\documentclass[10pt,a4paper]{article}
\usepackage[T1]{fontenc}
\usepackage{lmodern}
\usepackage[hmargin=23mm,vmargin=22mm,footskip=13mm,headheight=15pt]{geometry}
\usepackage{enumitem,array,calc,amsmath,amssymb,amsthm,mathtools,microtype}
\usepackage{titlesec,fancyhdr}
\usepackage{xcolor}
\usepackage[hidelinks]{hyperref}
\usepackage{embedfile}
\definecolor{SuppBlue}{HTML}{155589}
\edef\SuppFilename{\detokenize{Berge_transition_appendix.pdf}}
\newcommand{\SuppLink}[2]{#2}
\IfFileExists{\SuppFilename}{%
	\AtBeginDocument{%
		\embedfile[filespec={\SuppFilename},mimetype={application/pdf},
		desc={The two transition lengths for long Berge cycles. Supplementary appendix, pp. S1-S232.}]{\SuppFilename}%
	}
	\let\SuppLink\EmbeddedSuppLink
}{\PackageWarningNoLine{Supplement}{Appendix PDF missing. Typesetting plain references}}
\makeatletter
\newcommand{\BeginSuppItem}{%
	\let\SavedBibLabel\@biblabel
	\renewcommand{\@biblabel}[1]{\SuppLink{0}{\SavedBibLabel{##1}}}}
\newcommand{\EndSuppItem}{\let\@biblabel\SavedBibLabel}
\makeatother
\hypersetup{pdftitle={Long Berge cycles in 2-connected uniform hypergraphs},pdfauthor={Leilei Zhang},bookmarksdepth=3,bookmarksopen=true,bookmarksopenlevel=1}
\newtheorem{conjecture}{Conjecture}
\newtheorem{theorem}{Theorem}[section]
\newtheorem{lemma}[theorem]{Lemma}
\numberwithin{equation}{section}
\allowdisplaybreaks[2]
\setlist{leftmargin=1.65em,itemsep=3pt,parsep=1pt,topsep=4pt}
\newcommand{\tightlist}{\setlength{\itemsep}{2.5pt}\setlength{\parskip}{1pt}}
\titleformat{\section}{\large\bfseries}{\thesection.}{.55em}{}
\titleformat{\subsection}{\normalsize\bfseries}{\thesubsection.}{.55em}{}
\titleformat{\subsubsection}{\normalsize\itshape}{\thesubsubsection.}{.55em}{}
\titleformat{\paragraph}[runin]{\normalsize\bfseries}{}{0pt}{}
\titlespacing{\section}{0pt}{16pt plus 3pt minus 3pt}{6pt}
\titlespacing{\subsection}{0pt}{10pt plus 2pt minus 2pt}{4pt}
\titlespacing{\subsubsection}{0pt}{9pt plus 2pt minus 2pt}{2pt}
\titlespacing{\paragraph}{0pt}{5pt plus 1pt minus 1pt}{.6em}
\newcommand{\ind}{\mathbf{1}}

\makeatletter
\renewcommand{\l@subsubsection}{\@dottedtocline{3}{4.6em}{4.6em}}
\renewcommand{\l@subsection}{\@dottedtocline{2}{1.35em}{3.25em}}
\makeatother
\newcommand{\startcontents}{\clearpage\pdfbookmark[1]{Contents}{bcontents}\begingroup\setlength{\parskip}{0pt}\linespread{1.01}\small\tableofcontents\endgroup}
\newcommand{\arx}[1]{\href{https://arxiv.org/abs/#1}{arXiv:#1}}
\providecommand{\fl}[1]{\left\lfloor #1\right\rfloor}
\providecommand{\ce}[1]{\left\lceil #1\right\rceil}
\providecommand{\eps}{\varepsilon}
\begin{document}
	\thispagestyle{plain}
	\begin{center}
		{\LARGE\bfseries Long Berge cycles in 2-connected uniform hypergraphs\par}
		\medskip
		{\large Leilei Zhang\textsuperscript{1}\par}
		\smallskip
		{\small\itshape
			\textsuperscript{1}Faculty of Environment and Information Sciences, Yokohama National University, Yokohama, Japan\par}
		\smallskip
		\small\href{mailto:mathdzhang@163.com}{\texttt{mathdzhang@163.com}}
	\end{center}
	
	\begin{abstract}
		Let $G$ be a 2-connected bipartite graph with no cycle of length at least $2r$, where $r\ge3$. Let $T$ be a set of at least $r$ vertices in one part of $G$, each of degree at least $r$. We prove a lower bound on $|N(T)|$ that settles Jackson's conjecture on long cycles in bipartite graphs. For each $r\ge5$, equality holds for infinitely many values of $|T|$. For simple 2-connected $r$-uniform hypergraphs on $n$ vertices, we determine the maximum number of edges under the condition that every Berge cycle has length less than $k$. Our formulas hold for all $k\ge7$ and $n\ge r+1$.
	\end{abstract}
	
	\section{Introduction}
	\subsection{Two problems on long cycles}
	Let $G$ be a 2-connected bipartite graph with parts $X$ and $Y$. Suppose that every vertex of $X$ has degree at least $r$. In 1981, Jackson~\cite{Jackson} asked how small $|Y|$ must be to ensure that $G$ contains a cycle of length at least $2\min\{|X|,r\}$.
	
	When $|X|\le r$, the desired cycle covers $X$. Kostochka, Luo and Zirlin~\cite[Theorem~1.6]{KLZ} proved that $|Y|\le3r-5$ suffices in this case. For $|X|\ge r$, we state Jackson's conjecture in the form given by Li and Luo~\cite[Conjecture~4.1]{LL} (see also~\cite[Conjecture~5.3]{KLLZ}). Let $\varepsilon_r=1$ if $r$ is even and $\varepsilon_r=0$ if $r$ is odd.
	
	\begin{conjecture}[Jackson]\label{conj:jackson}
		Let $r\ge3$ be an integer and let $G=(X,Y)$ be a 2-connected bipartite graph with $|X|=a\ge r$. Suppose that every vertex of $X$ has degree at least $r$. If
		\begin{equation}\label{ja:condition}
			|Y|\le (r-2)\left\lfloor\frac{2(a-\varepsilon_r)}{r-1-\varepsilon_r}\right\rfloor+1,
		\end{equation}
		then $G$ contains a cycle of length at least $2r$.
	\end{conjecture}
	
	In this paper we prove Jackson's conjecture and use it, together with a refinement of our argument, to determine the maximum number of edges in a simple 2-connected $r$-uniform hypergraph on $n$ vertices containing no Berge cycle of length at least $k$.
	
	The \emph{incidence graph} of a hypergraph $H$ is the bipartite graph with parts $E(H)$ and $V(H)$ in which $F$ is adjacent to $v$ if $v\in F$. A \emph{Berge cycle} of length $s\ge2$ consists of distinct vertices $v_1,\ldots,v_s$ and distinct edges $F_1,\ldots,F_s$ such that $\{v_i,v_{i+1}\}\subseteq F_i$ for $1\le i\le s$, where $v_{s+1}=v_1$. It corresponds to a cycle of length $2s$ in the incidence graph. We call $H$ \emph{2-connected} if its incidence graph is 2-vertex-connected. A hypergraph is \emph{simple} if it has no repeated edges.
	
	For $r,k\ge3$, call a simple 2-connected $r$-uniform hypergraph \emph{admissible} if it contains no Berge cycle of length at least $k$. Let $E_{r,k}(n)$ be the maximum number of edges in an admissible hypergraph on $n$ vertices. If no such hypergraph exists, we leave $E_{r,k}(n)$ undefined.
	
	For example, if $k\le r$ and $n\le2k-3$, then every admissible $H$ has at most $k-1$ edges. Otherwise, apply Conjecture~\ref{conj:jackson} to its incidence graph with $k$ in place of $r$ and $a=|E(H)|\ge k$. The right-hand side of \eqref{ja:condition} is at least $2(k-2)+1$, so we obtain a Berge cycle of length at least $k$.
	
	For graphs, Kopylov~\cite{Kop} determined the maximum for $n\ge k\ge5$. One of his two constructions contains a clique of order $k-2$. In the other, some $\lfloor(k-1)/2\rfloor$ vertices meet all but at most one edge. For $r\ge3$ and $k\ge4r$, F\"uredi, Kostochka and Luo~\cite[Theorem~2.3]{FKL2} determined $E_{r,k}(n)$ for all sufficiently large $n$. Zhao, Gerbner and Zhou~\cite[Theorem~1.10]{ZGZ} extended this result to $k\ge2r+2$.
	
	F\"uredi, Kostochka and Luo~\cite[Section~9]{FKL2} also asked for the exact value at smaller orders. Their Construction~9.1 contains all $r$-sets on $k-2$ vertices and requires $r-1$ to divide $n-k+2$. This divisibility condition helps explain why the maximum can decrease when we add one vertex. For instance, $E_{4,9}(10)=37$, $E_{4,9}(11)=29$ and $E_{4,9}(12)=33$. We show in Section~\ref{uni:complete} that for $k\ge r+5$ and $n-k+2>r-1$, the presence of such a complete set forces this divisibility condition. In Section~\ref{drop} we determine the largest possible decrease for fixed $r$ and $k\ge r+5$.
	
	\subsection{Main results}\label{all:formula}
	Our first result strengthens Conjecture~\ref{conj:jackson}. For $T\subseteq X$, write $N(T)=\bigcup_{v\in T}N_G(v)$.
	
	\begin{theorem}\label{ja:main}
		Let $r\ge3$ be an integer and let $G=(X,Y)$ be a 2-connected bipartite graph with no cycle of length at least $2r$. If $T\subseteq X$ consists of $m\ge r$ vertices of degree at least $r$, then
		\begin{equation}\label{ja:bound}
			|N(T)|\ge\max\left\{3r-4,\,
			2+\frac{2(r-2)(m-\varepsilon_r)}{r-1-\varepsilon_r}\right\}.
		\end{equation}
	\end{theorem}
	
	For the remaining theorems let $r\ge3$. If $n\le r$, every vertex of a simple $r$-uniform hypergraph has degree at most one, so no admissible hypergraph exists. If $r+1\le n<k$, then $E_{r,k}(n)=\binom nr$. Indeed, every pair of vertices of the complete $r$-uniform hypergraph lies in at least $r-1$ edges. Its incidence graph therefore remains connected after the deletion of any one vertex.
	
	Henceforth assume $n\ge\max\{k,r+1\}$. Let $t=\lfloor(k-1)/2\rfloor$ and let $Q$ and $j$ be the integers such that $n-2=(r-1)Q+j$ and $0\le j<r-1$. Let $\ind_{\{P\}}$ be $1$ if $P$ holds and $0$ otherwise.
	
	\begin{theorem}\label{thm:small}
		If $7\le k\le r+2$, then
		\[
		E_{r,k}(n)=\max\left\{k-1,\,
		\left\lfloor\frac{k-1}{2}\right\rfloor
		\left\lfloor\frac{n-2}{r-1}\right\rfloor+\ind_{\{2\mid k\}}\right\}.
		\]
	\end{theorem}
	
	In particular, the first increase occurs at $n=3r-1$. For $k\ge7$, let
	\[
	L=
	\begin{cases}
		tQ+\ind_{\{2\mid k\}},&7\le k\le2r-2,\\
		\max\{(r-1)Q,\,2\lfloor(n-r+1)/2\rfloor\},&k=2r-1,\\
		n-\ind_{\{j\ne0,\ 2\nmid(n-r-1)\}},&k=2r,\\
		\binom{k-t}{r}+(n-k+t)\binom t{r-1},&k\ge2r+1 .
	\end{cases}
	\]
	In the third case, we subtract $1$ only when both conditions hold. For $k\ge r+4$ let $d=n-k+2$ and $x=n-k+3$, the numbers of vertices outside the two possible complete sets. Let $A$ and $B$ be defined on the following domains.
	\begin{align*}
		A&=\binom{k-2}r+
		\begin{cases}
			2,&2\le d\le r-1,\\
			2d/(r-1),&d\ge r,\quad (r-1)\mid d ,
		\end{cases}\\
		B&=\binom{k-3}r+
		\begin{cases}
			3x,&r=3,\ d\ge r,\\
			\max\{4,\,3\lfloor x/(r-1)\rfloor,\,2\lfloor x/(r-2)\rfloor\},
			&r\ge4,\ d\ge r .
		\end{cases}
	\end{align*}
	We omit $A$ or $B$ from a maximum whenever it is undefined.
	
	\begin{theorem} \label{thm:transition}
		For $k\in\{r+3,r+4\}$ we have
		\[
		E_{r,k}(n)=
		\begin{cases}
			2\lfloor n/2\rfloor,& (r,k)=(3,6),\\
			\max\{k,L\},& k=r+3,\quad r\ge4,\\
			n-r+3,& k=r+4,\quad r\ge5,\quad 2r+2\le n\le3r-1,\\
			\max\{A,B,L\},& k=r+4\text{ in the remaining cases}.
		\end{cases}
		\]
	\end{theorem}
	
	\begin{theorem}\label{thm:large}
		If $k\ge r+5$, then
		\[
		E_{r,k}(n)=\max\{A,B,L\}.
		\]
	\end{theorem}
	
	The \SuppLink{0}{supplementary appendix}~\cite[Theorem~A.1]{supp} proves Theorem~\ref{thm:transition}. For $r\ge5$, see \SuppLink{74}{Section~H ($k=r+3$)} and \SuppLink{127}{Section~I ($k=r+4$)}. \SuppLink{50}{Section~E} also gives the exact values for $3\le k\le6$.
	
	In Section~\ref{proofjackson}, we use two choices of a cycle to prove \eqref{ja:bound}. A cycle covering as many vertices of $T$ as possible yields the constant term. For the linear term, we maximize the number of vertices of $T$ covered by a longest cycle. In Section~\ref{jackson}, the distinct neighborhoods allow us to strengthen the count at separating pairs. This yields Theorem~\ref{thm:small}. In Section~\ref{prooflarge}, we first count the edges outside a complete set of $k-2$ or $k-3$ vertices. When neither set exists, we use a longest cycle for $k\le2r$ and a matching between hyperedges and pairs of vertices for larger $k$.
	
	\startcontents
	
	\clearpage\section{Preliminaries}\label{inputs}
	\subsection{Incidence paths and notation}
	We use Hall's theorem and Menger's theorem in their usual forms. By Dirac's theorem~\cite{Dirac}, a 2-connected graph of order $v$ and minimum degree $\delta$ contains a cycle of length at least $\min\{v,2\delta\}$. By the Erd\H{o}s--Gallai theorem~\cite{EG}, a graph of order $v\ge1$ and circumference less than $k$ has at most $(k-1)(v-1)/2$ edges. For papers listed with arXiv numbers, the theorem numbers refer to the arXiv versions.
	
	In a bipartite graph $G=(X,Y)$, we call the vertices of $X$ \emph{labels} and those of $Y$ \emph{points}. We often identify a label with its neighborhood. In Section~\ref{proofjackson}, distinct labels may have the same neighborhood. In the uniform hypergraph problem, the neighborhoods are distinct $r$-sets. The points on a cycle form its \emph{defining set}, and the labels on it are its \emph{slots}. Two consecutive points and the slot between them form a step. A label off the cycle is \emph{missed}. A label is \emph{pure} if all its neighbors lie in the defining set. Points off the cycle are \emph{exterior points}. The \emph{contacts} of a component of $G-V(C)$ on a cycle $C$ are the vertices of $C$ with neighbors in that component. Unless stated otherwise, a \emph{branch} at two terminals consists of a component left after deleting the terminals, together with the terminals and their edges to the component. Its \emph{budget} is the maximum number of internal labels on a path between the terminals in the branch.
	
	In Sections~\ref{jackson} and~\ref{prooflarge} we use
	\[
	K=k-1=2t+\varepsilon,\quad R=r-1,\quad
	n-2=RQ+j,\quad 0\le j<R,\qquad S=tQ+\varepsilon .
	\]
	Thus $\varepsilon\in\{0,1\}$. Some local counts use the same letters as the functions in the main theorems. A complete set of order $v$ supports all $\binom vr$ possible labels.
	
	A $K$-cycle uses $K$ labels. Unless we count steps or labels, the length of a path or a detour is its number of incidence edges. The \emph{exterior degree} of a label, on or off the cycle, is the number of its neighbors outside the defining set.
	
	When we split a graph at a separating pair, we may add an edge joining two vertices in the same part. A \emph{terminal path} is a simple path between two prescribed terminals with at least one internal vertex. We mark certain labels as targets. For a family $T$ of targets, let $U(T)$ denote the union of their point neighborhoods. We call it the \emph{support} of $T$. Each target has at least $r$ point neighbors unless we explicitly change the degree parameter. No target is incident with an added edge. A family is \emph{inseparable} if, after the deletion of any set of at most two vertices, the surviving targets all lie in one component.
	
	A \emph{region} is a nonempty connected set of vertices outside a path or cycle. Its external neighbors are its \emph{exits}. A $j$-fan from a vertex to a set consists of $j$ paths disjoint except at their common start, each truncated at its first hit on the set, with all hits distinct.
	
	\subsection{Two cuts and a crossing count}\label{s2.2}
	
	Let $P_0$ be a terminal path containing as many targets as possible. Add a distinguished edge between its ends to form a cycle $Z$. We keep this edge in every exchange, so that deleting it recovers a terminal path. If we start with a cycle $Z$ containing as many targets as possible, no distinguished edge is needed. In an incidence graph, taking all labels as targets on a cycle, or all nonterminal labels on a terminal path, amounts to maximizing the length. In this subsection let $Y$ be the set of points of $Z$ in the support of the targets, and let $c=|Y|$. For the crossing count we need only require that $Y$ contain both neighbors on $Z$ of each target on $Z$. For a longest cycle or a longest terminal path we may take all its points.
	
	Fix an orientation of $Z$. Choose two contacts $x_1,x_2$ and let $U_i$ be the first target strictly after $x_i$ in this orientation. We require that the two segments from $x_i$ to $U_i$ be disjoint and avoid the distinguished edge, if present. Let $J$ be an $x_1,x_2$-path whose interior lies outside $Z$ and contains a target. Deleting the two segments and using $J$, we obtain the path
	\[
	P=U_1\overrightarrow Z x_2\,J\,x_1\overleftarrow Z U_2 .
	\]
	This path contains every target on $Z$ and at least one more on $J$. We claim that $U_1,U_2$ have no common exterior neighbor. A common neighbor outside $J$ would close $P$ to a cycle. If a common neighbor lies on $J$, the subpath of $J$ from some $x_i$ to that neighbor contains an internal target. Replacing the segment from $x_i$ to $U_i$ by this subpath and the edge to $U_i$ increases the number of targets. More generally, no $x_i,U_i$-path with interior outside $Z$ can contain an internal target.
	
	Traverse $P$ from $U_1$ to $U_2$. On each part of $P$ inherited from $Z$, break the order at the distinguished edge if present. Two consecutive points $u,v$ of $Y$ in one such segment form a \emph{crossing} if $u\in U_2$ and $v\in U_1$. Joining $u$ to $U_2$ and $v$ to $U_1$ closes a cycle omitting only the open interval between $u$ and $v$ on $P$. Both neighbors of every target in that interval belong to $Y$, so it contains at most one target. Since $J$ adds at least one target, equality must hold. Thus the interval consists of a single target $B$, and $J$ contains exactly one internal target.
	
	Let $b$ count the crossings and let $E$ be the sum of the exterior degrees of $U_1,U_2$. For consecutive $u,v$ as above, count the incidences $u\in U_2$ and $v\in U_1$. There is at most one, except at a crossing. On a segment with $a\ge1$ points of $Y$, the $a-1$ tests leave just two incidences untested, one at each end. Thus the contribution of the segment is at most $a+1$ plus its number of crossings. Each discarded point of $Y$ meets at most one successor, since a common neighbor would close $P$. There are at most two retained segments, or three if we break at the distinguished edge. Since both successors have degree at least $r$,
	\[
	E+b\ge
	\begin{cases}
		2r-c-2,&\text{cycle},\\
		2r-c-3,&\text{terminal path}.
	\end{cases}                                                   \tag{A1}\label{eq:A1}
	\]
	Each test with neither incidence increases the lower bound by one.
	
	\textbf{Separation of crossing slots.} A crossing slot $B$ and $U_2$ cannot have a common neighbor outside $Z\cup J$. Otherwise, start at $U_1$, follow $P$ to $B$, pass through the common point to $U_2$, follow $P$ backwards to $v$ and close at $U_1$. The same argument applies to $U_1$. If two crossings $u_i,B_i,v_i$ occur in this order and $B_1,B_2$ share a point $w$ outside the original cycle and $J$, then
	\[
	U_1\overrightarrow P B_1\,w\,B_2\overrightarrow P U_2\,
	u_2\overleftarrow P v_1\,U_1
	\]
	is a cycle containing all the targets of $P$. The reversed segment may be a single vertex. In both arguments a connection internally disjoint from the original cycle and $J$ can take the place of the common point.
	
	Interchanging the cuts if necessary, we may assume the cyclic order is
	\[
	x_1,\ldots,U_1,\ldots,u,B,v,\ldots,x_2,\ldots,U_2,\ldots,x_1.
	\]
	Nor is there an $x_1,B$-path whose interior lies outside $Z$ and contains a target. Otherwise we could gain a target by appending the path that runs backwards from $B$ to $U_1$, takes $U_1v$ and continues forwards to $x_1$. All these exchanges preserve the distinguished edge.
	
	\phantomsection\label{base:third} Let $U_3\ne B$ be the first target strictly after a third contact $x_3$. We show that the separation also holds for $B,U_3$. Assume the three cuts are disjoint and avoid the distinguished edge, and that any two contacts can be linked by a path $J_{ij}$ with interior in the same exterior component and containing a target there. The case $x_3=B$ was just excluded. If $B$ is linked to $U_3$ by a path $J'$ off the cycle and internally disjoint from that component, use the first cycle below when $x_3$ lies between $x_2$ and $B$ in the forward order and the second otherwise.
	\[
	\begin{aligned}
		&U_3\overrightarrow Z u\,U_2\overrightarrow Z x_3\,
		J_{32}\,x_2\overleftarrow Z B\,J'\,U_3 ,\\
		&U_1\overrightarrow Z B\,J'\,U_3\overrightarrow Z x_1\,
		J_{13}\,x_3\overleftarrow Z v\,U_1 .
	\end{aligned}
	\]
	In each case the discarded segments are two cuts and one incidence at $B$. The cycle keeps every old target and the distinguished edge and gains a target on the new link, a contradiction.
	
	\textbf{Support of the targets.} Fix a family $T$ of targets and let $P_0$ be a terminal path containing as many targets as possible. Let $Y=V(P_0)\cap U(T)$ and let $f$ be a missed target. The open interval between any two neighbors of $f$ on $P_0$ contains a target, since otherwise we could insert $f$. Let $a'=|f\cap Y|$, and let $a$ be its maximum over all such pairs $P_0,f$. Suppose that $f$ has two arms to $P_0$ whose ends admit the two disjoint cuts described above, both avoiding the distinguished edge. Let $J$ be the union of these arms, disjoint except at $f$. Shorten each arm by joining $f$ directly to its last neighbor on that arm. Let $\lambda$ count the exterior points that $f$ shares with the two successors. Any such point shared with $U_i$ must lie on the arm to $x_i$. Otherwise we could go from $x_i$ through $f$ to $U_i$. Hence $\lambda$ is at most the number of indirect arms. Exchanging a crossing slot $B$ for the target on $J$ leaves a terminal path with the same number of targets. By the choice of $a$, at least $r-a$ neighbors of $B$ lie off this new path. The two cycles below show that none of these neighbors were discarded in the cuts. They therefore lie outside $Z\cup J$. None meets $f$, since we could then go from $x_1$ along $J$ to $f$ and through the common point to $B$, with the cuts interchanged if necessary. By the separation of the crossing slots,
	\[
	\begin{aligned}
		|U(T)|&\ge c+r-a'-\lambda+E+(r-a)b\\
		&\ge 3r-3-a'-\lambda+(r-a-1)b .                  \end{aligned}\tag{T}\label{eq:T}
	\]
	If $J$ contains at least two internal targets, we can bound the exterior degree sum without shortening the arms. There are no crossings, so $E\ge2r-c-3$ follows directly.
	
	Let $D$ be the component of $G-V(Z)$ containing the interior of $J$. Suppose a crossing label $B$ is joined to a discarded point $w$ directly or through a different exterior component. In the cyclic order used above, take the first cycle below if $w$ was discarded in the first cut and the second otherwise.
	\[
	\begin{aligned}
		&x_1\,J\,x_2\,\overleftarrow Z B\,\cdots\,w\,\overrightarrow Z u\,
		U_2\,\overrightarrow Z x_1,\\
		&x_2\,J\,x_1\,\overleftarrow Z w\,\cdots\,B\,\overleftarrow Z U_1\,
		v\,\overrightarrow Z x_2 .
	\end{aligned}
	\]
	Each cycle preserves the distinguished edge when present, retains all the old targets and gains a target on $J$. Thus the exclusion applies even when we maximize only the number of targets.
	
	\paragraph{Longest cycles and longest terminal paths.} Here all labels except the terminals are targets. Each successor $U_i$ has at most one neighbor in $D$. If it has one, $x_i$ must be a slot, and both vertices have the same unique neighbor in $D$. Otherwise we could join them by a path containing an internal label. No other exterior component can meet both successors, since it would close $P$. A crossing slot $B$ has the same property with respect to $x_1$, so any neighbor it has in $D$ must already lie on $J$. Hence, after closing at the crossing, the exterior component of the new cycle containing $B$ consists precisely of $B$ and the old components other than $D$ that it meets. In particular, if every label missed by any longest cycle has at least $s$ exterior points, then each crossing slot contributes at least $s$ additional exterior points outside the old cycle and $D$.
	
	\subsection{Two fans in the same exterior component}\label{s2.6}
	
	\begin{lemma}\label{lm:fan-common}
		Let $Z$ be a longest cycle in a 2-connected bipartite graph $G$, with $|Z|\le4t+2$ and $t\ge2$. If two distinct labels in one component of $G-V(Z)$ each have a $(t+1)$-fan to $Z$, they have the same neighborhood, of size $t+1$.
	\end{lemma}
	\begin{proof}
		Let $K=|Z|/2$, and let $F_1,F_2$ be the two fan centers in the same exterior component $D$. Either cycle arc between two distinct hits is at least as long as any path with the same ends and interior in $D$. In particular, its length is at least two.
		
		Suppose the two centers lie in the same 2-connected block of $D$. Follow each arm backwards from its hit to its first vertex in the block. Call this vertex the \emph{root} of the arm. Each hit has one or two roots. In cyclic order, group consecutive hits with the same unique root, treating each hit with two roots as a group on its own. There are at least two groups, since a single root would differ from at least one fan center, and at most one arm of that fan could pass through it. Suppose there are $g$ groups and $g+e$ distinct hits. A group of $s$ hits receives at most $s+1$ arms. This is clear if $s=1$. If $s\ge2$, the group has a unique root. At least one fan has its center elsewhere and contributes at most one arm to the group. Hence $2(t+1)\le2g+e$. For successive hits in different groups we can choose distinct roots. The two paths to these roots are disjoint. Otherwise a path with interior outside the block would join distinct vertices of the block, contrary to its maximality. Inside the block the roots can be joined by a path of length at least two, so each gap between groups has length at least four. Thus
		\[
		2K\ge4g+2e\ge4(t+1),
		\]
		a contradiction.
		
		Otherwise, since the centers are nonadjacent, $D$ has a cut vertex $w$ separating them. Let $D_i$ be the component of $D-w$ containing $F_i$, and let $X_i$ be the set of hits of arms of fan $i$ avoiding $w$. Thus $|X_i|\ge t$. For distinct $x\in X_1,y\in X_2$, join $x$ to $w$ through $D_1$ and $y$ to $w$ through $D_2$. Each path has length at least two, so each arc between $x$ and $y$ has length at least four. Suppose each set has a hit of its own and let $b$ be the number of common hits. At least $b+2$ gaps then have length at least four. Indeed, on each side at most $|X_i|-b-1$ gaps have both ends exclusive to that side. Hence $2K\ge2(2t-b)+2(b+2)$, a contradiction. Thus one set contains the other. Since both have size $t$ or $t+1$, at most one hit belongs to just one set. Every gap has length at least four. As $4|X_1\cup X_2|\le2K\le4t+2$, we have $X_1=X_2$ and both sets have size $t$.
		
		The first fan has one more arm, passing through $w$ to a new hit $z$. The interior of the final segment from $w$ to $z$ meets at most one component of $D-w$. Each common hit can therefore reach $w$ through one of $D_1,D_2$ disjoint from this interior and then follow the final segment to $z$. Consequently $z$ is at distance at least three from every common hit, so the gap containing it has length at least six. By $2K\le4t+2$ this gap has length exactly six and all others have length four. Each common hit $x$ borders a gap of length four. Combining any path from $x$ through $D_1$ to $w$ with a path from the other end through $D_2$ to $w$ forces the former path to have length exactly two. Let $u$ be its internal vertex. If $w$ had another neighbor in $D_1$, joining $u$ to that neighbor inside $D_1$ would give a longer path. Thus $u$ is the only neighbor of $w$ in $D_1$. Applying the same argument at every common hit shows that its only neighbor in $D_1$ is also $u$. The retained arms of the first fan all pass through $u$, so $u=F_1$. There is no other cycle contact of $D_1$. Otherwise a connection through $w$ to the second side would force this contact to be at distance at least four from every common hit, more than half the largest gap. Thus $F_1$ has exactly $t$ neighbors on $Z$. A neighbor in $D$ other than $w$ could reach neither $w$ nor the cycle after deletion of $F_1$, contrary to 2-connectivity. The same holds for $F_2$. The common set of hits together with $w$ is the neighborhood of both labels.
	\end{proof}
	\phantomsection\label{onehigh}\label{twofans}
	In particular, in a simple uniform hypergraph at most one such label lies in each exterior component. The same conclusion holds for labels of degree greater than $t+1$, even if repeated neighborhoods are allowed.
	
	\subsection{Descent between two exits}\label{ja:sets}
	For a connected vertex set $D$ meeting $T$, call the vertices of $\partial D=N_G(D)\setminus D$ its \emph{exits}, and let
	\[
	h=|\partial D|,\qquad s=|\partial D\cap X|,\qquad p=|D\cap T|.
	\]
	We call $D$ \emph{minimal} if every proper connected subset meeting $T$ has more than $h$ exits. A \emph{passage} between distinct exits is a path with nonempty interior contained in $D$. In a bipartite graph its length is twice the number of internal labels plus the number of ends that are labels.
	
	\phantomsection\label{ja:through} If $D$ is minimal, any two exits can be joined by a passage through any one or two prescribed targets of $D$. Indeed, fix the exits and choose a passage $P$ covering as many prescribed targets as possible. If no such passage covers all the prescribed targets, choose $P$ and a component $W$ of $G[D]-V(P)$ containing a missed target so that $|W|$ is as small as possible, subject to the first choice. At least three vertices of $P$ have a neighbor in $W$, since these vertices and the other $h-2$ exits of $D$ account for all exits of $W$. Between consecutive such vertices there must be a prescribed target in the open interval. Otherwise rerouting through $W$ gains a prescribed target or leaves one in a smaller component, since the discarded vertices have no neighbors in $W$. Two disjoint open intervals would then contain two prescribed targets on $P$, leaving none in $W$.
	
	Links to a cycle or a path stop at their first hit and may have length zero. We use Menger's theorem in two forms.
	\begin{enumerate}
		\item If $D$ minimizes $h$ among connected sets meeting $T$ and disjoint from a cycle $Z$, there are $h$ vertex-disjoint links in $G-D$ from $\partial D$ to $Z$. Otherwise delete a smaller separator, possibly including ends of links. The component containing $D$ in the remaining graph misses $Z$ and has fewer than $h$ exits.
		\item Suppose $W$ meets $T$, is disjoint from a path $P$, and $\partial W\subseteq V(P)\cup B_0$, where $B_0$ misses both $W$ and $P$. Among connected subsets of $W$ meeting $T$ choose $D'$ with the fewest exits, say $h'$. In the graph induced by $(W\setminus D')\cup V(P)$ there are at least $h'-|B_0|$ disjoint links from exits of $D'$ to $P$. Otherwise deleting a smaller separator together with $B_0$ leaves a component containing $D'$ inside $W$ with fewer than $h'$ exits. The same proof works with two specified vertices in place of $P$.
	\end{enumerate}
	
	Let $D$ be minimal with $h\ge2$. Fix two exits $u,v$. Let $c$ be the largest number of internal labels on a passage between them. Suppose $p>c$. Choose a longest $u,v$-passage $P$. Some component $W$ of $G[D]-V(P)$ meets $T$. Inside $W$ choose a connected set $D'$ meeting $T$ with the fewest exits and then of least order. Define $h',s',p'$ for $D'$ as for $D$. Then $D'$ is minimal and $h'>h$. Apply the second link assertion with $B_0=\partial D\setminus\{u,v\}$ to obtain $j=h'-h+2\ge3$ disjoint links to $P$. Let $q$ count the links starting at labels other than $u,v$. There are $h-2$ unused exits and at most $\min(s,2)$ starts at label ends of $P$, so
	\[
	s'\le h-2+\min(s,2)+q .
	\]
	Order the links by their hits on $P$. For each consecutive pair maximize the number of internal labels on a passage through $D'$ between their starts. Let $c'$ be the least of these maxima and fix a pair attaining it. By the \hyperref[ja:through]{prescribed-target property}, $c'\ge1$. Replace the interval between successive hits on $P$ by the two links and a maximizing passage. Since $P$ is longest and the two ends stay fixed, the number of internal labels cannot increase. Summing gives
	\[
	(j-1)c'+q\le c .
	\]
	Indeed, each label start off $P$ occurs in at least one detour, while each label start on $P$ other than $u,v$ is internal to $P$ but outside the open intervals. Consequently
	\begin{equation}\label{js:desc}
		\begin{aligned}
			h'+c' &\le h+c-(j-2)(c'-1)-q,\\
			s'+c' &\le h+c-3+\min(s,2).
		\end{aligned}
	\end{equation}
	
	These inequalities use only $c'\ge1$ and the two preceding bounds. The argument also works if a path is chosen to maximize its number of internal targets. In that case $c,c'$ count only these targets and $s,s',q$ count only marked labels.
	
	\subsection{Support bounds for fixed terminals}\label{s2.4}
	
	\begin{lemma}\label{lm:terminals}
		Let $c,d$ be positive integers and let $\beta$ be real. In a bipartite graph fix two distinct terminals and select $m\ge1$ nonterminal labels of degree at least $d$. Let $N$ denote the size of their support. Suppose the graph becomes 2-connected after we delete all nonterminal points of degree one and add the edge between the terminals. Then the following bounds hold.
		
		\begin{itemize} \tightlist
			\item Suppose every terminal path uses at most $c\ge1$ selected labels. If $\beta\ge1,\ d-\beta c\ge\max(2,\beta)$, then
			\[
			N\ge \beta m+d-\beta c .               \tag{D}\label{eq:D}
			\]
			\item Suppose every terminal path uses at most $c\ge2$ internal labels and the selected labels of degree exactly $d$ have pairwise distinct neighborhoods. If $1\le\beta\le2,\ \beta c\le d-1$, then
			\[
			N\ge\beta m+d+1-\beta c .               \tag{D+}\label{eq:D+}
			\]
			The only possible exception occurs when $d=c+2$ and $\beta>1$. In this case, if the bound fails, there are $c+1$ selected labels with $c+1$ common neighbors. Each of these labels has exactly one further neighbor, a nonterminal point of degree one. If $d\ge c+3$, it suffices in \hyperref[eq:D+]{(D+)} as well to bound only the number of selected labels on a terminal path.
		\end{itemize}
	\end{lemma}
	\begin{proof} We prove both bounds by induction on $c$. For \hyperref[eq:D+]{(D+)} it suffices to consider $\beta<2$, since we can let $\beta$ tend to $2$ from below. Let $b$ denote the constant term on the right. In either case $b\ge\max\{2,\beta\}$. Suppose the numerical bound fails. Choose an inclusion-minimal nonempty family $T$ of selected labels for which it fails. Let $M=|T|$ and, for the rest of the proof, let $N=|U(T)|$. Then $M\ge c+1$. Indeed, for \hyperref[eq:D]{(D)} this follows from $N\ge d$. For \hyperref[eq:D+]{(D+)} a single label satisfies the bound since $\beta(c-1)\ge1$, and any two selected labels together meet at least $d+1$ points.
		
		For any partition of $T$ into two nonempty families, the sizes of their supports sum to at least $\beta M+2b>N+b$. Hence the supports meet in more than $b$ points. A point meeting just one label of $T$ is \emph{private} to that label. Each label has fewer than $\beta$ private points, since deleting it leaves at least $\beta(M-1)+b$ points in the support. Let $C$ be the incidence graph of $T$ with all private points deleted. The intersection bound ensures that $C$ is connected and has no cut vertex in the point part. If a label were a cut vertex, its deletion would leave two nonempty families of labels with disjoint supports. Then $N\ge\beta(M-1)+2b\ge\beta M+b$, a contradiction. Thus $C$ is 2-connected. Each point of $C$ has degree at least two, and each label has degree at least three. For \hyperref[eq:D]{(D)} this follows from $d-\beta\ge2$. For \hyperref[eq:D+]{(D+)} each label loses at most one point. If $d=3$, then $\beta=1$ and no point is lost.
		
		By Menger's theorem there are two disjoint paths from the terminals to $C$, possibly of length zero. Stop them at their first hits $x,y$ on $C$. The added terminal edge cannot occur on either path. In $C$ every $(x,y)$-path uses at most $c$ labels, counting its ends if they are labels. For $c=1$, 2-connectivity yields an $x,y$-path through a point distinct from $x,y$. The two labels next to that point contradict the bound. Suppose $j\ge1$ of the two hits are labels. If $j=c=2$, a path through a third label gives a contradiction. Otherwise restore the private points. With $x,y$ as terminals, the remaining $M-j$ labels have budget $c-j$. Since $d-\beta(c-j)\ge\max\{2,\beta\}$, induction in \hyperref[eq:D]{(D)} yields
		\[
		N\ge\beta(M-j)+d-\beta(c-j)=\beta M+d-\beta c .
		\]
		In the case of \hyperref[eq:D+]{(D+)}, each hit that is a label is entered from a private point, since the prescribed terminals are unselected and the paths stop on reaching $C$. These $j$ points lie outside the support of the remaining labels. Thus in \hyperref[eq:D+]{(D+)} we can increase the last bound by $j\ge1$. Both cases contradict the choice of $T$. Thus we need only consider the case where $x,y$ are both points.
		
		\textbf{Base case $c=2$ for (D+).} In $C$ take $x,y$ as terminals. By 2-connectivity, every vertex lies on an $x,y$-path. Since each such path uses at most two labels, every label meets at least one terminal. If $F,z,L,w,H$ is a path avoiding the terminals and using three distinct labels, then $F,H$ must both meet the same terminal and miss the other. Otherwise we obtain a terminal path with three labels. Call the set of neighbors of a label in $C$ other than the two terminals its \emph{trace}. The support intersection bound implies that $C-\{x,y\}$ is connected. A label with a singleton trace meets both terminals. Its trace cannot meet a larger trace, since we could go from the common point through the label with the larger trace to another point of that trace and continue to a third label, violating the preceding restriction. Thus if there is a singleton trace, all traces are the same singleton. Each label then meets three common points and has at most one private point. If $d=3$, then $\beta=1$, so there are no private points and the neighborhoods coincide. This contradicts the hypothesis. Thus $d=4$, and each label has one private point. We check below that these points have degree one in the original graph.
		
		Suppose each trace has at least two points. If a nonterminal point $z$ meets at least three labels, choose any one of them, $L$, another point $w$ of its trace and a second label $H$ meeting $w$. For each label $F\ne L,H$ meeting $z$, apply the preceding restriction to $F,z,L,w,H$. Thus all labels at $z$ other than $L$ meet only the same terminal as $H$. Varying $L$, we see that all labels at $z$ meet only the same terminal, contrary to the existence of a terminal path through $z$. Thus each nonterminal point meets exactly two labels. Suppress these points to obtain a connected graph on the labels. A terminal path through a suppressed point assigns its two labels to distinct terminals. On the other hand, the end labels of any simple two-edge path in the resulting graph meet only the same terminal. Hence there is no triangle. Nor is there a simple three-edge path, since the terminals met by successive labels would alternate, giving a terminal path with four labels. The underlying simple graph must therefore be a star. Its leaves, of which there are at least two, all meet only the same terminal. The other terminal then has degree at most one in $C$, a contradiction.
		
		\textbf{Common induction step.} We now consider \hyperref[eq:D]{(D)} for $c\ge2$ and \hyperref[eq:D+]{(D+)} for $c\ge3$. The graph $C-x$ is connected and has minimum degree at least two. If it is 2-connected, let $B=C-x$ and $z=y$. Otherwise take an end block $B$ whose interior avoids $y$, and let $z$ be the cut vertex leading to $y$. Since $C$ is 2-connected, some label $X\ne z$ in the block meets $x$. Restore the private points of the labels in the block. Let $m_B,n_B$ denote the numbers of labels and points, respectively, after this step. Every $X,z$-path in the block can be extended at the start by $x$ and at the end by a path to $y$ avoiding the interior of the block. All nonterminal labels have degree at least $d-1$. For \hyperref[eq:D+]{(D+)}, those of degree exactly $d-1$ lost only $x$, so their neighborhoods remain pairwise distinct.
		
		Suppose $z$ is a point. If the block is the whole graph left after deleting $x$, the original point count decreases by one. For a proper end block, all its points except $z$ disappear from the support when we delete its labels. Thus $N-(n_B-1)\ge\beta(M-m_B)+b$, so $n_B-1<\beta m_B$. In both cases $n_B<\beta m_B+b-1$. Yet applying the corresponding induction hypothesis with terminals $X,z$ and parameters $c-1,d-1$ gives
		\[
		n_B\ge \beta(m_B-1)+b+\beta-1 .
		\]
		Thus only the exception in \hyperref[eq:D+]{(D+)} is possible. After restoring $x$, we have $d=c+2$ and there are $c$ labels in $C$ whose neighborhoods are all the same set $S$ of $c+1$ points, with $x\in S$. Their extra points are distinct from $z$. Each has degree one after the restriction to the block, so it was a restored private point and is private in $T$.
		
		If $z$ is a label, the end block is proper and all the points counted meet only labels of this block. Deleting the labels of $B$ removes all $n_B$ points from the support. Minimality gives $\beta c\le d-1\le n_B<\beta m_B$, so $m_B\ge c+1$. When $c=2$ a path through a third label gives a contradiction. Otherwise (D) with parameters $c-2,d-1$ gives
		\[
		n_B\ge\beta(m_B-2)+d-1-\beta(c-2)\ge\beta m_B,
		\]
		again a contradiction. The required lower bounds on the constants in the induction all follow from $b\ge\max(2,\beta)$.
		
		\textbf{The common-set exception.} Suppose that $c$ labels have the same neighborhood $S$ of size $c+1$ in $C$, as above. This includes the singleton trace case for $c=2$. If $y\notin S$, take a path from $y$ in $C-x$ up to its first hit on $S$, then append a spanning path through this set using the $c$ labels and ending at $x$. The path to its first hit uses at least one further label, so the resulting path exceeds the budget. Thus $x,y\in S$. Each component of $C-S$ has at least three contacts, since otherwise the support of its labels would meet that of the remaining family in at most two points. If a component contains a point, a 2-fan from this point to $S$ gives an ear using at least two labels. If its ends are $x,y$, go from a third contact through the component up to the first hit on the interior of the ear. Keep the part of the ear through the specified point. The resulting ear still uses at least two labels and its pair of ends differs from $\{x,y\}$. Choose a spanning $(x,y)$-path on $S$ in which the ends of the ear occur consecutively. Use $c$ of the common labels for this path. Replacing the corresponding step by the ear exceeds the budget. Thus all points of $C$ lie in $S$. Since $d=c+2$ and each label has at most one private point, all labels meet every point of $S$ and have one private point each. In particular $\beta>1$.
		
		Here $d=c+2$, so the bound on the number of internal labels applies to all labels. Since a spanning $x,y$-path on $S$ already uses $c$ labels, the two original connecting paths cannot use any nonterminal label. Each therefore has length zero or goes directly from a label terminal to $S$. Let $w_i$ be the private point of $F_i\in T$. Every prescribed point terminal belongs to $S$, so $w_i$ is nonterminal. If it meets another label in the host graph, take a path from it avoiding $F_i$, stopping as soon as it reaches $S$, another label in $T$ or a label terminal. Such a path exists by 2-connectivity of the host graph after the leaf deletions and addition of the terminal edge. If the path hits $S$, use the path together with $F_i$ to replace a step incident with the hit in the spanning order. If it hits another label $F_j$, replace a step by $F_i,F_j$ and the connection between them. As $M\ge c+1$, in both cases at least $c-1$ unused labels remain for the other $c-1$ steps. If the path first hits a label terminal, go backwards from that terminal to $F_i$ and then use all $c+1$ points of $S$ and $c$ other labels to reach the attachment of the opposite terminal. Each case exceeds the budget. Thus these private points are leaves of the host graph.
	\end{proof}
	
	Consider the graph $C$ of a minimal family violating the numerical bound in \hyperref[eq:D]{(D)}. The proof shows that any two distinct vertices of $C$ can be joined in $C$ by a path using at least $c+1$ labels, counting its ends if they are labels. Thus, if every detour between two contacts uses at most $c$ targets, we can apply (D) directly to the exterior neighbors of the targets in an exterior component. We need only take disjoint connections from $C$ to the cycle. Suppose instead that the bound applies only to paths from a fixed label $F$ that return to the cycle through exterior points. Delete $F$ and consider each adjacent connected exterior part separately, identifying the remaining cycle positions to form one terminal and taking $F$ as the other. Adding the terminal edge again gives a 2-connected graph, so we can likewise take disjoint connections from $C$ to the terminals. For \hyperref[eq:D+]{(D+)} the only step needing extra connectivity is the check that the private points are leaves of the host graph when $d=c+2,\ \beta>1$. In all other cases disjoint connections from the terminals to $C$ suffice.
	
	\textbf{Convention for identifying contacts.} We may retain one contact as the first terminal. Alternatively, we may take an internal label as the first terminal and treat the components left by its deletion separately. In the latter case delete the direct incidences between the first terminal and the points of the cycle. Identify all remaining point contacts to form the other terminal $y$, introducing a new vertex $y$ if there are none. For each slot contact $S$, introduce a separate new label for each incidence from an exterior point $z$ to $S$, replacing the incidence by
	\[
	z,\ L_{zS},\ y .
	\]
	Even distinct incidences at the same slot require distinct new labels. A terminal path can then use at most one auxiliary label, only in its last step, corresponding precisely to a hit at the original slot. With one auxiliary label shared by all exterior neighbors, a path could leave through a different exterior neighbor, and the original bound for paths stopping on first reaching the cycle would no longer apply directly.
	
	Each part attaches to both terminals. After the deletion of any internal vertex, each remaining component still meets a terminal. Otherwise the deleted vertex would be a cut vertex of the original graph. After deletion of either terminal the original connected interior still attaches to the other. Thus adding the terminal edge gives a 2-connected graph. Exterior points retain their original degrees. For \hyperref[eq:D+]{(D+)} the auxiliary labels on a path count against the budget but do not enter the number of targets being estimated. Identifying point contacts can reduce the degrees of the original labels or make their neighborhoods coincide. Hence each use of the stronger bound below also requires checking that the targets of degree exactly $d$ have pairwise distinct neighborhoods.
	
	\section{Proof of Jackson's conjecture}\label{proofjackson}
	We first deduce Conjecture~\ref{conj:jackson} from Theorem~\ref{ja:main}. Suppose that $G$ satisfies the hypotheses of the conjecture but has no cycle of length at least $2r$. Applying \eqref{ja:bound} with $T=X$ gives
	\[
	|Y|\ge 2+(r-2)\frac{2(a-\varepsilon_r)}{r-1-\varepsilon_r}
	\ge 2+(r-2)\left\lfloor\frac{2(a-\varepsilon_r)}
	{r-1-\varepsilon_r}\right\rfloor ,
	\]
	contradicting \eqref{ja:condition}. It remains to prove Theorem~\ref{ja:main}.
	
	Let $G=(X,Y)$ be a 2-connected bipartite graph with no cycle of length at least $2r$. Let $T\subseteq X$ be a set of targets, each of degree at least $r$. We impose no further conditions on the other vertices. Throughout this section let
	\[
	m=|T|,\qquad K=r-1=2L+\eps,\qquad
	L=\lfloor K/2\rfloor,\qquad \eps=\varepsilon_r,\qquad
	\alpha=\frac{r-2}{L},\qquad F(m)=2+\alpha(m-\eps).
	\]
	We shall prove $|N(T)|\ge\max\{3r-4,F(m)\}$ for $m\ge r$.
	
	\subsection{When no cycle covers the targets}\label{ja:cover}
	
	\phantomsection\label{ja:lem:jackson-support} We first prove that
	\[
	|N(T)|\ge 3r-4
	\]
	whenever $|T|\ge2$ and no cycle covers $T$. We allow fewer than $r$ targets here. In the induction we shall need this bound for $|T|=r-1$.
	
	Following~\cite{KLZ}, choose a cycle $C$ covering as many targets as possible. Subject to this, choose $C$ and a missed target $f$ so that $a=|N_G(f)\cap V(C)|$ is as large as possible. Since any two vertices of $G$ lie on a common cycle, $C$ covers at least two targets. Let
	\[
	U=N(T),\qquad Y_C=U\cap V(C),\qquad c=|Y_C|,\qquad s=r-a .
	\]
	Thus $a\le c\le r-1$, and $f$ has at least $s$ neighbors off $C$.
	
	Take a 2-fan from $f$ to $C$, using $\min\{a,2\}$ direct edges. For $a=1$, find the second arm after deleting the only neighbor on $C$. For $a=0$, use Menger's theorem. On each arm join $f$ directly to its last neighbor and omit the intervening vertices. The arms together form a path $Q$ with ends $u,v$ on $C$. Each open arc between the ends contains a target, since replacing an arc without one by $Q$ would gain $f$.
	
	Orient $C$ and take the first targets $A,B$ strictly following $u,v$, respectively. As in Section~\ref{s2.2}, form the path
	\[
	D=A\overrightarrow C v\,Q\,u\overleftarrow C B .
	\]
	For a label $z$, let $E_z=N_G(z)\setminus V(C)$. By the two cuts, $E_A,E_B$ are disjoint. Any point common to $E_A$ and $E_f$ lies on the arm from $f$ to $u$, for otherwise we could replace the cut from $u$ to $A$ by a path through $f$. Only the first point of that arm can qualify. The same holds at $v$. Thus
	\[
	e=|E_A|+|E_B|,\qquad
	\lambda=|(E_A\cup E_B)\cap E_f|\le 2-\min\{a,2\}.
	\]
	
	Let $j$ be the number of crossings on the two retained arcs, with the points of $Y_C$ in their order on $D$. By \eqref{eq:A1}, $e+j\ge 2r-c-2$. Each crossing displaces one target $g$, giving a cycle covering as many targets as $C$. By maximality of $a$, at least $s$ neighbors of $g$ lie off that cycle. By the two exchanges for discarded points in Section~\ref{s2.2}, no such neighbor lies in a discarded interval. Hence all these neighbors lie outside $C\cup Q$. The sets $N_G(g)\setminus V(C\cup Q)$ over all crossings are pairwise disjoint and avoid $E_A\cup E_B$ by the separation argument of that section. They also avoid $E_f$. Indeed, for a crossing on $A\overrightarrow C v$, a common point would allow us to go from $u$ along $Q$ to $f$ and then through that point to $g$, a forbidden connection through a target. Reverse $D$ for the other arc. Consequently
	\begin{equation}\label{ja:eq:jackson-crossings}
		|U|\ge c+s+e-\lambda+sj
		\ge 2r-2+s-\lambda+(s-1)j .
	\end{equation}
	For $a\le2$, we have $s-\lambda\ge r-2$ and $s\ge1$, proving the bound.
	
	Suppose $a\ge3$. We first show that $s\ge2$. If $s=1$, then $a=r-1$. Hence $C$ has length $2r-2$ and every point on it is adjacent to $f$. Start at $f$ via an exterior neighbor and use connectivity of $G-f$ to continue to a first hit $z$ on $C$. From $z$ return along this path to $f$, then go directly to the first point strictly following $z$ on $C$. If $z$ is a label, this replaces one edge by at least three. If $z$ is a point, it replaces two edges by at least four. In either case the resulting cycle has length at least $2r$, a contradiction.
	
	Let $h=r-c\ge1$. For each of the $a$ neighbors $z$ of $f$ on $C$, let $A_z$ be the first target after $z$. Any two neighbors can serve as $u,v$ in the two cuts. Hence the successors are distinct and their exterior neighborhoods are pairwise disjoint and avoid $E_f$. If $|U|\le3r-5$, then
	\[
	\sum_z |E_{A_z}|\le 3r-5-c-s=r+a+h-5 .
	\]
	Choose two successors with minimum sum $e$ of exterior degrees. Twice the average exterior degree of all $a$ successors bounds $e$ from above. Thus
	\[
	e\le 4+\frac{2(s+h-5)}a<s+h+1 ,
	\]
	where the strict inequality follows from $(a-2)(s+h-3)+4>0$. Hence $e\le h+s$, so $j\ge 2r-c-2-e\ge a-2$. Now $\lambda=0$ and $s\ge2$, so \eqref{ja:eq:jackson-crossings} gives $|U|\ge 2r-2+s+a-2=3r-4$, a contradiction.
	
	\subsection{Large fans to a longest cycle}\label{ja:high}
	We now give priority to the length of the cycle. A longest cycle is \emph{optimal} if it covers as many targets as possible among all longest cycles.
	
	\phantomsection\label{ja:fans} Let $r\ge5$, so $L\ge2$. Since every longest cycle $Z$ has length at most $2K\le4L+2$, Lemma~\ref{lm:fan-common} shows that two missed targets with $(L+1)$-fans to $Z$ lie in different components of $G-V(Z)$. Otherwise each would have degree $L+1<r$. This argument does not require distinct labels to have distinct neighborhoods.
	
	\phantomsection\label{ja:count} Suppose $m\ge K+L+1$ and, for every optimal cycle, each missed target has an $(L+1)$-fan to that cycle. We claim that $|N(T)|\ge F(m)$. Choose an optimal cycle $Z$ and a missed target $f$ maximizing $t=|N_G(f)\cap V(Z)|$. Let $|Z|=2\ell$, $c=|T\cap V(Z)|$ and $d=r-t$. The return from $f$ used in Section~\ref{ja:cover} rules out $t=r-1$, so $d\ge2$. By the choice of $t$, every missed target has at least $d$ exterior neighbors. The separation of the fan centers shows that these $m-c$ neighborhoods contain at least $(m-c)d$ distinct exterior points.
	
	At least $\max\{0,2t-\ell\}$ pairs of successive points on $Z$ have both ends adjacent to $f$, since the $t$ neighbors contribute $2t$ incidences to the $\ell$ pairs. Let $u$ be the label between the points of any such pair. Replacing $u$ by $f$ preserves the length. By optimality, $u$ is a target and the new cycle is optimal. Its point set is unchanged. Thus $u$ has at least $d$ exterior neighbors. It shares none with $f$, since a common neighbor would allow the two-edge arc to be replaced by a four-edge path through both labels. It shares none with any other missed target by separation on the new cycle. Finally, two such intervening labels cannot share an exterior neighbor. Cut the edge from the preceding point to each label, join the points through $f$ and the labels through their common neighbor to obtain a longer cycle.
	
	The $c$ points immediately following the targets on $Z$ all belong to $N(T)$. Since $c\le\ell\le K$ and $2t-K=K+2-2d$,
	\[
	\begin{aligned}
		|N(T)|&\ge c+d\bigl(m-c+\max\{0,2t-\ell\}\bigr)\\
		&\ge K+d\bigl(m-K+\max\{0,K+2-2d\}\bigr).
	\end{aligned}
	\]
	For $m=K+L+1$, the second term on the last line is at least $4(L+1)$ if $d\ge4$, $3(L+K-3)$ if $d=3$, and $2(L+K-1)$ if $d=2$. Each is at least $2K+1$, since $L\ge2$ and $K=2L+\eps$. This suffices, as $F(K+L+1)=3r-4+\alpha\le3K+1$. For each fixed $d$ the lower bound increases by $d\ge\alpha$ per additional target, proving the claim.
	
	\subsection{Descent and induction on the number of targets}\label{ja:induction}
	For a connected set $D$ meeting $T$, recall that $h$ is the number of exits, $s$ the number of label exits and $p=|D\cap T|$.
	
	\phantomsection\label{ja:descent} Assume $r\ge5$ and let $D$ be minimal with $h\ge2$. Fix two exits $u,v$ and let $c$ be the largest number of internal labels on a passage between them. Suppose
	\[
	h+c\le L+2,\qquad h+c=L+2\ \Longrightarrow\ s\le1 .
	\]
	If $p>c$, we claim that some proper connected subset $D_*$ meeting $T$ satisfies
	\[
	h_*+p_*\le L+2,\qquad s_*+p_*\le L .
	\]
	
	Apply \eqref{js:desc} to these exits, with $D'$, $h'$, $s'$, $p'$ and $c'$ as in that section. We get $h'+c'\le L+2$ and $s'+c'\le L$. Indeed, for the second inequality use $s\le1$ if $h+c=L+2$, and $\min(s,2)\le2$ otherwise. If $p'\le c'$, take $D_*=D'$. Otherwise $p'>c'\ge1$, so we may prescribe two targets. Hence $c'\ge2$. As $j\ge3$, the first inequality of \eqref{js:desc} now yields $h'+c'\le L+1$. Repeat with $D'$ and the chosen exits. The sets strictly decrease in order, proving the claim.
	
	For $r\ge5$, suppose that the bound in Theorem~\ref{ja:main} fails. In the fixed graph $G$, choose a counterexample $T$ of minimum size $m$. Since $m\ge r$, no cycle covers $T$. The \hyperref[ja:lem:jackson-support]{covering bound} gives $|N(T)|\ge3r-4=F(K+L)$. Hence
	\[
	m\ge K+L+1,\qquad |N(T)|<F(m).
	\]
	For a connected set $D$ meeting $T$, let $T_0=T\setminus(D\cup\partial D)$ and $x=m-|T_0|$. Since only $h-s$ exits are points, a target in $D$ has at least $r-h+s$ neighbors in $D$. None of them meets a target of $T_0$. Thus
	\begin{equation}\label{ja:erase}
		x\le p+s,\qquad |N(T)|\ge |N(T_0)|+r-h+s .
	\end{equation}
	If $h+p\le L+2$ and $x\le L$, then $|T_0|=m-x\ge K+1=r$. Since $x\le p+s$,
	\[
	r-h+s\ge r-L-2+x\ge\alpha x ,
	\]
	where the last inequality follows from $(\alpha-1)L=r-L-2$ and $x\le L$. By the minimality of $m$, $|N(T)|\ge F(m-x)+\alpha x=F(m)$, a contradiction. In particular the set $D_*$ in the \hyperref[ja:descent]{descent} cannot exist.
	
	By the \hyperref[ja:count]{count for large fans}, some target outside an optimal cycle has no $(L+1)$-fan to it. By Menger's theorem, at most $L$ other vertices separate this target from the cycle. Some of them may lie on the cycle. Minimize $h$ over all optimal cycles $Z$ and all connected sets $D$ meeting $T$ and disjoint from $Z$, then minimize $|D|$. Thus $D$ is minimal and the minimum $h_0$ satisfies $2\le h_0\le L$ by 2-connectivity.
	
	Take $h=h_0$ disjoint links to $Z$ as in Section~\ref{ja:sets}, of lengths $\lambda_1,\ldots,\lambda_h$ in cyclic order of their hits. For the $i$th gap between hits let $c_i$ be the largest number of internal labels in a passage between the corresponding exits. For $h=2$ both gaps use the same pair. Let $c=\min_i c_i\ge1$ and fix a pair attaining $c$. Since $Z$ is longest, each gap is at least as long as the detour through the two links and a maximizing passage. Each link and each exit is used twice, so the detours have total length $2\sum_i c_i+2s+2\sum_i\lambda_i$. Hence
	\begin{equation}\label{ja:gap}
		hc+s+\sum_{i=1}^h\lambda_i\le |Z|/2\le K .
	\end{equation}
	
	We claim that for \emph{every} minimal set $D$ with $h=h_0$ and every pair of exits whose maximum internal label count $c$ satisfies $hc+s\le K$, we have
	\begin{equation}\label{ja:mixed}
		\eps=1,\qquad h=2,\qquad s=1,\qquad p=c=L,\qquad
		\partial D\cap X\subseteq T .
	\end{equation}
	In particular $D$ need not be disjoint from the original cycle.
	
	For $c=1$ we have $h+c\le L+1$. For $c\ge2$ use
	\[
	2(h+c)-4+(h-2)(c-2)+s=hc+s\le2L+\eps
	\]
	to obtain $h+c\le L+2$, with $s\le\eps$ in case of equality. If $p>c$, the descent produces a set $D_*$ with $h_*+p_*\le L+2$ and $p_*+s_*\le L$, contrary to \eqref{ja:erase} and the minimality of $m$. Thus $p\le c$. Also
	\[
	2(c+s)-2+(h-s)+(h-2)(c-1)=hc+s\le2L+\eps ,
	\]
	so $x\le p+s\le c+s\le L+1$. Since $h+p\le L+2$, we have already excluded $x\le L$. Thus
	\begin{equation}\label{ja:tight}
		x=c+s=L+1,\quad p=c,\quad
		\partial D\cap X\subseteq T,\quad (h-s)+(h-2)(c-1)\le\eps .
	\end{equation}
	If $h>s$, then $\eps=1,\ s=h-1$ and either $h=2$ or $c=1$. If $c=1$, then $h=s+1=L+1$, contrary to $h=h_0\le L$. Hence $h=2$, and \eqref{ja:mixed} follows.
	
	It remains to exclude $h=s$. All exits are then targets. By \eqref{ja:erase}, $|N(T)|\ge |N(T_0)|+r$. If $|T_0|\ge r$, then minimality and $\alpha(L+1)=r-2+\alpha\le r$ yield $|N(T)|\ge F(m-L-1)+r\ge F(m)$, a contradiction. Thus $m=K+L+1,\ |T_0|=K$ and
	\[
	|N(T_0)|<F(m)-r=2r-4+\alpha<3r-4 .
	\]
	The \hyperref[ja:lem:jackson-support]{covering bound} gives a cycle $Z'$ covering $T_0$. Its $K$ labels are precisely $T_0$, so it is optimal. It avoids $\partial D$ and also $D$, since no remaining target has a neighbor in $D$. By the choice of $h_0$ over all optimal cycles, the first link assertion in Section~\ref{ja:sets} applies to $D,Z'$. We obtain $h$ disjoint links, now all of positive length. Any two exits admit a passage with at least $c$ internal labels. For $h=2$ this is the definition of $c$. For $h\ge3$, \eqref{ja:tight} gives $c\le2$, and we can prescribe all $p=c$ targets. Repeating the gap count gives
	\[
	K\ge hc+2h=2(c+h)+(h-2)c\ge2L+2 ,
	\]
	a contradiction. This proves \eqref{ja:mixed}.
	
	Apply \eqref{ja:mixed} to the set in \eqref{ja:gap}. Its exits are a target $u$ and a point $v$, and it admits a passage of length $2L+1=K$. Since $D$ is a component of $G-\{u,v\}$, every $u,v$-path through another component has length at most $K$, by closing it with this passage.
	
	Suppose another component $W$ contains more than $L$ targets. Choose an inclusion-minimal connected subset $D'$ of $W$ meeting $T$ with two exits. Such a set exists since $W$ itself has both exits, and 2-connectivity ensures that $D'$ is minimal in the sense of Section~\ref{ja:sets}. By the second link assertion with $B_0=\varnothing$, two disjoint links in $(W\setminus D')\cup\{u,v\}$ join these exits to $u,v$. Let $c'$ be the maximum number of internal labels on a passage through $D'$, and let $\lambda'_1,\lambda'_2$ be the lengths of the two links. The bound on $u,v$-paths through $W$ yields
	\[
	2c'+s'+\lambda'_1+\lambda'_2\le K .
	\]
	As $h_0=2$, \eqref{ja:mixed} gives $s'=1$ and $c'=|D'\cap T|=L$. Since $K=2L+1$, both links have length zero. Hence $\partial D'=\{u,v\}$, so connectedness of $W$ forces $D'=W$. This contradicts $|W\cap T|>L$.
	
	Thus each component of $G-\{u,v\}$ contains at most $L$ targets. If $q$ components meet $T$, then $K+L+1\le m\le1+qL$, so $q\ge3$. A target in each such component has at least $r-1$ neighbors in that component. Even without counting $v$, since $\eps=1$ and $r-2=2L$,
	\[
	|N(T)|\ge q(r-1)\ge2+q(r-2)\ge2+2(m-1)=F(m).
	\]
	This final contradiction proves the bound for $r\ge5$.
	
	\subsection{The two smallest degrees}
	Let $r\in\{3,4\}$ and let $Z$ be a longest cycle. Since $Z$ has at most $r-1$ labels and $m\ge r$, it misses a target $f$. Since $Z$ has at most $r-1$ points and $d(f)\ge r$, some neighbor $w$ of $f$ also lies off $Z$. Any two distinct edges of a 2-connected graph lie on a common cycle, as is seen by subdividing both and taking a cycle through the two new vertices. Apply this to $fw$ and an edge of $Z$. The segment containing $fw$ between successive hits on $Z$ has length at least three. By maximality of $Z$, both arcs between its ends have length at least three. This excludes $r=3$.
	
	For $r=4$ we obtain three internally disjoint paths of length three between a label $u$ and a point $v$. Their interiors lie in distinct components of $G-\{u,v\}$. Otherwise take a shortest link in that graph between interiors of two different paths. Its interior avoids all three paths. The two ways to go from $u$ to $v$ using this link and portions of the two paths use six original edges in total. One therefore uses at least three original edges. Together with the link and the third path we obtain a cycle of length at least $3+1+3=7$, a contradiction. Hence every $u,v$-path has length at most three, since its interior misses at least one of the three paths.
	
	Every edge lies on a $u,v$-path. For an edge other than $uv$, add $uv$ if necessary and take a cycle through the two edges. Deleting $uv$ leaves the required path. Each target $g\ne u$ is therefore adjacent to $v$, and all its other neighbors are adjacent to $u$. If two such targets $g,g'$ share a neighbor $z\ne v$, take $z'\in N_G(g')\setminus\{v,z\}$. Then $v,g,z,g',z',u$ is a path of length five. It follows that
	\[
	|N(T)|\ge1+3(m-1)\ge\max\{8,2m\},
	\]
	completing the proof of Theorem~\ref{ja:main}.\hfill$\square$
	
	\paragraph{Sharpness for degree four.} When $T=X$, the stronger bound $|Y|\ge3|X|-2$ is attained for every $|X|\ge4$. Fix a point $v$ and a label $u$. Join each other label to $v$ and three points of its own, and join all these private points to $u$. After any single deletion each surviving vertex can reach $u$ or $v$, and if both survive some intact group still links them. The graph is thus 2-connected. Every $u,v$-path has length three, so a cycle meeting different groups has length six. A cycle within one group has length at most four, since the group has only two labels including $u$.
	
	\paragraph{Sharpness for $r\ge5$.} Take $q\ge3$ sets of $r$ points, sharing two points and otherwise disjoint. For each set introduce $L$ labels with exactly this neighborhood, adding $\eps$ further such labels to the first set. Each complete bipartite graph is 2-connected since $L\ge2$, and so is their union. Deleting the two common points from a cycle leaves at most two components. Thus a cycle meets at most two groups of labels and uses at most $2L+\eps=K$ labels. Taking all labels as targets gives $m=qL+\eps$ and $|N(T)|=2+q(r-2)=F(m)$. For $q=3$ we can select any number $r\le m\le K+L$ of targets meeting all three groups, obtaining $|N(T)|=3r-4$.
	
	\section{\texorpdfstring{Proof for $7\le k\le r+2$}{Proof for 7 through r+2}}\label{jackson}
	We prove Theorem~\ref{thm:small}. In this range $r\ge5$ and $n\ge r+1$. Let $H$ be an admissible simple $r$-uniform hypergraph. Any two distinct labels of $H$ have at least $r+1$ points in their union. This extra point is important when several branches have the same two terminals.
	\subsection{Constructions and the required support bound}\label{all:construct}
	The following construction works for $7\le k\le2r$, $r\ge5$ and $Q\ge2$. We shall also use it in Section~\ref{prooflarge}.
	
	\paragraph{Two common points.} Let $n\ge2r$, so $Q\ge2$. Take $Q$ groups of points, each consisting of $a,b$ and a private set of $R+j_i$ points. Choose the private sets pairwise disjoint, with $\sum_i j_i=j$ and $0\le j_i\le\lfloor r/2\rfloor$. Since $j\le r-2$, we can divide $j$ between two groups. In each group we first choose three labels. If $j_i=0$ and $X$ is the private set, take $X\cup\{a\}, X\cup\{b\}$ and $(X\setminus\{z\})\cup\{a,b\}$ for some $z\in X$. If $j_i=u>0$, partition the private set into $U,V,W,Z$ of sizes $u,u,u-1,r-2u$, respectively, and take
	\[
	\{a\}\cup U\cup W\cup Z,\quad U\cup V\cup Z,\quad
	\{b\}\cup V\cup W\cup Z.
	\]
	In each group there is an $a,b$-path through all three labels. In the first case use two distinct points of $X\setminus\{z\}$ and take the label containing $a,b$ in the middle. In the second case use one point of $U$ and one of $V$. Every other private point is adjacent to at least two labels on this path. Thus adding the edge $ab$ makes the incidence graph of the group 2-connected. Extend the family to $t+\varepsilon$ distinct labels in one group and $t$ in each of the others. This is possible since $3\le t\le t+\varepsilon\le r$ and each group has at least $r+1$ points. Each added label has $r$ neighbors, so 2-connectivity is preserved. The union is 2-connected even without $ab$. Indeed, after deleting a vertex other than $a,b$, an unaffected group still contains an $a,b$-path. After deleting $a$ or $b$, all groups remain connected to the other point. A cycle using labels from more than one group must pass through both $a,b$. It therefore uses labels from exactly two groups. It therefore uses at most $2t+\varepsilon=K$ labels. The construction has $tQ+\varepsilon$ labels.
	
	Suppose $7\le k\le r+2$ and $Q=1$. We construct a family of $K$ labels on $n$ points. If $n=r+1$, take any $K$ distinct $r$-sets. Each pair of labels has at least $r-1$ common points and each point lies on at least $K-1$ labels, so the incidence graph is 2-connected. If $j>0$, partition $n-2$ points into sets of sizes $R-j,j,j$. Take the four labels formed by the first set, one of the two $j$-sets and one of the two remaining points. The four labels lie on an incidence cycle through one point of each $j$-set and the two remaining points. Every other point has at least two neighbors on the cycle. Add distinct labels until there are $K$. No Berge cycle can have more than $K$ labels. For $Q\ge2$ the previous construction suffices, since $S\ge K$.
	
	For the rest of this section let $L=t=\lfloor K/2\rfloor$, so $K=k-1=2L+\varepsilon\le r+1$. We must show
	\[
	e(H)\le\max\{K,LQ+\varepsilon\},\qquad
	Q=\left\lfloor\frac{n-2}{R}\right\rfloor,\quad R=r-1 .
	\]
	
	We refine the proof of Theorem~\ref{ja:main} to take account of the remainder modulo $L$. The lower bound on the support increases by more than one when the number of targets minus $\varepsilon$ passes a multiple of $L$. For each integer $z\ge1$ let
	\[
	J(z)=R\left\lceil z/L\right\rceil+((z-1)\bmod L).
	\]
	Let $N(T)=U(T)$ denote the support of $T$. Suppose every separating pair has a branch of budget at least $L+1$. For an inseparable family of $m>K$ targets we shall prove $|N(T)|\ge2+J(m-\varepsilon)$. We first consider $K+1\le m\le K+L$. For larger $m$ we remove some targets and estimate the resulting decrease in the support. Finally, we account for the remainders when several branches meet a separating pair.
	
	\subsection{Descent inside a region}\label{js:descent}
	Each virtual edge represents a path in the incidence graph. The interiors of these paths are pairwise disjoint and lie outside the current graph. All targets retain their original incidences. Unless stated otherwise, we expand all virtual edges before measuring lengths. For fixed ends, a path of maximum length also has the most internal labels, and conversely.
	
	Use $h,s,p$ as in Section~\ref{ja:sets}. Count exits in the current graph. The argument for prescribed targets uses only connectivity and minimality, so it applies to this graph. For the link comparison in \eqref{js:desc}, choose the passage and count its internal labels after expansion. The expanded intervals remain disjoint and the same inequalities follow.
	
	Unmark all targets in $D$ and at its exits. Let $T_0$ be the remaining family and let $x=|T|-|T_0|$. No target of $T_0$ meets a point of $D$. The $p$ internal targets cover at least $r+\ind_{\{p\ge2\}}$ points by simplicity. At most $h-s$ of these points are exits. Hence
	\begin{equation}\label{js:pay}
		x\le p+s,\qquad |N(T)|-|N(T_0)|
		\ge r+\ind_{\{p\ge2\}}-h+s .
	\end{equation}
	Since $x\le p+s$, the last lower bound is at least $R-L+x$ if $h\le L$ for $p=1$, or $h+p\le L+2$ for $p\ge2$. This suffices whenever $1\le x\le L$ and $z>x$, since
	\[
	J(z)-J(z-x)\le R-L+x .
	\]
	Indeed, in $x$ consecutive increments of $J$, at most one has size $R-L+1$, and all others have size one. For a path maximizing the number of marks, the same link comparison and \eqref{js:desc} hold with $c,c'$ counting internal marks and $s,s',q$ counting only marked labels. In \eqref{js:pay} this change can only weaken the bound.
	
	\subsection{Support bounds for terminal paths}
	
	Fix two terminals outside the target family $T$, and suppose that every terminal path contains at most $C$ points. We count points in the current graph, so a bound on the number after expansion also suffices. Call a terminal path $T$-optimal if it covers as many targets as possible. Suppose no terminal path covers all of $T$. Among all $T$-optimal paths $P$ and missed targets $f$, maximize $a=|N(f)\cap V(P)|$. Let $y=|V(P)\cap N(T)|$ and $d=r-a$.
	
	\paragraph{Counting at a missed target.}\phantomsection\label{js:path} If $C\le r-2$ and $f$ has a three-fan to $P$, then $|N(T)|\ge3r-6$. If $|N(T)|=3r-6$, then $y\le r-3$ implies $a\le3$.
	
	Call a one-edge arm direct and its hit a direct point. When $a\ge3$, use all direct arms. Otherwise include every direct arm in a three-fan, replacing an arm ending at that point if necessary. Shorten each remaining arm by going directly from $f$ to its last neighbor on the arm. Each arm now contains exactly one neighbor of $f$.
	
	Each open interval between successive hits contains a target, since otherwise we could reroute through $f$. Orient $P$ and choose two hits $u,v$ in this order, neither last. Let $A,B$ be their respective first strict target successors. Join the hits by the two arms through $f$. Apply Section~\ref{s2.2} with the distinguished edge closing $P$. Let $j$ be the number of crossings, $e$ the sum of the exterior degrees of $A,B$, $\lambda$ the number of indirect arms among the two, and $i$ the number of support points in the discarded interiors. The two points immediately following $A,B$ remain on the path. Thus $i\le y-2$. By \eqref{eq:A1} and \eqref{eq:T},
	\begin{equation}\label{js:pathcount}
		\begin{aligned}
			e+j&\ge2r-y-3,\\
			|N(T)|&\ge y+d+e-\lambda+(d-i)j\\
			&\ge 2r-3+d-\lambda+(d-i-1)j .
		\end{aligned}
	\end{equation}
	Here we allow the loss of at most $i$ neighbors for each displaced label, so this estimate is slightly weaker than \eqref{eq:T}. Virtual edges do not affect the count. Indeed, a target between two consecutive support points is adjacent to both.
	
	If $a\le3$, then $\lambda\le3-a$ and $d-i-1\ge3-a\ge0$. Thus \eqref{js:pathcount} yields $|N(T)|\ge2r-3+(r-a)-(3-a)=3r-6$. Suppose $a\ge4$ and $|N(T)|\le3r-6$. Let $b=r-y\ge2$. The first $a-1$ direct points have successors with disjoint exterior neighborhoods avoiding $N(f)\setminus V(P)$. Each has exterior degree at least $b$, and their sum is at most $3r-6-y-d=r+a+b-6$. Choose the two smallest degrees. Since $d+b\ge4$,
	\[
	e\le\frac{2(r+a+b-6)}{a-1}\le d+b .
	\]
	By \eqref{js:pathcount}, $j\ge2r-y-3-e\ge a-3$. All direct points remain, so $i\le y-a$, and $\lambda=0$. Hence
	\[
	|N(T)|\ge2r-3+d+(b-1)(a-3)=3r-6+(b-2)(a-3).
	\]
	If $y\le r-3$, then $b\ge3$, so equality is impossible for $a\ge4$.
	
	\paragraph{The terminal bound.} Let $r\ge6$ and let $D$ be a minimal region with two exits. Suppose every passage between the exits through $D$ has at most $B\le L$ internal labels after expansion. If $T$ consists of $p>B$ targets in $D$, then
	\begin{equation}\label{js:terminal}
		|N(T)|\ge R+2+J(p-B).
	\end{equation}
	
	Minimality persists for every nonempty subfamily of $T$. We first treat $1\le p-B\le L$, where the desired bound is $2r+p-B-1$. A $T$-optimal passage $P$ contains an internal target by the prescribed-target property of minimal regions. Every missed target has a three-fan to $P$. Otherwise a cut of size at most two would leave a proper connected subset of $D$ containing a target and having at most two exits, contrary to minimality. As $K\le r+1$ and $r\ge6$, each passage has at most $B+1\le L+1\le r-2$ points. By \hyperref[js:path]{the path estimate}, $N=|N(T)|\ge3r-6$.
	
	\paragraph{Short passages in ranks six and seven.}\label{js:small67path} For $r\in\{6,7\}$ we may assume $N\le3r-5$, since $2r+p-B-1\le3r-4$. We show that some optimal passage misses at most $r-4$ targets, and at most $r-5$ when $N=3r-6$. This suffices because at least $p-B$ targets are missed.
	
	Number the $y$ support points of an optimal passage in order. Two missed targets in one exterior component cannot have direct points at consecutive positions, one on each target. Otherwise we could join these points through the two targets, gaining two targets and losing at most one. Also, if an exterior component meets a target on the passage, every missed target in that component avoids both points next to this target, by insertion at a single incidence.
	
	Suppose first that the maximum $a$ above is at least four. If $a=r-2$, all $r-2$ points are direct, and each successive pair is joined by a target. Since the graph remains connected after deleting $f$, we can go from $f$ through an exterior point to a first hit on $P$. A label hit gains a target by replacing an incidence from a neighboring direct point. A point hit allows replacement of an adjacent step from the next direct point, exceeding the point bound. This excludes $a=r-2$. Since $4\le a\le r-3$, we have $r=7,\ a=4$. Choose $P,f$ attaining this value. The component of $f$ and the three groups of components meeting the successors of its first three direct points are disjoint. Indeed, no successor meets the component of $f$, by insertion, and any component joining two successors would close the two-cut path through $f$. These four sets contain at least $3,7-y,7-y,7-y$ exterior support points, respectively. Since $N\le16$, this leaves at most $2y-8\le2$ points, too few for another component with a missed target. A second missed target in the component of $f$ would need at least two direct points. Yet among at most five positions, at most one is not consecutive to any of the four direct positions of $f$. A successor group containing a missed target needs $7-(y-2)$ exterior points, two more than its minimum. Hence only one such group is possible, with $y=5$ and exactly four exterior support points. Every missed target there uses all four and the three path points other than the two next to the successor. Simplicity therefore allows at most two missed targets in total.
	
	Suppose now that $a\le3$. Among all optimal passages choose $P$ with a smallest exterior component $F$ containing a missed target. Each open interval between successive contacts of $F$ contains a target. Otherwise rerouting through $F$ gains a target or leaves a missed one in a smaller component, as none of the discarded vertices meets $F$. Take $f\in F\cap T$ and let $a_0=|N(f)\cap V(P)|$. Use a three-fan including all direct arms. The successors $A_1,A_2$ of the first two hits avoid $F$. Thus there is no overlap at $f$ in \eqref{js:pathcount}. A displaced target has at most three neighbors on the new path, giving
	\begin{equation*}
		N\ge2r-3+(r-a_0)+(r-4-i)j .
	\end{equation*}
	Since $i\le y-2\le r-4$, we have $a_0\ge2$. For $a_0=2$, a crossing requires $i=r-4$, leaving just the two points following the successors, in different segments. For $a_0=3$, we have $i\le y-3\le r-5$, so a crossing requires $i=r-5$, leaving just the three direct points in three different segments. A crossing needs two support points in the same segment. Neither case permits this, so $j=0$.
	
	Let $W,W_1,W_2$ count the support points in $F$ and in the two groups of exterior components meeting $A_1,A_2$, respectively. Again the groups are disjoint, by the two cuts. By \eqref{js:pathcount},
	\[
	W\ge r-3,\qquad W_1,W_2\ge r-y,\qquad W_1+W_2\ge2r-y-3.
	\]
	Since $y+W+W_1+W_2\le N$, each count is at most $r-2$, or $r-3$ if $N=3r-6$. Outside these groups at most one exterior support point remains, whereas a missed target needs at least $r-3$. At most one successor group contains a missed target, since otherwise $N\ge y+(r-3)+2(r-y+2)>3r-5$.
	
	Within a group all missed targets lie in one component, as each needs at least $r-3$ exterior points. Each also needs at least two direct points. For $y\le4$ there is at most one missed target per group. Indeed, two sets of at least two positions in $\{1,2,3,4\}$ admitting no consecutive positions from opposite sets must be the same nonconsecutive pair. Each of $(1,2),(3,4)$ contributes at most two memberships in total, and the two pairs cannot belong exclusively to opposite sets. Thus the two targets would use the same two direct points and all $r-2$ exterior points of their group. This proves the bound of two missed targets. For $r=6,\ N=12$ neither successor group has the required $r-y+2$ points, since each has at most three. Thus only one target is missed in that case.
	
	It remains that $r=7,\ y=5$. A group of at most four points again has at most one missed target. Two would have to use the same four exterior points and each have three direct points. A triple containing consecutive positions leaves at most two positions available to the other, so both triples would be $\{1,3,5\}$. A group of five points contains at most two missed targets. Indeed, any three use at least four exterior points each and share at least three in pairs. Hence we can link them in any order with distinct connecting points. Distinct direct positions of the two end targets must then differ by at least three, as an interval of at most two steps would lose at most two targets. Two disjoint sets of at least two positions with this property require at least six positions, by ordering two from each set. If the sets share a position, every other position in either set is at distance at least three from it. On five points this leaves at most two consecutive positions on one side. Thus both sets are the same pair and both targets use all five exterior points, again impossible. At most one group has five points, since $5+5+5+(7-5)>16$. We obtain at most three missed targets, or two if $N=15$, as required.
	
	\paragraph{The boundary cases at larger ranks.} For $r\ge8$ we have $L\le r-4$, so $N\ge3r-6$ suffices unless $(r,L)=(8,4)$ or $(9,5)$, with $p=B+L$ and $N=3r-6$. Here $y\le L+1\le r-3$, so \hyperref[js:path]{the path estimate} implies $a\le3$. Choose $P,F,f$ by the same minimality rule as above. Again
	\[
	N\ge2r-3+(r-a_0)+(r-4-i)j .
	\]
	Now $i\le y-2\le r-5$ forces $a_0=3,\ j=0$ and equality throughout. The same three disjoint groups account for the entire exterior support, each with at most $r-3$ points. Every missed target fills one group and has three direct points.
	
	Two targets in the same group would have distinct triples of positions in at most six places. Pair the positions consecutively, padding to six if necessary. If no consecutive pair can be chosen across the two triples, each of the three pairs contributes exactly two memberships. Each pair thus belongs to one triple alone or contributes the same position to both. Distinct triples require one exclusive pair each and one shared position. The two exclusive pairs cannot be adjacent, but then the shared position between them is adjacent to an exclusive pair. This contradiction proves that at most three targets are missed, whereas $p-B=L\ge4$.
	
	\paragraph{Induction beyond the first interval.} Suppose $p>B+L$. We may assume $B$ is the actual budget, since the bound increases as $B$ decreases. Start the descent of \eqref{js:desc} with $h=2,\ c=B$, and stop when the number of internal targets does not exceed the current passage budget. At the first descent, the number $\sigma'$ of label exits other than the original endpoints is at most $q$. Hence $\sigma'+c'\le B-1$, since $j\ge3$. If another descent is needed, $c'\ge2$, whence $h'+c'\le L+1$ by \eqref{js:desc}. Since $h$ increases at each step while $h+c$ does not, the process terminates. At every later stage $h''+c''\le L+1$ and $s''+c''\le L$. Thus at termination the number $x$ of targets removed is at most $L$, since the original endpoints are not targets.
	
	The loss of support is at least $R-L+x$ by \eqref{js:pay}, except possibly for one internal target with $L+1$ exits. This can occur only on the first descent, with $B=L,\ j=L+1,\ q=0,\ c'=1$. All successive gaps then allow just one internal label. The only possible label exits are the original endpoints. If there is one, $x=1$ and at least $r-L$ points disappear, as required. Otherwise all exits are points, and the sole internal target $f$ is adjacent to all of them, since each consecutive pair admits a passage through $f$. From a further neighbor of $f$, follow a path avoiding $f$ to its first exit, using 2-connectivity. Prepend $f$ and an exit consecutive to that hit. The resulting passage has at least two internal labels after expansion, a contradiction. As $p-x>B$, applying induction to the remaining targets and using $J(p-B)-J(p-B-x)\le R-L+x$ proves the claim.
	
	\subsection{Exterior neighbors of a missed label}\label{js:lem:vj-longest}
	To treat the first interval we first show that every label missed by a longest cycle has at least three exterior neighbors. In fact this holds whenever the longest incidence cycle has length $2c\le2r+2$ in the 2-connected incidence graph of a simple $r$-uniform hypergraph with $r\ge5$.
	
	Suppose otherwise. Over all longest cycles $Z$ and missed labels $f$, minimize $s=|N(f)\setminus V(Z)|\le2$. Let
	\[
	Z=y_0x_0y_1x_1\cdots y_{c-1}x_{c-1}y_0,\qquad
	Y=\{y_i:0\le i<c\},\qquad W=N(f)\setminus Y,
	\]
	with indices modulo $c$, points $y_i$ and slots $x_i$. Call the points in $Y\cap N(f)$ direct. There are $c-r+s\le3$ other points of $Y$, and $c\ge r-2$.
	
	We repeatedly cut two disjoint arcs in the same direction on $Z$. Join their initial vertices by a return path and their final vertices by a path through $f$. If the new paths have disjoint interiors outside $Z$, they form a cycle with the two remaining arcs.
	
	\paragraph{No exterior neighbor.} If $s=0$, then $c=r$ or $r+1$. By simplicity some slot $x_i$ has an exterior neighbor, since otherwise $c+1>\binom cr$ distinct labels lie in $Y$. From any such slot take a path through an exterior neighbor back to its first other hit on $Z$, possible by 2-connectivity. This path avoids $f$. If it ends at a slot, cut one incidence at each end. If it ends at a point, this point cannot be next to $x_i$, by direct insertion. Cut one incidence from the slot and two from the point. In either case two direct final points would lengthen $Z$, since the return has length at least two or three, respectively.
	
	Thus there is exactly one point that is not direct, say $y_0$. Both directions must fail. The only possible slot pair is $x_0,x_{c-1}$, and the mixed pairs are $x_0,y_{c-1}$ and $x_{c-1},y_1$. The short arcs bound the respective return lengths by two and three. Hence only $x_0,x_{c-1}$ can have exterior neighbors. Reversing the indexing if needed, we have a path of length four of one of the forms
	\[
	y_1x_0w x_{c-1}y_0,\qquad y_0x_0w g y_{c-1},
	\]
	where $w$ is an exterior point and $g$ is an exterior label distinct from $f$. Order all points of $Y$ so that the ends of this path are first and last. The $c-1$ labels $f,x_1,\ldots,x_{c-2}$ each omit a different point of $Y$. Each step admits at least $c-3$ labels, and each label fails on at most two steps. Thus any family of more than $c-3$ steps has all labels available in union, and Hall's theorem assigns distinct labels to all steps. The resulting path and the four-edge path form a longer cycle.
	
	\paragraph{One or two exterior neighbors.} Suppose $s\ge1$. Follow any path from $f$ through $W$ to its first hit on $Z$. If the hit is a slot, neither adjacent point is direct. If it is a point, neither point two incidences away is direct. Otherwise extending the path by a direct incidence at $f$ lengthens the corresponding arc. In particular $c\ge5$, since there are at least three direct points. The path has length at most two for a slot hit and three for a point hit. A longer one would exclude the next point in both directions as well, giving four distinct points that are not direct.
	
	In fact there is no path $f,w,g,y_j$ of length three of this kind. Every neighbor of $g$ in $Y$ would lie between two points that are not direct in the cyclic point order, giving at most three choices. If $g$ has an exterior neighbor $w'\notin W$, follow a path in $G-g$ from $w'$ to its first hit on $V(Z)\cup W$. A hit on $Z$ allows us to prepend $f,w,g,w'$. For a hit in $W$, go from $f$ to that hit, back to $w'$, and then through $g$ to $y_j$. In either case we obtain a path longer than the bound just proved. Thus $r\le3+s\le5$. Equality forces $r=5,\ s=2,\ c=6$, and the forward and backward shifts of the three points outside $N(f)$ in $Y$ coincide. These three points therefore alternate, so $N(g)=N(f)$, a contradiction.
	
	Since $G-f$ is connected, every $w\in W$ now sees a slot $x$. It sees no exterior label $g\ne f$. Otherwise go from $g$ in $G-w$ to the first hit on $V(Z)\cup\{f\}$. For a hit on $Z$ prepend $f,w,g$. For a hit at $f$ reverse the path and append $g,w,x$. In either case the path contradicts the bounds on returns from $f$.
	
	Fix a path $f,w,x_0$, so $y_0,y_1$ are not direct. Call a slot regular if both its incident cycle points are direct. Every regular slot $x_i$ has at least $s$ exterior neighbors, since we may replace it by $f$ on a longest cycle with the same point set.
	
	We claim that every exterior neighbor of a regular slot sees $x_0$, and that distinct regular slots have disjoint exterior neighborhoods. Take a return path from $x_i$ through such a neighbor to its first other hit on $Z$. It avoids $f$ and $W$, since each point of $W$ sees only $f$ and slots flanked by two points that are not direct.
	
	Suppose the return ends at a slot other than $x_0$. Cut from it to an adjacent direct point, or through $y_0$ or $y_1$ to $x_0$. At least one direction works, since at most one further point is not direct. For a point hit, first go to a neighboring slot, stopping if it is $x_0$ and otherwise applying the same rule in that direction. Again at least one direction works, since the two next points in cyclic order are distinct. A hit next to $x_i$ is already excluded by insertion. Cut one incidence from $x_i$ in the chosen direction. The cuts are disjoint, since the cut from the return hit uses at most one slot other than $x_0$, and it could use $x_i$ only from an adjacent point. Join the two final vertices through $f$, using a direct incidence at a direct point and the path $f,w,x_0$ at $x_0$. This restores all but at most one of the cut incidences. The return adds at least two more, a contradiction.
	
	Hence every return ends at $x_0$. From $x_0$ cut three incidences to a direct point among $y_2,y_{c-1}$, and from $x_i$ cut one incidence in the same direction. These cuts are disjoint since neither $x_1$ nor $x_{c-1}$ is regular. Joining the final points through $f$ shows that the return has length two. As $G-x_i$ is connected, any exterior neighbor of $x_i$ can start a return. This proves the claim.
	
	If $s=1$, only $y_0,y_1$ are not direct, $c=r+1$, and there are $r-2$ regular slots. Counting their exterior neighbors together with $y_0,y_1,w$, we obtain $d_G(x_0)\ge r+1$. If $s=2$ and the two or three points that are not direct are consecutive, there are at least $r-3$ regular slots, so $d_G(x_0)\ge3+2(r-3)>r$. Otherwise $c=r+1$ and there are $r-4$ regular slots. Only $x_0$ is flanked by two points that are not direct, so both points of $W$ see it. Hence $d_G(x_0)\ge4+2(r-4)>r$, the final contradiction.
	
	\subsection{The first interval and small exterior degrees}
	
	Return to the original incidence graph. We first prove
	\begin{equation}\label{js:base}
		|T|=K+1+x,\quad 0\le x<L,\quad T\text{ inseparable}
		\quad\Longrightarrow\quad |N(T)|\ge 3r-1+x .
	\end{equation}
	Let $N=|N(T)|$. A $T$-optimal cycle covers as many targets as possible, irrespective of its length. Every such cycle covers at least three targets. Indeed, start with a cycle through two targets. From a third target off the cycle, a three-fan allows us to replace an arc containing neither prescribed target in its interior. If there is no three-fan, a separating pair must consist of the two prescribed targets by inseparability. A two-fan then ends at these targets, again giving a cycle through all three.
	
	Suppose \eqref{js:base} fails and choose a counterexample with the least $x$. We keep the graph fixed when we unmark targets. Unmarking any $j$ targets, $1\le j\le x$, loses fewer than $j$ support points. Otherwise the remaining family is still inseparable and violates \eqref{js:base} with $x-j$ in place of $x$. Thus for $x>0$ every support point belongs to at least two targets.
	
	We first exclude missed targets with at most two exterior neighbors. We can then count the disjoint exterior sets forced by the cuts. When there are fewer than four direct neighbors, we also minimize the order of a component containing a missed target. A switch that preserves the target count but shrinks this component will then suffice.
	
	Suppose some $T$-optimal cycle misses a target of exterior degree at most two. Choose such a cycle $Z$ with the largest number $\ell$ of slots. Subject to this condition, choose $Z$ and a missed target $f$ so that its exterior degree $d$ is as small as possible. By Section~\ref{js:lem:vj-longest},
	\[
	r-2\le\ell<K\le r+1 .
	\]
	Denote the steps of $Z$ by $y_i,u_i,y_{i+1}$, with indices modulo $\ell$. Let $Y$ be the set of cycle points, and let $E_v=N_G(v)\setminus Y$, $e(v)=|E_v|$ for labels $v$. Call the points of $Y$ adjacent to $f$ \emph{direct}, and a slot between two direct points \emph{regular}. Between successive direct points there is a target, since otherwise $f$ could be inserted. In particular a regular slot is a target of exterior degree at least $d$, by exchanging it for $f$.
	
	In either orientation take the first target after each direct point as its successor. No component off $Z$ meets two successors, and the component of $f$ meets none. Indeed, if the component of $f$ meets no successor but another component meets two, cut from the two direct points to their successors. Join the direct points through $f$ and their successors through the common component. A connection within the component of $f$ to a single successor would already replace the corresponding cut through $f$. In both cases we gain a target.
	
	\paragraph{Separating the missed targets.} Call a slot exceptional if neither adjacent point is direct, and a cycle point exceptional if neither of its neighbors in the cyclic point order is direct. There are at most two nondirect points. Two require $\ell=r\ge5$, so there is at most one exceptional vertex, denoted by $B$ if it exists.
	
	The component of any missed target $g\ne f$ neither contains $f$ nor meets a regular slot. Otherwise let $A=f$ in the first case and let $A$ be such a slot in the second. There is a path from $A$ through $g$ to a nonexceptional vertex of $Z$ other than $A$, internally in the component. To see this, keep the component and $A$ and add a sink adjacent to all vertices in the component touching $Z-\{A,B\}$, omitting $B$ only when present. By Menger's theorem there is a two-fan from $g$ to $A$ and the sink. Deleting the sink leaves access to $A$. After deleting any other single vertex distinct from $g$, inseparability in the original graph even with $B$ deleted gives access to a surviving target on $Z$. The first hit yields access to $A$ or the sink.
	
	From the nonexceptional hit, cut one incidence if it is a slot and two if it is a point. Choose the direction so that the cut ends at a direct point. For $A=f$ close the detour at that direct point. Otherwise cut one incidence from $A$ in the same direction and join the two direct points through $f$, which lies in a different component. For a hit next to $A$ simply replace the incidence. Each exchange gains a target, a contradiction.
	
	Thus every exterior neighbor of $f$ or of a regular slot belongs to no other target except possibly an exceptional slot. Indeed, a second slot with an adjacent direct point would allow insertion of $f$ or two cuts of one incidence each. At least one such neighbor exists. If $d=0$, then $\ell=r$ and $f=Y$, so by simplicity every slot is regular and has an exterior neighbor. If $x>0$, all these neighbors must therefore belong to an exceptional slot. But then $\ell=r,\ d=2$, and $f$ and the $r-3$ regular slots together require at least $2(r-2)$ distinct exterior neighbors there. This is impossible since $2(r-2)>r$.
	
	Consequently $x=0$, and we need $N\ge3r-1$. As $\ell<K$, there is another missed target $g$. It has at least $d$ exterior points, all outside the components counted at $f$ and the regular slots. If its component meets a successor $U$ of a direct point $z$, then $g$ has at most $\ell-r+d$ cycle neighbors. Indeed, none can immediately follow a direct point $p$ in this orientation. Otherwise cut from $z$ to $U$ and from $p$ to this neighbor, joining $z,p$ through $f$ and the other ends via $g$. If the cuts meet, replace the arc from $U$ to the neighbor having no internal target by the path through $g$.
	
	\paragraph{Fewer than $r$ slots.} Here $d\ge1$, at most one point is nondirect and every cycle point is in the support. By 2-connectivity return from $f$ through an exterior neighbor to a first hit on $Z$. This must be a point $y_0$, since a slot hit allows insertion next to a direct point. Orient so that $y_1$ is direct. Replacing $y_0u_0y_1$ by the return and $fy_1$ lengthens the cycle while keeping all its points. Thus $u_0$ is a target and $e(u_0)\ge3$ by the maximality of $\ell$.
	
	For $d=2$, count two points at each regular slot, at $f$ and at $g$. If there is a nondirect point, also count one at a target next to it, choosing $u_0$ if it is not regular. Count one further point at $u_0$. Only the contributions of $g$ and the nonregular target can overlap. The latter is a successor in one orientation. In that case $g$ alone supplies at least $r-1\ge4$ exterior points, covering both charges. For $\ell=r-2,r-1$ the respective totals are
	\[
	(r-2)+2(r-2)+4+1,\qquad
	(r-1)+2(r-3)+4+1+1 ,
	\]
	both $3r-1$.
	
	For $d=1$, $\ell=r-1$ and all points are direct. Let $b$ slots have exterior degree at most two. For each such $u_j$, the point $y_{j+1}$ misses $u_0$. Otherwise follow the return backwards from $y_0$ to $f$, go to $y_j$, follow $Z$ backwards to $u_0$, jump to $y_{j+1}$ and continue forwards to $y_0$. This longer optimal cycle still misses a target of exterior degree at most two. Thus $e(u_0)\ge b+1$, and likewise for $u_{\ell-1}$ by reversal. Both end slots have exterior degree at least three by the initial replacement, so neither is among the $b$ slots. Counting $f,g$ as well, we obtain
	\[
	N\ge\ell+2+3(\ell-2)-2b+2(b+1)=4r-6\ge3r-1 .
	\]
	
	\paragraph{Exactly $r$ slots.} Here $K=r+1$. From a label $A$ a return starts through an exterior point and ends at a first hit on $Z$ other than $A$. If all returns have length at most three, a return $A,w,H,y$ satisfies $E_H\subseteq E_A$. Otherwise, from a point of $E_H\setminus E_A$ go in $G-H$ to a first hit on $Z$ or $E_A$. For a hit on $Z$ prepend the segment through $A,w,H$. For a hit in $E_A$ go from $A$ to that hit, backwards to the starting point, then through $H$ to $y$. Both returns have length greater than three.
	
	If $d=0$, each slot $A$ has an exterior point by simplicity. All slots are successors, so a return from $A$ must end at a point. A hit next to $A$ would lengthen the cycle still missing the pure label $f$, contrary to Section~\ref{js:lem:vj-longest}. Cut one incidence from $A$ and two from the hit in the same direction, joining the final points through $f$. The length bound forces a return of length three. Thus $E_H\subseteq E_A$ as above, and $H$ misses both cycle points next to $A$. So every slot has at least two exterior points, giving $N\ge3r$.
	
	Suppose $d>0$. A return from $f$ ending at a slot can only hit an exceptional slot, by insertion. A point hit other than an exceptional point allows length at most three by closing to a neighboring direct point. First assume every return has length at most three and there is no slot hit. Take a return $f,w,H,y$. Since $E_H\subseteq E_f$, the two labels miss at most $d$ cycle points each, with at most $d-1$ common omissions by simplicity. All but at most two consecutive pairs of points can be joined through $f,w,H$ in one of the two orders. Indeed, a common omission excludes just its incident pairs, and with none, an excluded pair is missed altogether by one label. Each replaceable step has a target of exterior degree at least three, by optimality and Section~\ref{js:lem:vj-longest} on the new $K$-cycle retaining all cycle points. Its slot avoids the component of $f$, since one end is direct. No two such slots meet the same exterior component. Otherwise cut their preceding incidences and join the initial points through $f$ if both are direct, reversing orientation if needed. If neither orientation works, one initial point is direct and the other sees $H$, so use $f,w,H$ instead. We obtain $N\ge(r-d)+d+3(r-2)\ge3r-1$.
	
	There remains a return to an exceptional slot or one of length at least five to an exceptional point. In either case $d=2$. In the first case denote the slot by $u_0$, so $y_0,y_1$ are nondirect. Close the return to $y_2$ or $y_{r-1}$, displacing $u_1$ or $u_{r-1}$ and losing only one point. Each displaced slot is a target of exterior degree at least one, by minimality of $d$ at $r$ slots or the longest-cycle estimate at $K$ slots. Thus all cycle points count. In addition to two points each at $f$ and the $r-3$ regular slots, count one point at $u_1$ and two at $g$. If their components overlap, $g$ supplies at least $r-2\ge3$ points by the successor restriction. Hence $N\ge r+2(r-2)+3=3r-1$.
	
	Finally let the exceptional point be $y_0$, so $y_{r-1},y_1$ are nondirect. Each lies next to a target, so again all cycle points count. Close the return to $y_2$ or $y_{r-2}$. The cycle has $K$ slots, losing only one point, so both displaced slots have exterior degree at least two. Thus, in either orientation, the two nonregular successors have exterior degree at least two. Count two points at each of the $r-2$ successors and at $f$. The target $g$ adds at least one more, since if its component meets a successor it requires at least $r-2\ge3$ exterior points. Thus $N\ge3r-1$.
	\subsection{The first interval with exterior degrees at least three}
	Henceforth every target missed on any $T$-optimal cycle has at least three exterior points. Maximize the number $a$ of direct points over these cycles and missed targets, and let $d=r-a$. For $a\ge4$ take a maximizing pair $Z,f$ and use all $a$ direct arms. For $a\le3$ instead choose a smallest component $D$ containing a missed target over all $T$-optimal cycles and take $f\in D\cap T$, keeping $a$ as the global maximum. Every open gap between successive contacts of $D$ contains a target. Otherwise rerouting through $D$ gains a target or leaves a smaller component containing one. Since $Z$ has at least three targets, inseparability gives a three-fan from $f$ to $Z$. When $a\ge4$, let $D$ denote the component of $f$ off $Z$.
	
	Let $Y=N(T)\cap V(Z),\ y=|Y|$ and $W=|N(T)\cap D|\ge d$. Exterior degrees are still measured relative to the whole cycle. Let $z_i$ denote the hits of the arms in cyclic order. Let $u_i$ be the first target strictly after $z_i$, and let $e_i=e(u_i)$. For the two successors of smallest exterior degree let $b$ count their crossings. By Section~\ref{s2.2},
	\[
	e_i+e_j\ge2r-y-2-b .
	\]
	We claim that the exterior neighborhoods of the distinct successors and crossing targets are pairwise disjoint and avoid $D$. We can therefore count these neighborhoods in addition to the $W$ points of $D$.
	
	No successor touches $D$, by insertion for direct arms and the open-gap property otherwise. Consider a crossing $p,g,q$ on $u_i\overrightarrow Z z_j$, with $pu_j,qu_i$ incidences, interchanging indices if necessary. If $g$ touches $D$, go from $z_i$ through $D$ to $g$, backwards to $u_i$, across to $q$ and forwards to $z_i$. In the direct case start through $f$. Otherwise no discarded vertex touches $D$, so failure to gain a target contradicts minimality of $D$. The same two exchanges with a discarded point as in Section~\ref{s2.2} show that $g$ cannot reach such a point directly or through a component other than $D$. Both exchanges retain every old target and gain $f$. Displacing $g$ at the crossing therefore yields another $T$-optimal cycle. All its neighbors off the new cycle also lie off the original one. Hence $g$ has at least $d$ original exterior points. Distinct successors, distinct crossing targets, and a crossing target and any different successor cannot touch the same component, by the separation exchanges of Section~\ref{s2.2}, including the one for a third successor.
	
	\paragraph{Four or more direct points.} Suppose $a\ge4$, so $r\ge7$. Let $X$ be the set of direct points, $w=y-a$ and $A=2r-y-2$. Group the exterior components meeting each successor or crossing target, one group for each distinct label. Take $D$ as a further group. By the separation above these groups are disjoint. Allow an empty group for a successor having no exterior neighbors. The size $s$ of a group counts its support points. Charge $\min(s,d)$ to each group, and let $M$ be the sum of these charges plus $y$.
	
	Besides $D$, let $h$ groups have size at least $d$, including all $b$ crossing groups. If $h\ge a-1$, then $M\ge r+ad$ since even a remaining successor has at least $r-y$ exterior neighbors. Otherwise let $i=a-h\ge2$. At least $i$ successors belong to smaller groups, and any two exterior degrees sum to at least $A-b\ge A-h$, by the choice of the tested pair. Hence
	\begin{equation}\label{js:cost}
		M\ge y+(h+1)d+i(A-h)/2
		=r+ad-\tfrac12(i-2)(w-i).
	\end{equation}
	In all cases
	\begin{equation}\label{js:room}
		4r-9\le M\le N,\qquad N-M\le x+7-r .
	\end{equation}
	Indeed, $r+ad-(4r-9)=(a-3)(d-3)$. As $w\le d+1$, the deduction in \eqref{js:cost} is at most $(a-2)(d-3)/2$ for $i\ge4$ and at most $(d-2)/2$, rounded down, for $i=3$.
	
	Call a missed target other than $f$ an \emph{extra target}. There are at least $x$ such targets, since at most $K$ targets lie on $Z$. The \emph{trace} of a missed target is its set of neighbors on $Z$. An extra target in any group misses every point immediately following a member of $X$ in the cyclic order of $Y$. Indeed, suppose it sees $p$ just after $z_l\in X$. In $D$ we could join $z_l,p$ through both targets. In a successor group join $u_i$ to $p$ through the extra target and $z_i$ to $z_l$ through $f$. The two cuts lose at most one target. If they meet, simply replace the arc between $u_i$ and $p$ having no internal target.
	
	If the component meets a crossing target $g$ other than a successor, denote the crossing by $z,g,z'$ on the forward arc from $u_i$ to $z_j$, with $zu_j,z'u_i$ edges. Let $P$ join $g$ to $p$ through the extra target. The arc from $z_l$ to $p$ cannot contain $g$, since then $g$ would be a successor. If $z_l$ lies on the forward open arc from $z_j$ to $g$, use the first cycle below. Otherwise it lies on the closed arc from $z'$ to $z_j$, and we use the second.
	\[
	\begin{aligned}
		&p\overrightarrow Z z\,u_j\overrightarrow Z z_l f z_j
		\overleftarrow Z g Pp ,\\
		&u_i\overrightarrow Z g Pp\overrightarrow Z z_i f z_l
		\overleftarrow Z z' u_i .
	\end{aligned}
	\]
	Both add two targets and lose at most one, proving the restriction.
	
	We will also use a spacing observation. Suppose $q\ge j\ge2$ missed targets have all their exterior neighbors among $s<r$ points, and $2d-s\ge j-1$. Let $c=r-s$. Then
	\begin{equation}\label{js:spacing}
		y\ge j(c+1).
	\end{equation}
	Each trace contains at least $c$ points. If their union had only $c$ points, every target would consist of these points and all $s$ exterior points, contrary to simplicity. Two distinct points assignable to different targets are at least $j$ positions apart around $Y$. Indeed, we can insert $j-2$ other targets between the assigned ones, choosing distinct common exterior points greedily. A shorter arc would cost fewer than $j$ targets.
	
	If $v$ positions are shared by several traces, each is separated from the next used position by at least $j$. If $v\ge c$, there are either at least $c+1$ shared positions or at least one further gap of size at least $j$ from an exclusive position to a shared one. If $v<c$, each target has at least $c-v$ exclusive positions. In the cyclic order of used positions every maximal run exclusive to one target also ends with a gap of size at least $j$. Thus
	\[
	y\ge v+q(c-v)+(j-1)(v+q)\ge j(c+1).
	\]
	This proves the observation. In a crossing group we may include the crossing label itself, after exchanging it out for $f$. Neither this label nor any missed target in its group sees a point discarded in the cuts, by the forbidden connection to the crossing. Thus all neighbors of these labels outside the new cycle still lie in the group, and the new cycle has at most $y$ support points.
	
	\emph{Ranks at least eight.} By \eqref{js:room}, $x\ge r-7$ and $N-M\le x+7-r\le2$. An ungrouped extra target would need at least $d\ge3$ further points. Thus, in either orientation, each extra target lies in a group of size at least $d$. Its trace lies in the set $P$ of points whose two neighbors in $Y$ are outside $X$. No group has size greater than $d+2$.
	
	Suppose $y\le2a+1$. Then $|P|\le a-1$ unless $P=X$. Indeed, $P$ omits the two unit shifts of $X$. For $y=2a$ equality of those shifts forces alternation. For $y=2a+1$ their union has size at least $a+1$, with equality only when $X$ is a single run in the order of steps of size two, giving $P=X$. For $y<2a$ we even have $|P|\le a-2$, since equality of the shifts requires $X$ to be a union of parity classes.
	
	In a successor group whose successor is not a crossing target, an extra target also misses the direct point starting that cut, by insertion. It thus has at most $a-1$ available points. So a group of size $d$ holds no extra target and one of size $d+1$ holds at most one. The same holds in $D$ or a crossing group by \eqref{js:spacing} with $j=2,3$, respectively, counting $f$ or the displaced label as well.
	
	If all groups had size at most $d+1$, the number of extra targets would be at most $N-M<x$. Thus some group has size $d+2$. It uses both remaining points, so contains all $x$ or more extra targets, where $x=r-5\ge3$. If $y<2a$, their traces must all use the same $a-2$ points and their exterior sets must coincide. Otherwise $d\ge a-1$, and $d=3$ is impossible since $r\ge8$. By \eqref{js:spacing} with $j=3$, $2a+1\ge y\ge3(a-1)$. Thus $a=4,\ y=9$. In the spacing argument $v<2$ would imply $y\ge12$. Thus at least two positions are shared, and the three required gaps of length at least three exhaust the nine positions. The three used positions are spaced three apart. Their two unit shifts leave only three positions for $X$, a contradiction.
	
	Suppose $y\ge2a+2$. Then $d\ge a+1$. If $a\ge5$, the calculation in \eqref{js:room} saves at least $(a-4)(d-3)/2\ge3/2$ more, whereas $x+7-r\le1$ for $r\ge11$. Hence $a=4,\ 9\le r\le13$. If $h\ge2$, then $M\ge5r-16$ forces $r=9,\ x=4,\ M=N=29$, and $h=2$ since $y+4d\ge30$. For $h=1$ we have $M\ge5r-16-(r-6)/2$, forcing $r=9,\ x\ge3$ or $r=10,\ x=4$.
	
	In these cases every group has size at most $d+1$ and contains at most two missed targets by \eqref{js:spacing} with $j=3$, since $y\le11$. For $r=9,\ y=10$ a group of size $d$ other than $D$ contains at most one extra target. This follows for a crossing by counting its displaced label as well. For a successor, $|P|\le5$, since the shifts of $X$ cannot coincide. Equality requires $X$ to lie in one parity class, when $P$ is that class. Excluding the starting point leaves at most four choices, so simplicity applies. For $r=9,\ x=h+2$, we have $N=M$, so there are at most $2+h<x+1$ missed targets. For $h=1,\ x=4$ the two groups hold at most four, again too few.
	
	Finally, if $h=0$, all missed targets lie in $D$. For $r=9,\ x\le3$, apply \eqref{js:spacing} with $j=3$ and $s\le d+1$, giving $y\ge12$. At $r=9,\ x=4$ take $j=4,\ s\le d+2$ for the same conclusion. For $r\ge10$ use $j=4,\ s\le d+1$, giving $y\ge16>r+1$.
	
	\paragraph{Four direct points in rank seven.} Let $r=7,\ a=4,\ d=3$. We have $6\le K\le8$ and $N\le19+x\le22$. Let $p$ be the number of targets on $Z$, and let $X=\{z_1,z_2,z_3,z_4\}$ be the set of direct points. There are $K-p+x$ extra targets, meaning missed targets other than $f$.
	
	By \eqref{js:room} at most $x$ support points remain after the count, and every group has size at most $3+x$. The same bound $M\ge19$ holds if we charge only $\min(e_i,3)$ at each ordinary successor, since the pair inequalities concern the exterior degrees themselves.
	
	\emph{Eliminating the extra targets.} Each extra target in a group misses the points immediately following $X$ in the cyclic order of $Y$, by the preceding restriction. Thus an extra target grouped in both orientations has its trace in the set $P$ of points flanked in $Y$ by nondirect points. We have $|P|\le2$ unless $y=8$ and $X$ alternates, when $P=X$. Indeed, each member of $P$ lies between two nondirect points at distance two in $Y$. For $y=7$ the shift by two has a single orbit, and for $y=8$ each parity class meeting but not contained in $Y\setminus X$ loses a point under this shift.
	
	Suppose first $|P|\le2$. In each orientation there is at most one ungrouped extra target, possible only for $x=3$. Indeed, two would use the same exterior triple and have four cycle neighbors each. The two unit shifts of one trace must avoid the other, since we cannot join consecutive support points through both targets. This forces identical alternating traces, contrary to simplicity. If $x=3$, there are at least three extra targets, of which at most two are ungrouped in some orientation. If $x<3$, none is ungrouped. Hence, whenever there is an extra target, at least one is grouped in both orientations. Its group in each has size at least five, using at least two of the $x$ spare points. Now all extra targets are grouped in both orientations, and they lie together in one group in either count.
	
	If $x=2$, two extra targets would duplicate each other on five exterior points and $P$. If $x=3$, then $K=8$. Any three lie on a six-cycle outside $Z$, and any four lie on an eight-cycle there. Indeed, each pair shares at least four of the six available points, so we can choose distinct connecting points successively. By inseparability there are three disjoint links between such a cycle and $Z$. For each pair of links use the two arcs containing the ends of the third. Each vertex of either cycle occurs at least twice in the three resulting cycles. For an exterior cycle with $q$ targets we obtain $3p\ge2(p+q)$ and $6K\ge4(\ell+q)+6$, where $\ell=|Z|/2$. For $p<8$ there are at least four extra targets, contradicting the first inequality with $q=4$. For $p=8$ take $q=3$ in the second. This excludes all extra targets when $|P|\le2$.
	
	If $X$ alternates, no slot touches the component of $f$. For $x>0$ every support point meets two targets by minimality of $x$. Thus some extra target $g$ shares an exterior point with $f$. All extra targets in this component have nonempty trace contained in $X$, since its group has at most six points. By simplicity $g$ has an exterior point outside $E_f$, which meets a further target $g'$. Join a trace point of $g'$ to the next member of $X$ through $g',g,f$. This gains a target. For $x=0$ every extra target is grouped in both orientations and has trace $X$ and an exterior triple. In the group of $f$ it duplicates $f$, and in any other group it can be inserted between the defining slot and its direct end.
	
	\emph{The tight count.} Thus $x=0,\ p=y=\ell=K,\ N=19$. In either orientation the sets $E_f,E_{u_1},\ldots,E_{u_4}$ partition the exterior support, with each $e_i\le3$. Indeed no crossing for the tested pair can be outside the successors. To see this let $i$ successors have exterior degree less than three and let $b$ count crossings. For $i\le1$ the successors, $f$ and $Y$ already account for nineteen points. For $i\ge2$ the count is at least
	\[
	y+3+3(4-i)+i(12-y-b)/2+3(b-4+i)_+ .
	\]
	At $b=4-i$ this is $19-(i-2)(y-4-i)/2\ge37/2$. An outside crossing increases this bound by at least one, whether $b>4-i$ or $b\le4-i$. This proves the partition. For any pair a crossing outside the successors is now impossible by separation from all their groups and from $f$.
	
	By 2-connectivity take a return from $f$ to $Z$ through an exterior point, shortened to use only one neighbor $w$ of $f$ in its interior. We claim the hit belongs to $X$. Otherwise use this arm as a fifth arm and let $U$ be the successor of its hit. A slot hit cannot be next to a direct point, by insertion, so $U$ is new. The two cuts show that $U$ misses all four original successor groups. It also misses $E_f$. A common neighbor other than $w$ would allow a detour through $f$ to $U$, gaining a target. If $w\in U$, follow the return back from the hit to $w$ and then go to $U$, retaining all targets and all direct points. Now $f$ has five direct points, again impossible. Thus $e(U)=0$.
	
	Pair $U$ with a successor of least degree $e$. There are at least $12-y-e$ crossings. This exceeds the number $h_3$ of original successors of degree three, since $3h_3+(4-h_3)e\le16-y$ and $e\le2$ (substitute $e=0,1,2$). Each crossing has at least three original exterior neighbors by the same two exchanges excluding discarded points. A crossing outside the original successors avoids all their groups by the third-successor exchange, so it sees some point of $E_f$ other than $w$. We obtain a path from the hit starting the corresponding retained arc through $f$ to the crossing, which was excluded by the two cuts. This proves the claim.
	
	Let the return end at $z_l$. Use it instead of the direct arm. No pair $u_l,u_i$ permits a crossing, since the resulting cycle would keep all $K$ points and gain another. Nor can $u_l$ be a crossing for a different pair. Indeed the point following $u_l$ would then meet another successor $u_i$. Go from $z_l$ along the return to $f$, then to $z_i$, backwards to that point, across to $u_i$ and forwards to $z_l$, again lengthening $Z$.
	
	Let $A=12-y$. We have $\sum_i e_i=A+4$ and $e_i+e_l\ge A$ for $i\ne l$, so $3A\le A+4+2e_l$ and $e_l\ge A-2$. For the three other indices $i,j,k$, the only possible crossing for $u_i,u_j$ is $u_k$, of degree three. Hence
	\[
	A-\mathbf1_{\{e_k=3\}}\le e_i+e_j=A+4-e_l-e_k .
	\]
	If $e_l=3$, all three other degrees are at most one, impossible. Thus $A=4,\ y=8$, and every degree is two in either orientation.
	
	Now $X$ alternates, since otherwise replacing the slot between two direct points by $f$ would leave a missed target with five cycle neighbors. Denote the four segments by $z_i,u_i,w_i,v_i,z_{i+1}$, with indices modulo four. No pair of successors has a crossing, and each pair has total degree $10=y+2$ on $Z$, so every comparison at consecutive points in the crossing count is tight. For $A,B$ in this order in $(u_{i+1},u_{i+2},u_{i+3},u_i)$, the test on the segment from $B$ to $A$ yields
	\[
	\mathbf1_{\{w_i\in N(A)\}}
	+\mathbf1_{\{z_{i+1}\in N(B)\}}=1 .
	\]
	Hence the first three labels have the same indicator $\beta_i$ at $w_i$, and the last three have indicator $1-\beta_i$ at $z_{i+1}$. Taking $A=u_{i+1},B=u_{i+2}$ and testing $z_i,w_i$, we obtain $1-\beta_{i-1}+\beta_i=1$. The return to $z_l$ forbids $w_l$ from meeting any other successor, so $\beta_l=0$ and every $\beta_i=0$. Thus $N(u_i)\cap Y=X\cup\{w_i\}$, and in the reverse orientation we obtain $N(v_i)\cap Y=X\cup\{w_i\}$. Replace just the $i$th segment by $z_i,v_i,w_i,u_i,z_{i+1}$. The other three successors and $f$ keep their exterior neighborhoods. The four successors each use two points and exhaust the exterior support outside the group of $f$. Consequently $u_i,v_i$ also have identical exterior neighborhoods, contradicting simplicity.
	
	\subsection{At most three direct neighbors}
	We have excluded $a\ge4$. Use $d=\max\{3,r-3\}$ as the lower bound on the exterior degree of each missed target and let $A=2r-y-2$. Recall that $N\le3r-2+x$, with $x$ minimal. Choose a smallest exterior component $D$ containing a missed target over all $T$-optimal cycles, and let it contain $z$ targets. The crossing count applies whenever two contacts can be linked through a target in $D$. For $z\ge2$ there is no crossing. Otherwise the exchange brings in just one target from $D$, and neither the displaced crossing nor the discarded interiors of the two cuts touch $D$. The other missed targets of $D$ would remain in smaller components.
	
	Suppose another component $E$ contains a missed target. Let $S=W+|E\cap N(T)|\ge2d$. In $D$ choose a connected set $D'$ containing a target, minimizing first the number $h$ of exits and then its order. Let $p$ be the number of internal targets and $s_T$ the number of target exits. By inseparability, $h\ge3$. A smaller cut would enclose a target in $D$ with fewer than $h$ exits. Hence Menger's theorem yields disjoint links from the $h$ exits to $Z$. Thus we have $h$ hits joinable in pairs through targets of $D$.
	
	At least $h-1$ successors avoid $E$. Take the two of least exterior degree among them, with $b$ crossings. At most one crossing meets $E$. The others each contribute at least $d$ exterior points. Since the two successors contribute at least $2r-y-2-b$, we have
	\[
	2d\le S\le r+x+b-\max\{0,b-1\}d\le r+x+1 .
	\]
	
	\paragraph{Rank five.}\label{js:small5multi} Here $K=6,\ x\le2$, and each missed target has at most two direct points.
	
	\emph{Two or more targets in $D$.} Let $z\ge2$. Take a three-fan from $f\in T\cap D$. Each gap contains at least two targets. Indeed, a gap with just one target has no interior contact by the minimality of $D$. Replacing it through $f$ would gain a target or leave a missed target in a smaller component. Hence all six slots are targets and the hits are three equally spaced points. They are the only contacts. Indeed, a path from $f$ to a fourth contact can be rerouted into a three-fan retaining that hit and two old ones, by augmenting the flow with just these four contacts allowed as sinks. The sink edge already used stays saturated during augmentation. Its hits cannot again be equally spaced.
	
	Thus $x\ge1$, and each exterior point of $f$ lies on another target $g$ in $D$. We claim that two contacts can be joined through both $f$ and $g$. To see this, shorten each arm to use just one neighbor of $f$. If $g$ lies on an arm use this arm and any other. Otherwise choose a shared exterior point $w$ and, avoiding $f,w$, go from $g$ to its first hit on the fan, possible by inseparability. Continue outwards to the corresponding contact. At the other end use $g,w,f$ and a different arm avoiding $w$. Such a passage has length at least four, and the corresponding gap has length four. Since the cycle already has six slots, equality holds. Replacing the gap leaves any third missed target in a smaller component, excluding $z\ge3$.
	
	If there is another missed target elsewhere, $x=2$, and deleting $f,g$ loses at least three points by simplicity, impossible. Hence $x=1$, and $f,g$ have identical exterior sets. Their direct sets are distinct and equally large. For two singleton traces take a shortest path from $\{f,g\}$ through $D$ to the third contact. This costs at least three edges and uses only one common neighbor, by shortestness. Prepending a direct arm of the other target and a link through a different shared point exceeds four. For two pairs, any two contacts can be assigned to different targets, so each gap can be exchanged for a path of length four through both. Each displaced slot thus has at least two original exterior points, since only one old point is lost. Counting the three successors, we obtain $N\ge6+3+3\cdot2>14$.
	
	\emph{Several components.} Let $z=1$ and suppose $E$ exists. Let $W_F=|F\cap N(T)|$ for an exterior component $F$. We have $S=W_D+W_E\le6+x$. At equality $b=1$ and the crossing target $J$ sees three points of $E$, its entire exterior neighborhood.
	
	No missed target admits two direct arms and two arms of length two to distinct target slots in a fan. Each open gap requires a target, so all six slots are targets, and all gaps are tight since the arms have total length six. Each gap has a unique internal slot. Exchanging the gap shows that its exterior degree is at least three minus the number of internal points. These lower bounds sum to eight. The slots avoid the component of the fan center. This follows by insertion next to a direct point, and a slot between two label hits would force both hits to have the same sole neighbor in that component by longestness. Their exterior sets belong to disjoint collections of components by the two cuts. At least three slots avoid the other component containing a missed target. Their lower bounds sum to at least $8-3=5$. Hence $N\ge6+3+3+5>15$.
	
	A component with three support points has at most one missed target. Otherwise two use all three points and distinct direct pairs. For intersecting pairs all three gaps of their union need two targets, and for disjoint pairs at least two of the four gaps need two and the others one. Thus all six slots are targets, $x=2$, and the component has exactly two missed targets. No slot meets their exterior sets. Such a hit and two direct points assigned to different targets are joinable in pairs through both, requiring seven targets including the hit. Deleting the two missed targets now loses three points. Likewise, at $S=6+x$ and $W_E=4$ two missed targets in $E$ would each have a direct point, assignable distinctly by simplicity. They share at least two exterior points with each other and with $J$, so the same seven-target argument applies.
	
	If $x>0$, in a component with three support points all three must see target slots. There is just one such slot by the four-fan exclusion. If $x=2$, unmarking the missed target and this slot would lose three points, contrary to the minimality of $x$. Thus for $x=2$ all components with missed targets would have four support points each and just one missed target by equality in the bound on $S$. At least three such components leave $y\le3$, forcing at least six, impossible.
	
	A component with three support points and a missed target $g$ whose three exterior points all see the same target slot $J$ can play the role of $D$ without minimality. Indeed use the two direct points of $g$ and $J$ as hits. From any further contact one can enter the component, reach the first exterior neighbor of $g$, then go through $g$ to either direct point or via a different neighbor to $J$. Thus a contact at a successor or crossing permits the same forbidden exchange.
	
	If a four-point component remains, then $x=1$. We may therefore take $W_D=3,\ W_E=4$, reversing roles if necessary. All components with missed targets have just one each. Three leave $y\le4$, requiring a fourth and more than fourteen points. Hence all six slots are targets. Use the two direct points of $f$ and the common slot $H$ of its exterior points as hits. Their gaps have minimum lengths $2,3,3$, so at least one is tight. Its internal slot needs at least two exterior points by exchange, hence meets $E$ since only one point is available elsewhere. At most one gap is tight by separation of successors. Each remaining gap therefore has two internal slots. All four avoid $E$ by the two orientations, and $H$ also avoids $E$. Only the slot of the tight gap could cover these four support points. This is impossible, since it already has two neighbors on the cycle and $r=5$.
	
	Finally choose two components using three points each, with missed targets $f,g$. They each have a target slot $H,J$, respectively, covering their three points. For $x=0$ this follows first for $E$ by equality in the bound on $S$, then for $D$ on reversing the roles. Uniqueness follows from the four-fan exclusion.
	
	In either direction $J$ must be among the successors of the two direct points of $f$ and $H$. Otherwise all three successors avoid $E$ and their degrees sum to at most $13+x-y-6\le A$. The two smallest sum to at least $A-1$, since $b\ge2$ would imply $S\le4+x<6$. This leaves no degree above one. Yet the gaps have minimum lengths $2,3,3$, with total at most twelve and even excesses. One must be tight, forcing exterior degree at least two. The reverse statement holds for $H$. Choose an arc from $H$ to $J$ containing an internal target. A direct point of $g$ precedes its first internal target and a direct point of $f$ follows its last. Keep the arc between these points and that from $J$ to $H$, joining the ends through $f,g$ to gain two targets.
	
	\emph{Just one missed target.} Now $x=0$, all six slots are targets and $N\le13$. Take a three-fan including all direct arms. Its successors satisfy $\sum e_i\le7-W\le4$. For any tight gap, a displaced slot has exterior degree at least three minus the number of points inside the gap. If $f$ has at most one direct point, $W\ge4$ and a crossing would imply $N\ge6+4+2-b+3b>13$. Hence every pair of degrees sums to at least two. All are one, $W=4$, and the arm lengths are $1,2,2$ or $1,2,3$. In either case a tight gap of length three forces degree at least two.
	
	Let $f$ have two direct points. We shall use the following exchange. If the point after a successor meets another successor, go from the first hit through $f$ to the second hit, backwards to that point, across to the second successor and forwards to close. This displaces just the first successor. It must therefore have at least three neighbors outside the new cycle.
	
	If the third hit is a point its arm has length at least three, so a crossing involving this hit would lengthen the cycle. The direct points cannot be consecutive, as their slot would cost three and force such a crossing for the other pair. All gaps thus have length four and the two at the third hit are tight, giving degrees $2,2,0$. By the exchange, which loses no points here, the last successor misses the points following both others, impossible.
	
	Denote the steps by $y_i,X_i,y_{i+1}$, with third hit $X_0$. Neither $y_0$ nor $y_1$ is direct. Denote the direct successors by $U,V$ and the third by $X_1$. Both $U,V$ miss $y_1$, since otherwise we could cut after the corresponding direct point and after $X_0$, reconnecting via the incidence with $y_1$ and the fan. This is the only point the preceding exchange can lose. Thus the point following a direct successor of exterior degree at most two misses both other successors. The same holds for $X_1$ at degree at most one.
	
	If both direct successors have degree at most two, each successor therefore misses at least two cycle points, giving three positive degrees. Degree one at $X_1$ would make both others miss $y_2$ as well, exceeding the sum bound. Thus the exterior degrees of $U,V,X_1$, in this order, are $1,1,2$. Otherwise it is $3,1,0$ up to swapping $U,V$, since the smaller direct successor misses $y_1,y_2$. Neither $y_2$ nor $y_5$ can be direct. The internal slot of the resulting tight gap needs degree at least two, yet is the third successor in one orientation and a direct successor in the other.
	
	Thus $y_3,y_4$ are direct and $X_3$ costs three. The two orientations force $X_1,X_5$ to have degree zero and $X_2,X_4$ to share the last exterior point $w$. Among the cycle points, $X_1$ misses only $y_5$, $X_5$ misses only $y_2$, and $X_2$ misses only $y_0,y_5$. But
	\[
	X_0y_0X_1y_1X_2wX_4y_5X_5y_3X_3y_4f
	\]
	closes by the arm to $X_0$, a longer cycle.
	
	\paragraph{Several exterior components in ranks at least seven.} Suppose $r\ge7$ and $E$ exists. Here $d=r-3$, $A\ge r-3$ and $x\le\lfloor(r-1)/2\rfloor$. We claim
	\[
	h\le4,\qquad S\le r+x+\mathbf1_{\{p=1\}}-2(h-3).
	\]
	Indeed, for $b\le1$ each further successor avoiding $E$ contributes at least $\lceil(A-b)/2\rceil\ge2$ points. There are at least $h-3$ such successors. Since $b=0$ for $p\ge2$, the claimed bound follows. As $S\ge2d$, it excludes $h\ge5$. For $b\ge2$ we have $2d\le S\le x+5\le2d$. Thus $r=7,\ x=3,\ b=2,\ p=1$, and equality leaves room only for the tested pair and one crossing outside $D,E$. Each further successor avoiding $E$ has positive exterior degree and must be that crossing. This proves the claim.
	
	By \eqref{js:pay},
	\[
	W\ge r+\mathbf1_{\{p\ge2\}}-h+s_T,\qquad p+s_T\ge x+1 .
	\]
	Indeed, unmarking the internal targets and the target exits loses at least $r-4\ge x$ support points. If $p+s_T\le x$, this contradicts the minimality of $x$.
	
	If $p=1$, then $S\ge2r-3-h+x$, forcing $r=7,\ h=3$ and $S=8+x$. Thus $b=1$, and the tested pair exhausts the exterior support outside $D,E$. The crossing target $g$ and any missed target $f'$ in $E$ both use all four support points of $E$. Take the three direct points of $f'$ and $g$ as hits, interchanging $D,E$. The preceding count for four hits yields $S\le x+6$, a contradiction. Minimality of $E$ is unnecessary here. From any other contact enter $E$, go to the first of the four points, then to $f'$ and either to a direct point or via a different neighbor to $g$. Thus contact at a successor or inside its cut gains $f'$, as does contact at a crossing by the reverse exchange.
	
	For $p\ge2$, combining these bounds yields
	\[
	x\ge r+h-8+s_T,\qquad p\ge r-4,\qquad W\le x+3-2(h-3).
	\]
	Hence $r\le9$, with $W\le r-2$ except possibly at $r=7,\ W=6,\ h=3$. Each internal target has a nonempty trace on the cycle, and two singleton traces cannot coincide by simplicity. If the union of the traces has size at least three, choose three targets whose traces together contain at least three points. Since no two singleton traces coincide, Hall's theorem matches the three targets to distinct points. Any two internal targets share at least $2d-W$ exterior points, at least two in rank seven and four in higher ranks. We may therefore join any two matched points through three targets in rank seven or four in higher ranks, choosing successive common points greedily. The three gaps require at least nine or twelve targets respectively, exceeding $K$.
	
	A union of size two requires $r=7,\ W=6,\ h=3$, since otherwise all internal targets would coincide. Choose three. Each uses at least five of the six exterior points, so each pair shares at least four. Take a shortest path inside $D'$ from the triple to the third exit. By shortestness it uses at most one neighbor of its starting target. This target misses at most one of the six exterior points, so the path uses at most two of them. Extend by the original link to the cycle. Beyond the exit this link avoids all neighbors of the triple, which lie in $D'$ or at its exits. Match the other two targets to the two direct points. Any two of the three hits can again be joined through all three targets, since at least two common exterior points per pair remain available. This again requires $K\ge9$.
	
	\paragraph{Two components in rank six.} Suppose $r=6$ and $E$ exists. Here $x\le2,\ y\le7,\ A=10-y$ and $6\le S\le7+x$. We use $D,E$ in either order. For $F\in\{D,E\}$, let $W_F=|F\cap N(T)|$. For $x>0$ every support point lies on two or more targets, and for $x=2$ at most one point belongs to a given pair alone, by minimality of $x$.
	
	\emph{Adding contacts.} Let $f\in F$ be a missed target. In addition to its direct points, take as contacts some target slots matched to distinct exterior neighbors of $f$. Three direct points and two slots are impossible. The five open gaps each need a target, exhausting all seven slots. Each gap target misses the exterior set of $f$, since otherwise it could be joined through $f$ to one of the two ends without losing a target. Their exterior sets are therefore disjoint by the two cuts. Replacing each gap through $f$ shows that its target has exterior degree at least three minus the number of internal points, giving $N\ge7+3+15-4>18$.
	
	If each added slot shares at least two exterior points with $f$, the previous crossing count applies even without minimality of $F$. Indeed, any other contact can reach $f$ using only one neighbor of $f$ inside $F$, by shortening at the first such neighbor. Thus a successor or a crossing touching $F$ allows insertion or reversal through $f$. For four contacts including one or two such slots we claim
	\begin{equation}\label{js:six-two-four}
		S\le x+5 .
	\end{equation}
	For $b\ge2$ this already follows. Otherwise three successors avoid the opposite component, the third contributing at least $\lceil(A-1)/2\rceil$ beyond the tested pair. It remains to exclude $S=x+6,\ y=7$, with all three degrees equal to one. If $s$ contacts are slots and $j$ gaps contain multiple targets, then $j\le3-s$. A gap whose only target has exterior degree one needs at least two internal points by replacement through $f$. Hence $3+s\ge 2(3-j)+j$, forcing $j=3-s$ and all slots targets. But the $s$ required single-target gaps with two internal points need slot ends, possible for at most $s-1$.
	
	\emph{A component with $W_F\le4$.} Two missed targets share at least two exterior points. If both have three direct points, their triples are distinct when the exterior sets coincide. For distinct triples with intersection size $i$, at most $2(2-i)$ of the $6-i$ gaps have ends exclusive to the same triple. The other gaps admit both targets and hence require two, giving at least $6-i+2+i=8$ targets on the cycle. In particular $W_F=3$ allows only one missed target.
	
	For $W_F=4$, any two missed targets have at least two direct points each and together at least three by simplicity. Three missed targets could therefore be matched to three direct points, every gap admitting all three via distinct common neighbors. If there are two, say $f,g$, no target slot $H$ meets their exterior sets. Otherwise suppose $H$ meets that of $f$. From $H$ we can reach each direct point through at least one missed target, and each point of $g$ through both, using a common point distinct from the first one. For intersecting traces take three points, at least two on $g$, pairwise assignable to opposite targets. Of the four gaps including $H$, three require two targets and the fourth one. For disjoint traces take two points from each. Counting $H$ as of type $f$, the five gaps require one each and at least two changes of type require another each, again exceeding seven with $H$.
	
	\emph{Excluding $x=2$.} Choose $W_F\le4$. Two missed targets would lose at least three points on deletion. Thus there is just one $f$. Its exterior neighbors meet target slots and admit a matching to at least two by the deletion condition. Thus $f$ has just two direct points and $W_F=4$. A third matched slot would require eight targets including the gaps. Every slot meeting the four exterior neighbors contains at least three of them. Otherwise two of the four points outside that slot can be matched to two further slots by the deletion condition. Indeed a failure would leave both points covered only by $f$ and one other target. Now \eqref{js:six-two-four} forces the opposite component to have size three in support, already excluded.
	
	\emph{Equality and reversal.} For $x=1,\ W_F=3$, the three exterior points of the sole missed target meet just one target slot, by the five-contact argument. Hence \eqref{js:six-two-four} forces $S=6$.
	
	If $S=7+x$, both components thus have support size at most four. Test the original two successors avoiding $E$. Equality forces $b=1$. The crossing has at least three exterior neighbors, all in $E$. Thus $E$ has just one missed target, sharing at least two of them. Three direct points violate \eqref{js:six-two-four}, so $W_E=4$ and there are two direct points. With these and the crossing as contacts, interchange the components to get $W_D=4$, hence $x=1$.
	
	Now let $x=1$. Let $f,g$ be the unique missed targets in $D,E$, respectively. There is a unique target slot $H$ sharing at least three exterior neighbors with $f$, and similarly a unique slot $J$ for $g$. Uniqueness for size four follows from \eqref{js:six-two-four}. In either orientation $J$ is a successor for the direct points of $f$ and $H$. Indeed for size four the two tested successors and the crossing $J$ exhaust the exterior support outside $D$. If the third successor meets $E$, it has positive exterior degree. Otherwise its exterior degree is at least the larger of the two tested degrees, which is positive. Thus it must equal $J$ by separation. For size three, suppose $J$ is not a successor. Then all four successors avoid $E$. With $b\le1$ their degrees sum to at least $2(A-1)$ and at most $11-y$, forcing four degrees one at $y=7$, already excluded. With $b\ge2$ equality forces $b=2$, leaving room for only one crossing outside $E$ but two more positive successors.
	
	Similarly, $H$ is a successor for the opposite system. The two slots are distinct by degree. Choose an arc from $H$ to $J$ with an internal target. Before its first target lies a direct point $v$ of $g$, and after its last a direct point $u$ of $f$. Join $H,u$ through $f$ and $v,J$ through $g$, retaining the arcs from $v$ to $u$ and from $J$ to $H$, gaining two targets.
	
	Finally, suppose $x=0,\ S=6$. Each of the two missed targets has three direct points. No target slot touches $D$, by its minimality and the four-contact proof applied with any such slot. Thus the three successors for $E$ and their crossings avoid $D$. With a crossing we obtain $S\le6-2b$, and without one $S\le1+y/2$, impossible.
	\subsection{One component containing all missed targets}
	It remains to treat $r\ge6$ when all $z\ge x+1$ missed targets lie in $D$. For $z\ge2$ we have excluded crossings. If $r\ge8$ and $z=1$, then $x=0$, and one crossing for any pair of contacts linked through a target in $D$ would imply $N\ge y+d+A+d-1=4r-9$, a contradiction. For three contacts pairwise linked through targets in $D$, if their successors have no crossings then
	\begin{equation}\label{js:smallW}
		W\le x+1+y/2,\qquad W-d\le x+4+y/2-r\le4 .
	\end{equation}
	For four such contacts with no crossings, counting all four successors yields
	\begin{equation}\label{js:fourW}
		W\le3r-2+x-y-2A-(y\bmod2)=x+2+y-r-(y\bmod2).
	\end{equation}
	Indeed, four integers with pair sums at least $A$ sum to at least $2A+(A\bmod2)$. In particular this bound applies when $z\ge2$ and the missed targets together have at least four direct points.
	
	\paragraph{Equality in the crossing count.}\phantomsection\label{js:reverse} First take $z\le2$, so $x\le z-1$ and at most one slot is unmarked. Every cycle point is in $Y$. Let $X$ be the union of the direct sets. For each chosen contact $z_i$, let $u_i$ be its successor and $w_i$ the point just after $u_i$.
	
	For ranks six and seven we record the following equality argument. Take three contacts $z_i$, at least two of them points, pairwise linked through targets in $D$. Suppose all slots are targets and each missed target on any optimal cycle has at most $r-4$ direct points. In both orientations suppose there are no crossings, and the three successors exhaust the exterior support outside $D$. Suppose also that their exterior degrees are $(2,2,2)$ for $y=2r-6$, or $(1,2,2)$ in some order for $r=6,\ y=7$. Thus every successor belongs to a pair with degree sum $2r-y-2$. For such a pair each consecutive test in the crossing count has exactly one incidence. Both unpaired end incidences on each segment occur, and each discarded point meets exactly one successor. Hence the trace of one successor determines that of the other.
	
	Each open gap contains at least two targets. Otherwise replacing it through a missed target loses one label and at most one point. The displaced label retains at least $r-3$ neighbors on a new optimal cycle. Likewise, $w_i$ misses every other successor $u_j$. Otherwise join $z_i,z_j$ through a missed target, go backwards to $w_i$, across to $u_j$ and forwards to $z_i$, again displacing just one target. If $z_i$ is a label, the preceding point of $u_i$ also misses the other two successors, since the same exchange would gain a target. Thus for $y=8$ no contact is a label, by the exact test on these two points for the other two successors.
	
	Consequently there is a two-slot gap between point contacts. Indeed, the three gaps contain at least six slots. If one contact is a label, then $y=7$, so each gap has exactly two slots. If all contacts are points, three slots in every gap would require $y\ge9$. For its first label $u_i$ take a tight pair with $u_j$. Since $w_i$ misses $u_j$, the test on $w_i,z_{i+1}$ forces $u_i$ to see the opposite end. The reverse holds for the last label. Interchange the labels in this gap. The cycle vertex set, point order and contacts are unchanged, so the same bounds force equality again. The other two successors are fixed. Since the three successors exhaust the exterior support outside $D$, the new first label has the same exterior set as the old one. The same tight pair fixes its trace as well. This contradicts simplicity.
	
	\paragraph{Just one missed target.} Here $x=0,\ y=K$ and all slots are targets. If every missed target on every optimal cycle has at most two direct points, $W\ge r-2$. A crossing would imply $N\ge y+W+A+(r-2)-1\ge4r-7$, impossible. Thus $r-2\le W\le1+\lfloor y/2\rfloor$, forcing $W=r-2$, with $r=6$ or $r=7,\ y=8$. The missed target $f$ has exactly two direct points. Use them and a third contact. The three successor degrees sum to at most $2r-y=A+2$ and have pair sums at least $A$. This forces exactly the degrees and exhaustion just excluded.
	
	We may therefore choose $f$ with three direct points, minimizing the order of $D$ subject to this choice. The gap and crossing arguments still apply. Indeed, a gap with no internal target would consist of two slots flanking one point. That point cannot be direct, since a slot next to a direct point cannot touch $D$. Replacing this gap through $D$ gains a target or preserves the three direct points and shrinks $D$. Likewise the reversal excluding a crossing touching $D$ discards at most one point, a nondirect point after a label contact.
	
	Suppose there is a fourth contact. Use the three direct arms and an arm of length $b'\ge2$ to this contact. The four successor degrees, in increasing order $e_1,\ldots,e_4$, sum to at most $N-y-W\le A+3$. Since $2A+(A\bmod2)>A+3$, the two smallest have $b\ge1$ crossings. Thus
	\[
	A+3\ge e_1+e_2+bd\ge A+b(d-1).
	\]
	We have $b=1,\ d\le4$. Besides the crossing at least one of the other two successors supplies $\lceil(A-1)/2\rceil$ further points. This forces $r=6,\ K=7$ and degrees $1,1,1,3$. Every pair of the three low-degree successors has a crossing.
	
	The four arms have total length $3+b'\le7$. If $b'=2$, the four gaps have total slack four above the sums of the two incident arm lengths. Each slack is even, so two gaps are tight. Each loses one slot and at most one point when replaced, forcing exterior degree at least two at two successors. If $b'\ge3$, the fourth successor cannot be in a tested pair giving a crossing, since the arm is longer than its cut and the resulting cycle would be longer. It thus has degree three. But the total slack is at most two, so one of the two gaps between direct points has length two. Its slot can be exchanged with $f$, forcing degree at least three there too.
	
	Thus the only contacts are the three direct points. We have $W=r-3$. Since $G-f$ is connected, there is a return from $f$ via an exterior point to $Z$. Some such return, ending at $z_l$ say, has length at least five. Otherwise all such returns have length three, and for one of them $f,w,g,z_l$ the short-return argument above implies $E_g\subseteq E_f$. All its cycle points also belong to $f$, violating simplicity.
	
	In rank six, the lengths of the long arm and the other two direct arms sum to at most seven, so $K=7$, and the arcs have lengths $6,6,2$, each with an equal replacement through $D$. No path internally avoiding $Z\cup D$, even a single edge, joins two different open arcs. Indeed, if its ends have distances $s,t$ from the common end of the arcs, we can keep the third arc and use the two replacements in turn. The resulting paths back have lengths $14+s-t$ and $14+t-s$. At least one closes to a longer cycle. Thus each arc uses only its own points and the three contacts on the cycle. The exterior sets used by different arcs are disjoint and avoid $D$. Each long arc has three distinct labels, needing at least seven points, at most five on the cycle. The short arc needs three exterior points by exchange with $f$. Hence $N\ge7+3+2+2+3=17$, a contradiction.
	
	For $r\ge7$ the three degrees sum to at most $A+3$. A pair of sum below $A$ has a crossing, which costs at least $d\ge4$. As above this forces $r=7$, a single crossing, and equality in the count for the pair of minimum sum. The crossing must be the third successor, since its degree would otherwise cost at least $\lceil(A-1)/2\rceil$ more. If the pair involves $u_l$, replace the direct arm $z_lf$ by the long return to lengthen the crossing cycle. Otherwise the crossing is at $u_l$, so $w_l$ sees another successor $u_i$. Go by the return through $f$ to $z_i$, backwards to $w_l$, across to $u_i$ and forwards to close, again exceeding $K$.
	
	Hence every pair sum is at least $A$, and each degree at most three. No crossing is possible, as even the tested pair and the crossing would need at least $A+4$ points. Moreover $w_i\notin u_j$ for $i\ne j$, since the same reversal using the direct arms would displace only $u_i$, leaving it with at least $r-3\ge4$ direct points. Each gap has at least two slots by exchange with $f$. After $z_l$ the gap has at least three slots and its second point too misses the other two successors. Otherwise the long return would gain three slots at the cost of at most two.
	
	Now every pair sum strictly exceeds $A$. For the pair excluding $u_l$, neither incidence occurs in the test on the first two points in the gap after $z_l$. For a pair including $u_l$, let $u_j$ be the third successor. Equality would force both tests at $w_j$ to be tight. As $w_j$ misses both tested labels, the preceding and following points must meet the last and first labels in the cut path, respectively. Close using those incidences and the long return at $z_l$, gaining at least three slots and losing only the two flanking $w_j$. Thus the sum of degrees is at least $3(A+1)/2>A+3$, since $A\ge4$.
	
	\paragraph{Two missed targets.} Let $F,G$ be the direct sets of $f,g$, so $X=F\cup G$. We have
	\[
	r-3\le W\le 1+x+\lfloor y/2\rfloor\le2+\lfloor(r+1)/2\rfloor .
	\]
	If $|X|\ge4$, then \eqref{js:fourW} forces $W=r-3$ and $r=6,7$. The targets share their exterior set and have distinct triples as traces. In either rank there are at most four direct points, since five successors require at least $5A/2>N-y-W$. With union size four, any two points can be assigned to the two distinct triples. Thus all four gaps contain at least two targets. This forces $r=7,\ y=8$, four two-slot gaps and four successor degrees equal to two. Replacing one gap through both targets leaves its first label with at least four direct points, impossible.
	
	Hence $|X|\le3$. Since the two targets together cover at least $r+1$ points, $W\ge r-2$. If $W\ge r-1$, the bounds force $r=6,7,\ W=r-1,\ x=1$ and all $K$ slots are targets. We have at least two direct points by simplicity. Take two and a third contact. Each of the first two can reach the other contacts through its incident missed target, since $D$ is connected. For $r=7$ we have $y=8$, and pair sums at least four with total at most six force the equality case above.
	
	For $r=6,\ W=5$, we can choose three contacts pairwise linked through \emph{both} targets. If $|X|=3$ there is no further contact by \eqref{js:fourW}, since any further contact can reach each of the three points in $X$ via its incident missed target in the connected set $D$. Each of the five support points of $D$ must then lie on both targets, giving only singleton traces. Thus $|X|=2$. If, say, $|G|=2$, some exterior point of $f$ is not on $g$, by simplicity or counting. It must meet a target slot $v$. Reach either point of $G$ from $v$ through $f,g$ in turn. For two singleton traces take any third contact $v$. Both targets see all five points, so a shortest link from either can start at either target and leaves another shared point for joining them. In both cases the two direct points can also be assigned to different targets.
	
	If $v$ is a point, each of the two detours to $v$ uses at least three labels, requiring $K\ge3+3+2=8$. Thus $v$ is a slot, $K=7$, and each open gap contains two targets. All three contacts, including $v$, are retained in both exchanges that follow.
	
	Denote the gap between the two points by $p,u,w,u',q$. No incidence from $u$ to an internal point of another gap is possible. Indeed for gaps $A,B$ from their common end, an incidence between interior vertices $s,t$ lets us follow the first gap to $s$, cross to $t$, finish the second, retain the third and close through both missed targets. Interchange the gaps to obtain a second cycle. Together they lose at most three targets when an end of the incidence is a target, but gain four. Thus $u$ sees at most three cycle points, so its degree is at least three. The other successors require at least $2r-y-2=3$ more exterior points, exceeding $17-7-5=5$.
	
	\paragraph{Three point contacts.}\phantomsection\label{js:gapbridge} It remains that $W=r-2$, so $6\le r\le9$. Each trace has size at least two and $|X|=3$ by simplicity. Every pair in $X$ can be joined through both targets using a common exterior point. No further contact is possible by \eqref{js:fourW}, since it could be linked through a target in $D$ to each point of $X$.
	
	The first and last targets of each gap have exterior degree at most $N-W-2r+2\le2+x\le3$ by the other two successors. For $r\ge8$ equality in $r-2\le2+\lfloor(r+1)/2\rfloor$ forces $x=1,\ y=K$. Every gap has at least three slots, since exchanging a shorter gap through both targets leaves the first displaced label with at least $r-4\ge4$ direct points. Neither of the first two points in a gap sees a successor of another contact. Otherwise go from the start of the gap through both targets to that contact, backwards to the point, across to the successor and forwards to close. Again at most two labels and one point are lost. Thus for each pair the test on the two points of the third gap counts neither incidence. The three successors therefore need $3(A+1)/2>A+3\ge N-y-W$ points.
	
	For $r=6,7$ we use the preceding exchange between gaps in the following general form, also needed below. Suppose the three points are all the contacts of $D$, and each pair admits a passage through $j\ge2$ missed targets in $D$. Let $g_A,g_B$ denote the numbers of targets in two gaps $A,B$, measured from their common end. Let $u,v$ be interior vertices, one in each gap, joined by a path internally outside $Z\cup D$, possibly a single incidence. Let $d_u,d_v$ count targets strictly before them and $b_u,b_v$ indicate whether they are targets. Follow the first gap to $u$, cross to $v$, finish the second gap, keep the third gap and close through $D$. At least $j$ targets must be lost. Reversing the roles of the gaps, we obtain the second of the following inequalities.
	\[
	g_A-d_u-b_u+d_v\ge j,\qquad g_B-d_v-b_v+d_u\ge j .
	\]
	Thus $b_u+b_v\le g_A+g_B-2j$. If all three gaps have exactly $j$ targets, the supports of the three gap families and of the missed targets are disjoint outside the three contacts. Each family uses at least $r+1$ points, giving $N\ge4r-5$.
	
	Apply this with $j=2$. We may assume at least seven targets on $Z$. Each label of a two-slot gap has exterior degree at least $r-4$, since replacing the gap loses only one old point and each displaced target retains at most three neighbors. If one slot is unmarked then $r=7,\ x=0,\ y=8$, with a two-slot gap, contradicting these bounds. Hence all slots are targets.
	
	Compare a two-slot gap and a three-slot gap. Starting at their common end, denote them by
	\[
	Q,a_1,u,a_2,S\qquad\text{and}\qquad Q,c_1,v,c_2,w,c_3,P .
	\]
	The inequalities permit only $a_1v,a_2w,c_2u$ between a label and an interior point across the gaps. Respectively, the cycle exchanges above displace $(a_2,c_1),(a_1,c_3),(c_3,a_1)$, losing just $u,u,w$. In each case the second displaced label misses the lost point by the same inequalities. It therefore has exterior degree at least $r-3$, impossible for $r=7$. For $r=6$ the third gap has two slots. Its first label and the two displaced labels have disjoint exterior sets avoiding $D$, since any two gap counts sum to at most five. They require at least $2+2+3=7>N-y-W$ points.
	
	For gaps of sizes $2,2,3$, counting the four families now yields $N\ge4r-5$ as before. For $2,3,3$ the two-slot gap needs at least $r+1-4=4$ exterior points disjoint from the other gaps, whose two successors require at least $2r-y-2=4$ more. But $N-y-W\le7$.
	
	Finally for $2,2,4$ both end labels of the long gap have exterior degree at most one, since the two short successors use at least six points. Denote the long gap by $Q,c_1,v,c_2,w,c_3,t,c_4,P$. The only possible incidences from the labels of the short gap to interior points of the long gap are $a_1v,a_1w,a_2w,a_2t$. They respectively displace $(a_2,c_1),(c_3,c_4),(c_1,c_2), (a_1,c_4)$, losing just one old point. A displaced long end would retain at least five neighbors. Thus both short gaps need four exterior points each, disjoint by the inequalities, again impossible.
	
	\subsection{Three or more missed targets}
	Suppose $z\ge3$, all in the smallest component $D$. For $r=6,7$ choose a connected set $D'\subseteq D$ containing a target, minimizing the number $h$ of exits and then its order. By inseparability, $h\ge3$. As before the exits link disjointly to $h$ contacts on $Z$.
	
	Every gap between these hits contains at least two targets. Indeed, a gap with only one has no internal contact of $D$. Replacing it through a target of $D'$ gains a target or leaves a missed target in a smaller component. If the two links and a passage in $D'$ contain at least two targets off $Z$, the gap must contain at least three. To see this, a gap with two targets and no intervening contact leads to the same contradiction, since $z\ge3$. From an intervening contact, go through $D$ to the first of the links, using a path to $D'$. It must reach a link before entering $D'$, since all exits are linked. We can now join this contact to at least one end of the gap through a target of $D'$. The resulting subgap needs two targets and the other at least one.
	
	Thus $2h\le K\le8$, and $D'$ contains only one target $f$, since two prescribed targets would imply $3h\le K$. At least $x$ exits are targets. Otherwise erasing $f$ and the target exits, at most $x$ targets, loses at least $r-h$ points plus one per target exit, contradicting minimality of $x$. By \eqref{js:smallW},
	\[
	W\le x+1+\lfloor K/2\rfloor<(r-h+x)+(r-3).
	\]
	Every other missed target must therefore meet one of the at least $r-h+x$ points of $f$ inside $D'$, hence be an exit. At least two links start at missed targets. For $h=3$ all gaps need three targets, and for $h=4$ even one such gap suffices for a contradiction.
	
	\paragraph{Longer passages in ranks at least eight.} Let $r\ge8,\ z\ge3$. If each pair of targets in $D$ shares at least $j+1$ exterior points for some $3\le j\le z$, we can decrease both upper bounds in \eqref{js:smallW} by $3(j-2)/2$. Indeed, by inseparability there are three disjoint paths from distinct targets in $D$ to distinct contacts on $Z$. For any two of these contacts choose two disjoint paths to them from distinct targets in $D$, minimizing total length. Their interiors contain no other target. Each path uses at most one neighbor of its initial target and at most one neighbor of any unused target. Otherwise we could shorten it by starting at the corresponding target and going directly to its last neighbor on the path. Insert $j-2$ unused targets between the two initial targets. Each successive pair has at least $j-1$ common exterior neighbors outside the two paths, so we can choose distinct connecting points greedily.
	
	Let $z_1,z_2,z_3$ be the contacts in cyclic order, with successors $u_1,u_2,u_3$, respectively. Each open gap contains at least $j$ targets. In the gap after $z_3$, all points strictly before the $j$th target miss both $u_1,u_2$. Otherwise cut from $z_3$ to such a point and from $z_i$ to $u_i$, join the contacts through $j$ targets and close with the chord, losing at most $j-1$ targets. This excludes at least $j-1$ support points. Test $u_1,u_2$ using the path through $j$ targets. There are no crossings, and omitting the excluded interval leaves at most three retained segments. Hence the degree sum on the cycle is at most $y-(j-1)+3$, so the exterior degrees sum to at least $A+j-2$. Summing over the three pairs proves the improvement.
	
	We show how to use this improvement successively for $j=3,4,5$, stopping if $z<j$. Let $S_f$ and $B_f$ denote the sets of direct and exterior neighbors of $f$, respectively. Initially $W\le r+1$, and $W\le8$ at rank eight by integrality in \eqref{js:smallW}. Hence
	\[
	|B_f\cap B_g|\ge 2r-W-|S_f|-|S_g|
	\ge8-|S_f|-|S_g|.
	\]
	This suffices for $j=3$ unless some two trace sizes sum to at least five. In that case take $|S_f|=3,\ |S_g|\ge2$. If a third target has a direct point, assign that point first and distinct points to $g,f$ in turn. Any two assigned points can be joined through all three targets, since successive pairs have at least two common exterior points. If all other traces are empty, then $W\ge r$, so \eqref{js:fourW} forces $S_g\subseteq S_f$. Use the three points of $S_f$. Each pair can be assigned to $f,g$, inserting a third target between them.
	
	Thus $W\le x+\lfloor(y-1)/2\rfloor\le r-1$, and every trace is nonempty. For $z\ge4$ all pairs now share at least $r-5\ge3$ exterior points. Either all share at least five, or again two trace sizes sum to at least five. In the latter case use the same three direct points and join any two through four targets. This proves the improvement for $j=4$. Now $K\ge12$, so $r\ge11$, and $W\le x-2+y/2\le r-2$. For $z=4$ we have $x\le3$, so $W\le1+(r+1)/2<r-3$. Otherwise $2d-W\ge r-4\ge7$ permits $j=5$, reducing the original upper bound on $W-d$ by $9/2$, a contradiction.
	
	Thus $z=3,\ x\le2$ and $r-3\le W\le2+\lfloor r/2\rfloor$. Equality $W=r-3$ forces distinct triples on the cycle, hence at least four direct points. Yet by \eqref{js:fourW}, $W\le5$, strictly below $r-3$ except possibly for $r=8$, when the parity term yields $W\le4$.
	
	This leaves $r=8,\ W=6$, forcing $x=2,\ y=K=9$. All nine slots are targets. The three traces have size at least two and union of size three, by simplicity and \eqref{js:fourW}. Assign three distinct points to them. Every pair of these points can be joined through all three targets, so each gap has three slots. A further contact would link through a missed target to each of the three points. Indeed, a shortest link to a missed target uses at most one of its at least four common exterior neighbors with any other missed target. This contradicts \eqref{js:fourW}. The three-gap count in \hyperref[js:gapbridge]{the argument for three point contacts}, with $j=3$, now yields $N\ge4r-5>24$, proving \eqref{js:base}.
	
	\subsection{Induction for inseparable target sets}
	
	Call two vertices a \emph{separating pair} if at least two components of their deletion contain labels. The budget of a branch is the maximum number of internal labels on a passage through it between the two vertices. Throughout this subsection, assume that every separating pair has a branch of budget at least $L+1$. Since passages through two different branches form a cycle and $K=2L+\eps$, this branch is unique. If the pair contains $s$ labels, then the budget $B$ of any other branch satisfies $B+s\le K-L-1\le L$.
	
	Every inseparable target set $T$ of size $m>K$ satisfies
	\begin{equation}\label{js:central}
		|N(T)|\ge 2+J(m-\eps).
	\end{equation}
	
	Let $N=|N(T)|$. We proceed by induction on $m$. In view of \eqref{js:base}, assume $m>K+L$. We remove targets from $T$ without changing the graph. Every subset of $T$ is still inseparable. Among all longest cycles, we call those containing the most targets \emph{preferred}.
	
	By the first observation in the proof of \eqref{js:base}, every longest cycle has at least three labels.
	
	Suppose some connected set outside a preferred cycle $Z$ contains a target and has only two exits. Choose such a set $D$ minimal under inclusion. Let $B$ be its budget and let $s$ count its label exits. Link its exits disjointly to $Z$ outside $D$. Neither arc between the ends can be shorter than the detour through $D$, so $2B+s\le K$. As $Z$ contains a label distinct from the two exits, these exits form a separating pair. Thus another branch has budget at least $L+1$, giving $B+s\le L$. Since $T$ is inseparable, all targets other than the exits lie in $D$. Thus $p\ge m-s$. For $r\ge6$, \eqref{js:terminal} yields
	\[
	N\ge R+2+J(p-B)\ge R+2+J(m-L)\ge 2+J(m-\eps).
	\]
	The last inequality follows from $J(m-L)=J(m)-R$. For $r=5$, we have $B+s\le2$, so the two-target property forces $B=2$ and $s=0$. Take a passage $aFbGc$ through two targets. A third target has a three-fan to this passage in $D\cup\{a,c\}$ by minimality. Its ends must be $a,b,c$, since otherwise two consecutive ends enclose no label and we could lengthen the passage. All three arms must be single edges. Since the third target has degree five and $G$ is 2-connected, we can leave it through a fourth neighbor and return to the passage. Stop at the first hit. If the return is at a label, close to an adjacent point of the passage by a direct arm. If it is at a point, use a direct arm to the next point in either available direction. In both cases we lengthen the passage, a contradiction.
	
	Consider a component of $G-V(Z)$ containing a missed target, where $Z$ is preferred. Among its connected subsets containing a target, choose $D$ with the fewest exits $h$, and subject to this, of least order. Suppose $3\le h\le L$. By Menger's theorem and the choice of $h$, there are $h$ disjoint links from the exits to $Z$ avoiding $D$. Number the exits in the cyclic order of the ends of the links on $Z$. Let $\lambda_i$ denote the length of the $i$th link and $c_i$ the budget between exits $i$ and $i+1$ through $D$, with indices modulo $h$. Let $c=\min_i c_i$. Comparing each gap with the corresponding detour and summing, we obtain
	\[
	hc+s+\sum_i\lambda_i
	\le \sum_i c_i+s+\sum_i\lambda_i\le K .
	\]
	If $p=1$, we can apply \eqref{js:pay} and induction unless $h=s=L$ and every exit is a target. For $p\ge2$ the two-target property gives $c\ge2$. Since
	\[
	\begin{aligned}
		hc+s&=2(h+c)-4+(h-2)(c-2)+s\\
		&=2(c+s)-2+(h-s)+(h-2)(c-1)\le 2L+1,
	\end{aligned}
	\]
	we have $h+c\le L+1$ and $s+c\le L$, with just two types of exceptions. Either $h=L,\ c=2,\ s\le1$, or $K=9$ and $(h,s,c)$ is $(3,0,3)$ or $(3,3,2)$. When both bounds hold and $p\le c$, we apply \eqref{js:pay}. If $p>c$, then \eqref{js:desc} preserves both bounds. Since the region becomes smaller at each step, we eventually reach $p\le c$. We remove at most $p+s\le L$ targets, leaving more than $K$ for induction.
	
	For $h=L,\ c=2,\ s\le1$, the case $p=2$ still follows from \eqref{js:pay}. Let $p\ge3$. There are consecutive point exits $A,B$ with budget two, since $\sum_i(c_i-2)+s\le1$. Take a passage $AfwgB$ through two targets. By minimality each other target $u$ has a three-fan to this passage in $D\cup\{A,B\}$. Since the passage has only two internal labels, the three arms must be edges to $A,w,B$. Applying the same argument to $AuwgB$ and $AfwuB$ shows that every target in $D$ sees $A,w,B$. Each component of $D-w$ contains at most one target. Indeed, if $P$ joins two targets in $D-w$ and has no internal target, choose a third target $z$. Then $APwzB$ is a longer $A,B$-passage. For $r\ge6$, unmark two targets in $D$ and all target exits. Their total number is $x\le2+s\le L$. Outside the exits and $w$, the two neighborhoods are disjoint and neither meets the support of the remaining targets. Since $r\ge L+3$, the support decreases by at least $2(r-L+s-1)\ge R-L+x$. We return to $r=5$ at the end of the proof.
	
	\paragraph{Three exits with equality in the gap count.} In the two exceptions with $K=9$, the three exits form a set $X$ on $Z$. Equality in the gap count forces all three links to have length zero. Each arc has length six, and each pair of exits admits a passage of length six through $D$. No path internally disjoint from $Z\cup D$ joins interiors of different arcs. Indeed, if its ends are at distances $a,b$ from the common end of those arcs, the third arc and a passage of length six through $D$ give two return paths of lengths $18+a-b$ and $18-a+b$. The proposed path and the longer return path would form a cycle of length greater than $18=2K$. Hence each component of $G-X$ meets the interior of at most one arc. For any component $E$ containing a target, each pair of exits has budget at most $c$ through $E$. When $E\ne D$, close a passage by the other two arcs, replacing an arc meeting $E$ by a passage of length six through $D$ if necessary.
	
	We first reduce to the case where each such $E$ is minimal. The choice of $D$ ensures this for $E=D$. For $E\ne D$, inseparability and the target in $D$ force all three exits. If $E$ is not minimal, take an inclusion-minimal proper connected subset $E'$ with a target and three exits. By inseparability and Menger's theorem, three disjoint links join its exits to $X$ with interiors in $E-E'$. A single target in $E'$ permits \eqref{js:pay} directly. Otherwise each exit pair admits a passage through at least two targets. There is at least one new exit, since $E$ is connected. For $c=2$ every new exit must be a point, so at most two exits are labels. For $c=3$, all members of $X$ are points. Each new exit costs at least one label on its link, counting the new exit itself if it is a label. Hence at most one exit is new, and any pair containing it has budget at most two through $E'$. In either case a pair has budget two and at most two exits are labels. Thus $h+c=5$ and $s+c\le4$ for the new region, so we can apply the preceding argument.
	
	If $s=3,\ c=2$ and some component contains at least three targets, descend in it. Since $h+c=5$, the first step gives $h'+c'\le5$ and $s'+c'\le4$ by \eqref{js:desc}, as needed for the general case. Otherwise each component contains at most two targets. Since the three exits are labels, targets in different components have disjoint supports. Thus $N\ge r(m-3)/2$.
	
	If $s=0,\ c=3$, we claim that any nonempty target subset $U$ in a component $E$ satisfies
	\[
	|N(U)|-3\ge (r-2)|U|/3 .
	\]
	For $|U|=1$ use $r-3\ge(r-2)/3$. For $2\le |U|\le3$, simplicity implies $|N(U)|\ge r+1$. For $|U|>3$, take $U$ as the target set. The region $E$ remains minimal, so we can descend once from $E$. Since $(j-1)c'+q\le3$, we have $c'=p'=1$, with either $h'=4,\ s'\le2$ or $h'=5,\ s'\le1$. Unmark the sole internal target and all target exits, a total of $x\le1+s'\le3$ targets. Since $r\ge8$, by \eqref{js:pay} the support decreases by at least $r-h'+s'\ge(r-2)x/3$. The remaining set is nonempty, so induction on $|U|$ proves the claim. The supports of different components can overlap only in $X$, giving $N\ge3+(r-2)m/3$. Both estimates suffice, since $m\ge14$ and
	\[
	\min\{r(m-3)/2,\ 3+(r-2)m/3\}
	\ge 2+R(m+2)/4\ge 2+J(m-1).
	\]
	
	A reduction on any preferred cycle suffices. Apart from the remaining case in rank five, we may therefore assume the following for every preferred cycle. Each branch containing a missed target has one of two properties. Either every target in it has an $(L+1)$-fan to the cycle, or it contains an exceptional set with $h=s=L,\ p=1$ and all exits targets. In the first case the branch has only one target. Indeed, the cycle has length at most $2K\le4L+2$, and each target has degree $r>L+1$. Thus Lemma~\ref{lm:fan-common} excludes two such targets in one branch.
	
	Suppose some preferred cycle $Z$ has an exceptional branch, and let $f$ be the target in its chosen set $D$. By the minimality of $h$, there is an $L$-fan from $f$ to $Z$. Its arms pass through distinct label exits, so their lengths $d_i$ are at least two. Let $z_i$ denote their ends in cyclic order. The gap from $z_i$ to $z_{i+1}$ has length $d_i+d_{i+1}+e_i$, where $e_i$ is nonnegative and even. As $2\sum_i d_i+\sum_i e_i\le2K$, there are two types. In the first, all arms have length two and $\sum_i e_i\le2$. In the second, one arm has length three, all others have length two and every $e_i=0$.
	
	For the first type all exits are on $Z$ and the branch is $D$. For the second type a unique exit $F$ lies off $Z$. Only $f,F$ can be targets in this branch. Otherwise there is a path from $F$ through a third target to $Z$, internally in a single component left in the branch after removing $D\cup\{F\}$. Indeed, contract $Z$ to a vertex and add an edge from it to $F$. That component together with the two ends is 2-connected, since it has no other exits and $G$ is 2-connected. This path has length at least three. Its end on $Z$ is within distance five of a distinct end of an arm of length two. Prepending the four-edge path from the latter end through $f$ to $F$ lengthens $Z$. Thus an exceptional branch has at most two missed targets and contributes at least $r$ exterior points, all neighbors of $f$.
	
	Let $q=m-K$. Since $q\ge L+1$ and $Z$ has at most $K$ targets, at least $L+1$ targets are missed. Take a fan from a missed target in any other branch to $Z$. Its ends cannot lie in two distinct open gaps of the fan from $f$. Indeed, suppose two such ends are at distances $t,t'$ from the starts of gaps $i,j$. Let $b$ be the length of the path between them through the other branch. Cut out the two initial segments and insert the path through $f$ and the path of length $b$. We repeat the exchange with the two final segments. Since neither exchange can lengthen $Z$,
	\[
	b\le t+t'-d_i-d_j,\qquad
	b\le e_i+e_j-(t+t'-d_i-d_j).
	\]
	This contradicts $b\ge2$ and $\sum_i e_i\le2$.
	
	Suppose all exceptional branches are of the first type. Let $b_0=2$ for $K=6$ and $b_0=3$ for $K\ge7$. Every missed target in another branch has at most $b_0$ neighbors on $Z$. Its direct edges form a fan, and the gaps of the first fan have label ends and length at most six, or four when $K=6$. Each branch containing a missed target contains just one. Count the successor points of the targets on $Z$ and the exterior neighbors of each missed target. One exceptional branch contributes $r$ points and each of the others contributes at least $r-b_0$. Since $r-b_0\ge1$,
	\[
	N\ge K+q(r-b_0)+b_0\ge 2+J(m-\eps).
	\]
	Indeed, at $q=L+1$ we have $K+(L+1)(r-b_0)+b_0\ge4r-2=2+J(3L+1)$. Within each block of $L$ consecutive values starting at $q=L+1,2L+1,\ldots$, the right-hand side increases by one at each step. From one block to the next it increases by $R\le L(r-b_0)$.
	
	Suppose now that the fan from $f$ is of the second type. All $e_i=0$, and just one end $y$ is a point. In another branch take an $(L+1)$-fan if available, and otherwise the exceptional $L$-fan. Suppose an end lies inside gap $i$ at distance $t$ from its start. This closed gap has length at most five, so it contains at most two ends of an exceptional fan or three ends of an $(L+1)$-fan, by the arm lengths. There is an end outside the closed gap, necessarily some $z_j$ by the preceding exchange. In the first exchange regard $z_j$ as the end of the preceding gap, and in the second as the start of the next gap. We obtain
	\[
	b\le\min\{d_j+t-d_i,d_j-t+d_i\}\le d_j\le3 .
	\]
	For an exceptional fan this contradicts $b\ge4$. For an $(L+1)$-fan we may choose a label $z_j$ outside the gap. Otherwise only $y$ lies outside, so $L=3$ and the closed gap has two label ends, length four and three fan ends. Both spacings would have to be two, impossible since an arm to a label has length at least two. Thus $b\ge3>d_j=2$.
	
	Hence all ends of the other fan belong to $\{z_1,\ldots,z_L\}$. It follows that every other branch containing a missed target is of the second type and has the same $L$ fan ends. There are no other contacts. Otherwise a path from the corresponding $F$ to an additional contact avoiding $D$ could be preceded by the four-edge path through $f$ from a label end at distance at most four from that contact. This lengthens $Z$, since $y$ is the only vertex more than four edges from every label end.
	
	Let $a_0$ be the number of branches containing missed targets. Since each contains at most two, $q\le2a_0$. Suppose first that $L\ge4$. If $a_0\ge4$, count also the successor points of the $L-1$ label exits on $Z$ to obtain
	\[
	N\ge a_0r+L-1\ge2+J(2L+2a_0)\ge2+J(m-\eps).
	\]
	At $a_0=4$ the middle bound $2+J(2L+2a_0)$ is at most $4r+1$, and each further branch increases it by at most $R-L+2$. If $a_0=3$, then $L=4$ or $5$ and at least $K-1$ targets lie on $Z$. A target there which is not a contact has all $r$ neighbors outside the three branches, so $N\ge4r\ge2+J(2L+6)$.
	
	For $L=3$, a branch of the second type forces $K=7$. If $a_0\ge3$ and at least three targets lie on $Z$, a target which is not a contact again gives $N\ge(a_0+1)r\ge2+J(6+2a_0)$. If at most two targets lie on $Z$, then $4\le q\le2a_0-5$, and $N\ge a_0r\ge2+J(2a_0+1)$. The two inequalities hold at $a_0=3,5$, respectively. Increasing $a_0$ by one increases either right-hand side by at most $R-L+2\le r$. Finally if $a_0=2$, then $q=4$ and all seven labels on $Z$ are targets. The three contacts split $Z$ into arcs of lengths $4,5,5$. No path avoiding both exceptional branches and internally disjoint from $Z$ joins interiors of different arcs, since the two cuts above with $e_i=0$ would force its length to be at most zero. Choose one internal target on each arc. Their neighborhoods avoid both branches and can intersect only in $y$. Thus $N\ge2r+3(r-1)>4r-2$.
	
	We may now assume that for every preferred cycle, each missed target has an $(L+1)$-fan to the cycle. Among preferred cycles $Z$ and missed targets $f$, maximize $t=|N(f)\cap V(Z)|$. Let
	\[
	\ell=|Z|/2,\qquad c=|T\cap V(Z)|,\qquad d=r-t,\qquad q=m-K .
	\]
	By Section~\ref{js:lem:vj-longest}, $d\ge3$. By Lemma~\ref{lm:fan-common}, the missed targets lie in distinct exterior branches. Together with the successor points of the targets on $Z$, they account for at least $c+d(m-c)$ support points. Let $Z=y_0u_0y_1u_1\cdots y_{\ell-1}u_{\ell-1}y_0$, where the $y_i$ are points and indices are taken modulo $\ell$. Call the neighbors of $f$ on $Z$ \emph{direct points}. If $y_i,y_{i+1}$ are both direct, then $u_i$ is a target, since we can replace it by $f$. The resulting cycle is preferred and has the same point set, so $u_i$ has at least $d$ exterior neighbors. They avoid the neighborhoods of all other missed targets by applying Section~\ref{s2.6} to the new cycle.
	
	For each direct point $y_i$, its successor $u_i$ has no neighbor in the exterior branch of $f$, since otherwise we could lengthen $Z$ by replacing the edge $y_i u_i$. No two such successors touch the same exterior branch. Otherwise cut the two corresponding edges, join the direct points through $f$ and the successors through that branch. At most $2(\ell-t)$ labels on $Z$ are next to a point that is not direct. Thus at least $P=\max\{0,2t-K\}$ labels are flanked by direct points. Each contributes another $d$ points. Hence
	\[
	N\ge c+d(m-c+P)
	=K+d(q+P)+(d-1)(K-c).
	\]
	Since $d\ge3$ and $r=d+t\le d+2L+1$, we have $dL\ge R$. It suffices to compare our bound with $4r-2$ at $q=L+1$. Indeed, within each block the required bound increases by one at each step and over $L$ steps it increases by $R$. Let
	\[
	\Delta=K+2-4t+d(L-3+P)
	=K+d(L+1+P)-(4r-2).
	\]
	
	If $t<L$, then $d\ge3$ implies $\Delta\ge L-3+\eps\ge0$. Suppose $t=L$. Choose an $(L+1)$-fan containing every direct edge. We can shorten any arm ending at a direct point to that edge, then add the missing direct edges and discard surplus arms. If two direct points are consecutive in the cyclic order of points, we gain another $d$ points. Otherwise the $L-1$ gaps with two direct ends have length at least four, and the other two have length at least three. Thus $\eps=1$ and all these lengths are tight. Replace a gap of length three by the path through $f$. The new cycle is as long as $Z$. Since it contains $f$, the displaced label must be a target. Thus we lose one point and one target, and the new cycle is preferred. The displaced target has at least $d$ neighbors outside the new cycle, at most one of them on the old cycle. The others avoid the neighborhoods of the other missed targets by the two-fan argument. They also avoid the original branch of $f$, since the displaced target is consecutive with a direct point. Thus we gain at least $d-1$ points. For $r\ge8$ we have $d\ge3$ if $L\ge4$, and $d\ge5$ if $L=3$. In either case $\Delta+d-\eps\ge0$.
	
	Suppose $t>L$, so $P=2t-K$ and $\Delta\ge L-7$. If two target successors of direct points have exterior degree zero, we apply \eqref{eq:A1} to all $\ell$ cycle points. There are at least
	\[
	2r-\ell-2\ge P+2d-2
	\]
	crossing labels. Here both segments start with the immediate successor of a direct point, so no point is skipped. Each crossing exchanges just one label for $f$, so that label is a target and the resulting cycle is preferred. The crossing exchanges of Section~\ref{s2.2} give pairwise disjoint exterior neighborhoods for these targets, all avoiding $N(f)$. Applying Section~\ref{s2.6} to each new cycle shows that they also avoid the neighborhoods of all other missed targets. Thus we may replace $Pd$ by $(P+2d-2)d$ in our count. This suffices since $\Delta+2d(d-1)\ge L-7+12>0$.
	
	We may therefore assume that at most one target successor of a direct point has exterior degree zero, and none if $r>K$. Beyond the $P$ labels already counted, each target successor $u_i$ of positive exterior degree supplies one more point. Indeed, suppose an exterior neighbor $w$ of $u_i$ belongs to the neighborhood of a missed target $g$. Then $g\ne f$ and $g$ cannot see $y_{j+1}$ for any direct point $y_j$. Otherwise cut $y_i u_i$ and $y_j u_j y_{j+1}$ and insert $y_i f y_j$ and $u_i w g y_{j+1}$, lengthening $Z$. If $y_{j+1}$ equals $y_i$ or $y_{i+1}$, simply replace one edge. Hence $g$ has at least $r-(K-t)=d+P$ exterior neighbors. Since $P\ge1$, we may count an extra point in this branch. No other successor meets it.
	
	Let $\delta=\ind_{\{r\le K\}}$. There are at least $t-(K-c)-P-\delta$ such extra contributions, so at $q=L+1$ we have
	\[
	\begin{aligned}
		N-(4r-2)
		&\ge \Delta+(d-2)(K-c)+t-P-\delta\\
		&\ge 2K+2-5t+d(L-3+2t-K)-\delta\\
		&\ge 2L-6-\eps+(t-L-1)-\delta .
	\end{aligned}
	\]
	This is nonnegative for $L\ge4$. For $L=3,\ r\ge8$, we have $\delta=0$. The only remaining case is $K=7,\ t=4$. Here $d\ge4$, so the penultimate line exceeds the last by at least one.
	
	\paragraph{Large fans in ranks six and seven.}\label{js:small67fan} The deletion for $h=L,\ c=2$ applies since $r\ge L+3$, and the comparisons for exceptional branches are unchanged. For large fans the preceding bounds suffice when $t<L$ or $L\ge4$. Thus $L=3,\ K\in\{6,7\}$, and we compare with $4r-2$ at $q=4$.
	
	We first sharpen the extra contribution of a successor. Suppose $y_i$ is direct but $y_{i-1}$ is not. If an exterior neighbor $w$ of the target $u_i$ belongs to a missed target $g$, then besides the $t$ excluded points $y_{j+1}$ with $y_j$ direct, $g$ must also miss $y_i$. Otherwise replace the edge $y_i u_i$ by $y_i g w u_i$. Thus $g$ has at least $r-(K-t-1)$ exterior neighbors, an excess of $2t-K+1$ over $d$. The extra contribution of $u_i$ is at least the smaller of its exterior degree and $2t-K+1$. Distinct successors touch disjoint collections of exterior branches, so there is no double counting.
	
	For $t=3$ we have $\Delta=-4+\eps$. In rank seven, $d=4$ and $\Delta+d-\eps=0$. In rank six, $d=3$. If $c<K$, the term $(d-1)(K-c)$ covers the remaining deficit after the gain $d-\eps$. Assume $c=K$, so every label on $Z$ is a target. When $K=7$, one consecutive pair of direct points suffices. If there is no such pair, the four fan gaps have lengths $4,4,3,3$. Let $y_0u_0y_1u_1y_2u_2y_3$ be the union of the two adjacent gaps of length three. Then $y_0,y_3$ are direct and the fourth arm is $fwu_1$. Exchanging these gaps separately gives each of $u_0,u_2$ at least $d-1=2$ neighbors outside the old cycle avoiding the neighborhoods of the missed targets. They have no common exterior neighbor $v$, since otherwise replacing $y_0u_0$ and $u_1y_2u_2$ by $y_0fw u_1$ and $u_0v u_2$ would lengthen the cycle. Thus the two exchanges account for at least four additional points. When $K=6$ there must be a consecutive pair of direct points, and two pairs suffice. With just one pair, the third direct point is isolated in the point order. At least one of its incident cycle labels has positive exterior degree, as otherwise they have identical neighborhoods. Orient $Z$ to make that label its successor. The sharpened count gains one point in addition to the $d$ already gained, as required.
	
	If $t>3$, then $d=r-t\ge3$ forces $r=7,\ t=4,\ d=3$. When $K=6$ the earlier bound applies with $\delta=0$. Let $K=7$, so $P=1,\ \Delta=-4$. Each consecutive pair of direct points supplies three points, the first pair already counted in $Pd$. If there are at least two pairs and $c<7$, the term $(d-1)(7-c)$ adds at least two, which suffices. If $c=7$ and there are exactly two pairs, at least one of the other two successors has positive exterior degree by simplicity and $r=K$, giving the last point. Three pairs suffice by themselves.
	
	With only one pair we have $\ell=7$, and the successive gaps between direct points have lengths $2,4,4,4$. At most one of the seven cycle labels has exterior degree zero. Reversing the orientation selects three different first labels in the gaps of length four. Since at most one label has exterior degree zero, we may choose the orientation so that all three first labels have positive exterior degree. If $c<7$, at least $3-(7-c)$ of them are targets, which together with $2(7-c)$ covers the deficit of four. If $c=7$, two of these labels follow isolated direct points. If both have exterior degree one, their crossing count gives at least $2r-\ell-2-2=3$ crossing targets, adding $3d=9$ points to $c+d(m-c)$. Otherwise one of the two has exterior degree at least two. The sharpened count gives two points there and at least one at each of the other two successors.
	
	\paragraph{Rank five.} For $r=5,\ K=6$ we have $t\le2<L$, and exceptional branches can only be of the first type, with $6+4(5-2)+2\ge4r-2$. It remains to treat $h=L=3,\ c=2,\ p\ge3$. Then $s=0$ and all three exit pairs have budget two. Recall that all targets in $D$ see $A,w,B$, and each component of $D-w$ contains at most one target. If a component with a target missed an exit, it would have at most three exits, including $w$, contrary to minimality. If a target $f$ can reach an exit $x$ through its component using another internal label, choose another target $g$ and a different exit $y$. Append $fwg$ to the reversed path and continue through the component of $g$ to $y$, exceeding the budget of two. Similarly a path from $f$ to $w$ through its component cannot use another internal label, since we could prepend $Af$ and append $wgB$. But $f$ has a neighbor outside the three exits and $w$. Starting at this neighbor in $G-f$, go to the first exit or $w$. This necessarily uses another internal label, the final contradiction.
	
	\subsection{Splitting at separating pairs and rounding}
	
	When we remove a connected set $D$ with two exits, we keep both exits and add a virtual edge joining them. Parallel edges remain distinct. We call the removed part, together with all earlier attachments on edges removed at this step, the \emph{attachment} of the new edge. We unmark all targets in $D$ and at its exits. Thus every remaining target keeps all its original incidences. Every surviving label that was once a target and is now unmarked is an end of a virtual edge. Joining the exits on each side preserves 2-connectivity, since a path through the opposite side can be shortened to the new edge. The final graph may consist of two vertices joined by parallel edges. At every stage we can expand all virtual edges at once. Their expansions have pairwise disjoint interiors outside the current graph.
	
	We count labels after expanding the virtual edges and take the maximum over all choices of expansions. We use two procedures.
	
	\begin{enumerate}
		\item \emph{Fixed terminals.} For a branch of budget $b\le L$ at a separating pair in the original graph, join the terminals by a distinguished edge and mark all internal labels. While a target remains, take an inclusion-minimal connected set containing a target, disjoint from the terminals and having two exits, and remove it as above. As long as a target remains, the component containing it after deletion of the terminals is a candidate. Exclude the original terminals from the label count.
		
		\item \emph{Retaining a center.} Suppose every separating pair has a branch of budget at least $L+1$. Start with all labels marked in the original graph. While a pair separates surviving targets, remove an inclusion-minimal connected set with two exits containing a target, subject to two conditions. At least one target must lie outside the set and its exits. Each passage through the set must use at most $K-L-1=L-1+\eps$ labels, including label exits. Such a set exists. Indeed, distinct components off the pair remain separated in the original graph, since a path avoiding the pair would project to one in the current graph. At most one of the components containing targets can belong to the branch of budget at least $L+1$. For any other one the bound follows by closing its passage through that branch. At the end, the remaining graph, called the \emph{center}, has a nonempty inseparable target set. It is also inseparable in the original graph. Indeed, any two surviving targets are nonadjacent. By Menger's theorem, they are joined by three internally disjoint paths in the center. These paths expand simultaneously and remain internally disjoint.
	\end{enumerate}
	
	Both procedures select minimal regions. Indeed, suppose a smaller region has two exits. By Menger's theorem we can link its exits disjointly to the old exits outside the smaller region, allowing trivial links. Any passage through the smaller region would therefore extend to a passage through the old one. In the first procedure the same argument extends each passage to the original terminals, avoiding the distinguished edge. In the second, a target outside the old region and its exits still survives.
	
	Let $W_i$ be the number of points removed at step $i$, where $W_i=v_iR+\rho_i$ and $0\le\rho_i<R$. Let $p$ be the number of internal targets, $s$ the number of label exits and $s_T$ the number of target exits. Thus $x_i=p+s_T$ targets are unmarked. Let $B$ be the maximum number of internal labels on a passage, and $h_i$ the maximum count including label exits except for the original terminals in the first procedure. Then $B+s_T\le h_i$. For a nonempty sequence let $h=\max_i h_i$. Thus $h\le b$ in the first procedure and $h\le L$ in the second.
	
	We need one further consequence of minimality. Every edge meeting the interior lies on a passage through an internal target. To see this, take a cycle containing the prescribed edge and the added edge between the exits. Removing the added edge leaves a passage through the prescribed edge. Suppose no such passage contains an internal target. Choose the passage so that a component of $D$ off it containing a target has least possible order. By minimality this component has at least three contacts on the passage. Some gap between consecutive contacts avoids the prescribed edge. Rerouting through the component across that gap either adds a target or leaves a smaller component containing one, a contradiction. In particular, if we absorb an earlier virtual edge, we can expand it to retain its full count and include a new internal target on the same passage. This target is distinct from every label counted in the earlier attachment, since its interior was removed and its ends were unmarked.
	
	\paragraph{The terminal estimate for $r=5$.}\label{js:small5path} Here $K=6$ and $L=3$. Suppose $p>B$. Since any two prescribed internal targets lie on a common passage, $B\ge2$. We claim that
	\begin{equation}\label{js:j5terminal}
		\begin{aligned}
			B=2:\quad &s\ge1,\qquad W_i\ge4+s+4\ce{(p-2)/3},\\
			B=3:\quad &W_i\ge4\ce{p/3}+s,
			\quad\text{except that for $p=4,\ s\ge1$ we require only $W_i\ge7+s$.}
		\end{aligned}
	\end{equation}
	
	Let $T$ consist of the internal targets and let $N=|N(T)|$. At most $2-s$ of their neighbors are exits, so $W_i\ge N-2+s$. Restore all earlier attachments on edges touching $D$. In the resulting side every internal label has its five original neighbors and each label exit has a neighbor outside the side. Every passage projects to a passage before restoration. Among the longest passages choose $P$ containing the most targets. Let $t$ be their number and $q=p-t$. Each missed target has a three-fan to the projected path by minimality, since a smaller cut would isolate a proper subregion. No arm uses a virtual edge of the projected path. Thus the arms expand to a three-fan to $P$.
	
	If $B=3,\ s=2$, both exits are original terminals of the first procedure, as counting either would exceed three. Since $K=6$ and $B+s=5$, any other branch containing a label has budget one. We claim that each of the five neighbors of any such label is adjacent to at least one terminal. Take a terminal path through this label and let $u,v$ be its neighbors on the path. If another neighbor is adjacent to neither terminal, delete the label and follow a path from that neighbor to its first hit on the terminal path. Whether the hit is a terminal, $u$ or $v$, this route yields a passage through the original label and a second internal label, a contradiction. The two terminals therefore use at least five incidences in the other branch and two on $P$. Together they have at most $10-5-2=3$ incidences left.
	
	We show that no component off $P$ contains two missed targets $f,g$. Otherwise mark the hits of their three-fans on $P$. The distance between two contacts on $P$ is at least the length of any path between them through this component. In particular it is at least two. At distance two the contacts have the same unique neighbor in the component. At distance three each neighbor of one contact in the component is adjacent to every such neighbor of the other, and all these edges are bridges, since a longer connection is impossible. They thus form a star.
	
	Since $P$ has length $2B+s\le8$, the two fans have at most five distinct hits. Five hits would force four gaps of length two, hence one common neighbor through which both fans would have to pass. For four hits we consider the possible gap lengths up to reversal.
	\begin{itemize}
		\item Two successive gaps of length two force three hits to have the same unique neighbor. Both fans use at least two of these hits, so both centers would equal this neighbor.
		\item For $(2,3,2)$ one close pair consists of labels and the other of points. A fan uses at most one of the two labels and so both fans must use both points, impossible. For $(2,4,2)$ both pairs consist of labels.
		\item For $(2,3,3)$ the first two hits are labels. Each fan uses one of them and the last two hits, a point and a label. The last gap forces the point to see $f,g$ directly and the label to have a unique neighbor $w$ in the component, with $fw,wg$ bridges. The common neighbor of the first pair must also see $f,g$, by the middle gap. It is therefore $w$, which would lie on two arms of each fan.
		\item For $(3,2,3)$ the middle points have a unique common neighbor. At least one center differs from it. Its fan uses one middle point by a nondirect arm and both end labels, contrary to the adjacent gap of length three.
	\end{itemize}
	
	Suppose there are three hits. Both fans use all three. A gap of length two would force the centers to coincide, so both gaps have length at least three. Suppose one gap has length three, with point $x$ and label $Q$. As above $x$ sees $f,g$ and $Q$ has a unique neighbor $w$ in the component, with $fw,wg$ bridges. If both gaps have length three, the middle hit must be $Q$, since two label hits would both need $w$. Otherwise let $z$ be the remaining hit. If it is a point, its distance from $x$ is four. Prefixing the arm from $f$ to $z$ by $x,g,w,f$ forces that arm to be direct, and similarly for $g$.
	
	There are no further contacts. By parity and the length bound, at most one incidence of $P$ lies beyond the outermost hit at either end. Splitting a gap of four into two gaps of two would force a point hit to have only one neighbor in the component, or two label hits to use $w$. A gap of five could only split as three and two from $x$, again forcing two labels to use $w$. From any neighbor of $f$ other than $w$ and the point hits, return to $P$ avoiding $f$. The bridges prevent reaching $w$ or $g$. The return cannot end at $Q$, nor at a point hit, since prefixing it by $Q,w,f$ or $x,g,w,f$ would exceed the corresponding gap. Thus $z$ must exist and be a label. The same prefixes bound each return to $z$ by two incidences from $f$. Consequently all three neighbors of each of $f,g$ other than $x,w$ see $z$. Since $fw,wg$ are bridges, the six points are distinct. This contradicts $d_G(z)=5$.
	
	The only remaining case has gaps of lengths $4,4$. Then $B=3,s=2$. All three hits are labels, and the two outer hits are the terminals. Since each arm has length at least two, equality in both gap bounds forces all arms to have length two. Take a shortest $f,g$-path in the component. It uses at most one arm point of each fan. Unused arms of opposite fans going to consecutive hits must have the same internal point, or they would give a detour of length at least six. Neither middle arm point can be unused. Indeed, if one were unused, the opposite fan could have only one unused outer arm and thus would also have its middle arm unused. The first middle arm and that opposite outer arm now share a point. Using it as a shortest $f,g$-path leaves both outer arms of the first fan and the middle arm of the other unused, impossible. Thus every shortest path uses both middle arm points. In particular no outer arm point is shared between fans, since it would itself give a shortest path. The terminal labels need at least four exterior incidences, exceeding the three available. This proves the separation assertion.
	
	First let $B=2$. Each of the two gaps of a three-fan contains an internal label, so neither internal label can be a hit. Let $a,b,c$ be the points of $P$ and $F,G$ its internal labels, in order. The middle hit is $b$ and the other two are $a,c$ or the terminal labels beyond them. Each gap admits an equal-length exchange through the missed target, so $t=2$. A missed target cannot see all three points. Otherwise take a return through another neighbor. At a label hit we could lengthen an incidence and at a point hit we could lengthen an adjacent step. Thus $s\ge1$, and each missed target has at least three exterior points. The middle arm is direct, so neither $F$ nor $G$ meets a component with a missed target, by lengthening the incidence at $b$. Nor can $F,G$ share an exterior point $u$. Reach $b$ from the left via the first fan hit and its center, then follow $b,F,u,G,c$ and finish at the right terminal. This lengthens $P$. Hence
	\[
	N\ge3+4+3q\ge6+4\ce{q/3}.
	\]
	
	For $B=3$ number the positions of
	\[
	a,F,b,G,c,H,d
	\]
	from $0$ to $6$, with possible label ends $X,Y$ at $-1,7$. No missed target sees all four points, by the same return argument. If a missed target $f$ sees three points for some optimal choice of $P$, use that choice. Up to reversal the points are $a,b,d$ or $a,b,c$.
	
	In the first case a return from $f$ through an exterior point to any vertex other than $d$ allows an extension from a nearby direct point. Thus every such return ends at $d$. Its length is at most three by comparison with the segment from $b$ to $d$, so it has the form $f,u,Z,d$. Every neighbor of $Z$ except $d$ must see $f$. Otherwise choose a neighbor $v\ne d$ of $Z$ not adjacent to $f$. In $G-Z$, take a path from $v$ to its first hit on $\{f,u,d\}$. A hit at $f$ or $u$ gives a longer path from $d$ to $f$ starting with $d,Z,v$, and a hit at $d$ gives one starting with $f,u,Z,v$. The path stays off $P$ until $d$ since this is the only contact available after deleting $f$. Thus $Z$ has degree at most $1+|N(f)\setminus V(P)|\le4$, impossible. The argument also works when the only direct points are $a,b$ and the component off $f$ can return only at $d$.
	
	Now suppose the direct points are $a,b,c$. By the same extension argument the only possible return ends at $Y$. Comparing with the segment from $c$ to $Y$, the return must have the form $f,u,Y$. The gaps from $a$ to $b$, $b$ to $c$ and $c$ to $Y$ admit equal-length exchanges through $f$. Hence $t=3$. None of the three internal labels meets the component of $f$, and their exterior neighborhoods are disjoint. Indeed, a common exterior point $w$ for $F,G$, $F,H$ or $G,H$, respectively, gives a longer passage by the following routes, prepending $X$ if present.
	\[
	\begin{gathered}
		a,F,w,G,b,f,c,H,d,Y,\qquad a,f,c,G,b,F,w,H,d,Y,\\
		a,F,b,f,c,G,w,H,d,Y .
	\end{gathered}
	\]
	In each of these routes a connection through a different exterior component can replace the two incidences at $w$. Thus a component containing another missed target meets at most one of $F,G,H$. If it meets one, its missed target avoids both adjacent path points of that label by the insertion test, and so has at least three exterior points. Count two points per missed target, then at least one further point for each internal label, using the third point of a missed target if necessary. Thus $N\ge4+2q+3=2p+1$, sufficient since $s\ge1$.
	
	We may now assume that for each optimal passage every missed target has at most two direct points. Hence $N\ge3q$, with at least $t+1$ further points if $t\ge1$. For $p\ge5$ this gives $N\ge3p-5\ge2+4\ce{p/3}$. For $p=4,t\le2$ it gives $N\ge9$. For $p=4,t=3$, choose $P$ so that the component containing the sole missed target has least order. Each gap between its consecutive contacts must contain an internal target. Otherwise it is a two-edge segment between labels, and an equal-length exchange leaves a smaller missed component. For the first three contacts, the slots strictly following the first two avoid the component and have disjoint exterior neighborhoods by the two cuts of Section~\ref{s2.2}. Thus $N\ge4+3+2=9$.
	
	It remains to obtain $N\ge10$ for $p=4,s=0$. For a missed target the three arm lengths in order satisfy $d_1+2d_2+d_3\le6$. Both ends of $P$ are points, and at most two fan arms are direct. Two nondirect arms would require equality, with both ending at the path ends in length two, impossible by parity. Thus the third arm has length two or three. Length three forces hits $0,2,6$ up to reversal. No fourth contact is possible, since four contacts would have successive gaps two and a common unique neighbor in the component, precluding the fan with an indirect arm. This is the excluded return to $d$ with direct points $a,b$. For length two the possible triples are $0,2,5$, $1,4,6$ and $0,3,6$, again with no further contact. Both gaps allow equal-length exchanges, so each has an internal target. If $t=2$, the two targets on $P$ lie strictly inside the two gaps for each fan. Hence neither meets a component containing a missed target. We count at least three support points on $P$, six at the two missed targets off $P$, and one further exterior point at a target on $P$. Thus $N\ge3+6+1=10$. If $t=3$ and $N=9$, equality in the preceding count forces both successors to see all four path points. For $0,2,5$, take the common exterior point $u$ of $f,H$ and use $a,f,u,H,c,G,b,F,d$. For $0,3,6$, take the corresponding point of $f,G$ and use $a,F,b,H,c,G,u,f,d$. Both paths are longer. Reversal covers $1,4,6$, proving \eqref{js:j5terminal}.
	
	If $p\le B$, simplicity gives $W_i\ge R-1+s+\mathbf1_{\{p\ge2\}}$. If $p>B$ and $r\ge6$, then $W_i\ge R+s+J(p-B)$ by \eqref{js:terminal}. Since $J(p-B)\ge R\ce{(p-B)/L}$, we have $p-B\le L(v_i-1)$. For $r=5$ use \eqref{js:j5terminal}. At $B=2$ it gives $p-2\le3(v_i-1)$. At $B=3$ we have $h_i=3,\ x_i=p\le3v_i$, since even the exception at $p=4$ gives $v_i\ge2$. Thus
	\begin{equation}\label{js:round}
		\begin{aligned}
			v_i=0&\ \Longrightarrow\ W_i=R-1,\quad x_i=1,\quad s=0,\\
			v_i\ge1&\ \Longrightarrow\ x_i\le L(v_i-1)+h_i .
		\end{aligned}
	\end{equation}
	
	Let $V=\sum_i v_i$ and $z=|\{i:v_i=0\}|$. For any nonempty sequence, $V\ge1$ and
	\begin{equation}\label{js:sum}
		\sum_i x_i\le L(V-1)+h+\max(0,z-1).
	\end{equation}
	If $z=0$, sum \eqref{js:round}, using $h_i\le L$ for all but one term and $h_i\le h$ for that term. Suppose $z>0$. At the first step with $v_i=0$, some earlier virtual edge must meet the interior. Otherwise its only internal label is the single target, since every surviving unmarked nonterminal label is an end of a virtual edge. No removed label could meet an interior point without leaving a virtual edge there. Thus both exits being points, the $R-1$ internal points would have degree one in the original graph. Consequently the first step has positive quotient. As proved above, a passage at this step can use an absorbed virtual edge together with a new internal target. Hence the earlier count of this edge was at most $h-1$. Its quotient was positive, so in the sum over positive quotients one term uses $h-1$ in place of $h$. Adding the $z$ terms with $x_i=1$ proves \eqref{js:sum}.
	
	\paragraph{A pair with all budgets at most $L$.} Apply the fixed-terminal procedure to each branch containing a label at this pair. In a branch with $W$ internal points, $M$ internal labels and budget $b$, let $v=\fl{W/R}$. Then
	\[
	v\ge1,\qquad M\le L(v-1)+b,
	\]
	since $v\ge V+\fl{z(R-1)/R}$ and $L\fl{z(R-1)/R}\ge\max(0,z-1)$. Let $s$ count the original label terminals, and $b_j,v_j$ be the budgets and quotients of the branches. Any two satisfy $b_i+b_j+s\le K$. If $\sum_j v_j\le Q$, combine the two largest budgets and use $b_j\le L$ for the others to obtain $|E(H)|\le LQ+\eps$.
	
	Suppose $\sum_jv_j>Q$. The branches use at most $n-2+s=RQ+j+s$ internal points. Since $j<R$ and $s\le2<R$, we have $\sum_jv_j=Q+1$, and the remainders sum to at most $j+s-R<s$. We show that each branch contributes at most $Lv-(L-1)$ labels, with a further saving of one when $s=2$ and the remainder is zero. Fix one branch and let $W=vR+\rho$, where $\rho<s$. If $v>V$, then $z(R-1)\le(v-V)R+1$, whence $z\le2(v-V)-1$. Since $L\ge3$ and $h\le L$, \eqref{js:sum} implies $M\le LV+2(v-V)-2\le Lv-L$.
	
	If $v=V$, then $z=0$. At the last step let the remainder be $\rho_i$ and the number of label exits be $s'$. The $2-s'$ point exits are among the $2-s$ original point terminals and at most $\rho-\rho_i$ remaining internal points. Thus $2-s'\le 2-s+\rho-\rho_i$, so $s'\ge1+\rho_i$. For $p>B,\ r\ge6$,
	\[
	v_iR+\rho_i\ge R+s'+J(p-B)
	\quad\Longrightarrow\quad p-B\le L(v_i-2),
	\]
	so $x_i\le p-B+h_i\le L(v_i-1)$. The same follows from \eqref{js:j5terminal} for $r=5$, except at $B=3,p=4$. There $x_i=4\le3v_i-2$, and if $s=2,\rho=0$ then $s'=2,\rho_i=0$, so $W_i\ge9$ gives $v_i\ge3$. For $p\le B,\ v_i\ge2$ we have $x_i\le L$. Finally, if $v_i=1$, the graph just before this step has at most $R+\rho+2-s\le r$ points, giving $x_i=1$ by simplicity. This last possibility is excluded when $s=2$ and $\rho=0$, since then there are fewer than $r$ points. This proves the stated savings.
	
	If $s=1$, two branches save at least $2(L-1)\ge L+1$. If $s=2$, one has zero remainder, so two branches save at least $2L-1\ge L+2$. These savings cover the extra quotient and the $s$ terminal labels.
	
	\paragraph{A branch of budget at least $L+1$ at every pair.} Use the second procedure. Let $m_c,N_c$ be the numbers of targets and points in the center, respectively. Let $N_c=2+Rv_c+\rho_c$, with $0\le\rho_c<R$. Then
	\[
	Q\ge v_c+V+\fl{z(R-1)/R}.
	\]
	If no removal occurs, either $m_c\le K$ or \eqref{js:central} gives $m_c\le LQ+\eps$. Hence assume that at least one removal occurs. If $v_c\ge2$, we have $m_c\le Lv_c+\eps$, directly for $m_c\le K$ and by \eqref{js:central} otherwise. Adding \eqref{js:sum} proves the desired bound. If $v_c=0$, simplicity gives $m_c=1$ and \eqref{js:sum} suffices since $h\le L-1+\eps$.
	
	Suppose now $v_c=1$ and at least one removal occurred. Then $N_c\le2r-1$ and $m_c\le K$ by \eqref{js:central}. An attachment realizing $h$ survives in the center, as its absorption would give a larger count. Also $h_1\ge2$. Otherwise the first region would have two point exits and, by the two-target property, just one label. Its internal points would have degree one.
	
	\paragraph{The boundary case $h=2,\ K=r+1$.} No attachment can be absorbed. Indeed the first such absorption would combine a count of two with an internal target, since before it each removed region has only target labels inside and hence has count at least two. Thus all counts equal two and $v_i\ge1$ throughout. If an exit is a label, the other is a point and the region contains exactly one label, giving $x_i\le2$.
	
	With point exits there are also at most two internal targets. Otherwise take a passage through two of them, necessarily $u',g,w,g',v'$. A third target has a three-fan to this passage by minimality. Each open gap needs an internal label, so the hits are $u',w,v'$ and the length bound makes the arms direct. Return via a further neighbor of the third target. At a label hit lengthen an incidence, and at a point hit lengthen the step from an adjacent point. Both are impossible.
	
	The number of steps is at most $V$. For $V\ge3$, or $V=2,\ L\ge4$, this gives
	\[
	|E(H)|\le K+2V\le K+L(V-1)\le LQ+\eps.
	\]
	For $V=2,\ L=3$, the bound $K+3$ suffices unless there are two steps each removing two targets. Thus in the remaining cases there is one step or there are two such steps. The first always removes two targets, since its label exits are still marked.
	
	\subsection{A passage covering the center}
	Return to general $h,K$. Choose a surviving attachment of count $h$ on a virtual edge $uv$. Consider a $u,v$-path avoiding this edge. Its expansion has one fewer internal label than points. Closing it through the attachment adds $h$ labels to this count, so the expansion contains at most $C=K-h+1\le r$ points. Equality $C=r$ requires the boundary case just discussed. There choose the first attachment.
	
	When $C=r$, each attachment with two point ends expands through two internal labels. If its ends are a label $a$ and a point $b$, its unique internal label sees $b$ and $r-1$ internal points, all adjacent to $a$. The label $a$ has a unique remaining neighbor $p$. If $p=b$, deleting $b$ would separate $a$ and the interior of the attachment from the remaining graph. In the possible second step its label exit must still have been a target, since the step removes two targets. Thus the first label exit cannot be used again and its remaining neighbor cannot be removed. In the center $a$ has just the two neighbors $p,b$, with $ab$ virtual. The segment $p,a,b$ expands to length four. In particular, a label end of the first attachment must use its remaining neighbor on every path under consideration. A second attachment, whether between two points or through such a degree-two label, would increase the number of points upon expansion. A path already containing $r$ points therefore has only original incidences and all its internal labels are targets.
	
	Suppose that no $u,v$-path covers all the targets in the center. Choose a path containing as many of them as possible. We claim that every missed target has a three-fan to this path. Otherwise, by inseparability, a cut of size two separating it from the path must contain all targets on the path. The two arms guaranteed by 2-connectivity use both cut vertices, so the path targets can only be their hits. Replacing the interval between them would gain a target.
	
	Use the choices and notation of \hyperref[js:path]{the path estimate}, counting in $y$ only path points in the support of the center targets. First suppose $r\ge6$ and $a\le3$. Include all direct arms in the three-fan, so $\lambda\le3-a$. For $y\le r-1$ we have $i\le y-2$, and $i\le y-3$ if $a=3$. For $y=r$ all internal labels are targets, so each cut discards at most one point. Hence $d-i-1\ge0$ and \eqref{js:pathcount} gives
	\[
	N_c\ge2r-3+d-\lambda\ge3r-6>2r-1.
	\]
	
	For $4\le a\le r-2$, test any two of the first $a-1$ direct hits. By \eqref{js:pathcount},
	\[
	N_c\ge2r-3+d+(d-i-1)j,\qquad e+j\ge2r-y-3.
	\]
	Here $i\le y-a$ for $y\le r-1$, and $i=0$ for $y=r$. Thus $d-i-1\ge0$. Since $N_c\le2r-1$ and $d\ge2$, this forces $d=2$. If $y<r$, at most $y-a\le1$ support point is not direct. If $y=r$, no direct cut discards a point. Hence at least $a-2$ of these cuts discard no support point. Test two of them. Then $i=0$, so $j=0$, and their successors have exterior degree sum at least $2r-y-3$. Yet all the successors have disjoint exterior neighborhoods avoiding that of $f$, so their total exterior degree is at most $N_c-y-2\le2r-y-3$. For $y<r$ a third successor has positive exterior degree. For $y=r$ every pair satisfies the same positive lower bound and there are at least three successors. Both are impossible.
	
	\paragraph{The center at rank five.}\label{js:small5centre} Now $K=6,\ h=2,\ C=5$. We may assume $m_c\ge5$, since otherwise \eqref{js:sum} suffices. Let $b$ be the maximum number of targets on a $u,v$-path. Suppose $a\le2$. Among paths attaining $b$, minimize the order of a component $F$ containing a missed target $f$. Consecutive contacts of $F$ have a target strictly between them, by rerouting. Take a three-fan including all $a_0\le a$ direct hits of $f$. The successors of the first two hits avoid $F$, so there is no overlap to deduct. Since $i\le2$, by $y\le4$ or by the structure at $y=5$, the count of Section~\ref{s2.2} gives
	\[
	N_c\ge2r-3+(r-a_0)+(r-a-i-1)j\ge10,
	\]
	a contradiction.
	
	For $a=3$, return to a maximizing choice $P,f$. Let $A,B$ be the target successors of the first two direct hits. Let $e(U)$ denote the exterior degree of $U$. No exterior component meets two of $f,A,B$, by the two cuts. Hence
	\[
	e(A),e(B)\ge5-y,\qquad e(A)+e(B)\le7-y.
	\]
	The same holds in reverse. A slot between consecutive direct points is a target and has exterior degree at least two by exchange with $f$.
	
	If $y=3$, then $b=2$, and $f,A,B$ have two exterior points each, exhausting the exterior support. Since $m_c\ge5$, there is another missed target. Its exterior neighbors lie in one component, so it must use one of the three pairs and all three support points on $P$. It duplicates $f$ or can be inserted at an incidence of $A$ or $B$ via a common point.
	
	For $y=4$ there are just four path points, since at five all internal labels are targets. If $b=2$, each of the two intervals between direct hits contains one target. After replacing either interval by $f$, the displaced target has exterior degree at least two. The intervals together lose at most one point, so $e(A)+e(B)\ge3$. The exterior sets of $f,A,B$ have sizes $2,2,1$ in some order and exhaust all available points. Each missed target fills a pair and sees three of the four path points. Two filling the same pair can be joined through a common exterior point between consecutive path points, gaining a target. Indeed, each misses only one position. Together they exclude at most two of the three ordered pairs. Thus $m_c\le4$. If $b=3$, all three slots are targets. Exactly one lies between direct points, since two would violate the degree sum. Its exterior degree is two. The other two occur with it as successors in the two directions and each has exterior degree one. Both avoid the four exterior points of $f$ and the first slot, so use the same remaining point. Both also see all four path points, violating simplicity.
	
	For $y=5$ all four slots are targets. Two adjacent pairs of direct points are again impossible. If there is just one, the first and last slots of the other interval between direct points are distinct and both have exterior degree zero by the two directions, again impossible. Thus the direct points are the first, third and fifth. All internal slots avoid the component $F$ of $f$, since each is next to a direct point. The successor degree sum is two by \eqref{js:pathcount} with $i=0,d=2$, since a crossing would give $N_c\ge10$. Since $N_c\le9$, the five path points, the two exterior points at the successors and the two at $f$ account for all points. Hence $F$ has only the two exterior points of $f$. Another target there must use both and avoid the second and fourth path points, or the two targets can replace one step. This would duplicate $f$. If the first attachment has a label end, its remaining neighbor is on $P$. Neither point of $F$ can therefore meet the first attachment at a label end. Both points need a second attachment to have degree at least two in the center. They must be its two point ends, possibly with a degree-two label between them. Deleting $f$ then separates them from $P$, a contradiction.
	
	\paragraph{At most one exterior neighbor.} Finally let $a\ge r-1$. If $a=r$, all $r$ path points are direct. The $r-1$ internal targets have disjoint nonempty exterior sets by simplicity and the two cuts. Hence each has exterior degree one. Exchange one of these targets with $f$. The new path has the same number of targets and the same points. Relabeling the displaced target as $f$, we may assume in both cases that $f$ has a unique exterior neighbor $w$.
	
	If the path has $r-1$ points, each consecutive pair has a target between them, and there is no further target on the path. In the center with $f$ deleted, follow a path from $w$ to its first hit on $P$. If the hit is a label, take a nearest path point in either available direction. This point is direct, and the intervening open segment contains no target, even if it uses virtual edges. Replacing the segment by the route through $f,w$ gains a target. At a point hit replace the step from a neighboring point in the point order. The new path contains the additional point $w$. This is impossible for $C\le r-1$. For $C=r$ the resulting path has $r$ points and hence $r-1$ internal targets, again a gain.
	
	Thus $C=r$ and $P$ has $r$ points, just one of which is not direct. Let $D$ be the component of $w$ after deleting $V(P)\cup\{f\}$ from the center. It cannot meet an internal label of $P$, since one of the adjacent points is direct and we could lengthen the incidence through $f,w,D$. A label end has no available neighbor in $D$. Likewise every path point met by $D$ has no direct point two incidences away on $P$. Since only one point is not direct, $D$ can meet only the first or last point. It cannot meet both since the second and penultimate points are distinct.
	
	If $D$ has no target, a return from $f$ through $w$ avoiding $f$ thereafter must use the second attachment. By the description of the attachments it contains a segment between two points that expands to at least four incidences. Including $fw$, the return has length at least five after expansion. From its hit a direct point is only two or four incidences away on $P$. Using the return and the incidence from $f$ to this point would exceed the bound of $r$ points. Thus $D$ has a target with at most one path neighbor. It needs $r-1$ points in $D$, exhausting all exterior points. The internal labels of $P$ must then all equal the set of its $r$ points, contrary to simplicity.
	
	A covering path therefore exists. Closing it with the chosen attachment gives $m_c\le K-h$. By \eqref{js:sum},
	\[
	|E(H)|\le K-h+L(V-1)+h+\max(0,z-1)\le LQ+\eps.
	\]
	This proves Theorem~\ref{thm:small}.\hfill$\square$
	
	\section{\texorpdfstring{Proof for $k\ge r+5$}{Proof for k at least r+5}}\label{prooflarge}
	We prove Theorem~\ref{thm:large}. Let $n\ge k\ge r+5$, and let $A,B,L$ be as in Section~\ref{all:formula}. We first describe the constructions for the three bounds. For the upper bound we consider families containing a complete set of at least $k-3$ points. In the absence of such a set, we use separating pairs for $k\le2r$ and a matching between labels and pairs of points for larger $k$.
	\subsection{Constructions}\label{large:constr}
	
	We shall use the following construction several times. Let $X$ be a set of $s$ new points, where $1\le s<r$. Choose distinct $(r-s)$-subsets $U,V$ of a 2-connected core and add the labels $X\cup U$ and $X\cup V$. These labels and one point of $X$ form an ear between distinct points of the core. Each remaining point of $X$ lies on a two-edge ear between the labels. Hence the new incidence graph is 2-connected. Since each point of $X$ is incident with both labels and no others, a cycle with more than two labels uses at most one defining point in $X$.
	
	For $r+5\le k\le 2r-1$ and $Q\ge2$, use the construction in Section~\ref{all:construct} to obtain $tQ+\varepsilon$ labels. When $Q=1$, we have $n\le2r-1$, so $A=\binom{k-2}r+2$ is defined and exceeds $t+\varepsilon$.
	
	\paragraph{The transition at twice the uniformity.} At $k=2r-1$ take $R$ anchors, including $a,b$. Partition the other $n-R\ge r\ge4$ points into pairs and one triple if necessary. For each pair add two labels, extending it by all anchors except $a$ and all except $b$, respectively. Extend the triple, if present, by $a$ and by $b$, using the same $r-4$ further anchors in both labels. There are at least two groups, at least one of which is a pair. The paths from $a$ to $b$ through the two labels and one point of each group form a 2-connected graph. Each unused point of a group sees its two labels, and each further anchor sees both labels of a pair. Each private point on a cycle uses both labels of its group. Thus on a cycle of length at least three, consecutive anchors are separated by at most one private point. The length is at most $2R=2r-2$. The number of labels is $2\lfloor(n-R)/2\rfloor$.
	
	At $k=2r$, if $R\mid(n-2)$, use the two-common-point construction with $R$ labels in each group except for one full family on $r+1$ points. A passage through this family has at most $r$ labels, since it uses at most $r+1$ points. Any cycle meeting two groups therefore has at most $r+R=2r-1$ labels. The total number of labels is $(Q-1)R+r+1=RQ+2=n$. For the other residues take $R$ anchors and a full family on them and two more points. Partition the remaining points into pairs and, if necessary, one triple. Attach each group by two labels as above, choosing both supports among the anchors. A cycle meeting more than one group has at most $R$ passages between anchors. If it uses either of the two private points of the full family, at least one passage lies in that family. Thus at most $R+1$ private points occur, and the cycle has at most $2R+1=2r-1$ labels. The construction has $r+1+2\lfloor(n-r-1)/2\rfloor$ labels, as required.
	
	For $k\ge2r+1$, choose $t$ anchors and take all $r$-sets containing at most one other point. For even $k$ also allow a fixed exterior pair as the entire exterior trace. The count is $L$ by Pascal's identity. Begin with the complete family on $t+1$ points, attach each further point by two labels joining it to distinct anchors, then add the remaining allowed labels. In a cycle of length at least three, at most $\varepsilon$ steps join two exterior points. The other steps use an incidence at an anchor, so the length is at most $2t+\varepsilon$.
	
	For every $r\ge3$ and $k\ge r+5$ we obtain $A$ by attaching one group to a complete $(k-2)$-set by two labels when $2\le n-k+2\le R$. For a larger multiple of $R$, as in~\cite[Construction 9.1]{FKL2}, partition the exterior into $R$-sets, using the same singleton supports $\{a\},\{b\}$ for every group. The number of added labels is $2(n-k+2)/R$. A cycle with more than two steps uses at most one exterior point unless it meets two groups, in which case its only core points are $a,b$.
	
	For $B$ start with a complete $(k-3)$-set and $x=n-k+3\ge r+1$ exterior points. Choose three distinct core points $a,b,c$. For $r=3$ take the three labels $uab,uac,ubc$ for each exterior point $u$. For $r=4$, partition the exterior into pairs, leaving one triple if $x$ is odd. Extend each pair by $\{a,b\}$ and by $\{a,c\}$, and the triple by $b$ and by $c$. These constructions contribute $3x$ and $2\lfloor x/2\rfloor$, respectively. Each attachment starts with an ear between distinct core points. The remaining new vertices each have two neighbors already attached. On a cycle of length at least three no two consecutive defining points can be exterior. For $r=3$ this follows from the construction. For $r=4$ two consecutive exterior points would belong to the same group and use both its labels, forming a cycle of length two. Each exterior point therefore occurs between two of $a,b,c$. If there are three exterior points, they use both cycle incidences at each of the three anchors. The resulting Berge cycle has length six. Otherwise at most two points are added to the $k-3$ core points.
	
	For $r\ge4$ let $p=\lfloor x/R\rfloor$.
	
	If $p=1$, then $R+2\le x<2R$. Partition the exterior into groups of sizes $R$ and $x-R$, and attach each by two labels. A cycle of more than two steps uses at most one exterior point from each group. Indeed each such point uses both labels of its group on the cycle. Thus at most two points are added to the $k-3$ core points.
	
	If $p\ge2$, use $p$ three-label groups as in Section~\ref{all:construct}, with the same two anchors in the core. Since $x-pR\le r-2$, we can distribute the remainder between two groups, adding at most $\lfloor r/2\rfloor$ points to each. A cycle through any other core point can use at most one of these groups, contributing at most two private points. A cycle using only the two anchors and the groups has at most six labels. All cycles therefore have length less than $k$.
	
	For $r\ge5$ and $x\ge r+1$ one has
	\[
	\max\{4,3p,2\lfloor x/(r-2)\rfloor\}=\max\{4,3p\}+\mathbf{1}_{\{r=5,\ x=15\}} .
	\]
	Indeed $2\lfloor x/(r-2)\rfloor\le 2p+2+2\lfloor p/(r-2)\rfloor$. This is at most $3p$ when $r\ge6,p\ge2$, or when $r=5$ and $p=2,4,5$ or $p\ge6$. For $p=1$ the upper bound is four. For $r=5,p=3$ the only excess occurs at $x=15$. In this case use five private triples, each with two labels having supports $\{a,b\},\{a,c\}$ on three fixed core points. Every passage through a triple has both ends among $a,b,c$. A cycle using a further core point has at most two such passages, since three would exhaust both cycle incidences at each of $a,b,c$. All other cycles have at most six labels.
	
	\subsection{The two large complete sets}
	\subsubsection{Completing a set and counting two-label ears}\label{uni:complete}
	Let $r\ge3,\ n\ge k\ge7$. For the upper bound, we may assume that $H$ is edge-maximal among the admissible families on its point set. Each new label has at least two old neighbors, so its addition preserves 2-connectivity. In the proof below a linear forest is a union of vertex-disjoint paths, allowing isolated vertices.
	
	Let $W$ have $k-\ell$ points, with $1\le\ell$ and $|W|\ge3$. An ear has distinct ends in $W$, at least one internal point, and all its internal points outside $W$. Suppose every linear forest of one to $\ell$ prescribed steps on $W$ extends to a cyclic order of $W$ whose remaining steps have distinct representatives supported on $W$. Internally disjoint ears whose end pairs are distinct and form a linear forest then have at most $\ell-1$ internal points in total. Indeed, each ear has at least one internal point, so a minimal collection violating the bound has at most $\ell$ ears. Replace the corresponding steps of the cyclic order by these ears. The new labels all meet the exterior of $W$, so they are distinct from the representatives on $W$. The resulting cycle has at least $|W|+\ell=k$ points, a contradiction.
	
	In an edge-maximal family the same extension property forces $W$ to be complete. If adding a missing label on $W$ creates a forbidden cycle, cut the cycle at that label. The resulting path visits each point of $W$ at most once. The end pairs of its excursions outside $W$ thus form a linear forest. Together these excursions contain at least $k-|W|=\ell$ exterior points. This violates the ear bound. Conversely, a complete set $W$ with $|W|\ge r+1$ has the extension property. Join the components of the forest, including the isolated points, in a cyclic order. Each remaining step has at least $\binom{|W|-2}{r-2}\ge r-1$ possible representatives, and any label represents at most $r-1$ steps of the cyclic order. Thus any $j$ remaining steps have at least $j(r-1)/(r-1)=j$ possible representatives in total, as required by Hall's theorem. In particular a complete set of order $k-1\ge r+1$ is impossible, since an exterior point has a 2-fan to it.
	
	For the next classification $W$ can be any set of at least two points. Neither completeness nor edge-maximality is needed. Delete $W$ and all labels supported on it. For each remaining label $f$, let $P_f=f\setminus W$ be its trace and $S_f=f\cap W$ its support in $W$. Every incidence at an exterior point lies on an ear. To see this, subdivide the incidence and take a 2-fan from the new vertex to $W$. We also use this observation with just two exits. A connected part with exactly two exits becomes 2-connected on restoring those exits and joining them. After an internal vertex is deleted each remaining component reaches an exit, and deletion of an exit leaves the other available. Thus every incidence of the part lies on a path between the exits. Contracting $W$ to one vertex and retaining just one exterior component also gives a graph without a cut vertex.
	
	Suppose every ear through a component uses just two labels. Since each exterior incidence lies on an ear, every label in the component meets $W$. For any path $g,z,f,w,h$ in the component, with $g,f,h$ labels, we must have $S_g=S_h=\{a\}$ for some $a$. Otherwise distinct ends in $W$ would extend this path to a three-label ear.
	
	Suppose $z,w$ are distinct points of $P_f$ and $z$ has degree at least three. Choose $h\ne f$ at $w$. For every label $g\ne f,h$ at $z$ the path $g,z,f,w,h$ gives $S_g=S_h=\{a\}$ for the same $a$. Thus all labels other than $f$ at $z$ have this support, including $h$ if it meets $z$. Choose two of them, $g,g'$, and $w'\in P_g\setminus\{z\}$. The two-label ear through $gw'$ needs a label $d$ at $w'$ with a core neighbor other than $a$. It differs from $g,g'$, so $g',z,g,w',d$ violates the path condition.
	
	In a component with at least two points a one-point trace cannot meet a larger trace. Indeed, the support of a label with a one-point trace has size $r-1\ge2$. Applying the preceding path condition at the common point and a second point of the larger trace would force this support to be a singleton. Thus all traces in such a component have size at least two. By the preceding paragraph, every point has degree two. Suppress these points to obtain a multigraph on labels. Adjacent labels admit distinct core ends, whereas labels at distance two along a simple path have the same singleton support. This excludes triangles and also paths on four vertices, since the latter would alternate between distinct singleton supports and give a four-label ear. The underlying simple graph is a star. If there were two leaves, their singleton supports would force $2(r-1)>r$ distinct exterior points at the center. Thus the component has exactly two labels, both containing its entire point set, of size between $2$ and $R$.
	
	For a complete $(k-2)$-set all ears are short by the bound with $\ell=2$. There are $n-k+2\ge2$ exterior points. If there is more than one component, ears in different components must have identical end pairs by the linear forest bound. A component on one point would have at least two distinct supports of size $r-1$ and hence more than one possible end pair. The same holds for a two-label group with supports of size at least two. Thus every component has two labels with singleton supports and $R$ exterior points. Hence the number of exterior labels is two for $n-k+2\le R$. For larger orders we need $R\mid(n-k+2)$ and there are exactly $2(n-k+2)/R$ exterior labels. When $k\ge r+5$ these are precisely the possibilities counted in $A$.
	
	\subsubsection{The exterior of a complete set of \texorpdfstring{$k-3$}{k-3} points}\label{j:core}
	Assume $r\ge4,\ k\ge r+5,\ n\ge k$, and take $H$ edge-maximal. We bound the number of labels meeting the exterior of a complete $(k-3)$-set.
	
	Use the same notation $P_f=f\setminus W$, $S_f=f\cap W$ for the two parts of a label meeting the exterior of $W$.
	
	\paragraph{Restrictions on ears.} Suppose $W$ is complete of size $k-3$ and no complete $(k-2)$-set exists. Let $x=n-k+3\ge3$. Every ear uses at most three labels. A three-label ear and any ear in another component must have the same unordered end pair. Nor can three ears in different components give three distinct pairs forming a linear forest. In either forbidden configuration, the ears would have at least three internal points in total, contrary to the bound with $\ell=3$.
	
	\paragraph{A singleton trace.} At most one label has trace $\{v\}$ for a given exterior point $v$. Let $W'=W\cup\{v\}$. Suppose two labels have trace $\{v\}$. Prescribe a linear forest of one or two steps on $W'$. Complete the degree of $v$ to two using the two labels as needed. If $v$ has degree one, choose the new neighbor outside its path and avoid all internal points of the other paths. At most two points are forbidden, and each support has size $r-1\ge3$. If $v$ is isolated, avoid at most one internal vertex and choose one point from each support in different components of the forest. Indeed, the supports are distinct $(r-1)$-sets, so after this exclusion each is nonempty and their union has size at least three. If there were no such choice, the union would be contained in the two endpoints of a single path. Complete the remaining steps on $W$ by Hall's theorem as above. The extension property forces $W'$ to be complete, a contradiction. With just one such label $f_v$ we still have this extension whenever a prescribed step meets $v$.
	
	Assume $f_v$ exists. Every path from $v$ to its first hit on $W$ avoiding $f_v$ uses at most two labels, since we can start at a different core point and reach $v$ through $f_v$. If all three-label ears contain $v$, every ear relative to $W'$ is short. If there is only one component relative to $W'$, it has $x-1\ge2$ points. By the short-ear argument above $x-1\le R$ and there are only three labels outside $W$, including $f_v$. Otherwise take a label incident with $v$ other than $f_v$. An incidence of this label with a point outside $W'$ lies on a short ear, whose end at that label can be changed to $v$. Let $va$ denote the resulting pair. An ear of any other component with a different pair would give two prescribed steps on $W'$, one meeting $v$. Inserting the two ears would give a forbidden cycle. Thus all ears in the other components have end pair $va$. Applying the same argument to one of them shows that every ear in the original component also has end pair $va$. All components are therefore groups of $R$ points and two labels. Completing $W'$ cannot create a forbidden cycle. Indeed, a cycle of length greater than two using just one group gains at most one point, and a cycle using two groups goes from $v$ to $a$ and back in four steps. This contradicts maximality and the exclusion of a complete $(k-2)$-set.
	
	Now let $a,e_1,u,g,w,e_3,b$ be a three-label ear avoiding $v$. It lies in the component of $v$, since an ear through $vf_v$ allows a choice of core end. A shortest path in the component from $v$ to the interior of this ear must be $v,g$. Otherwise continuing to the farther end uses at least three labels before reaching $W$ and avoids $f_v$. The same bound gives $v\notin e_1\cup e_3$. If a point $z$ of this component is outside $g$, contract $W$ and retain only this component and the contracted vertex. Since this graph has no cut vertex, it contains a path from $v$ through $z$ to the contracted vertex. It expands to $v,f,z,h,c$ with $f,h\ne g$ and $f\notin\{e_1,e_3\}$. Join it at $v$ to $v,g,u,e_1,a$ or $v,g,w,e_3,b$. If $h=e_1$ take $c=a$ and use the other arm, and symmetrically for $h=e_3$. Otherwise choose an end different from $c$. This gives a four-label ear. Also the three-label ear through $f_v,v,g,u,e_1$ has a variable end, excluding every other component. Hence all $x$ points lie on $g$, so $x\le r$ and every label other than $g$ meets $W$ by simplicity.
	
	If $y\ne v$ lies on two labels $F,H$ besides $g$, then $P_F,P_H\subseteq\{v,y\}$. Indeed a third point $z\in P_F$ would allow $v,g,z,F,y,H$ to reach $W$ in three labels, and the other case is symmetric. At most one of $F,H$ has trace $\{y\}$, so we may assume $v\in H$. Choose any third exterior point $z$ and a label $T\ne g$ at $z$. Then $v,H,y,g,z,T$ reaches the core in three labels without using $f_v$. Thus every exterior point other than $v$ lies on at most one label besides $g$. Since every exterior label other than $g,f_v$ meets such a point, there are at most $2+(x-1)=x+1$ exterior labels.
	
	\paragraph{Components without singleton traces.} The exterior incidence graph now has minimum degree at least two. Let a component $D$ have $q$ points and $m$ labels. If $q=2$ then $m\le2$, since any three labels would give a three-label ear with variable ends and $x\ge3$ guarantees another component.
	
	Let $J$ be a 2-connected exterior subgraph with at least three points. We claim that $J$ has at most three labels under the following conditions. Two labels $u,v$ of $J$ meet distinct points $a,b$ of $W$, respectively, and for each other label of $J$ all its exterior incidences belong to $J$. Let $U,V$ be the neighborhoods of $u,v$ in $J$. By 2-connectivity every vertex of $J$ is on a $u,v$-path. Extending this path to $a,b$ shows that it uses at most three labels. Hence all points lie in $U\cup V$, and for each other label $f$ there are distinct connectors $y\in U\cap P_f$ and $w\in V\cap P_f$.
	
	Suppose there are two other labels $f,g$. If their traces are disjoint then at least one, say $g$, meets $W$, since $|U\cup V|\le2r-2$. Extend $u,y,f,w,v$ to $g$ through a point of $V\cap P_g$. Extend the reverse path to $g$ through a point of $U\cap P_g$. To prevent four-label ears, $S_g$ must be contained in both $\{a\}$ and $\{b\}$.
	
	If $z\in P_f\cap P_g$, choose distinct $y\in P_f\setminus\{z\}$ and $w\in P_g\setminus\{z\}$ unless the traces are the same two-set. Neither $u,y,f,z,g,w,v$ nor the path with $u,v$ interchanged can occur. Since $y,w\in U\cup V$, both lie in $U\setminus V$ or both lie in $V\setminus U$. Assume the former. Varying first $y$ and then $w$ with the other fixed shows that both traces apart from $z$ lie in $U\setminus V$, so $z\in V$. A second common point $z'$ and a third point $y'$ of their union, say in $P_f$, would give $u,y',f,z',g,z,v$. Thus the intersection is $\{z\}$. The path $v,z,f,y,u,w,g$ and its counterpart interchanging $f,g$ and $y,w$ force $|S_g|,|S_f|\le1$. Since the two traces meet only at $z$, we obtain $|U|\ge2(r-2)>r-1$, a contradiction. The only possibility left is that all labels besides $u,v$ have the same trace $\{y,w\}$, say $w\in V$. Any third point $z$ must meet both $u,v$, by 2-connectivity. As $|S_f|=r-2\ge2$, the path $f,y,g,w,v,z,u$ extends to a four-label ear. This proves the claim.
	
	\paragraph{Cut vertices.} For $m\ge4$ and $q\ge3$, the component $D$ has a cut vertex. Indeed, $D$ meets at least two distinct core points, and the preceding claim therefore rules out 2-connectivity. We show that either the traces other than $P_h$ partition $P_h$ for some central label $h$, or there is an integer $b\ge1$ such that $q\ge bR$ and $m\le2b+1$. In the first case $q\le r$ and $m\le 1+\lfloor q/2\rfloor$.
	
	Suppose a point $z$ is a cut vertex. Each component of $D-z$ contains the interior of a path from $W$ to $z$ using at least two labels. Otherwise the only label meeting $W$ or $z$ there is a single label whose deletion separates its other exterior point. All such paths of at least two labels must start at the same $a\in W$, by joining paths from different components. Some label $h$ meets $c\in W\setminus\{a\}$. In its component of $D-z$ it is the sole neighbor of $z$ and the only label meeting $W\setminus\{a\}$, since a longer path from any of those core points is forbidden.
	
	We claim that this component contains the interior of an $a,z$-path with at least three labels. Otherwise remove $h$ from the component, leaving at least one point. Each remaining component has exactly the two exits $a,h$ by 2-connectivity. Every incidence in it lies on a path $a,f,y,h$. Thus all $r-1$ exterior points of $f$ lie on $h$ besides $z$, impossible since $c\in h$. Joining the longer path to a path through another component now rules out even a one-label connection there from $z$ to a core point other than $a$.
	
	If no point is a cut vertex, take a cut label $h$. Each component of $D-h$ meets $h$ in at least two points, since otherwise the unique point of attachment is a cut vertex. Suppose all paths from $W$ to $h$ through these components have just one label before $h$. Identify the core ends in each component and add an edge to $h$. Every incidence lies on such a path, so each other label meets $W$ and its trace is contained in $P_h$. A component with two or more labels would contain two sharing a point, and one could pass through both to $h$ via a second point of the latter. Hence each component has only one label, and the traces of these labels partition $P_h$. If some path from $a$ uses at least two labels before $h$, all other components can meet only $a$ in $W$. Each also has a longer path of this kind, for otherwise its single label occupies $r-1$ points of $h$ and the first component needs two more. Interchanging the components now shows that the first component also meets $W$ only at $a$.
	
	Outside the partition case, we have found a label $h$ meeting $c\ne a$ in $W$ with $S_f\subseteq\{a\}$ for every $f\ne h$ in $D$. Root the block tree at $h$, or at its block if $h$ is not a cut vertex. A leaf block not containing $h$ cannot be a bridge by minimum degree two. Its interior must meet $a$, since otherwise its attachment vertex would separate the incidence graph.
	
	If the attachment is a point $z$, adjoin $a$ and the edge $az$ to the block. A path from $a$ to $z$ in it has at most two labels, as the continuation through $h$ to $c$ uses at least one more. Apply the short-ear argument above with core $\{a,z\}$. The interior is connected and every label retains all $r$ neighbors. If the block had only one interior point, each label would have at most three neighbors, contrary to $r\ge4$. Thus there are two labels with a common trace and distinct singleton supports on $\{a,z\}$, making $z$ have degree one in the block, a contradiction.
	
	If the attachment is a label $g$, adjoin $a$ and the edge $ag$. Continuing from $g$ through $h$ to $c$ uses at least two labels, including $g$. Thus an $a,g$-path in the block has at most one label before $g$. Thus every other label $f$ of this block contains $a$ and has $P_f\subseteq P_g$. As $g$ also meets the outside of the block, $f=Y\cup\{a\}$ and $g=Y\cup\{z\}$ with $|Y|=R$. Simplicity excludes a second such $f$. The edge $gz$ is a bridge, and from $z$ to $c$ through $h$ at most one more label is allowed. Thus $zh$ is also an edge and a bridge, since an alternative path would be too long.
	
	Every branch away from the root ends at a leaf block, and the route from any such block to the root consists of just the two bridges described above. Hence every nontrivial block not containing $h$ is a leaf block of the form just described. A nontrivial block containing $h$ has no other attachment vertex. Its interior meets $a$ at some label, so the block has at least $R$ exterior points. Apply the claim on 2-connected subgraphs to this label and $h$ to get at most three labels in the block. The nontrivial blocks have pairwise disjoint point sets and together account for every label except possibly $h$, contributing at most two besides $h$ per block. Their number $b$ thus gives $q\ge bR$ and $m\le2b+1$.
	
	For $3\le x\le r$, the preceding alternatives give $m\le q$ in the absence of singleton traces, so the total is at most $x$. For $x>r$ singleton traces are impossible. If there is just one component, the partition case is impossible and it has at most $3\lfloor x/R\rfloor$ labels. This is immediate for $m\le3$, and otherwise follows from $m\le2b+1\le3b$ and $x\ge bR$.
	
	Suppose there are several components and some ear has three labels. All three-label ears then have the same end pair, as do all ears in the components with only short ears. The two end labels of a three-label ear meet $W$ only in this pair. By simplicity their union has at least $r+1$ points, of which at most two belong to $W$. Thus their component has at least $R$ exterior points. A component with at least four labels cannot have the partition form, since it would have at least three leaves. Each leaf would then have at most $r-4$ exterior points and a three-label ear through the center would have a choice of ends. Every component with only short ears has $R$ points and two labels. Hence
	\[
	\sum_D m_D\le3\sum_D\left\lfloor q_D/R\right\rfloor
	\le3\lfloor x/R\rfloor .
	\]
	
	Finally, suppose all $b\ge2$ components have only short ears. They contain $2b$ labels in total. If $b=2$ the bound is immediate, so assume $b\ge3$. If each group has at least $r-2$ points, we have $2b\le2\lfloor x/(r-2)\rfloor$. Otherwise a smaller group has two distinct equal-sized supports of size at least three. Its possible end pairs form a connected graph on at least four points of minimum degree at least two. It can extend any two distinct pairs to a three-edge linear forest. For disjoint pairs avoid the two pairs themselves. For $ab,bc$ avoid all edges at $b$ and the edge $ac$. If these were the only possible edges, every vertex outside $\{a,b,c\}$ would have degree at most one. Thus all other groups must give the same single end pair. They each have $R$ points, so $x\ge(b-1)R+2$ and $2b\le3(b-1)\le3\lfloor x/R\rfloor$.
	
	Combining these bounds, including the singleton case, gives
	
	\begin{equation}\label{all:exterior}
		e(H)-\binom{k-3}r\le
		\begin{cases}
			x+1,&3\le x\le r,\\
			\max\{4,\,3\lfloor x/R\rfloor,\,2\lfloor x/(r-2)\rfloor\},
			&x\ge r+1 .
		\end{cases}
	\end{equation}
	
	For $x\ge r+1$ the right side is the exterior contribution in $B$. For $3\le x\le r$ the total is at most $A$ since $\binom{k-3}{r-1}\ge\binom{r+1}2\ge x-1$.
	
	\subsection{Counting outside a longest cycle}
	\subsubsection{Cuts and tight gaps}\label{s2.5}
	
	Let $Z$ be a longest cycle. A \emph{detour} is a path between two distinct cycle vertices with interior outside the cycle. By the choice of $Z$, neither arc between its ends is shorter than the detour. Starting at $u,v$, cut out two disjoint arcs of lengths $a,b$, respectively, in the same direction. Join their final vertices by a detour of length $L$. Any detour joining their initial vertices and internally disjoint from the first detour has length at most
	\[
	a+b-L. \tag{C}\label{eq:C}
	\]
	Indeed, the two detours and the two retained arcs form a cycle.
	
	Take a fan from an exterior label to the cycle, with hits $c_i$ indexed in cyclic order and corresponding arm lengths $d_i$. The gaps between successive hits have lengths
	\[
	d_i+d_{i+1}+2\lambda_i,\qquad
	\lambda_i\in\mathbb Z_{\ge0},\qquad
	\sum_i\lambda_i=|Z|/2-\sum_i d_i ,
	\]
	where $|Z|$ denotes the number of edges of the cycle in the incidence graph. We call a gap \emph{tight} if $\lambda_i=0$. No internal vertex of a tight gap meets the component containing the fan center. Otherwise take a path from such a vertex through the component to its first vertex on the detour formed by the two arms. Continue along the detour to each end in turn. The sum of the two lengths exceeds the gap length by twice the length of the initial path. Hence one of the paths is longer than the corresponding arc, a contradiction.
	
	Suppose the two arms of a tight gap each have length one or two, and let $X$ be its unique internal slot. A path from $X$ through an exterior component up to its first hit at another cycle vertex $v$ is a \emph{return}. It avoids the component containing the fan center. In what follows we assume there are at least three hits.
	
	\begin{itemize} \tightlist
		\item If $v$ lies inside another gap, cut from it towards each end of that gap in turn, each time cutting from $X$ in the same direction to the end of its own gap. The cuts are disjoint and the length cut from $X$ exactly cancels the corresponding arm length. By (C), the two upper bounds on the return length are the distances from $v$ to the two ends minus the respective arm lengths. They sum to $2\lambda_j$, so the return has length at most $\lambda_j$. Each other internal vertex of the original tight gap is adjacent to $X$. A return to it would be longer than this edge.
		\item If $v=c_j$, cut across the gaps on either side of it and apply \eqref{eq:C} to each to get the upper bound $d_j+2\min(\lambda_{j-1},\lambda_j)$. If $v$ is itself an end of the gap containing $X$, the short arc directly gives the upper bound $d_j$.
	\end{itemize}
	
	Fix a cycle vertex $X$ and an exterior component meeting it. Every vertex of that component lies on a return from $X$. Indeed, retain the component and its contacts and identify all contacts other than $X$ as one terminal. Take a 2-fan from the specified vertex to this terminal and $X$. If a single vertex could block such a fan, its deletion would either disconnect some internal vertices from both terminals or show that the component meets only one terminal. Both alternatives contradict 2-connectivity. This observation also applies to an exterior component attached to a path.
	
	\subsubsection{Exchanges of equal length and counting exterior components}\label{s2.7}
	
	Fix a longest cycle $Z$ with $K$ labels. For a real number $\beta>0$, define the \emph{cost} of an exterior component to be its number of points minus $\beta$ times its number of labels. The costs of all components sum to
	\[
	n-K-\beta(e(H)-K).
	\]
	We sometimes double the cost, scaling the contributions of points and labels by the same factor. To reuse the following cost bounds after an exchange, we require them to hold for every longest cycle.
	
	\textbf{Exchanges of equal length.} When a detour through an exterior component $D$ has the same length as the arc it replaces, call the arc a tight gap. No vertex of the open gap meets $D$, by the same argument as for a tight gap of a fan. Suppose the open gap contains $i$ slots and $j$ points. Consider all exterior components meeting the open gap. After the exchange these components and the open gap form a single new component, since no vertex of the open gap meets $D$. If the new component has cost at least $L$, the original group has cost at least
	\[
	\beta i-j+L .                 \tag{C2}\label{eq:C2}
	\]
	
	Arrange a set of distinct hits in cyclic order. To apply \hyperref[eq:C2]{(C2)} simultaneously to two gaps, it suffices to have detours through $D$ joining their initial vertices and their final vertices, respectively, whose lengths sum to at least the sum of the gap lengths. Suppose some component meets both open gaps. Join the two contacts by a path through this component. At both contacts cut in the same direction to the final vertices and reconnect by the detour between them. Then repeat in the reverse direction, cutting to the initial vertices. Neither new cycle can be longer than the original, yet their combined length exceeds twice the original length by at least twice the length of the connecting path, a contradiction. Thus, if the hits carry weights and any two can be joined by a detour of length at least the sum of their weights, all gaps of length equal to the sum of their endpoint weights can be counted separately. This also applies to two hits and the two opposite arcs between them.
	
	\textbf{The cost of crossings.} Choose contacts of $D$ such that any two can be joined through at least one label in $D$. In a common direction take the first slot strictly following each contact as its successor. The lower bound on the distance between contacts ensures that the successors are distinct and none is a chosen contact. Apply \hyperref[eq:A1]{(A1)} to two contacts $x_1,x_2$. Let $e$ be the sum of the exterior degrees of their successors $U_1,U_2$, and let $z$ be the number of crossings. Then
	\[
	e+z\ge 2r-K-2 .
	\]
	If the detour used has two or more internal labels, then $z=0$. The two-cut argument for \hyperref[eq:A1]{(A1)} shows directly that any two of these successors have disjoint exterior neighborhoods. Each successor has at most one neighbor in $D$. Such a neighbor is possible only for a hit at a slot, when the slot and its successor share the same unique neighbor in $D$. Otherwise a detour through at least one internal label would be longer than the cut.
	
	Closing the path at a crossing slot $B$ replaces one slot by one exterior label. Thus the new cycle is also longest. By the two ways of reconnecting described after \hyperref[eq:A1]{(A1)}, any neighbor of $B$ in $D$ already lies on the detour. Neither $B$ nor any other exterior component meeting it can meet a point discarded at either cut. Thus, outside the new cycle, $B$ and all the old components other than $D$ that it meets form exactly one component. If the new component has cost at least $L$, these old components must have total cost at least $\beta+L$.
	
	Consider all successor slots and the crossing slots obtained from one pair of successors. No component other than $D$ meets two distinct slots in this list. Thus we may count the costs separately, counting a slot only once if it occurs twice. For a third successor use the \hyperref[base:third]{third-successor exchange} on the arc $U_1\overrightarrow Z x_2$ containing $u,B,v$. If a connection from $x_1$ to $x_3$ can use at least two internal labels, even the coincidence of $B$ and $U_3$ is impossible. In that case cut from $x_1$ to $U_1$ and from $x_3$ to $v$, then reconnect using $U_1v$ and the given connection. The only old slot we might lose is $B$. The same argument applies to a crossing on the other retained arc.
	
	\subsubsection{Exterior regions and unmarking}\label{s2.9}
	
	Initially mark all missed labels as targets. Perform the following procedure separately in each exterior component. We only unmark labels, leaving all vertices and incidences in place, so the 2-connectivity of the original graph remains available throughout. At each step choose, within the component, a connected region $D_0$ containing a target. First minimize the number $h$ of exits in the original graph and then the order of the region. Let
	\[
	a=\#\text{ internal targets},\quad b=\#\text{ label exits},\quad
	x=\#\text{ target exits},\qquad 0\le x\le b\le h .
	\]
	Unless stated otherwise, stop if $h>t$. If $h\le t$, unmark all $a+x$ targets in the region and at its exits. Let $M$ count the points inside the region adjacent to at least one internal target. None of these points meets a remaining target. Thus no point is counted in two steps, and none belongs to any target left at the end.
	
	Each internal target has an $h$-fan to the cycle. The arms use all $h$ exits. Their final segments are vertex-disjoint paths from the exits to distinct first hits on the cycle, avoiding the region. These paths may have length zero. If the fan did not exist, Menger's theorem would yield a region containing the target with fewer than $h$ exits. For a marked exit $I$ and an internal target $F$, the graph obtained from $D_0$ by restoring $I$ contains two internally disjoint ($F,I$)-paths. Otherwise replacing $I$ as an exit by one internal vertex would give a proper subregion with no more exits that still contains a target.
	
	When $a=1$ we have
	\[
	M\ge r-h+b,\qquad h+b+x\le K.
	\]
	The second bound follows from the fan at the internal target. The arms have distinct first exits. An arm has length at least one through a point exit, at least two through a label exit and at least three through a marked exit. The sum of the arm lengths is at most $K$.
	
	When $a\ge2$, the prescribed-target property in Section~\ref{ja:sets} gives a passage through any two internal targets between any two exits.
	
	Order the exits by the cyclic order of their hits. For each successive pair, consider the maximum number of internal labels on a path between them through the region. Include labels already unmarked. Let $c$ be the least of these maxima. Let $\delta_i$ be the length of the connecting path from exit $i$ to its hit, plus one if the exit is a label. The corresponding gap has length at least $2c+\delta_i+\delta_{i+1}$. Thus
	\[
	c\ge2,\qquad hc+b+x\le K.        \tag{R2}\label{eq:R2}
	\]
	When $h=2$, the other branch, via the two connecting paths and either cycle arc, also has budget at least $c$. Indeed, the arc is at least as long as the longest terminal path on this side together with the two connecting paths, and we use both connecting paths once more to reach the exits from the arc.
	
	Suppose $a\ge2$. Choose a pair of consecutive exits attaining the minimum budget $c$, and let $u$ count the labels in this pair. Retain only these terminals and the interior of the region. Since we omit $h-2-b+u$ point exits, each internal target has degree at least $d=r-h+2+b-u$. Those of degree exactly $d$ originally met all omitted point exits, so their neighborhoods are pairwise distinct. Add the terminal edge and take the 2-connected block containing this edge. Every component outside the block meets at most one vertex of the block. If such a component contained an internal target, this one vertex and the $h-2$ exits originally omitted would enclose a region with fewer exits, a contradiction. Thus all internal targets lie in the block. Restore their point neighbors inside the region but outside the block. Each restored point is a nonterminal leaf. Hence, for $1\le\beta\le2,\ \beta c\le d-1$ and outside the exception in \hyperref[eq:D+]{(D+)}, subtracting the retained point exits gives
	\[
	M\ge\beta a+r+1-h+b-\beta c .\tag{R}\label{eq:R}
	\]
	
	\subsubsection{Counting the points lost in one removal}\label{sec:removal}
	The same argument applies to any family of marked labels. We may also replace the cycle by a fixed path. Choose a nonempty connected region off the path or cycle containing a mark, first minimizing its number $h$ of exits and then its order. Unmark the $m$ interior marks and $x$ marked exits, leaving the graph unchanged. No interior point on an interior mark can be charged a second time, since every mark through it is erased.
	
	Let $s$ count label exits. The number of points counted for $m=1$ is at least $r-h+s$. For $m\ge2$ fix any two exits with passage budget $c$ through the region. The proof of \hyperref[eq:R2]{(R2)} puts any two specified interior marks on one passage, so $c\ge2$. This part only uses minimality. With $q$ label ends the retained degree bound is $d=r-h+2+s-q$. Exactly as in \hyperref[eq:R]{(R)}, if $1\le\beta\le2$ and $\beta c\le d-1$, the interior charge is at least
	\[
	\beta m+r+1-h+s-\beta c ,
	\]
	subject to the common-set exception in \hyperref[eq:D+]{(D+)} when $d=c+2$ and $\beta>1$. Indeed, a proper connected subregion containing a mark has at least three neighbors after the other exits are omitted. Hence all interior marks belong to the block containing the added terminal edge, and the only points that need to be restored as leaves are outside this block. The exception concerns that retained graph, so one must check it before using the bound. In the cycle setting, with all marks off the cycle and $c$ minimized over consecutive exits, the corresponding gap inequalities are $h+s+x\le K$ for a single mark and $hc+s+x\le K$ otherwise.
	
	\subsection{Rounding the branch bound}\label{full:terminal}
	\paragraph{The estimate for point terminals.}\phantomsection\label{term-round} Let $r\ge6$, and let $a,b$ be two points of a simple $r$-uniform incidence graph $G$ with $p$ other points and $M>0$ labels. Suppose $G+ab$ is 2-connected and $G-\{a,b\}$ is connected. Let $B$ be the maximum number of labels on an $a,b$-path in $G$. If $B\le r-1$, then
	\begin{equation}\label{br:main}
		M\le B+\theta\left(\left\lfloor\frac{p}{r-1}\right\rfloor-1\right),
		\qquad \theta=\max\left\{5,\left\lfloor\frac{r+3}{2}\right\rfloor,B-1\right\}.
	\end{equation}
	Here $p\ge r-1$, since otherwise simplicity allows at most one label and every nonterminal point has degree at least two. Let $R=r-1$. For an integer $t\ge\max\{5,\lfloor(r+3)/2\rfloor\}$ and $\varepsilon\in\{0,1\}$, the bound implies
	\begin{equation}\label{br:app}
		B\le\min(R,t+\varepsilon)\quad\Longrightarrow\quad
		M\le t\lfloor p/R\rfloor+\varepsilon.
	\end{equation}
	In particular, $B=R$ gives $M\le(R-1)\lfloor p/R\rfloor+1$ for $r\ge7$, and $M\le5\lfloor p/5\rfloor$ for $r=6$. We need no separate hypothesis on the lengths of cycles inside $G$.
	
	A virtual edge represents an incidence path with interior outside the current graph. The paths represented by distinct virtual edges have disjoint interiors. Targets retain all their original incidences. Lengths count incidences after expansion. We use the argument for two prescribed targets in Section~\ref{ja:sets}. Call a connected set containing a target minimal if every proper connected subset containing a target has more exits.
	
	The last two exchanges in Section~\ref{s2.2} also apply to paths maximizing only the number of targets.
	
	\subsubsection{Support inside a piece}
	A piece has two exits as terminals, with only its distinguished edge between them. Its interior is connected, and every proper connected subset of the interior containing a target has at least three exits. Adding the distinguished edge makes the piece 2-connected. The targets are internal labels. The other edges may represent paths as above. We assume that each expanded terminal path extends at its ends to an original $a,b$-path using no further vertices of the piece. We will construct precisely these pieces below. A point is exterior to a path if it is outside the path in the current piece. Every neighbor of an internal target remains in the piece. Hence none lies in the interior of a path represented by a virtual edge or of either extending path.
	
	Let $H\le B$ be an integer upper bound on the number of targets on a terminal path. Let $m$ denote the number of targets, $N$ the size of their support and $u=m-H$. We claim for $v\ge1$ that
	\begin{equation}\label{br:goal}
		u\ge(v-1)\theta+1\quad\Longrightarrow\quad N\ge(v+1)R+2 .
	\end{equation}
	We prove for $u>0$ the stronger estimate
	\begin{equation}\label{br:J}
		N\ge J(u)=2r-1+u+(R-\theta)\lfloor(u-1)/\theta\rfloor
		-\mathbf 1_{\{r=6,\ 2\le u\le5\}} .
	\end{equation}
	Since $\theta=5$ for $r=6$, the correction term vanishes at each $u=(v-1)\theta+1$. At these values $J(u)=(v+1)R+2$, and $J$ is nondecreasing. We induct on $m$ with the piece fixed, allowing the targets to change.
	
	\paragraph{Exterior points on a terminal path.} Call a path optimal if it maximizes the number of targets. We show that every missed target on an optimal path, or on a path of maximum expanded length, has at least two neighbors outside the path. First consider an $a,b$-path $p_0,E_1,p_1,\ldots,E_R,p_R$ with $R$ labels in the original graph. Suppose a missed label $F$ contains all $r$ points. By simplicity each path label $E_i$ has a neighbor outside the path. Return through it to a first hit on the path avoiding $E_i$, using 2-connectivity of $G+ab$. For a label hit $E_j$, say $j>i$, follow the return from $E_i$, reverse to $p_i$, then use $F$ to reach $p_j$. For a point hit $p_j$, orient so $j\ge i$. If $j=i$, replace the incidence $E_ip_i$ by the return. Otherwise join $p_{i-1}$ to $p_{j-1}$ through $F$, reverse to $E_i$ and take the return to $p_j$. In each case the new path has more than $R$ labels, contrary to $B\le R$.
	
	If $F$ has just one exterior point $x$, return from $F$ through $x$ to a first hit avoiding $F$. A label hit lengthens an incidence, and a point hit lengthens a step whenever a neighboring point is on $F$. Since $F$ misses only one path point, every internal path point has a neighboring point in $F$. The only possible hit is therefore an end, say $p_0$, with $p_1$ omitted. The return together with $p_2F$ is no longer than the four incidences from $p_2$ to $p_0$. Thus every return has the form $F,x,L,p_0$. Take a further neighbor $z$ of $L$, necessarily off the path. After deleting $L$, go from $z$ to the first of $x,F$ or the path. One cannot reach $F$ first. Hitting $x$ permits reversing this route from $x$ to $z$ and using $L,p_0$. Hitting the path gives a return via $x,L,z$. Both are too long.
	
	Now suppose a missed target $F$ in a piece has at most one point outside the path. At least $r-1$ points of $F$ lie on it. Expand the path and extend it to the original terminals $a,b$. By the preceding argument the extension cannot have $R$ labels. Hence it has exactly $r-2$ labels and $r-1$ points. All these points belong to $F$ and are retained in the piece. In particular, its terminals are $a,b$. Let $x$ be the remaining point of $F$. For a path of maximum expanded length, take a return from $F$ through $x$ in the piece. A point hit lengthens an adjacent step, and a label hit lengthens an incidence. For an optimal path, every step must be a target, since otherwise we could replace it by $F$. Consider a return in the original graph. If it ends at a label after two incidences, that label is a retained target, so inserting $F$ through $x$ is possible in the piece. A return to a label after at least four incidences adds at least two labels to the expanded path, contrary to $B\le r-1$. For the same reason a return to a point must have the form $F,x,L,p_j$. By simplicity $L$ contains a point outside $F$. Starting there after deleting $L$ yields a longer return as above, a contradiction.
	
	\paragraph{Counting the support with one label set aside.} Among all optimal paths choose one for which a component $D$ off the path containing a missed target has minimum order. Each open gap between successive contacts of $D$ contains a target. Otherwise a detour through $D$ would gain a target or leave a smaller component containing a missed target. The component is a proper subset of the interior and has at least three contacts. A missed target $F$ in it has three disjoint arms to the path by Menger's theorem. Order the hits from left to right and take the first strict target successors of the first two hits. The successors avoid $D$, as they lie in open gaps.
	
	Apply the two-cut argument with $J$ formed by the first two arms through $F$. Each crossing label also avoids $D$. Indeed the route from the first contact to the crossing via $D$, followed by the reversal through the first successor, gains a target or leaves a smaller component containing a missed one. The discarded portion of the cut has no contact with $D$. The crossing exchange itself drops one target and gains one. Its discarded label has at least two exterior points on the new optimal path, none in the old cuts. Thus each crossing provides at least two old exterior points, disjoint from $D$, the successor sets and the other crossing sets.
	
	In particular, for \emph{any} $H$ targets $T_0$ and one more target $F$, we have
	\begin{equation}\label{br:reserve}
		|U(T_0)|\ge2r-3 .
	\end{equation}
	Here $U$ denotes support. If no terminal path covers $T_0$, apply the preceding argument to $T_0$ alone. Otherwise use $T_0\cup\{F\}$, minimizing the component of $F$ among paths covering $T_0$. Such paths are optimal since $|T_0|=H$, and any path retaining $T_0$ must still miss $F$. In both cases take $Y$ to be the path points in $U(T_0)$. They include all path neighbors of the targets on the path. Since the successors and crossing labels are in $T_0$, \eqref{eq:A1} gives $|U(T_0)|\ge |Y|+e_1+e_2+2z\ge2r-3$.
	
	\paragraph{The first interval.} We next show that
	\begin{equation}\label{br:first}
		N\ge3r-6,\qquad N\ge3r-5\quad\text{if }u\ge3 .
	\end{equation}
	Over all optimal paths and missed targets, let $l$ be the maximum number of neighbors of a missed target on the path. Let $d=r-l\ge2$. For the path under consideration, let $Y$ be the set of support points on it, $y=|Y|$ and $s=r-y\ge0$. If $l\le2$, take the smallest component as above. The $d$ or more exterior points of the missed target give $N\ge2r-3+d\ge3r-5$.
	
	For $l\ge3$ choose $F$ attaining $l$. Take the strict target successor of each direct hit except the last. The open gaps contain targets by insertion of $F$. Their successors have disjoint exterior sets, all avoiding the component of $F$. Indeed, joining $F$ to a successor through the component would allow us to insert $F$ at the corresponding direct hit. The same reasoning at a crossing excludes a connection from $F$ to the crossing label. Thus here we need no minimality of the component. By exchange each crossing label has at least $d$ exterior points. For any two successors,
	\begin{equation}\label{br:pair}
		e_i+e_j\ge r+s-3-z,\qquad
		N\ge y+d+e_i+e_j+zd\ge3r-l-3+z(d-1).
	\end{equation}
	
	Suppose $N\le3r-6$. If $l\ge4,\ d\ge3$, then $z\le(l-3)/(d-1)$ for every pair. Sum the first inequality in \eqref{br:pair} over all pairs and use $N\ge y+d+\sum_i e_i$. Since each degree occurs $l-2$ times, we obtain
	\[
	N-(3r-6)\ge\frac{l-3}{2}
	\left(r+s-5-\frac{l-1}{d-1}\right)>0
	\]
	since $r\ge7$ and $l-1\le r-4$. If $l=3$, equality follows from \eqref{br:pair}, and $e_1+e_2=d+s$ gives $e_i\le d$ since $e_j\ge s$.
	
	It remains to consider $d=2$. There are $l-1=r-3$ gaps, of which at most $y-l$ contain another support point. Every other gap is a single target step of exterior degree at least two, by substitution of $F$. For $y\le r-1$, the remaining successors each contribute at least one. Thus $N\ge y+2+2(r-3)-(y-l)=3r-6$. For $y=r$ this count still works unless some successor has degree zero. For such a successor, comparison with any other one in \eqref{br:pair} gives
	\[
	e_j+z\ge r-3,\qquad e_j+2z\le2r-8 .
	\]
	Hence $e_j\ge2$ and $N\ge r+2+2(r-4)=3r-6$. In all cases equality forces every successor degree to be at most two.
	
	At equality the exterior support is partitioned by the exterior sets of $F$ and the successors, each of size at most $d$. A component outside the path meets at most one part, since a connection between two successors closes the two-cut path, and a connection to $F$ inserts it. Since a missed target has at least $d$ exterior neighbors, its exterior neighborhood is exactly one part of size $d$.
	
	Two missed targets cannot fill the same part. Their direct hits together number at least $l+1$ by simplicity. If $d=2$, two consecutive support points can be assigned to opposite targets. Indeed at least $r-4\ge2$ points are common and at most one is outside the union, so some common point has a neighbor in the union in the order on $Y$. The open segment between two consecutive support points contains at most one target. Replacing it by a path through both missed targets and a common exterior point therefore gains a target. If $l=3$, take three successors from the union of the hits. Every two hits can be joined by one or both targets through their component. Its exterior part has size $d$. The two-cut count again applies, since every hit leads to one of these targets and a crossing is impossible when the link uses both. Thus by \eqref{br:pair} there are no crossings and each pair of degrees sums to at least $d+s$. Yet the three disjoint sets together have size at most $N-y-d=d+s$.
	
	If $l=3$, then there are two successor parts. If both have size $d$, then $2d=e_1+e_2=d+s$, so $s=d$ and $y=3$. Filling either would then duplicate that successor. Thus at most two targets are missed. For $d=2$, a missed target filling the exterior part of a successor $E$ must miss both path neighbors of $E$, by insertion. Hence $y=r$ and its only omissions are these two consecutive points. Use this target in place of $F$. There is at most one gap with extra points. All other gaps cost at least two each, exhausting the $2(r-4)$ available points. Thus there is such a gap, with a successor of degree zero in both orientations. By simplicity these two successors must be the same label. This is impossible, since $E$ has degree two outside the path and lies strictly between them in that gap. This proves \eqref{br:first}.
	
	\subsubsection{Descent and large fans}
	Assume \eqref{br:J} fails. By \eqref{br:first}, $u\ge r-3$ for $r\ge7$ if $u\le\theta$, and $u\ge4$ at rank six. For $1\le x<u,\ x\le\theta$ we have
	\begin{equation}\label{br:increment}
		J(u)-J(u-x)\le x+\max(1,R-\theta).
	\end{equation}
	In fact the floor increases at most once, and the rank-six correction changes by at most one.
	
	Take any terminal path $P$ of maximum expanded length. Among connected sets off $P$ containing a target, minimize the number $h$ of exits and then the order. Let $D$ be the resulting set, with $p'$ targets inside and $z$ at its exits. We have $h\ge3$. Let $q=4$ for $r=6$ and $q=\theta$ otherwise. Suppose $h\le q$. By Menger's theorem an interior target has an $h$-fan to $P$, since a smaller separator would enclose a target with fewer exits. Taking the final portions gives disjoint links from all exits to $P$, outside $D$.
	
	Order the exits by their hits. Among pairs consecutive in this order take one minimizing the maximum number $c$ of internal labels on an expanded passage through $D$ between the pair. We have
	\[
	(h-1)c+z\le B,\qquad c\ge\min(2,p').
	\]
	Indeed, compare each open interval with the corresponding passage and links. A marked exit on $P$ counts between intervals, and one off $P$ counts on at least one link. The second assertion uses the two prescribed targets property of minimal sets.
	
	\paragraph{Descending to a smaller set.} While $p'>c$, repeat the choice inside $D$ off a passage attaining $c$, counting exits in the entire piece. Let $h',z',c'$ denote the new parameters. Here $h'>h$ by minimality. After omitting the $h-2$ unused old exits we obtain $j=h'-h+2\ge3$ disjoint links to the passage by the same separator argument. Use these links to select the new pair. If $w$ linked starts are marked and are not the old passage ends, then
	\[
	(j-1)c'+w\le c,\qquad z'\le h-2+\min(z,2)+w .
	\]
	Thus $h'+c'\le h+c$ and
	\[
	(h'-1)c'+z'\le c+(h-2)(c'+1)+z\le(h-1)c+z.
	\]
	Here $c'+1\le c$, and the descent terminates since the set shrinks. Keep the unprimed notation for the final set.
	
	If initially $c\ge2$, then $h+c\le\lfloor B/2\rfloor+3\le\theta+1$, by $(h-1)c\le B\le\theta+1$ and $\theta\ge5$. For $r=6$, we have $B\le5$ and hence $h+c\le5$. If initially $c=1$ there is no descent and $h\le q$. In every case, erasing the $x=p'+z$ targets in the set and at its exits gives
	\[
	x\le c+z\le\left\lfloor\frac{B+3}{2}\right\rfloor\le\theta,
	\qquad
	W\ge r+\mathbf1_{\{p'\ge2\}}-h+z
	\ge x+\max(1,R-\theta),
	\]
	where $W$ counts the points inside covered by internal targets. Indeed, $2(c+z)\le B+z-(h-3)c\le B+3$, since $z\le h$ and $c\ge1$. At most $h-z$ points of the internal support lie outside, and the union of two distinct labels has size at least $r+1$. No remaining target meets these $W$ points. If $x<u$, induction and \eqref{br:increment} prove the claim.
	
	\paragraph{When the erasure reaches the excess.} Now $u\le x\le\lfloor(r+2)/2\rfloor$. The first interval leaves only
	\[
	(r,u,x)=(6,4,4),\ (7,4,4),\ (8,5,5).
	\]
	In each case $N\le3r-5$ and $W\ge r-1$. To see the latter, use $(h-1)p'+z\le r-1$ and $p'+z=x$. If $p'=1$, then $h-z\le r-2(x-1)\le1$. If $p'\ge2$, then $(h-2)p'\le r-1-x\le2$, so $h=3,\ p'=2,\ z\ge2$. The remaining $H$ targets have support at most
	\[
	N-W\le 2r-4 .
	\]
	This contradicts \eqref{br:reserve}, using any one erased target as the additional target. This argument applies at the last stage of the descent, even if the exits no longer link disjointly to the original path.
	
	\paragraph{Separating two large fans.} Thus every missed target on every longest expanded path has a fan with $q+1$ arms. We show that two such targets cannot lie in the same component off $P$. Indeed, $P$ has expanded length at most $2B<4q-2$. Suppose the centers are in the same 2-connected block of that component. Follow each arm backwards from its hit to the first vertex of the block. Call this vertex the root of the arm. In linear order group consecutive hits with the same unique root, placing any hit with two roots in its own group. A hit with two roots receives two arms. For a group of $s$ hits with a common root, at least one center differs from that root. At most one arm from that center can use the root, so the group receives at most $s+1$ arms. For $g$ groups and $g+e$ hits we obtain $2(q+1)\le2g+e$. Between adjacent groups we can select distinct roots. The two portions up to the block are disjoint, since an outside connection between distinct vertices of a block is impossible. A path of length at least two in the block joins the roots. Thus the gap has length at least four, while gaps within a group have length at least two. This gives length at least $4(g-1)+2e\ge4q$.
	
	Otherwise a cut vertex $w$ in the component separates the centers, which are nonadjacent. Take $q$ arms on each side avoiding $w$. If the sets of hits have $j<q$ common vertices, at most $2(q-j-1)$ gaps have both ends exclusive to one side. At least $(2q-j-1)-2(q-j-1)=j+1$ gaps remain. Each has length at least four, since we can join the opposite sides through $w$. Again the length is at least $2(2q-j-1)+2(j+1)=4q$. If the hit sets coincide, all their gaps have length at least four. The extra arm of the first fan ends at a new hit. If it avoids $w$, it can use the opposite side to reach each common hit through $w$. Otherwise its last portion from $w$ meets at most one side. In either case it gives distance at least three from each common hit. Inserting this hit into the order gives length at least $4(q-1)+2$, a contradiction.
	
	Among longest expanded paths maximize the number of targets used and then minimize the exterior degree $d$ of a missed target $F$. At least $L=\max\{0,2(r-d)-B-2\}$ steps have both ends in $F$, by counting consecutive pairs among at most $B+1$ defining points. Both ends of such a step are retained. Substituting $F$ preserves the expanded length, so the step it replaces must itself use a target. Its exterior set avoids that of $F$ by insertion, and the sets for different such steps are disjoint by reversal between them. After replacing any such step by $F$, its label is missed by a longest path with the same number of targets. Thus its exterior degree is at least $d$, and the fan separation just proved makes its exterior set disjoint from those of all other missed targets. There are at least $u$ missed targets on the original path. Counting their exterior neighborhoods, the $L$ exterior sets just found and the $r-d$ direct points yields
	\[
	N\ge r+d(u+L-1)
	\ge r+\min\{2(u+r-6),(r-1)(u-1)/2\}.
	\]
	For the second inequality use $L\ge(r-1-2d)_+$, concavity for $2\le d\le(r-1)/2$ and monotonicity thereafter.
	
	For $r\ge8$ and $r-3\le u\le\theta$ the last bound is at least $2r-1+u$, as is seen at $u=r-3$ (the interval is empty if $\theta<r-3$). For $r=6$, integrality yields $N\ge14$ at $u=4$ and $N\ge16$ at $u=5$. For $r=7$, the estimate suffices when $u=5$. When $r=7$ and $u=4$ a failure requires $N=16,\ d=3,\ L=0$, exactly four missed targets and only the four direct support points on the path. The path then uses $H$ targets. The property for two prescribed targets gives $H\ge2$. Every target step joins two support points, so each of these $H$ steps has both ends in $F$. Counting their exterior sets as above yields $N\ge16+3H>16$, a contradiction. Finally at $u=\theta+1$ both expressions give at least $3r-1=J(\theta+1)$ since $\theta\ge5$. Thereafter a full period of $\theta$ increments gains at least $2\theta\ge R$, and each individual increment gains at least one. This proves \eqref{br:J} and \eqref{br:goal}.
	
	\subsubsection{Adding the pieces}
	We return to $G+ab$ with distinguished edge $ab$. Mark all labels. While any mark remains, choose an inclusion-minimal connected set $D$ off the original terminals containing a mark and having exactly two exits. A component off the terminals containing a mark is a candidate. Delete $D$, join its exits by a virtual edge and erase the marks in $D$ and at its exits. Allow parallel edges. On each side, joining the exits makes the graph 2-connected, since excursions through the opposite side can be shortened to this edge. We allow the final graph on two vertices with parallel edges. All remaining marks retain their original incidences. By minimality the deleted side, with the exits joined, is a piece of the kind considered above.
	
	Each virtual edge may expand through its deleted set along any passage, recursively expanding earlier virtual edges. These expansions have disjoint interiors outside the current graph. Moreover the exits can be linked disjointly to the original terminals on the retained side, allowing trivial links. This follows from Menger's theorem after joining the exits. The links cannot use either the new edge or the distinguished edge. Consequently every expanded passage extends to an original terminal path as required in the support argument.
	
	At step $i$ let $W_i$ denote the number of deleted points. Let $v_i,\rho_i$ be the integers satisfying $W_i=v_iR+\rho_i$ and $0\le\rho_i<R$. Let $x_i$ be the number of marks erased, including marked exits, and let $a_i$ be the maximum number of these marks on a passage through this piece, including its ends. Then
	\begin{equation}\label{br:pieces}
		\begin{aligned}
			v_i=0&\quad\Longrightarrow\quad W_i=R-1,\quad x_i=1,\\
			v_i\ge1&\quad\Longrightarrow\quad x_i\le\theta(v_i-1)+a_i .
		\end{aligned}
	\end{equation}
	Indeed the support of the internal marks has size at most $W_i+2$. For $v_i=0$, both exits must be points and simplicity permits only one internal mark. Otherwise, if $s_i$ exits are marked, apply \eqref{br:goal} with $m=x_i-s_i,\ H=a_i-s_i$. The support has size at most $(v_i+1)R+1$, proving the assertion.
	
	\paragraph{A path using the full allowance.} Assign to the new edge all labels erased at this step, together with the assignments of all virtual edges incident with the deleted set. These are the edges it absorbs. Current assignments are disjoint. The region represented by a virtual edge consists of the set deleted at its creation and the regions of the absorbed edges. Different current regions are disjoint and avoid the current vertices. Let the weight of an edge be the maximum number of its assigned labels on an expansion, counting the ends if assigned. Its weight is at least $a_i$ and at most $B$.
	
	Absorbing an edge of weight $w$ gives weight at least $w+1$. Indeed there is a passage using that edge, by a common cycle with the distinguished edge of the piece. Suppose no such passage visits an internal mark. Among these passages choose one for which a component off the passage containing a mark has minimum order. It has at least three contacts. Reroute across an open gap avoiding the prescribed edge. This gains a mark or reduces the component, a contradiction. Expand the prescribed edge to realize its weight.
	
	At most one current edge has weight $B$. To see this, observe that deleting $a,b$ leaves the current graph connected whenever it has any interior vertices. Each old path avoiding $a,b$ shortens to one still avoiding them. Expand an edge of weight $B$ to attain its weight and extend this path to the original terminals. Since all $B$ labels on that path are assigned to the edge, each end is an original terminal or an assigned label adjacent by an incidence to the corresponding terminal. Indeed the extending links have no labels to spare, and labels assigned to an edge lie only in its region or at its ends. An edge joining $a,b$ could be created only by deleting the whole interior.
	
	If two such edges coexist, their nonterminal end sets are therefore nonempty and disjoint. Join these sets by a shortest path off $a,b$, keeping its interior off both sets. Start from the terminal opposite the chosen end of the first edge and traverse its whole expansion. Follow the joining path. At the second edge one can reach either terminal, directly or through that edge, so finish at the other terminal. The second chosen end is an additional label. Expanding the joining path now gives at least $B+1$ labels, impossible.
	
	\paragraph{Rounding.} Let $V=\sum_i v_i$ and $z=|\{i:v_i=0\}|$. The first step with $v_i=0$, if any, absorbs a virtual edge. Otherwise there would be no previously erased label inside, since each surviving erased label is an end of an assigned edge. Similarly an internal point formerly adjacent to a deleted label would be an end of a virtual edge. Both exits being points, the $R-1$ internal points would have had degree one originally. In particular $V\ge1$.
	
	Let $c=\min(B,\theta)$. Then
	\[
	\sum_{v_i>0}(a_i-c)\le B-c-\mathbf1_{\{z>0\}} .
	\]
	If $B\le\theta$ all summands are nonpositive. Otherwise $B=\theta+1$, and a positive summand creates an edge of weight $B$, which is unique and cannot be absorbed. Assume $z>0$. If a summand is negative, the desired saving of one already follows. Otherwise the first step of quotient zero absorbs an edge of weight at least $c$, which is impossible for $B\le\theta$ and creates the unique full weight without a positive summand for $B=\theta+1$. This proves the inequality.
	
	Using $c\le\theta$ and at least one positive quotient in \eqref{br:pieces}, we obtain
	\[
	M\le\theta(V-1)+B+\max(0,z-1).
	\]
	Since $\lfloor p/R\rfloor-V\ge\lfloor z(R-1)/R\rfloor \ge\lfloor z/2\rfloor$, the surplus is absorbed by rounding. This proves \eqref{br:main}.\hfill$\square$
	
	\subsection{Two sharp bounds at density one}\label{full:density}
	For point terminals $a,b$, let $p$ be the number of other points and $m$ the number of labels. Assume that adding $ab$ makes the graph 2-connected and that deleting the ends leaves a connected graph. Suppose every label has degree at least $d\ge3$, and labels of degree $d$ have distinct neighborhoods. If each passage has at most $d-1$ labels, then \hyperref[eq:D+]{(D+)} with $c=d-1,\ \beta=1$ yields $p+2\ge m+2$. We need the equality case and a bound when the passage may use one further label.
	
	\subsubsection{Equality at density one for two terminals}
	\paragraph{The equality case.}\phantomsection\label{lem:unit-density} Let $d\ge4$, and let $a,b$ be distinct points in a bipartite incidence graph on labels and points. Adding the edge $ab$ makes the graph 2-connected. Suppose every label contains at least $d$ points, no two labels of size $d$ are equal, and deleting $a,b$ leaves a connected graph. If the number $m$ of labels equals the number of points other than $a,b$ and every $a,b$ path has at most $d-1$ labels, then $m=d-1$. Thus the labels are supported on $d+1$ points.
	
	For a family $S$ of labels, let $N(S)$ denote its support. We call $|N(S)|-|S|$ its surplus. We use the strict density-one bound in the following form. A minimal nonempty $S$ with $|N(S)|\le |S|+1$ supports a path of at least $d$ labels between any two of its points. Indeed, the support graph is 2-connected. A separation at a point would give two smaller label sets, each having at least two more points than labels, with at most one point in common. A separation at a label would leave at most two more points than labels in total, whereas each label-bearing component has surplus at least two and an isolated point contributes one. The same count excludes disconnection. If all paths between the specified points had at most $d-1$ labels, \hyperref[eq:D+]{(D+)} with $\beta=1$ would imply $|N(S)|\ge |S|+2$, a contradiction. Consequently, such an $S$ cannot occur here. Two disjoint paths from $a,b$ to this support graph, stopped at their first contacts, reach distinct points, since every neighbor of a label of $S$ is already inside. Splicing gives a forbidden path. Throughout the proof we allow trivial connecting paths.
	
	Take a minimal nonempty label set $T$ with $|N(T)|=|T|+2$. It exists by the hypothesis on $m$. Every proper nonempty subset has at least three more points than labels. Its incidence graph $B$ on $T\cup N(T)$ is 2-connected by the same separation count, now with surplus three on proper label subsets. Let $h=|T|$. A singleton is impossible. Two distinct labels cover at least $d+1$ points, so $h\ge d-1$.
	
	We prove by induction on $d$ that if $h\ge d$, any two distinct points $u,v$ in $B$ have a path with at least $d$ labels. First suppose $h=d-1$. We show that some path from $u$ to $v$ uses all $d-1$ labels. Indeed, each label misses at most one point of $N(T)$, and each point is missed by at most one label. Order the labels so the first contains $u$ and the last contains $v$. Each consecutive pair has at least $d-3$ possible connectors off $u,v$. For the $d-2$ pairs together the union has size at least $d-2$, since two distinct consecutive pairs cannot both miss the same two points. Hall's theorem gives the desired path.
	
	\paragraph{The base $d=4$.} Suppose $h\ge4$ and every $u,v$ path has at most three labels. Let $P=N(T)\setminus\{u,v\}$ and $P_f=f\cap P$. In the incidence graph on $T,P$ every proper nonempty subset of labels sees at least one more point than its size. The two parts have equal size, so the same strict expansion holds from the point side by complementation. In particular this graph is 2-connected. Indeed, after deleting one vertex, every component has more vertices in the opposite part than in the part of the deleted vertex. Since the total difference is one, only one component remains.
	
	Let $L,R$ be the sets of labels containing $u,v$, respectively. Both sets have size at least two. Choose distinct $x\in L$, $y\in R$. Let $A=P_x$ and $D=P_y$. Every vertex of the incidence graph on $T,P$ lies on an $x,y$-path. Such a path has at most three labels, so $A\cup D=P$, and every other label $f$ has distinct connectors $p\in A\cap P_f$, $q\in D\cap P_f$. We claim that for any two distinct $f,g$ outside $x,y$, at most one of $u,v$ belongs to $f\cup g$.
	
	If $P_f,P_g$ are disjoint, take $z\in D\cap P_g$ and $w\in A\cap P_g$. The paths
	\[
	x,p,f,q,y,z,g\qquad\hbox{and}\qquad y,q,f,p,x,w,g
	\]
	exclude $v$ and $u$, respectively, from $g$. By symmetry the same holds for $f$. Otherwise choose $z\in P_f\cap P_g$. The union of the two traces has size at least three by the surplus condition. Choose distinct $p\in P_f\setminus\{z\}$ and $q\in P_g\setminus\{z\}$. The path $x,p,f,z,g,q,y$ and the version interchanging $x,y$ force $p,q$ both into $A\setminus D$ or both into $D\setminus A$. Take the former case by symmetry. Varying either connector while holding the other fixed shows that all points of $(P_f\cup P_g)\setminus\{z\}$ belong to $A\setminus D$. Hence $z\in D$. The paths $y,z,f,p,x,q,g$ and $y,z,g,q,x,p,f$ exclude $u$ from both labels, proving the claim.
	
	Thus at most one terminal occurs among all labels other than $x,y$. This holds for every such choice of $x,y$. Suppose $|L|\ge3$. If $|R|=2$, choose $x\in L\setminus R$. If $|R|\ge3$, any $x\in L$ suffices. After choosing $y\in R\setminus\{x\}$, both terminals still occur among the remaining labels, a contradiction. The same applies with $L,R$ interchanged. When both sizes are two but $L\ne R$, take $x\in L\setminus R$ and $y\in R\setminus L$. Thus $L=R=\{x,y\}$. The other $h-2$ labels have support in the $h$ private points, contradicting the surplus of three.
	
	\paragraph{The induction step.} Let $d\ge5$, $h\ge d$, and suppose all $u,v$ paths use at most $d-1$ labels. In $B-u$ all labels have size at least $d-1$, and equal labels of size exactly $d-1$ cannot occur since both would have lost $u$. All points have degree at least two. If $B-u$ has a cutvertex, take an end block $F$ with attachment $q$ whose interior avoids $v$. It is nontrivial by minimum degree. Some interior label $x$ is adjacent to $u$ in $B$, by 2-connectivity. Let $W$ be the set of labels of $F$ other than $x,q$, and let $Y_F$ be its point set. Let $\epsilon=1$ if $q$ is a label and $\epsilon=0$ otherwise. The labels outside $F$ are nonempty and avoid all its interior points. Their surplus of at least three in $B$ gives
	\[
	|Y_F|-(1-\epsilon)\le
	h+2-\big(h-|W|-1-\epsilon+3\big)=|W|+\epsilon.
	\]
	Hence $|Y_F|\le |W|+1$, and $W$ is nonempty since $x$ has at least $d-1$ neighbors in $F$. All labels of $W$ retain their entire supports in $B-u$. Apply the strict bound at rank $d-1$ to a minimal dense subset of $W$ as at the start of the proof. Take disjoint paths in $F$ from $x,q$ to the support graph of this subset, stopping at their first contacts. Both contacts are points since all neighbors of the selected labels are already in the support graph. This gives an $x,q$ path with at least $d-1$ internal labels. Adding $ux$ and a path from $q$ to $v$ off the interior of $F$ is a contradiction.
	
	We may therefore take $B-u$ 2-connected. Fix any label $x$ incident with $u$ and let $J=B-\{u,x\}$. It has $h-1$ labels and $h+1$ points. Every nonempty label subset in $J$ has surplus at least two, by the strict surplus in $B$ before deletion of $u$. There are no isolated points, and this count excludes both a disconnection and a cut at a point. Choose a minimal nonempty family $C$ of surplus two in $J$ and let $Y_C=N_J(C)$. Its support graph is 2-connected as for $T$. By the induction claim at $d-1$, every two points of $Y_C$ have a path of at least $d-2$ labels in this graph, and at least $d-1$ if $|C|\ge d-1$. Connect $x,v$ disjointly to this graph in $B-u$. Restoring $ux$ adds the label $x$. If $|C|\ge d-1$, or if the connection from $v$ contains another label, we obtain at least $d$ labels. Thus $|C|=d-2$ and $v\in Y_C$. If $x$ had a neighbor outside $Y_C$ in $B-u$, this neighbor could reach $Y_C\setminus\{v\}$ in $J-v$ by the absence of a point cut. Stopping at the first contact adds at least one label to the connection from $x$, again a contradiction. Thus $N_B(C\cup\{x\})\subseteq Y_C\cup\{u\}$. Its surplus is at most two, so $C\cup\{x\}=T$. This contradicts $h\ge d$ and completes the induction claim.
	
	Disjoint connections from $a,b$ to $B$ now force $h=d-1$ and $a,b\in N(T)$. Let $Q=N(T)$. Then $|Q|=d+1$. Consider a path with distinct ends in $Q$, at least one internal point, all internal points outside $Q$ and all labels outside $T$. Its end pair must be $\{a,b\}$. Otherwise we can place the ends consecutively in a spanning $a,b$-path on $Q$ and replace the corresponding step by this path. The other $d-1$ steps admit distinct representatives in $T$. Each pair has at least $d-3$ choices, two different pairs cannot both lose the same two labels, and no label misses all $d-1$ steps since it omits at most one point and $d-1\ge3$. Hall's theorem now yields a path with at least $(d-1)+2=d+1$ labels, a contradiction.
	
	If there were a point outside $Q$, connectedness after deleting $a,b$ would give a component outside $Q$ with a label $f$ meeting $w\in Q\setminus\{a,b\}$. Here components use exterior points and all labels containing one. There is another label $g$ in that component meeting $Q$, since otherwise deleting $f$ separates the exterior. If such a $g$ has a contact different from $w$, a path between $f,g$ through exterior points extends to the forbidden path. Otherwise all the other contacts are $w$, so $f$ has a second contact by 2-connectivity after deleting $w$. Use that contact with $w$ on $g$ for the same contradiction. All points therefore belong to $Q$, proving $m=d-1$.
	
	\subsubsection{One additional label on a passage}
	\paragraph{Allowing one further label.}\phantomsection\label{lem:even-special-two} Let $d\ge4$, and let $a,b$ be two point terminals in an incidence graph of a simple $d$-uniform hypergraph. Suppose adding $ab$ gives a 2-connected graph, deleting $a,b$ leaves a connected graph, and every $a,b$ path uses at most $d$ labels. If there are $p$ private points and at least $p+1$ labels, then $p=d-1$. In particular there are at most $p+2$ labels, with equality only for the complete family on $d+1$ points.
	
	A label family $T$ will be called minimal in this proof if $|N(T)|\le |T|+1$ and no proper nonempty subfamily satisfies this inequality. As in the proof of \hyperref[lem:unit-density]{the equality case}, its incidence graph is 2-connected, $|N(T)|=|T|+1$, and each proper nonempty subfamily has surplus at least two. We allow label sizes at least $d$ with no two labels of size $d$ equal in the following induction.
	
	\phantomsection\label{base:dense-path}
	\emph{Paths in a minimal family.} Let $d\ge3$. Any two distinct points $u,v$ of $N(T)$ are joined in $T$ by a path of at least $d$ labels. If $|T|>d$, they are joined by a path of at least $d+1$ labels, with only the following possible exception. At $d=3$ the family may consist of the triples $\{u,v,y\}$ for every other point $y$ together with a single label containing all these other points. We prove this by induction on $d$.
	
	Let $m=|T|$, $P=N(T)\setminus\{u,v\}$ and $P_f=f\cap P$. Thus $|P|=m-1$. \hyperref[eq:D+]{(D+)} with $c=d-1$ and $\beta=1$ guarantees a $u,v$ path of at least $d$ labels. Assume $m>d$ and that every $u,v$-path in $T$ uses at most $d$ labels. Every proper nonempty label set $U$ satisfies $|P(U)|\ge |U|$, with $P(U)$ the union of its traces $P_f$. The incidence graph on $T,P$ is therefore connected. Otherwise summing this inequality over its components would yield $|P|\ge m$.
	
	\paragraph{A singleton trace at $d=3$.} Suppose $h=\{u,v,z\}$. Every path from $z$ to a first contact in $\{u,v\}$ avoiding $h$ has at most two labels, by prepending $h$ at the other terminal. Identify $u,v$ to one point $c$. The resulting graph is 2-connected by the connectedness just proved and 2-connectivity before identification. Each incidence outside $h$ lies on a common cycle with $zh$. Since $h$ now has just the neighbors $z,c$, the rest of that cycle is a $z,c$-path avoiding $h$. Call a remaining label left if it contains $z$, and right if it meets $\{u,v\}$. Every label has at least one type, and every $y\in P\setminus\{z\}$ sees distinct labels of the two types.
	
	Delete $h,z,c$ to obtain $J$. It has $m-1$ labels and $m-2$ points. Every proper nonempty label subset in $J$ sees at least its size in points, by adjoining $h$ before applying the surplus condition. Therefore $J$ is connected. Every point has at least two neighbors. Two points cannot both have the same two labels as their entire neighborhoods, by applying the inequality in $J$ to the remaining $m-3\ge1$ labels.
	
	Let $f$ meet two distinct points $y,w$ in $J$. For any distinct labels $g$ at $y$ and $j$ at $w$, both different from $f$, the path $g,y,f,w,j$ forces $g,j$ to be of the same single type. Such a choice exists by the preceding paragraph. Comparing all choices shows that all other neighbors of $y,w$ have the same single type. This conclusion extends to all the points of $f$ by varying $y,w$. Every point of $J$ meets a label of degree at least two in $J$, by connectedness. It follows that each point has degree two. Indeed one of its two required types can only come from the label $f$ of degree at least two. If there are two other incident labels, they have the same single type. If either has degree at least two in $J$, applying the same argument to it contradicts the two required types on the other neighbors. Otherwise both have degree one and violate the inequality for a pair of labels in $J$.
	
	Suppress the points of $J$. Consecutive labels must permit opposite types, while ends of every two-edge simple path have the same single type. Hence there is no triangle and no simple three-edge path, the latter giving too long a $z,c$ path. The resulting connected graph has $m-1$ vertices and $m-2$ edges. It is therefore a tree, and the absence of a three-edge path makes it a star. Its leaves have one point in $J$, so they are right only and are the triples $\{u,v,y\}$. Its center contains all points of $P$. This proves the stated exception.
	
	\paragraph{No singleton trace.} The argument now covers all $d\ge3$. Delete any label $x$ and the two terminals. Every component of the remaining graph has equally many points and labels, by summing $|P(U)|\ge |U|$. In each choose a minimal nonempty $C$ with $|P(C)|=|C|$. The graph on $C,P(C)$ is 2-connected by strict expansion in both directions as in \hyperref[lem:unit-density]{the equality case}. It has at least two labels since the traces are nonsingletons. Since $|N(C)|\ge|C|+2$ and $|P(C)|=|C|$, both terminals meet $C$.
	
	For any $y\in P(C)$ there is a path from $y$ to $v$ through $C$ avoiding $u$ of at least $d-1$ labels. For $d\ge4$ apply \hyperref[eq:D+]{(D+)} to $C$ with $u$ removed, with parameters $d-1,d-2,1$ for the degree, path bound and slope. Indeed, adding $yv$ yields a 2-connected graph, and the labels of size $d-1$ are distinct since they all lost $u$. A path bound of $d-2$ would require at least $|C|+2$ points, whereas $|P(C)\cup\{v\}|=|C|+1$. For $d=3$, take a path of at least three incidence edges from $y$ to a label meeting $v$ in the 2-connected graph on $C,P(C)$. The same conclusions hold with the terminals interchanged.
	
	If there were at least two components, join $x$ through one to the first point in its chosen $P(C)$ and do the same in the other. Extending toward opposite terminals gives at least $2d-1$ labels, impossible. Fix now $x$ incident with $u$. If $x$ has any private neighbor outside $P(C)$, this neighbor can reach $P(C)$ in the connected remainder. Prepending $ux$ and extending from the first contact to $v$ gives at least $1+1+(d-1)$ labels. Consequently $P_x\subseteq P(C)$, so $C\cup\{x\}$ has surplus at most one, forcing $C=T\setminus\{x\}$.
	
	For $d=3$, fix a label $f\in C$ meeting $v$. For every $y\in P_x$, all $y,f$ paths on $P,C$ have at most three incidence edges. By 2-connectivity each vertex lies on such a path. Thus all labels other than $f$ meet $y$ and all points other than $y$ meet $f$. Deleting $y,f$ leaves no three-edge path, which would extend to five edges. Each component left is balanced by strict expansion on both sides, hence is a single edge. Since $|P|\ge3$, the only point seeing every label other than $f$ is $y$. This contradicts $|P_x|\ge2$.
	
	For $d\ge4$, the family $C$ with $u$ removed has surplus one and is minimal. Indeed a proper subfamily of surplus at most one after deleting $u$ must miss $v$ by strict expansion on $C,P$. Take a minimal such subfamily. It supports a path with at least $d-1$ labels between any two of its points, by the strict bound. For $y\in P_x$, connect $y,v$ disjointly to its support graph in the graph on $C,P\cup\{v\}$ augmented by $yv$. The connection at $v$ adds at least one label, and prepending $uxy$ gives a contradiction. Thus we may apply induction to $C$ with $u$ removed and terminals $y,v$, since all these paths have at most $d-1$ labels. Its size is $m-1>d-1$. The only possibility is the exceptional family at $d-1=3$. This exception cannot occur for two distinct choices of $y\in P_x$. Indeed, in the exceptional family for $y,v$, take three distinct other points $y',z,w$, with $y'\in P_x$. Travel from $y'$ to $y$ on the triple at $y'$, then to $z$ on its triple, to $w$ on the center and to $v$ on the last triple. This proves the claim.
	
	Choose a minimal family $T$ in the original graph, possible by the edge count. Disjoint connections from $a,b$ to its support graph end at points. The strict bound inside it gives at least $d$ labels, so both connections are trivial. The claim gives $|T|=d$, hence $|N(T)|=d+1$. As in the last paragraph of \hyperref[lem:unit-density]{the equality case}, any passage through exterior points with an endpoint in $N(T)\setminus\{a,b\}$ can be inserted in a spanning $a,b$ path on $N(T)$. Any $d-1$ of the $d$ internal labels suffice for the other steps, by the same application of Hall's theorem. This gives at least $d+1$ labels and is impossible. Connectedness after deleting $a,b$ now forces all points into $N(T)$ as there, proving the claim.
	
	\subsection{Rank four at length nine}\label{uni:k49}
	\subsubsection{Deletion at the odd boundary}\label{uni:k37}
	
	\phantomsection\label{ranks:deletion}
	Take $r\ge3,\ k=2r+1$ and $n\ge k$. We show that we can reduce the order to $2r-1$ by successively deleting a point and at most $r$ incident labels at each step. Even if the surviving family ceases to be 2-connected, we may use the original incidence graph to join its parts.
	
	Suppose a remainder on $p\ge2r+1$ points with $m$ labels has minimum point degree at least $r+1$. Since $rm\ge(r+1)p$, we have $m>p$. If the remainder is 2-connected, the theorem of Kostochka, Luo and McCourt~\cite[Theorem~7]{KLM} with degree parameter $r+1$ yields a Berge cycle of length at least $\min\{2r+2,p,m\}\ge2r+1$, a contradiction.
	
	Otherwise take two end blocks, in different components if possible. A single-block component qualifies. No end block is a bridge, by the degree bounds on both sides. In each block keep all labels except a possible cut label. Each retained label has all its neighbors in the block. On $q$ points there are at least $q$ retained labels. Indeed if the cut vertex is a label, each point retains at least $r$ incidences. If it is a point, the incidence count is at least $(r+1)(q-1)+2\ge rq$, since $q\ge r$. With no cut vertex the count is at least $(r+1)q$.
	
	In each block choose a minimal nonempty family $T$ of retained labels whose union $N(T)$ has size at most $|T|+1$. By the \hyperref[base:dense-path]{minimal-family argument} with $d=r$, any two points of $N(T)$ can be joined through $T$ using at least $r$ labels.
	
	The two supports meet in at most one point. If disjoint, take two vertex-disjoint links in the original incidence graph, trimmed to have interiors off both supports. If they meet at $z$, use $z$ as one link and take a shortest link between the remaining sets in the original graph minus $z$. Neither link uses a label of either family, since all the points of such a label belong to the same support. Joining the ends in each support gives a cycle using at least $2r$ labels in the supports and at least one more on the links.
	
	For $p=2r$, the degree condition $\delta\ge\binom r{r-1}+1=r+1$ would imply Hamilton-connectedness by the theorem of Kostochka, Luo and McCourt~\cite[Theorem~1.4(1)]{KLMH}. In the original incidence graph an ear through an outside point would then close a spanning path on these $2r$ points. Each ear label contains an exterior point, so none occurs on the spanning path. The resulting cycle has at least $(2r-1)+2=2r+1$ labels, a contradiction. This proves the deletion assertion.
	
	\subsubsection{The target bound}
	For $n\ge9$ the asserted value is
	\[
	E_{4,9}(n)=
	\begin{cases}
		37,& n=9,10,\\
		39,& n=13,\\
		4n-15,&n=11,12\ \text{or}\ n\ge14 .
	\end{cases}
	\]
	Indeed, $L=4n-15$, and for $n\ge11$ the six-point construction gives at most $15+(n-6)<L$. The seven-point construction gives $37$ at orders nine and ten. Thereafter it is available only at $n=7+3j$, $j\ge2$, where $35+2j-L=22-10j$ is positive only for $j=2$.
	
	Suppose an admissible family $H$ exceeds this value. Make it edge-maximal. In particular,
	\[
	e(H)\ge4n-14,\qquad e(H)\ge38\ \text{if } n=9,10,\qquad
	e(H)\ge40\ \text{if }n=13.
	\]
	We first show that deleting points at cost at most four per point leaves a dense seven-set. All connections between different parts of a remaining family will be taken in the original incidence graph.
	
	\subsubsection{Deleting points without a connectivity assumption}
	Apply the \hyperref[ranks:deletion]{deletion argument at $k=2r+1$} with $r=4$. We obtain a seven-set supporting at least
	\[
	e(H)-4(n-7)\ge14
	\]
	labels.
	
	\subsubsection{Cyclic orders on seven points}
	
	We apply the extension test of Section~\ref{uni:complete} to a set of $9-\ell$ points. Up to $\ell$ prescribed steps forming a nonempty linear forest must extend to a cyclic order with distinct internal representatives for the other steps. A set passing this test is complete by edge-maximality.
	
	In particular no seven-set passes. By the two-label count of Section~\ref{uni:complete}, a complete seven-set would give $35+2=37$ labels at $n=9,10$. For $n\ge11$ it would force $3\mid(n-7)$ with exactly $35+2(n-7)/3$ labels. Both possibilities were excluded above.
	
	We show that at least fourteen labels on seven points with minimum point degree at least five suffice for the test. Fix one or two prescribed pairs. Form the graph $D$ of pairs of codegree at most one among these labels. If a point were incident with three such pairs, at most three labels through it would contain any of the other ends. Only one further label through it could avoid all three ends. This contradicts the minimum degree condition. Thus $\Delta(D)\le2$. For each subgraph of $D$ with $b$ edges, all but at most $b$ labels are independent four-sets of that subgraph. On seven points a path of order five has eight independent four-sets, a triangle and a disjoint edge have six, and a four-cycle and a disjoint edge have four. Even after adding the respective edge counts these are fewer than fourteen. Hence $D$ is a linear forest, a triangle with isolates or a four-cycle with isolates.
	
	Allow all pairs outside $D$ and the prescribed pairs. If a cycle of forbidden pairs remains, allow one more of its pairs of positive codegree. Such a pair exists since a triangle and a four-cycle have only thirteen and ten independent four-sets, respectively. The remaining forbidden pairs form paths. Allow their end edges successively. At each addition the two ends have degree sum at least $5+4=9$ in the available graph. Once the graph is complete, choose a cyclic order containing the prescribed pairs. Undo the additions of end edges in reverse order. If a removed edge is used, open the cycle there to obtain $v_1,\ldots,v_7$. For at least $9-6=3$ indices $i$, both $v_1v_{i+1}$ and $v_iv_7$ are available after removal, by intersecting the two sets of favorable indices in $\{1,\ldots,6\}$. At most two steps $v_iv_{i+1}$ are prescribed. A reversal at one of the other favorable steps closes the path and preserves all prescriptions. In the resulting order the only possible unprescribed edge of $D$ is the extra pair allowed on a cycle of $D$.
	
	\paragraph{A linear forest.} If $D$ is a linear forest, every unprescribed step has at least two representatives. Any three steps include two disjoint pairs. These share at most one label, so their union has at least three choices. Four steps form paths of orders $5,\ 4+2,\ 3+3$ or $3+2+2$ apart from isolates. They have $8,6,7,4$ independent four-sets, respectively, by choosing $i$ nonconsecutive points on a path of order $h$ in $\binom{h-i+1}{i}$ ways. Thus any four or more steps see at least six labels and at most six steps need representatives. Hall's theorem applies.
	
	\paragraph{A cycle.} Reserve a label for the extra allowed cycle pair if that pair is used. For the other unprescribed steps use only labels independent in $D$. For a four-cycle at most four labels contain a cycle edge. Thus at least $14-4=10$ labels are independent four-sets, so all ten such sets are present. A diagonal admits three choices of two isolates. A pair from a cycle point to an isolate can be completed with both remaining isolates or with the opposite point and one more isolate. A pair of isolates has even more choices. Thus each step has at least three choices and each label covers at most three steps, giving Hall's condition.
	
	For a triangle, at least $14-3=11$ labels are independent four-sets. Thus at most two of the thirteen such sets are missing. At a triangle vertex one required step to an outside point has three independent choices before losses, and two such steps have four together. Different triangle vertices use disjoint families. Any step between two outside points has $1+3\cdot2=7$ independent choices before losses. Hence Hall's condition holds for every subcollection of at most five steps. If six remain, there is just one prescription and no extra cycle pair is used. At each triangle vertex at least one unprescribed step to an outside point remains. One such step at each vertex gives at least $3\cdot3-2=7$ choices in their union. This proves the seven-point test.
	
	\subsubsection{The last deletion}
	
	When $n=9,10$ the seven points left by deletion support at least $38-12=26$ labels, so their minimum degree is at least $26-\binom64=11$, a contradiction. For $n\ge11$ the test again gives a contradiction if the minimum degree is at least five. Otherwise deleting a point of degree at most four leaves at least ten labels on six points $Q$.
	
	We show that $Q$ passes the extension test with $\ell=3$. Choose any cyclic order containing the prescribed forest. At most five of the fifteen possible labels are missing. One unprescribed pair retains at least one of its six choices and two have at least $12-3-5=4$ together. Three or more include disjoint pairs, so see at least $12-1-5=6$ labels in total. Since at most five steps remain, Hall gives distinct representatives.
	
	Consequently $Q$ is complete. No seven-set is complete, since it would pass the test. Applying \eqref{all:exterior} with $q=n-6\ge5$ gives
	\[
	e(H)\le15+\max\{2\lfloor q/2\rfloor,3\lfloor q/3\rfloor\}
	\le15+q=n+9<4n-14 .
	\]
	This last contradiction proves the upper bound.
	
	\subsection{The first orders and the reduction to a fixed circumference}
	\subsubsection{A matching bound for the first orders}\label{all:core}
	From now through Section~\ref{small:boundary}, assume $r\ge5$. Take an edge-maximal family. Sections~\ref{uni:complete} and~\ref{j:core} settle the case of a complete set of at least $k-3$ points. We can therefore assume none is present. We start with $k\le2r+2$.
	
	We prove
	\begin{equation}\label{all:matching}
		e(H)\le\frac{(k-1)(n-1)}2+
		\max\left\{0,\binom{k-4}r-\binom{k-4}2\right\}.
	\end{equation}
	Choose a maximum matching between labels and the pairs they contain. Let $G$ be the graph of matched pairs. Every cycle of $G$ lifts to a Berge cycle. Hence $e(G)\le(k-1)(n-1)/2$ by the Erd\H{o}s--Gallai cycle theorem. In the bipartite matching graph direct matched edges toward labels and the others toward pairs. From the unmatched labels reach a family $\mathcal R$ of labels and a graph $D$ of pairs. Each reached pair is matched to a reached label, since a directed path to an unmatched pair would augment the matching. The graph $D$ is the union of the cliques given by $\mathcal R$, and
	\[
	e(H)=e(G)+|\mathcal R|-e(D).
	\]
	We may suppose $\mathcal R\ne\varnothing$.
	
	Every nontrivial block $W$ of $D$ is 2-connected, since each edge belongs to a clique on $r$ points. The label representing each edge lies entirely in this block. Let $x$ have degree $d$ in $W$. We claim that at least $d+1$ reached labels of $W$ contain $x$. Otherwise the $d$ distinct labels matched to the edges of $W$ at $x$ are the only reached labels of $W$ through $x$. Take a shortest directed path from an unmatched label to this set of $d$ labels. The last pair on the path contains $x$, so the preceding label also contains $x$ and belongs to $W$, contradicting minimality. Thus $d+1\le\binom d{r-1}$, so $\delta(W)\ge r+1$. By Dirac's circumference theorem $r+2\le v=|W|<k$.
	
	Prescribe $i$ steps forming a linear forest, $1\le i\le k-v$. Add those edges to $W$. If there is no spanning cycle through them, add missing edges one at a time until such a cycle first occurs. Cutting at the last edge $xy$ leaves a spanning path. Before the last addition, the degree sum at the ends of the path was at least $2(r+1)\ge k\ge v+i$. Thus at least $i+1$ path edges permit a crosswise closure by reversing one segment. Choose one outside the prescribed steps, a contradiction. Representatives of all other steps lie in $W$. The ear argument makes this set complete and excludes $v=k-1$.
	
	Two such blocks cannot coexist. If disjoint, join them by two vertex-disjoint paths in the incidence graph, trimmed to first contacts. If they share a point, join them by a path avoiding that point and use the common point as the second connection. Each block has a spanning path between the chosen ends with internal representatives, by prescribing the step between the ends and then removing it. The connecting paths cannot use a label internal to either block. Joining the two spanning paths by the connecting paths yields a cycle with at least $2(r+2)-1>k$ points, a contradiction. Consequently a single block contains every reached label, and $v\le k-4$. Now
	\[
	|\mathcal R|\binom r2\le e(D)\binom{v-2}{r-2}.
	\]
	Since $|\mathcal R|>e(D)$, we have $v\ge r+3$. Since $e(D)\le\binom v2$, we obtain $|\mathcal R|-e(D)\le e(D)\bigl(\binom{v-2}{r-2}/\binom r2-1\bigr)\le\binom vr-\binom v2$. The latter difference increases for $v\ge r+2$, proving \eqref{all:matching}.
	
	For $k\le n\le k+r-3$ compare \eqref{all:matching} at $n=k+r-3$ with $\binom{k-2}r+2$. At $k=r+5$ the latter is larger by $r(r^2-16)/6+1$. Increasing $k$ by one increases the former by at most $(2k+r-4)/2+\binom{k-4}{r-1}$, and the latter by $\binom{k-2}{r-1}$. By Pascal's identity, $\binom{k-2}{r-1}-\binom{k-4}{r-1}\ge\binom{k-3}{r-2}\ge\binom{r+2}4>(2k+r-4)/2$ in this range. This proves the initial value. For larger $k$ the initial interval is covered by Section~\ref{uni:longinit}.
	
	\subsubsection{Completion and choice of representatives}\label{bridge}
	For the remaining comparisons we can assume $n\ge k+r-2$ and that no complete $(k-3)$-set occurs, by Sections~\ref{j:core} and~\ref{all:core}. We record the two operations used throughout these comparisons.
	
	We apply the linear forest criterion of Section~\ref{uni:complete} to sets that need not yet be complete. The following single reversal handles both parities. For $v=r+a$, $a\ge1$, fix $i\ge1$ prescribed steps represented by dummy labels. In seeking a spanning cycle through all the dummies we may join a point $x$ to all real labels if its original internal degree is at least
	\[
	\begin{cases}
		a+1 & i\le r-a-1,\\
		\max\{r+1,a+3\}& i=r-a .
	\end{cases}
	\]
	Undo the added incidences in reverse order. If an incidence between $x$ and $F$ is needed, open the cycle at that incidence to obtain $x=x_1,F_1,\ldots,x_v,F$. Mark $j<v$ when $x_j$ originally belonged to $F$. If $F_j$ at a marked position contains $x$, use $x_jF$ and $F_jx$ and reverse the intervening segment to close the cycle. Otherwise at most $a$ used labels originally see $x$. An unused original label through $x$ must avoid all successors $x_{j+1}$ of marked positions with real $F_j$, or it can replace $F_j$ before the same reversal. There are at least $r-1-i$ such successors.
	
	In the first case at least $a$ points are forbidden, so at most one original label through $x$ is unused. There is exactly one and all $a$ unmarked positions carry original labels through $x$. In particular the first does. The unused label must consist of the $r$ points that are not forbidden. In particular it contains $x_2$, so it can replace $F_1$. The marked positions and the forbidden points remain unchanged. Now $F_1$ must consist of the same $r$ points, contrary to simplicity. In the second case there are at least three unused original labels through $x$. Thus exactly $a-1$ successors are forbidden and the remaining set $W$ has $r+1$ points. Every dummy step is marked. Each unused label through $x$ omits just one point of $W$. By simplicity, each point is omitted by at most one such label. Thus some unused label contains any prescribed pair of points of $W$. Let $F_j$ be any used label originally seeing $x$. Its position is unmarked, so $x_{j+1}\in W$. If $x_j\in W$, replace $F_j$ by a fresh label on this pair. The same reversal shows the original $F_j$ is supported on $W$. If $x_j\notin W$, let $p$ be the first marked position. Then $j>p$, $x_{p-1}\in W$, and $F_{p-1}$ is real. Starting at $x_j$, go back to $x_p$, take $F$ to $x_v$, go back to $x_{j+1}$, join it to $x_{p-1}$ by a fresh label, go back to $x_1$ and close by $F_j$. This misses only $F_{p-1}$ among the original path labels, giving the required cycle. Thus all original labels at $x$ are supported on $W$, impossible since at most $r$ such labels exist.
	
	For a longest cycle on a fixed set of $z\le2r-1$ defining points choose representatives and a cyclic order maximizing the number of pure slots. Every step whose two ends lie in the union of the missed pure labels must itself have a pure representative. Indeed, suppose $xy$ is impure and take missed pure labels $F,G$ containing $x,y$ respectively. Neither covers $xy$, or we can improve directly. Orient from $x$ to $y$. A second step $uv$ from $F$ to $G$ lets us cut both steps, join $x,u$ by $F$ and $y,v$ by $G$, and reverse a segment. This gains a pure slot. Otherwise the $r$ successors of points of $F$ include only one point of $G$, namely $y$. Hence $r\le z-r+1$, and equality follows from $z\le2r-1$. Thus the successor set of $F$ consists of $y$ and all points outside $G$. Since $x\notin G$, the predecessor of $x$ belongs to $F$. The step entering $x$ already has a pure representative, since otherwise using $F$ there would increase the number of pure slots. Replace its representative by $F$. The former representative is now missed together with $G$. It contains $x$, so its successor set must also consist of $y$ and all points outside $G$. Since the successor map is a bijection, this label equals $F$, contrary to simplicity.
	
	\subsection{\texorpdfstring{Large complete sets for $r+6\le k\le2r$}{Large complete sets}}\label{ourcore}
	Suppose that $r+6\le k\le2r$ and $n\ge k+r-2$. Let $M=\max\{A,B,L\}$, with $A$ omitted when it is undefined. Suppose that an edge-maximal counterexample has more than $M$ labels. Let $K=k-1$, $t=\lfloor K/2\rfloor$, $R=r-1$ and $C=\binom{k-3}r$. Let $v$ be the largest order of a complete set with at least $r+2$ points. If no such set exists, let $v=0$. We shall prove that $v\le k-6$ for $6\le r\le13$. For $r\ge14$, we shall prove that $v\le k-\lfloor R/2\rfloor-1$ and $\binom vr/C\le1/[2(r+3)]$.
	
	In particular $v=0$ at $k=r+6,r+7$ whenever these lengths are in range. For larger $k$ we must also count the labels on smaller complete sets.
	
	We first record a consequence of these bounds. If $v>0$ and $v\le w\le K$, any $w$ points support at most
	\[
	\binom vr+\binom w2-\binom v2
	\]
	labels. Suppose otherwise. As long as there is a point of internal degree at most $w-1$, delete it and decrease $w$ by one. The proposed bound decreases by $w-1$ at a step starting at order $w$, so the inequality still fails. It holds at $w=v$ by simplicity. We must therefore stop at an order $w>v$ with minimum internal degree at least $w$. There are then at least that many labels and both degree tests in Section~\ref{bridge} hold since $k\le2r$. After making all points universal the prescribed forest extends immediately. Reversing the additions and using the preceding completion argument contradicts maximality of $v$.
	
	\subsubsection{Cuts and charges}
	
	Suppose $v>0$ and let $\ell=k-v$. We need to exclude $4\le\ell\le5$ for $6\le r\le13$ and $4\le\ell\le\lfloor R/2\rfloor$ for $r\ge14$. Since $v\ge r+2$ and $k\le2r$, we have $r\ge\ell+2$. Fix a complete $v$-set $U$. Each pair in $U$ has at least $\binom r2>K$ representatives in $U$.
	
	Let $Z$ be a longest cycle and let $Y$ be its set of $z$ defining points. We have $v\le z\le K<2(v-1)$. If $|Y\cap U|\le1$, take disjoint links from $Z$ to two first hits in $U$, allowing a common vertex as a trivial link. No link needs a label supported on $U$. The longer arc of $Z$, the two links and a spanning path in $U$ form a cycle with at least $v-1+\lceil(z+1)/2\rceil>z$ labels. If $2\le q=|Y\cap U|<v$, we can replace any gap between successive visits to $U$ by a path through the $v-q$ unused points of $U$. By the choice of $Z$, each such gap must already contain at least $v-q$ internal points. Then $z\ge q(v+1-q)\ge2(v-1)$. Thus $U\subseteq Y$. Call the points of $U$ core points. Use labels supported on $U$ for all steps within $U$ and let $a=z-v\le\ell-1$.
	
	A route of incidence length $L'$ through an exterior component between distinct cycle contacts is no longer than either cycle arc. Cut forward from each contact to the next strictly following point of $U$. If each cut stops strictly before the opposite contact, their lengths sum to at least $L'+2$, by joining their ends with a spare core label and reversing one arc. Otherwise one arc has no internal core point, so its length is at most $2a+2$. In either case $L'\le2a+2$. A cut skipping $b$ points has length $2b+2$ from a point and $2b+1$ from a label. Call a hit immediate if $b=0$. Since contacts are nonconsecutive, the first skipped points at non-immediate contacts are distinct. Hence at most $a$ contacts are non-immediate. Two immediate contacts must be points with the same unique neighbor in the component, since every route between them has length at most two and equality requires point ends. Hence a label admitting $\ell+1$ disjoint arms to $Z$ must be that unique neighbor of two immediate contacts. There is at most one such label per component.
	
	Let $\beta=\min\{2,R/\ell\}$. We first consider a component with no slot contact that contains a label $F$ with just one exterior point $x$. Among its $R$ cycle contacts at least $R-a\ge2$ are immediate in each orientation. Every other label can touch only cycle points whose two neighbors in the point order lie outside $U$. There are at most $a-1$ such positions when $a>0$, since $2a<z$ precludes invariance of the omitted points under translation by two. Since deleting $F$ leaves the graph connected, there is at least one such contact. Thus $a\ge2$.
	
	Delete $F$ and identify the remaining contacts with a single point $y$. The graph becomes 2-connected on adding $xy$, since the interior is connected and after any internal deletion each surviving piece reaches a terminal. Let a longest $x,y$-path use $c$ labels and end at the actual contact $w$. In either direction choose an immediate contact of $F$ outside the open cut at $w$, which contains at most one such contact. The route via $F$ has $2c+2$ incidences. The cut inequality, or the arc bound when a cut reaches the opposite contact, forces at least $c$ skipped points at $w$ in each direction. Thus $2c\le a$. Every incidence lies on a terminal path, so $c=1$ would require $R$ contacts on each remaining label. The retained degrees are at least $r-a+2$. Let $d_0=r-a+1$. All retained degrees exceed $d_0$, so the exception in (D+) cannot occur. For $\ell\le5$ necessarily $c=2$, $a=4$, $\ell=5$ and $d_0\ge3\beta$. For higher ranks $d_0-2c\ge r-2a+1\ge4$. Let $p$ be the original number of labels in this component. Applying (D+) to the remaining $p-1$ labels and excluding $y$, we obtain at least $d_0+\beta(p-1-c)\ge\beta p$ exterior points.
	
	In the other components mark the missed nonpure labels. Choose a minimal region with $h\le\ell$ exits. Let $s$ count the label exits, $x$ the marked exits and $m$ the internal marks. Erase all $m+x$ marks together and count only interior points on internal marks. Repeat this procedure while such a region exists. By Section~\ref{sec:removal}, no point is counted twice.
	
	For $m=1$ let the $h$ fan arms have lengths $l_i$, at least $x$ of them at least three. If a forward cut is shorter than $l_i+1$, parity bounds it by $l_i-1$. For every $j\ne i$ the cut at hit $j$ has length greater than $l_j+1$. Otherwise, by the arc bound, both cuts stop before the opposite hits and their total length is at most $l_i+l_j$. The two arms and a spare core label would then lengthen $Z$. Count only the points at positive distances at most $l_j+1$ after each such hit. There are $1+\lfloor l_j/2\rfloor$ of them, all omitted and in disjoint half-open intervals by the arm lengths. Hence $h+x\le a+2$. The same applies backwards. If neither orientation has a short cut, the points at positive distances strictly below $l_i$ on both sides of each hit are omitted and disjoint, giving $2x\le a$. For $\ell=4,5$ this yields $h+x\le5,7$, respectively. Since $s\ge x$, the charge $r-h+s$ is at least $r-\min\{\ell,2\ell-3-x\}+x\ge\beta(1+x)$: at $r=\ell+2$ substitute $0\le x\le\ell-2$, and subsequently the right side increases by at most $(1+x)/\ell$ per rank. For $\ell\le\lfloor R/2\rfloor$ one may simply use $h+x\le2\ell-1\le r-2$.
	
	For $m\ge2$, link the exits disjointly to $Z$ and number them in the cyclic order of their hits. Let $c_i$ be the maximum number of internal labels between exits $i,i+1$ with all other exits omitted, and $c=\min c_i$. Let $\gamma_i$ be the length of link $i$, increased by one if exit $i$ is a label. Let $x_i$ indicate whether exit $i$ is marked. Thus $\gamma_i\ge2x_i$. Any two exits permit a passage through two marks by Section~\ref{ja:sets}. The detour for gap $i$ has length $2c_i+\gamma_i+\gamma_{i+1}$, so $c\ge2$ and $c+x\le\ell$ at $h=2$.
	
	For $h\ge3$, call a gap good if it contains an internal core point and bad otherwise. Let $b_i$ count the points before the first such point, or all internal points in a bad gap. The bounds on arcs and cuts imply
	\[
	\begin{aligned}
		b_i&\ge c_i-1+(\gamma_i+\gamma_{i+1})/2 &&\text{in a bad gap},\\
		b_i+b_j&\ge1+x_i+x_j &&\text{for distinct good gaps},\\
		b_i+b_{i+1}&\ge c_i-1+(\gamma_i+\gamma_{i+1})/2
		&&\text{for consecutive good gaps}.
	\end{aligned}
	\]
	Thus $a\ge\sum b_i\ge h-1+x$. At most one good index has $b_i-x_i\le0$. A value $-1$ is offset by another good index or, if none exists, by the preceding bad gap.
	
	For consecutive good gaps $i,i+1$, use the last inequality forward at hits $i,i+1$ and backwards at hits $i+1,i+2$. The prefixes and suffixes are disjoint in each gap because a core point separates them. These two gaps alone contain at least $c_i+c_{i+1}-2$ omissions. Since $h\ge3$, either there are two bad gaps or there are two consecutive good gaps. Hence
	\[
	h+x\le\ell,\qquad 2(c-1)\le a \qquad (h\ge3).
	\]
	For $\ell\le5$, the only possibility with $c>2$ has $c=3$, $\ell=5$ and $a=4$. Every consecutive good pair then exhausts all four omissions. If all gaps were good, each gap could be omitted from one such pair and would contain no omission. If there were just one bad gap, it would require at least two more omissions in addition to the four in two consecutive good gaps. Two bad gaps use all omissions, leaving at most one good gap by the second inequality. Thus $h=3$ and $x=0$.
	
	For $\ell\le\lfloor R/2\rfloor$, these inequalities imply $h+2c+x\le2\ell+1\le r$ when $h\ge3$. For $\ell=4,5$ and $h\ge3$ we have $h+c\le r$ and $h+\beta c+(\beta-1)x\le r+1$, using $2\beta\le r+1-\ell$ for $c=2$ and $3+3\beta\le r+1$ for the remaining case. Retain a pair attaining $c$, with $q$ label ends. In the removal estimate of Section~\ref{sec:removal} the degree parameter is $d_0=r-h+2+s-q$. Thus $d_0\ge c+2$, $\beta c\le d_0-1$ and $\beta(c+x)\le r+1-h+s$. For $h=2$ these follow directly from $c+x\le\ell$. Consequently the estimate charges at least $\beta m+r+1-h+s-\beta c\ge\beta(m+x)$, subject to its exception.
	
	\paragraph{Why the degree exception cannot occur.} Since $d_0\ge r-h+2$ and $h+c\le r$, equality $d_0=c+2$ requires $r=\ell+2$, $h+c=r$. For $h=2$, $c=\ell$ forces trivial links to point exits. If $h\ge3$, we must have $h=\ell$, $c=2$ and $x=0$. Exactly one $b_i$ vanishes and the others equal one, exhausting $a$. Comparing the zero with any other good gap forces both corresponding links to be trivial with point exits, since the cuts sum to at most six and the route has at least four incidences. Each bad gap has only one internal point, so its two links are also trivial with point exits. Two consecutive budgets cannot both exceed two, since their gaps would be good and would then require at least four omissions between them. Thus every exit belongs to a budget-$c$ pair.
	
	Suppose the exception in (D+) occurs. Choose $c+1$ labels with $c+1$ common points and distinct additional private points. By Menger's theorem, we can link the two retained terminals disjointly to the complete bipartite graph on the common points and labels. Stop each link at its first hit. A label hit permits a path using all $c+1$ labels. Two point hits permit $c$ labels inside, so both links must be trivial. Restoring the other exits enlarges the common set by every omitted exit, since each exceptional label attained the degree bound. From an additional point, take a path avoiding its own label to the first common point or the first other exceptional label. Such a path exists by 2-connectivity and cannot leave the region before hitting an exit, which is already a common point. If the hit is an exit choose a budget-$c$ pair incident with it. Retain that pair and delete the other exits afresh. In a spanning path on the remaining common points between the pair, replace a step incident with a point hit by the original label and the return, which contains another label. For a label hit use both exceptional labels and the return for one step. In either case we can use distinct unused exceptional labels for the remaining $c-1$ steps. The resulting passage exceeds the budget $c$.
	
	\subsubsection{Counting and comparison}
	
	By Menger's theorem each remaining mark has an $(\ell+1)$-fan to $Z$. As shown above, no component contains two such marks. A remaining mark contributes at least two exterior points unless it has only one. In the latter case its component meets a slot. Both ends of each such slot lie outside $U$, by the condition on immediate contacts in both directions. At most $\max\{0,a-1\}(r-2)$ marks can be charged only one point, since each slot has at most $r-2$ exterior neighbors. Let $P_0$ denote the number of missed pure labels. Counting all labels, we obtain
	\[
	e(H)\le n/\beta+P_0+(1-1/\beta)\{K+(\ell-2)(r-2)\}.
	\]
	At most $2a$ steps have an end outside $U$. Hence at least $z-2a=v-a$ slots are pure. Applying the bound on internal labels at $w=z$ and using $1-1/\beta\le1/2$, we obtain
	\[
	e(H)\le n/\beta+\binom vr+D,\qquad
	D=(\ell-1)v+\binom{\ell-1}2+
	\frac{(\ell-2)(r-2)+3(\ell-1)-v}{2}.
	\]
	
	For $r\ge7$ let $u=R/\beta$, $\lambda=(t-u)/(t-3)$ and $Y_0=\binom vr/C$. The definitions of $L$ and $B$ imply $M\ge tn/R-t-1$ and $M\ge C+3n/R-9$. Taking the weighted average with weights $1-\lambda$ and $\lambda$, respectively, we see that the coefficient of $n$ is $1/\beta$. Thus it suffices to prove $(\lambda-Y_0)C\ge D+\max\{9,t+1\}$.
	
	For $\ell=4,r=7$ the two sides are $44,44$ at $k=13$ and $100,93/2$ at $k=14$. For $r=8$ the left side is $65$ at $k=14$ and at least $495(2/3-5/13)>139$ thereafter. The right side is at most $7r+6$ for every $r\ge8$ by $v\le2r-4$. For $r\ge9$ use $u=R/2$ to get
	\[
	\lambda-Y_0\ge\frac r{k-3}-\frac{r-7}{k-8}
	\ge\frac{2r+21}{(k-3)(k-8)}.
	\]
	The ratio $C/[(k-3)(k-8)]$ increases with $k$, since the successive quotient is $(k-3)(k-8)/[(k-r-2)(k-7)]>1$. At $k=r+6$ we have $(2r+21)(r+1)(r+2)/[6(r-2)]>7r+6$.
	
	For $\ell=5,r=7$ we have $k=14$ and the comparison is $74>60$. For $8\le r\le13$ we have $2u\le t+3$ since $k\ge r+7$, so $\lambda\ge1/2$ and $Y_0<1/4$. The left side exceeds $\binom{r+4}4/4>9r+12$, sufficient by $v\le2r-5$. For $r\ge14,\ell\ge5$ we have
	\[
	\lambda\ge\frac{k-r-1}{k-8},\qquad
	Y_0\le\frac{(k-r-3)(k-r-4)}{(k-3)(k-4)}
	<\frac{k-r-3}{2(k-3)}.
	\]
	Thus $\lambda-Y_0>4/(k-3)$. Since $v\le2r$ and $\ell\le r/2$, we have
	\[
	D+\max\{9,t+1\}\le 11r^2/8+7r/4\le3r^2/2
	<(r+1)(r+2)(r+3)/6\le4C/(k-3).
	\]
	
	\paragraph{Rank six.} Here $k=12$, $v=8$ and $a\le3$. We claim that a given nonempty trace of size $i$ on $Y\setminus U$ occurs on at most $i$ pure labels. Otherwise complete $U$ together with the trace by the prescribed-forest test using $i+1$ such labels. The test has at most $4-i$ prescribed steps. It suffices to bring each added point to degree two in a linear forest. Its paths then have core endpoints and can be joined by fresh core representatives.
	
	For $i=1$, each new attachment has five options. At the last attachment at most three internal core vertices and one opposite endpoint are forbidden, since at most four steps have been chosen. For $i=2$ join the two added points if this preserves the forest. If they cannot be joined, one is saturated or they already lie on one path. In either case at most two core attachments remain. Each has at least four options and must avoid at most two internal vertices and one opposite endpoint. This works also with two common labels and a singleton trace at one point. Reserve one common label for the joint step if used, then use the singleton at its own point if needed. If that point is saturated and a joint step was used, the other point needs at most one attachment. For $i=3$ place all three new points on one path with two core endpoints, incorporating the one prescribed step if it meets the trace. When the prescribed step lies in the core, choose the second endpoint to avoid both the first endpoint and closure via that step. At least three options are available. This proves the trace bounds.
	
	If $b$ singleton traces occur, each pair meeting one of them occurs at most once. The singleton and pair traces therefore contribute at most $b+3+\binom{3-b}2\le6$ labels, and triples at most three. Thus $P_0\le28+9-5=32$ and
	\[
	e(H)\le4n/5+32+19/5
	<\max\{n-1,84+3(n-13)/5\}\le M.
	\]
	The two expressions in the maximum agree at $n=193$. Since $3/5<4/5<1$, it suffices to check the strict inequality there.
	
	Finally, for $r\ge14$ let $J=\lfloor R/2\rfloor$. Since $v\le k-J-1$, we have
	\[
	\binom vr/C\le\prod_{i=0}^{J-3}\frac{r-3-i}{2r-3-i}
	\le\frac{1}{2(r+3)} .
	\]
	Before substitution each factor $(k-r-3-i)/(k-3-i)$ is maximized at $k=2r$. For $r=14$ use $11\cdot10\cdot9\cdot8/(25\cdot24\cdot23\cdot22)<1/34$. For $r=15,16$ use $(13/29)^5<1/38$. From $r=17$ the bound $2^{-(J-2)}$ suffices by checking $17,18$ and halving every two ranks. This completes the reduction.
	
	\subsection{\texorpdfstring{The length $r+5$ for $r\ge7$}{Length r+5 from rank seven}}\label{new:five}
	
	Let $r\ge7,\ k=r+5$ and $n\ge2r+3$. Let $K=r+4=2t+\varepsilon,\ R=r-1,\ n-2=RQ+j,\ 0\le j<R$, and $S=tQ+\varepsilon$. The proposed maximum $M$ satisfies
	\[
	M\ge \max\{S,\ C+3(Q-1-\mathbf 1_{\{j=0\}})\},
	\qquad C=\binom{r+2}{2},
	\]
	since $n-k+3=(Q-1)R+j-1$. By Section~\ref{j:core}, an edge-maximal counterexample has no complete $(r+2)$-set.
	
	\subsubsection{The terminal estimates}
	
	For two point terminals let $B_i$ denote the budget of branch $i$ and let $p_i$ count its private points. If two budgets are at least $t$, then $B_i\le t+\varepsilon\le R$ and $\sum_i(B_i-t)\le\varepsilon$, since any two passages in different branches form a cycle. For even $r$ it suffices that two budgets are at least $t-1$. Indeed $\varepsilon=0$, and if one budget is $t+1$, every other one is at most $t-1$. In both cases the coefficient in \eqref{br:main} is at most $t$, so
	\[
	e(H)\le t\sum_i\lfloor p_i/R\rfloor+\sum_i(B_i-t)
	\le tQ+\varepsilon=S .
	\]
	
	For $r\ge8$ we consider the following three cases in order. First, a mixed pair has two budgets at least $t$. Second, a pair of labels has two budgets at least $t-1$. Third, a mixed pair has two budgets at least $t-1$. In each case we assume that the preceding cases have been excluded. For $r=7$ we need only the first case. Let $\beta=r/t$. In a branch with $m>0$ internal labels take a longest terminal path $P$ with $B'$ internal labels. Its length in incidences is $2B'+b$, where $b$ counts label terminals. Closing the path through a second branch, we obtain $B'\le t$ in the first two cases and $B'\le t+\varepsilon$ in the third. At most one branch can have $B'=t+1$. Thus $r-B'\ge2$, with equality only at ranks $7,8,9$, where $\beta\le3/2$.
	
	Mark all $m$ labels, including those on $P$. Apply the minimal region procedure off $P$ until all surviving marks lie on $P$. Let $a,h,s,x$ denote the numbers of interior marks, exits, label exits and marked exits. Passage budgets count all internal labels, including those no longer marked. Let $c$ be the least budget over pairs of successive exits in the order of their linked hits on $P$, using the lower bound $c=1$ when $a=1$. Then
	\[
	(h-1)c+x\le B'.
	\]
	Indeed, each open gap contains at least as many labels as its replacement. Every marked exit off $P$ occurs in some replacement. Each marked exit on $P$ is an internal label outside the open gaps. The retained degree for a minimizing pair with $q$ label ends is $d=r-h+2+s-q$. The support loss for $a\ge2$ at slope $\alpha$ is at least
	\[
	\alpha a+r+1-h+s-\alpha c
	\qquad(d\ge c+3,\ \alpha c\le d-1,\ 1\le\alpha\le2).
	\tag{F1}\label{eq:F1}
	\]
	This follows from the removal estimate in Section~\ref{sec:removal}. The path contains both original terminals, so the same neighborhood minimality applies.
	
	Suppose $a=1$. The loss $r-h+s\ge r-B'-1+2x$ suffices for $\beta(1+x)$ except possibly at $B'=r-2,\ h=r-1,\ s=x=0$. In that case all consecutive passage budgets equal one by the gap sum. A passage through the mark between each consecutive pair shows that it sees every exit. From its remaining point return to a first exit avoiding the mark, using 2-connectivity. Reverse this return and continue through the mark to an adjacent exit, exceeding budget one.
	
	Suppose $a\ge2$, so $c\ge2$. For $h\ge3$, $h+2c+x\le B'+3$, whence $d\ge2c+1$. By \eqref{eq:F1} with $\alpha=2$, the loss is at least $2(a+x)+r-B'-2\ge\beta(a+x)+1$. Now suppose $h=2$. We claim that $c\le t-1$ and $c+x\le t$. The linked segment of $P$ has length at least $2c+s$ plus both link lengths, so the exits admit another passage of budget at least $c$ outside the region. If $c\ge t$, the cases already excluded force $s\ge b$ in the first two cases and rule out every type in the third. In the first two cases equality in the length bound forces trivial links and the original terminals as exits. This disconnects the branch interior, since the region misses the nonempty interior of $P$. Finally $c+x>t$ could only occur in the third case with $c=t-1$ and $x=s=2$, already excluded by the second case. Now $\beta c\le R$ and $\beta(c+x)\le R+s$, as required in \eqref{eq:F1}.
	
	If the last step leaves no marks, the support decreases by at least $\beta(a+x)+1$ in that step. For $a=1$ use the full $r$ points, since $1+x\le\lfloor(B'+3)/2\rfloor\le t-1$. For $a\ge2,\ h=2$ count the retained point ends as well, giving $\beta a+r+1-\beta c\ge\beta(a+x)+1$. If instead $l>0$ marks remain, their support has size at least $r$ for one and $r+1$ for two or more, by simplicity. Since $l\le B'$, initial support is at least $\beta m+1-\beta\mathbf1_{\{B'=t+1\}}$. Subtracting at most $2-b$ point terminals in each branch, summing and restoring the label terminals, we obtain
	\[
	e(H)\le 2+tn/r,
	\qquad e(H)\le1+5(n-1)/7\quad\text{in the rank-seven case}.
	\]
	Indeed the branches use at most $n-2+b$ private points in all. Only a mixed pair can have the exceptional branch, and at rank seven even this exception is impossible.
	
	\subsubsection{Counting on a longest cycle}
	
	Among the longest cycles choose $Z$ with as many pure slots as possible. Let $Y$ be its set of $z\le K$ defining points and let $P_0$ count the missed pure labels. A singleton is a missed label with one point outside $Y$. All lengths below count incidences unless cycle steps are specified.
	
	\paragraph{A preliminary component count.} Consider a component with a singleton $f$, its exterior point $w$, and no slot contact. Delete $f$ and identify all remaining cycle contacts to a terminal $y$. The resulting graph is 2-connected after we add $wy$. Indeed $f$ was pendant in the component, and after deletion of an interior vertex every remaining part must still reach $w$ or an attachment by original 2-connectivity. After deletion of $w$ every part must reach an attachment. Let $c$ be the budget from $w$ to $y$ and $v$ the actual last contact of a maximizing passage. Every different point of $Y\cap f$ has distance at least $c+1$ steps from $v$ by prefixing $f$. Since $f$ omits at most five points and sees $R\ge6$, this forces $c\le2$.
	
	We bound the number of contacts lost when the cycle points are identified. Every contact of another label has both neighboring points omitted by $f$, using a path to that label from $w$. If $c=1$, every incidence lies on a one-label terminal path by 2-connectivity after adding $wy$. Each remaining label would need $R$ contacts, impossible since their distinct successors are omitted. For $c=2$ we claim that a remaining label has at most two contacts. If $v\in f$, the two runs of omissions next to $v$ have sizes at least two each. With at most five omissions, these runs have sizes $2,2$ or $2,3$ up to order. In the former case there is at most one other run, of size one. It can be separated by a single point from at most one of the two specified runs, since $R\ge6$. Hence at most two points have both neighbors omitted. In the latter case only $v$ and the middle point of the longer run qualify. If $v\notin f$, there is one run of five centered at $v$. Only the middle three positions qualify. Any label reachable from $w$ using at least two labels can touch only $v$, by prefixing $f$. Every other label is adjacent to $w$ and differs from the final label of the maximizing passage. If it is the first label of that passage, its suffix from this label to $v$ already has two labels. Otherwise prepend the label at $w$. Either way a contact next to $v$ would lengthen the cycle.
	
	Consequently the degree after identification is at least $r-1$. Apply (D+) with $d=r-2,\ c=2,\ \beta=2$ to the remaining $m-1$ labels, where $m$ includes $f$. No label has degree exactly $d$, and $d\ge c+3$. For the number $p$ of exterior points we obtain $p+1\ge 2(m-1)+r-5$. Thus $p\ge2m$ for $r\ge8$ and $p\ge2m-1\ge5m/3$ for $r=7$, since $m\ge3$. Discard these components first.
	
	\paragraph{Residual labels and slots.} Mark all remaining nonpure missed labels and remove while $h\le t$. Here $h+2x\le z$ if $a=1$, and $hc+s+x\le z$ if $a\ge2$. When the procedure stops, all surviving marks have $(t+1)$-fans and lie in distinct components by \hyperref[onehigh]{the fan bound}, since $r\ge t+2$ and $z\le2t+1$. If the support decreases by at least $\beta(a+x)$ at each step and $m_1$ residual labels are singletons, disjointness of the support losses gives
	\[
	e(H)\le K+(n-K)/\beta+P_0+(1-1/\beta)m_1. \tag{F2}\label{eq:F2}
	\]
	
	Assign each residual singleton to a slot touched by its component. Each slot has at most $r-2$ assignments. Both endpoints are omitted by all residual singletons and all pure missed labels. For its own assignment, seeing either endpoint would lengthen the incidence to the slot. Otherwise orient the slot $X_i$ from a point $y_i$ seen by the other label $g$, if possible. The assigned singleton sees some $y_j$ whose predecessor is in $g$, since $R>5$, and sees neither endpoint of $X_i$. Replace $y_iX_i$ and the step ending at $y_j$ by the link through $g$ between the two initial points and the route from $X_i$ through its assigned component ending via its singleton at $y_j$. These paths are internally disjoint and lengthen the cycle.
	
	We next show that $m_1\le2r-2$. Suppose instead that $m_1\ge2r-1$. Since the assigned singletons omit at most five points in common, at most four slots receive assignments. At least three slots carry two assignments each, as $2(r-2)+2=2r-2$. Reserve two at each of three such slots. Remove the endpoints of these slots from $Y$, leaving $V$ of size $R$ or $R+1$. The at least $2r-7\ge |V|$ unreserved singletons each miss at most one point of $V$. Let $U$ consist of the points of $V$ that occur in at least two unreserved singletons. At most one point is lost and $u=|U|\ge R$. Through each reserved slot and its two components form an ear of at least three labels. Choose endpoints in $U$ forming three pairs that are a linear forest. Each end has at least $u-1\ge5$ choices. Choose the first five ends to be distinct and the last to differ from the fifth.
	
	For $u=6$ at least six unreserved labels are universal on $U$. Indeed $R=6$, and at most one of the seven or more unreserved labels can use a point of $V\setminus U$. For $u\ge7$ first make all unreserved labels universal and extend the forest to a cycle on $U$ using distinct such labels elsewhere. Undo the added incidences one at a time. If a used $xL$ is removed, the remaining path is $x=x_1,F_1,x_2,\ldots,x_u,L$, treating the three pairs as mandatory labels. At least $u-2$ indices $j<u$ have $x_j\in L$. If $F_j$ sees $x$, reverse to close the cycle. Otherwise at most one used ordinary label sees $x$, so an unused label sees it. That label sees some $x_{j+1}$ among the at least $u-5\ge2$ eligible ordinary steps and replaces $F_j$ in the reversal. After inserting the ears, the cycle has at least $u+6\ge r+5$ labels, a contradiction.
	
	\paragraph{Pure labels and common omissions.} For $i=1,2,3,4$ the numbers of labels supported on $r+i$ points are at most $r+1,r+3,r+6,r+10$, respectively. Start with simplicity at $i=1$. In a violation at $i\ge2$, deletion of a point of degree at most $i$ contradicts the preceding bound. Otherwise the prescribed-pair closure applies, since $i+(k-r-i)=5\le r-1$ and there are at least $r+i$ labels. It forces completion or a forbidden cycle. A pure missed label covers at least $2r-z\ge r-4$ slots, all pure by maximality. Hence $P_0\le14$.
	
	At ranks seven and eight, when $P_0>0$, we may repeatedly exchange a missed pure label with a slot whose ends it sees. Let $\mathcal F$ be the family of labels that can be missed this way and $F=|\mathcal F|$. All impure slots and nonpure exterior components are unchanged. Every original slot covered by any reachable label is itself reachable, since it was either already displaced or can be displaced next. Consequently $F\ge P_0+2r-z$. All assigned slot ends are omitted throughout $\mathcal F$. Thus $F\le r+3$ for one assigned slot and $F\le r+1$ for two. Three assigned slots would imply $F\le1$. In particular
	\[
	P_0+m_1/3\le r+2\quad(P_0\le r+2),\qquad
	m_1=0\quad(P_0>r+2).
	\]
	Indeed, for one assigned slot we have $P_0\le7,\ m_1\le r-2$. For two we have $P_0\le5,\ m_1\le2(r-2)$. For $r=7$ we also have $P_0\le12$. Otherwise $z=11$, $F\ge16$, and at most $17-P_0\le4$ positions are covered by the reachable labels. Fix four positions including these. A member covering three is determined by those three, since membership alternates elsewhere. A member covering four has exactly one step with both ends omitted, determining it once this step is specified. Hence $F\le4+7$, a contradiction.
	
	\subsubsection{Verification of the local charges}
	
	We use \eqref{eq:F1} for $a\ge2$. It suffices to have
	\[
	d\ge c+3,\qquad h+\beta c+(\beta-1)x\le r+1,
	\tag{F3}\label{eq:F3}
	\]
	since $d\ge r-h+2$ and $s\ge x$. For $h=2$ the exact conditions are $\beta c\le R,\ \beta(c+x)\le R+s$, in addition to $r\ge c+3$. By the arc bound, the two links and either cycle arc form a second passage with at least $c$ internal labels. Thus for $r\ge8$ we have $c\le t-1$, improved to $t-2$ if $s>0$ or $r$ is even. At rank seven $c\ge5$ would force $s\le1$ and one of the excluded pairs, so $c\le4$.
	
	\paragraph{Comparisons with a dense missed label.} Let $f$ be a pure missed label or a missed singleton, and $b'=|Y\setminus f|\le5$. We first show that any detour avoiding $f$ has length at most $2b'+2$. Cut from each end to the first strictly following point of $f$. If one open arc contains no such point, that arc has length at most $2b'+2$. Otherwise the cuts are disjoint and have total length at most $2b'+4$, paying for the detour and the link via $f$. For a detour containing $f$, the nearest different cycle point of $f$ from either end has distance at most $b'+2$, by adding the distances to the preceding and following such points. Extend the corresponding half-detour by one incidence to this point. Each half thus has length at most $b'+1$.
	
	Suppose $h=2$ and at least two pure labels are available. We claim that $c+x\le4$. Otherwise the detour has length at least $2c+s+x\ge10$. Since $b'\le4$, the preceding bound forces equality, $s=x$, trivial point links, one-edge links from marked exits, and two point hits. Also $b'=4,\ z=r+4>10$. If an open arc contains no point of $f$, it is a five-step arc with all four omissions inside. Otherwise the two forward cuts require four omissions in their prefixes and the backward cuts require four in their suffixes. But on each arc the prefix and suffix are separated by a point of $f$, which is impossible. Hence only the first case occurs. Since $z>10$ there is only one five-step arc, forcing the same label every time. Here and below a reachable pure label is available because the compared paths use only nonpure components and their hits. At $r=7,\ P_0\ge10$, one has $F\ge13$ and $z=11$, as $z\le10$ would give $14\le P_0+4\le F\le13$. In this last range any detour with an exterior point has length at most seven. Otherwise both arcs have at least eight incidences. Each direction needs at least three omissions in its two prefixes, forcing overlap with the opposite direction and hence a wholly omitted open arc. The same conclusion holds if a cut has no internal point of $f$ available on its arc. Only one arc can have at most four internal points, since $z=11$. This forces at least three common omissions, contrary to $F\ge13$.
	
	For $a=1$ let the mark $g$ have fan arm lengths $l_i$, and let $b_i=\lfloor l_i/2\rfloor$. If $h+x-2>b'$, then
	\[
	2\sum_i b_i\le b'.
	\tag{F4}\label{eq:F4}
	\]
	Indeed $g\ne f$ since $R>t$. If $f$ lies on arm $i$, every other hit must omit from $f$ all $b_j+1$ cycle points at positive forward distance at most $l_j+1$. Otherwise the path through $g,f$ would exceed that distance. The sets are disjoint by the arm gap bounds, giving at least $h+x-2$ omissions. If $f$ lies on no arm and a first forward cut has length less than $l_i+1$, parity bounds it by $l_i-1$. Every other cut must then exceed $l_j+1$, since the two short cuts would be disjoint and could be lengthened. This again contradicts $h+x-2>b'$. Reversing direction, the $b_i$ points strictly nearer than $l_i$ on each side of each hit are all omitted. These sets are disjoint, proving \eqref{eq:F4}.
	
	\paragraph{The charges for $r\ge9$.} If every missed label has at least two exterior points take $\beta=R/(t-1)$, except that we take $3/2$ at $r=9$ and $8/5$ at $r=11$. For $a=1$, subtracting $\beta(1+x)$ from $r-h+s$ leaves at least $r-h-\beta-(\beta-1)(K-h)/2$, minimized at $h=t$. At $r\ge12$ nonnegativity is equivalent to
	\[
	(R-t)(t-4-\varepsilon)\ge t+2+\varepsilon.
	\]
	For even and odd $r$ the first factor is $t-5,t-4$, respectively, and $t\ge8$. For $r=11$ the bound is zero. For $r=9,10$ it suffices for $h<t$, and at $h=t$ use $x\le3$.
	
	If some missed label is pure or has exactly one exterior point, take $\beta=2$ with the following exceptions. When $P_0\le1$, take $\beta=8/5$ for $r=9$ and $\beta=5/3$ for $r=10$. When $P_0=0$ and $r\in\{11,12\}$, take $\beta=R/6$.
	
	For $a=1$ and $h+x\le r-2$, the decrease in support is at least $r-h+s\ge2(1+x)$. If $h+x\ge8$, then $h+x-2>5\ge b'$. As at least $x$ arms have length at least three, \eqref{eq:F4} implies $2x\le b'\le5$, so $x\le2$. Thus the only remaining possibility is $r=9,10,\ h=t,\ x=2$. The four prescribed omissions imply $P_0\le1$, and $r-h+s\ge5\ge3\beta$.
	
	For $a\ge2,\ h=2$ in the first regime use $\beta(t-1)\le R$. When $x=2$, the bound on $c$ implies $\beta(c+x)\le R+\beta\le R+s$. In the second regime $c+x\le b'+1$, choosing $f$ pure whenever possible. This suffices for $r\ge11$, since $b'\le4$ for a pure label and otherwise $6\beta\le R$. For $r=9,10$ with $P_0\ge2$ use $c+x\le4$. With $P_0\le1$, for $r=9$ use $c\le5$, improved to four for $s>0$, and $x\le s\le2$. For $r=10$ use $c\le5$ and $c+x\le6$. Thus both required inequalities hold at $h=2$.
	
	For $h\ge3$, $h+c\le t+2\le r-1$ follows by maximizing $h+K/h$ at the endpoints and taking integer parts. For $h\ge4$, since $hc+2x\le K$, we have $h+2c+x\le K/2+h-(h-4)c/2\le K/2+4<r+2$. At $h=3$, the left side of \eqref{eq:F3} is at most $3+\beta K/3$ by $3c+2x\le K$. For $\beta<2$ this is at most $r+1$. For $r=9$ use $\beta\le8/5$, for $r=10,11$ use $\beta\le5/3$, for $r=12$ use $\beta\le11/6$, and for $r=13$ use $\beta\le12/7$. At $r\ge14$ even slope two suffices, and for $r=12,13$ take integer parts at slope two.
	
	In the remaining cases with $h=3$ and slope two there is a missed pure label. The following comparison also applies at rank eight. It excludes $c\ge4$ and $c=3,\ x\ge2$. Let $\gamma_i$ be link length plus the indicator of a label exit. Each gap has length at least $2c+\gamma_i+\gamma_{i+1} \ge8$. If one open gap contains no point of the pure label, it consumes at least three omissions. The two forward cuts in the other gaps then total at most six, impossible. Otherwise the three forward cuts total at most fourteen. Comparing each pair with its detour and the pure link and summing, we obtain $3(c-1)+\sum_i\gamma_i\le8$, impossible in both cases. For $r\ge9$ all other values satisfy \eqref{eq:F3}.
	
	\paragraph{A common fan exclusion at ranks seven and eight.} For $a=1,\ h=t$ we claim $x\le1$ at both ranks. Here $h=5$ at rank seven and $h=6$ at rank eight. In both cases $z\le h+6$. Suppose $I,J$ are two marked exits of the mark $g$. Each has an $h$-fan by minimality of $h$. There are two internally disjoint paths from $g$ to each of $I,J$ inside the region with just that exit restored. Indeed, a vertex separating $g$ from the restored exit would replace that exit and leave a smaller region with at most $h$ exits. Let $D_I,D_J$ be their components off $Z$ after deleting $g$. Each has at least $h-1$ contacts on $Z$. From any contact of $D_I$ a path through $I$ to $g$ of length at least three exists. Go to a first hit of the two paths in $D_I$, proceed to $I$, then return on the other path. The same holds for $J$.
	
	Suppose that $D_I\ne D_J$. Choose $p=h-1$ contacts on each side with $b$ common. A gap assignable to opposite sides costs at least six, every other gap at least two. When $b<p$, at most $2(p-b-1)$ gaps have both ends exclusive to the same side. The total is at least $2(2p-b)+4(b+2)>2(h+6)$. When $b=p$ it is at least $6p>2(h+6)$. Thus the components coincide, say with $D$.
	
	Every contact of $D$ now has a path to $g$ through $D$ of length at least four, at least five for a point contact. Indeed choose one of $I,J$ different from its neighbor in $D$ and apply the first-hit argument. In an $h$-fan from $g$ call an arm internal if it has interior in $D$. The two arms through $I,J$ are internal. Their baseline lengths are three, the other baselines one. Some arm is external, since otherwise the sum is at least $2h+2>h+6$. The sum of the gap lengths exceeds twice the sum of the baseline lengths by at most $2(h+6)-2(h+4)=4$. In a gap bordering an external arm we can use the longer path just proved on the internal side. Thus a boundary arm through $I$ or $J$ contributes at least $5+3$ or $4+4$ to its two gaps, costing two extra. Any other internal boundary arm costs at least four extra, and any further internal arm costs at least two. At least two distinct internal arms border external ones. Consequently only the two specified arms are internal and all other arms are direct. Gaps between successive direct arms cost exactly two.
	
	We claim that the two internal arms are consecutive. Otherwise each has an external neighbor on both sides. A point hit would cost $5+5$ in place of the allowed $5+3$, so both hits are slots. All four mixed gaps then cost precisely five each. In the list of direct hits alone the gaps have lengths two or ten, exactly two of them of length ten. Every contact of $D$ distinct from a given direct hit is at distance at least five from it, by the longer route to $g$ followed by the direct arm. Thus in the open gaps only the two midpoints of the long gaps are possible. Among direct hits only one flanked by two long gaps could be a contact. There is at most one such hit since there are $h-2\ge3$ direct hits. Thus there are at most three contacts, contrary to $h-1\ge4$. The internal arms are therefore consecutive.
	
	Every contact of $D$ is at distance at least five from each direct hit, and cannot coincide with one because another direct hit is only two away. Thus all contacts lie on an arc of length at most $2(h+6)-2(h-3)-10=8$. Their mutual distance is at least two. If there are five, all share the same unique neighbor in $D$, since consecutive gaps of two force that property. If there are four, some pair shares a unique neighbor and $h=5$. In either case at least $h-1$ arms of each fan from $I,J$ avoid $g$, so two arms in each fan must use the same forced neighbor. Hence the forced neighbor must be the center of each fan. Thus $I=J$, a contradiction.
	
	\paragraph{Finishing the local check at ranks seven and eight.} When $P_0=0$ use $4/3$ if no singleton is missed and $7/5$ otherwise. For $a=1$, $r-h+s\ge(7/5)(1+x)$ by the fan exclusion for $h=t$, and for $h<t$ by $h+2x\le K,\ x\le h$. For $a\ge2,\ h=2$ use $c\le4$, with $x\le1$ if $c=4,\ r=7$. At rank seven we have $c\le3$ for $h=3$ and $c\le2$ for $h=4$, with $x\le1$ at $c=3$ and $x\le5-h$ at $c=2$. These suffice in \eqref{eq:F3}. For $r=8$ with $3\le h\le5$, $d\ge10-h\ge c+3$ and the second left side of \eqref{eq:F3} is at most $h+(7/5)12/h\le9$.
	
	At $h=t,\ a\ge2$ we have $c=2,\ x=0$, and $s=0$ except possibly $s=1$ for $r=7$. At most one gap can have budget larger than two. Retain a minimizing pair of point exits. For $s=1$ we have $d=5$, as required. At $s=0$ we must exclude the $d=4=c+2$ exception of (D+). Three retained marks would have supports $A\cup\{w_i\}$ with a common triple $A$ and distinct additional points. Link the retained exits disjointly to the complete bipartite graph on $A$ and these marks, by region minimality. A first hit at a label permits three labels on the passage. Two point hits permit two, forcing trivial links. Hence both exits belong to $A$, and restoring the omitted exits shows the marks contain all exits, a common interior point $y$ and the respective $w_i$. From $w_i$ return avoiding its mark to a first hit of $y$, another of the three marks or an exit, by 2-connectivity. This uses another label, since $w_i$ belongs to neither other mark. If the hit is $y$ or another mark, join the retained exits through the return and two of the marks. At an exit reverse the return and use its original mark to $y$ and a second mark to an adjacent exit of budget two. Such a gap exists at every exit, since at most one gap has budget greater than two. All cases exceed the budget. Thus \eqref{eq:F1} applies through slope $3/2$, paying the required amount.
	
	Now let $P_0>0$. Use $\beta=3/2$ for $P_0\le r+2$ and $8/5$ otherwise. For $a=1,\ h+x\ge7$, \eqref{eq:F4} applied to every reachable label forces $x\le1$. Two long arms would force four common omissions, so $F\le1$. Thus only $r=8,\ h=6,\ x=1$ can occur here. Here $r-h+s\ge3=(3/2)(1+x)$. For $\beta=8/5$, two common omissions imply $F\le11$, contradicting $F\ge15$. For $h+x\le6$ direct counting suffices except at rank seven, $h=5,\ s=x=1,\ P_0\ge10$. There is a specified long arm. If in one direction some cut to a reachable label is shorter than $l_i+1$, the other four hits require at least $\sum_{j\ne i}(1+b_j)$ omissions. Thus $i$ must be the specified long arm and all four omissions are fixed. There is at most one such label in each direction. Every other member omits two fixed points next to the long hit, giving $F\le 2+10<13$, impossible.
	
	For $a\ge2$, for $r=8$ use $c+x\le4$ at $h=2$ and the three-gap comparison at $h=3$. For $h=2,3,4,5$ the bounds on $c$ are $4,3,3,2$, respectively. At $h=3,\ c=3$ use $x\le1$, and otherwise use $hc+2x\le12$. The respective lower bounds for $9-h+s-(8/5)(c+x)$ are $3/5,3/5,1/5,1/5$. At $h=6$ the six hits are points spaced two steps apart. A pure missed label sees at least two of the six intermediate points. The two preceding exits join through two marks. Replace the two forward steps by this passage and the pure link to lengthen $Z$.
	
	At rank seven with $P_0\le9$, use $c+x\le4$ at $h=2$ and the preceding bounds for $h=3,4,5$, valid at $3/2$. For $P_0\ge10$, the seven-incidence bound implies $c+x\le3$ at $h=2$ and rules out $c=3,\ x=1$ at $h=3$ by using the passage incident to the marked exit. At $h=5$ the five first strictly following points are distinct. A reachable label sees at most one of them, since the two forward cuts would cost at most four and the two hits can join via two interior marks. This leaves at most five choices for the four omissions, contrary to $F\ge13$. For $h=2,3,4$ we now have $d\ge c+3$ and $8-h+s\ge (8/5)(c+x)$, completing the charge check.
	
	\subsubsection{Comparison for every order}
	
	Since $n\le RQ+r$, the separating-pair estimate is at most $S+2+(t/r)(r-Q)-\varepsilon$, strictly below $S+1$ for $Q\ge r+2$. With $\beta=R/(t-1)$ and no pure or singleton missed labels, \eqref{eq:F2} is at most $(t-1)Q+K-4(t-1)/R<S+r+2-Q$. For both bounds use $C+3(Q-2)$ when $Q\le r+1$. At $Q=r+1$ its excess over $S$ is at least $2r-4$ and increases by $t-3>1$ per unit decrease in $Q$. For slope two, $P_0\le14$ and $m_1\le2r-2$, so \eqref{eq:F2} yields $e(H)\le n/2+3r/2+15$. For $Q\ge r+7$, $S-n/2\ge3r/2+15$. Below that range the minimum of $C+3(Q-1-\mathbf1_{\{j=0\}})-n/2$ is $3r/2+19$ at $Q=r+6,\ j=R-1$, since $R>6,\ (R-1)/2>3$.
	
	For each remaining slope let $un+w$ denote the upper bound in \eqref{eq:F2}. In each case $3\le uR\le t$ and $u(R-1)\ge3$. As $j$ increases from 1 to $R-1$, the upper bound increases and the lower bounds do not change. The increase from $j=0$ to $j=R-1$ is at least three, which also covers the extra term in the lower bound at positive remainders. Hence it suffices to check $j=R-1$. At that remainder the difference from $C+3(Q-1)$ increases weakly with $Q$, and that from $S$ decreases weakly. We compare the upper bound in \eqref{eq:F2} first with $C+3(Q-1)$ and then with $S$. In each case we subtract the lower bound from the upper bound. If pure labels or singletons are missed, we use $K+m_1\le3r+2$ and the bounds on $P_0$ above.
	
	For $r=9$ the two lower bounds agree at $Q=17$. The difference is $-2$ for $\beta=3/2$ and $-1/2$ for $\beta=8/5$. For $r=10$ and $\beta=5/3$, the differences at $Q=15$ and $Q=16$ are $-36/5$ and $-29/5$, respectively. For $r=11,12$, take $Q=18$ in the first comparison and $Q=19$ in the second. At $r=11$ the two differences are $-4,-11/4$ for $\beta=8/5$ and $-2/5,3/5$ for $\beta=R/6$. At $r=12$ they are $-112/11,-156/11$ for $\beta=R/6$.
	
	The only positive difference is $3/5$. Since $e(H)$ is an integer, this suffices. Indeed, at $Q=19,\ j=9$ we have $n=201,\ S=134$. With $P_0=0$ and $m_1\le20$, the applicable bound is
	\[
	e(H)\le 15+\tfrac35(201-15)+\tfrac25\cdot20
	=134+\tfrac35 .
	\]
	It follows that $e(H)\le134$, and the comparison of slopes and remainders above covers the other orders. For $r=7,8$ the two lower bounds agree at $(Q,n)=(16,103),(14,106)$, with values $81,84$. In increasing order of the four slopes $4/3,7/5,3/2,8/5$ the bounds on $P_0+(1-1/\beta)m_1$ are $(0,24/7,9,12)$ and $(0,4,10,14)$. Substituting these bounds in \eqref{eq:F2}, we obtain at most $81+1/3$ and $84+3/4$, respectively. Each is strictly less than the next integer. This proves the required upper bound for every order in this range.
	
	\subsection{\texorpdfstring{The range $r+6\le k\le2r-2$}{Interior lengths}}\label{sec:inside}
	Here $r\ge8,\ t\ge6,\ \Delta=R-t\ge1$. Suppose that $H$ is an edge-maximal counterexample. Let $v$ denote the largest order of a complete set with at least $r+2$ points, or zero if none exists. By Section~\ref{ourcore}, we have $v\le k-6$ up to rank 13 and $v=0$ or $v\le k-1-\lfloor R/2\rfloor$ thereafter. Throughout, a link is measured in incidence edges.
	
	\subsubsection{Separating pairs}
	Consider two components at a pair of vertices, each offering a passage with at least $t$ internal labels. For point ends, the sum of any two budgets is at most $2t+\varepsilon$. Hence at most $\varepsilon$ branches can exceed $t$, by at most one. Adding the terminal edge makes every restored branch two-connected and its interior is connected. Since $\lfloor(r+3)/2\rfloor\le t<R$, we can apply \eqref{br:app} to each branch. Summing the bounds yields
	\[
	e(H)\le t\sum_i\left\lfloor p_i/R\right\rfloor+\varepsilon
	\le t\left\lfloor(n-2)/R\right\rfloor+\varepsilon=L ,
	\]
	where $p_i$ denotes the number of points in its interior. If both ends were labels, the two passages would form a cycle with at least $2t+2>K$ labels. For a mixed pair, let $P$ be any passage. At least one of the two specified components is disjoint from the interior of $P$. Close $P$ by a passage in that component with at least $t$ internal labels. Since the resulting cycle uses the label terminal as well, the passage has at most $K-t-1\le t$ internal labels.
	
	For each mixed branch we prove $p\ge\gamma m$, where $p,m$ count its private points and labels and $\gamma=r/t<2$. Take a longest terminal path of budget $B'\le t$. Mark all private labels, including those on the path. While a mark is outside, minimize the number $h$ of exits of a connected region off the path containing a mark, then its order. Let $a$ count its internal marks. Let $s$ and $x$ count its label exits and marked exits, respectively. Erase the $a+x$ marks. Count the decrease of the support of all marks, for now allowing the point terminal.
	
	Link the exits disjointly to the path and order by the hits. With $c$ the least internal budget between successive exits through the region, take just the lower bound $c=1$ for $a=1$. Then
	\[
	(h-1)c+x\le B'.
	\]
	Indeed, the open intervals together contain at least as many labels as the passages and the marked exits off the path combined. Every marked exit on the path is an internal hit outside these open intervals. For $a=1$ the decrease is at least $r-h+s\ge r-B'-1+2x$. If $r-B'\ge3$, this is at least $2(1+x)$. Otherwise $t=r-2$, so $\gamma\le4/3$. Only $x=s=0,\ h=r-1$ could fail. Then every consecutive pair has budget one, so the mark contains every exit. Its other point can return to a first exit avoiding the mark by two-connectivity. Reversing this return and going through the mark to the next or previous exit produces a passage with at least two labels, a contradiction. If this is the last step and no marks remain, we count the entire support. We have $r\ge\gamma(1+x)+1$, since $x\le h$ implies $1+x\le\lfloor(t+3)/2\rfloor\le t-1$.
	
	For $a\ge2$, every two exits can be joined through two marks, so $c\ge2$. If $h\ge3$, then $h+2c+x\le B'+h-(h-3)c\le B'+3\le r+1$. For the retained pair with $q$ label ends, the degree parameter $d=r-h+2+s-q$ satisfies $d\ge2c+1\ge c+3$. Applying the support estimate at slope two, we obtain a loss of at least
	\[
	2a+r+1-h+s-2c\ge 2(a+x)+r-B'-2\ge\gamma(a+x)+1 .
	\]
	For the last inequality, when $B'=r-2$ use $a\ge2,\ \gamma\le4/3$.
	
	For $h=2$, we have $c+x\le t$. We also claim that $c\le t-1$. Indeed, the links and the intervening segment give a second passage with at least $c$ internal labels in a different component. If $c=t$, point ends are excluded. For $s\ge1$ the segment must have at least $2t+s$ incidences plus the lengths of both links. The path has at most $2t+1$, forcing trivial links at the original terminals. This would separate the region from the interior of the path inside one connected component. Now $d=r\ge c+3,\ \gamma c\le R,\ \gamma(c+x)\le R+s$, using $x\le s$ and $\gamma(t-1)<R$. The decrease is at least $\gamma a+R+s-\gamma c$. At the last step, if no mark remains, count instead the full support, at least $\gamma a+r+1-\gamma c\ge\gamma(a+x)+1$.
	
	If some marks survive on the path there are at most $t$, with support of size at least $r+1$ for two or more, or $r$ for one. Thus the support has size at least $\gamma m+1$ if $m>0$. Removing the point terminal leaves at least $\gamma m$ private points, a bound that also holds when $m=0$. Summing over branches and restoring the label terminal, we obtain
	\[
	e(H)\le 1+t(n-1)/r .
	\]
	
	\subsubsection{A component meeting the cycle only at points}
	Choose a longest cycle $Z$, with $z\le K$ labels, maximizing the number of pure slots. Let $P_0$ denote the number of missed pure labels. Let
	\[
	H_0=1+\lfloor(t+\varepsilon)/2\rfloor,\qquad
	\beta=\min\{r/t,1+\Delta/H_0\},
	\]
	except that $\beta=4/3$ if $r=8$ and $P_0>0$. Always $\beta\le\gamma<2$, and $\beta\le4/3$ when $\Delta=1$.
	
	Let a component off $Z$ avoid the slots and have a label $f$ with just one exterior point $x$. Let $S=f\setminus\{x\}$. Delete $f$ and represent the cycle by a new point $y$, adjacent to each remaining label having a cycle neighbor. The resulting graph is 2-connected after we add $xy$. Indeed $f$ was pendant in the component, and after deleting any one vertex every remaining part must still reach $x$ or a surviving attachment by two-connectivity of the original graph. When $y$ is removed the original component minus $f$ is connected.
	
	Let $x=x_0,F_1,x_1,\ldots,F_c,y$ be a longest path before adding $xy$, with last attachment $z_0$ on $Z$. In this paragraph we measure distances on $Z$ by the number of steps. Prefixing by $f$ puts $z_0$ at distance at least $c+1$ from every other point of $S$. For any remaining label take a first link to this path avoiding $y$, hitting $x_i$ or $F_i$, possibly trivially. Each cycle neighbor $w$ of this label is at distance at least $1+\max(1,i)$ from every different member of $S$, and at least $c-i+1$ from $z_0$ if different. Use the prefix with $f$ for the first inequality and the suffix for the second.
	
	We show that there are at most $z-R-2c+1$ choices for $w$. Among the $z-R$ omissions of $S$, exclude $i$ positions at either end of the gap containing $z_0$ and $c-i$ just to each side of $z_0$. If $z_0\in S$, use $c-i$ next to it and $i$ at the far end in each adjacent gap. The distance bound for $z_0$ makes all $2c$ exclusions disjoint. Since $z<2R$, two members of $S$ are consecutive. Cut the cyclic order at the empty gap between them. Every eligible member of $S$ other than $z_0$ has on its side away from the specified gap or gaps a forbidden omission adjacent to it. These omissions are different and outside the $2c$ just counted. This proves the bound, including the possible extra choice $z_0$.
	
	Since $z\le 2R-1$, fewer than $R$ contacts are possible. If $c=1$, two-connectivity after joining the ends puts every original incidence on a one-label terminal path, contradicting this bound. Thus $c\ge2$. The last label has a contact, so $z-R-2c+1\ge1$. Consequently even labels with no contacts have merged degree at least $d_0=r+R-K+2c$. Use (D+) at degree $d_0-1$. There are no nonterminal leaves, no selected label attains that degree, and
	\[
	d_0\ge2\Delta+2c\ge1+\beta(c+1).
	\]
	For $\Delta=1$ use $\beta\le4/3$, otherwise use $\beta<2$. With $p$ exterior points and $m$ labels before deleting $f$, this yields $p+1\ge\beta(m-1)+d_0-\beta c\ge\beta m+1$. We now omit this component from the count.
	
	\subsubsection{Removing the other nonpure labels}
	Mark the other missed nonpure labels. Apply the removal procedure of Section~\ref{sec:removal} off $Z$ while $h\le t$. The support being charged consists only of exterior points inside the region. An interior point on a surviving mark would force that mark to be internal or an exit, so no point is charged twice.
	
	For one internal mark, the fan inequality is $h+2x\le2t+\varepsilon$, and the charge is at least $r-h+s$. It suffices that $(\beta-1)(1+x)\le r-1-h$. At $h<t$ use $1+x\le t$ and $(\beta-1)t\le\Delta+1$. At $h=t$ use $1+x\le H_0$ and $(\beta-1)H_0\le\Delta$, except for rank eight with $P_0>0$.
	
	In this exception $h=t=6$. A missed pure label with point set $U$ omits at most five cycle points. In a fan from the mark let the incidence lengths of the arms be $l_i$, at least $x$ of which are at least three. The next hit is at distance at least $l_i+l_{i+1}$. If the forward cut to the first point of $U$ strictly after hit $i$ has length less than $l_i+1$, then by parity its length is at most $l_i-1$. Every other forward cut must cost more than $l_j+1$. Otherwise replacing the two cuts by the two arms and the missed pure label lengthens the cycle. The cuts are disjoint by the gap inequalities. Indeed the short cut ends strictly before the next hit. The other could reach the first hit only if $l_i=1$, which precludes a short cut there. Thus at least $\sum_{j\ne i}(1+\lfloor l_j/2\rfloor)\ge h+x-2$ points are omitted in disjoint forward intervals. The reverse argument holds too. If neither direction has such a short cut, the $\lfloor l_i/2\rfloor$ closest points on each side at distances less than $l_i$ are omitted and the intervals are disjoint. Thus $h+x\le7$ or $2x\le5$. In both cases $x\le2$, as required.
	
	For $a\ge2$, summing over the cyclic gaps yields $hc+s+x\le2t+1$ with $c\ge2$. To charge $\beta(a+x)$ by the support estimate we check
	\[
	d=r-h+2+s-q\ge c+2,\qquad
	\beta c\le d-1,\qquad \beta(c+x)\le r+1-h+s.
	\]
	At $h=2$, we have $c+x\le t$ since $s\ge x$. If $c=t$, then $s\le1$ and the two passages, one through the region and one via the cycle, yield a separating pair already treated. Thus $c\le t-1$, and the mixed-branch inequalities apply.
	
	If $3\le h<t$, then $h(t+2-h)\ge3(t-1)>2t+1$. Hence $h+c\le t+1$. Also $c+s\le t$. For $h\le t-2$, a failure would imply $hc+s\ge h(t+1-h)+h$ by $s\le h$. For $h=t-1$ we have $c=2$ and $s\le3$. It follows that $d\ge c+3$ and
	\[
	(\beta-1)(c+s)\le\Delta+1\le r+1-h-c .
	\]
	At $h=t$ we have $c=2,\ s\le1$, and $3(\beta-1)\le\Delta$. This proves the displayed tests.
	
	Only $h=t,\ \Delta=1$ permits $d=c+2$. At most one gap has budget greater than two, and $t\ge6$. Choose a minimizing pair of point exits, so the exception requires $s=0$. All exits belong to minimizing pairs. In the exception three marks have a common triple with distinct extra points in the retained support. The retained exits lie in the triple. Indeed link both disjointly to the complete bipartite graph on the triple and marks, stopping at first hits. A label hit permits three labels, while two point hits permit two, leaving no room for a nontrivial link from a point. The removed exits belong to all three marks by equality of degree. Return from an extra point avoiding its mark to the first common point or other exceptional mark by two-connectivity. If it hits an exit, retain a budget-two pair incident with that exit. After the other exits are removed again, the common points still form a triple containing the pair. Use a two-step path on this triple between the pair. At a point hit replace an incident step by the original mark and the return. At a label hit use the original mark, the return and the hit mark for one step. Finish with a spare mark. In both cases the resulting passage uses more than two labels.
	
	\subsubsection{Surviving labels and the final comparison}
	By Menger's theorem the surviving marks have $(t+1)$-fans. They lie in distinct components by \hyperref[onehigh]{the fan bound}, since $r\ge t+2$. Let $m_1$ count those with one exterior point. Each such component touches a slot, to which we assign its mark. Every other surviving mark has at least two exterior points. Thus
	\[
	e(H)\le n/\beta+P_0+(1-1/\beta)(K+m_1).
	\]
	
	Both ends of every assigned slot are omitted by every assigned mark and every missed pure label. For the mark in its own component, otherwise one can lengthen one incidence. For a different such label $g$, orient the slot $y_iX_i y_{i+1}$ so $y_i\in g$ if possible. Its assigned mark $g'$ has a contact $y_j$ with $y_{j-1}\in g$, since $2R>z$. We have $j\ne i,i+1$. Cut $y_iX_i$ and the step ending at $y_j$, joining $y_i$ to $y_{j-1}$ by $g$ and $X_i$ to $y_j$ through the component of $g'$. The two paths are disjoint and the cycle grows.
	
	Let $b=K-r$. A proper nonempty set of cycle points spans at most its size minus one steps, and at most $r-2$ components can touch a slot. Hence $m_1\le(r-2)b$, improving to $(r-2)(b-1)$ if $P_0>0$. For $i\le b$, the closure argument for prescribed steps and successive deletions of points of low degree yield at most $\binom vr+\sum_{j=v-r+1}^i j$ labels on $r+i\ge v>0$ points, or at most $r+i(i+1)/2$ for $v=0,\ i\ge1$. Indeed, a violation survives the removal of a point of degree at most $i$. If no such point exists above the stopping size, there are at least $r+i$ labels by the assumed violation. The number of prescribed steps needed is at most $k-r-i<r-i$. Thus degree $i+1$ suffices for completion, contradicting the choice of $v$. Below $v$ use $\binom vr$. At $v=0$ any missed pure label spans at least $r-b$ steps whose slots are pure by the choice of $Z$. Accordingly
	\[
	P_0\le\binom vr+b(b+3)/2,\qquad
	P_0\le r+(b-2)(b-1)/2\quad(v=0,\ m_1>0).
	\]
	For the second inequality, the two ends of an assigned slot are absent from every missed pure label, so at most $r+b-2$ points support these labels.
	
	Let $u=R/\beta,\ \lambda=(t-u)/(t-3),\ C=\binom{k-3}r,\ Y=\binom vr/C$. For $\beta=r/t$, $\lambda=t/[r(t-3)]$. Otherwise
	\[
	\lambda=\frac{\Delta(t-H_0)}{(H_0+\Delta)(t-3)}
	\ge\frac1{t+5}
	\]
	by $H_0\le(t+3)/2,\ \Delta\ge1$. Thus $3<u<t$ and $\lambda\ge1/(r+3)$. Combining $M\ge tn/R-t-1$ with $M\ge C+3n/R-9$ at weights $1-\lambda,\lambda$, it suffices to show
	\[
	E:=P_0+(1-1/\beta)(K+m_1)+\max\{9,t+1\}\le\lambda C .
	\]
	Since $\beta\le r/t$ and $K\ge1$, we also have $1+t(n-1)/r\le n/\beta+(1-1/\beta)K$. Thus the same comparison applies to the mixed pair.
	
	For $k=r+6$, we have $v=0$ and $b=5$. Consider in turn the cases $P_0=0$, $P_0>0$ with $m_1=0$, and $P_0m_1>0$. We have $P_0\le20$ in the second case and $P_0\le r+6$ in the third. Substitution in the expression for $E$ yields the following bounds in this order.
	
	For $r=8$, the first bound is $9+43/5<22$. The other two are $29+13/4$ and $23+37/4$, both less than $165/4$. Here $\lambda C$ equals $22$ in the first case and $165/4$ in the other two. For $r=9,10$, respectively, we have
	\[
	\max\{9+49/5,29+14/5,24+42/5\}<33,\qquad
	\max\{9+110/7,29+30/7,25+94/7\}<286/7,
	\]
	where the right-hand sides are the corresponding values of $\lambda C$. For $11\le r\le13$ we have $\beta=r/t$. The three bounds on $E$ are at most $10+73/3$, $30+18/3$ and $30+62/3$, all less than $52$. For $r=11,12,13$, the values of $\lambda C$ are $8\binom{14}3/55$, $8\binom{15}3/60$ and $9\binom{16}3/78$, respectively. Each exceeds $52$.
	
	For $r\ge14,\ k=r+6$, we have $\Delta\ge4,\ H_0/(t-H_0)\le2$, so $\beta=r/t$. Then
	\[
	E\le(7r+42)/2<
	\frac{(r+1)(r+2)(r+3)(r+5)}{6r(r-1)}\le\lambda C .
	\]
	After clearing denominators the strict difference has sign $r^2(r^2-10r-64)+187r+30$, equal to $1080$ at $r=14$ and positive term by term thereafter.
	
	At $k=r+7$, $v=0$. For ranks nine and ten we have $\lambda\ge1/12$, so $E\le27+64/3+9<715/12$. For $r\ge11$,
	\[
	E\le27+(7r-6)/2+(r+8)/2=4r+28<
	(r+4)(r+2)(r+1)/24\le\lambda C .
	\]
	
	At $k\ge r+8$, for ranks up to thirteen use $\lambda\ge1/16$ and $v\le k-6$. At $k=r+8$, $Y\le60/(15\cdot14\cdot13)$ and $E-\binom vr\le35+97/3+12<80$, while $(\lambda-Y)C>120$ since $C\ge3003$. For $k\ge r+9$, $Y\le8\cdot7\cdot6/(21\cdot20\cdot19)<3/70$, and $E-\binom vr\le65+133/3+12<122<(1/16-3/70)\binom{17}6$. Both ratio estimates use the product of the three factors from $k-3$ down to $k-6$, maximal at the smallest rank for fixed $k-r$, or at $k=2r-2,\ r=13$ over the whole range. For $r\ge14$ use $Y\le1/[2(r+3)]$. Then
	\[
	E-\binom vr
	\le b(b+3)/2+[r+(r-1)b]/2+r-1
	<r^2<\frac{(r+5)(r+4)(r+2)(r+1)}{240}
	\le(\lambda-Y)C .
	\]
	This proves the desired bound for all orders in this range.
	
	\subsection{\texorpdfstring{The two boundary lengths $2r-1$ and $2r$}{The two boundary lengths}}\label{sec:twoRnew}
	Let $R=r-1,\ k=2R+1+\varepsilon,\ K=k-1$, with $\varepsilon\in\{0,1\}$. Suppose $n\ge k+r-2$ and a maximal simple $r$-uniform family with two-connected incidence graph and no Berge cycle of length at least $k$ has $e>\max\{A,B,L\}$. We derive a contradiction for $r\ge7$ when $k=2r-1$ and for $r\ge6$ when $k=2r$. The component estimate also applies at $(6,11),(5,10)$. Their final comparisons require the separate arguments for $k=r+5$.
	
	We first bound the number of labels in a component left after deleting a set $T$ of points. Each passage has distinct ends in $T$, and no further vertex in $T$.
	\subsubsection{Two short passage counts}\label{passage:short}
	Take $|T|=r-1$ or $r-2$, with $r\ge5$, and call the points outside $T$ private. Let $q$ and $m'$ denote the numbers of private points and labels in the component, respectively. A single private point is impossible by simplicity and minimum degree two. If every passage uses at most two labels, then by Section~\ref{uni:complete} the component contains exactly two labels. Both contain all $q\ge2$ private points.
	
	Now suppose that every passage uses at most three labels. We show that $m'\le q$ for $|T|=r-2$, and for $|T|=r-1$ a positive surplus $m'-q$ is at most one unless $q=2$. We also show that if $m'>q$, then at least two distinct pairs of ends admit three-label passages. For $q\ge3$ no two labels can have the same private pair $x,y$. Otherwise take a component containing a further private point after removing $T,x,y$, adjacent to $x$ or $y$, say $x$. There is a path from $x$ to $T\cup\{y\}$ through a private point in that component. Indeed take a two-fan from that point to distinct exits. If neither exit is $x$, link $x$ to the first hit of the fan through the component and keep the arm passing through the chosen point. The resulting path uses at least two labels. If it ends in $T$, prefix the two pair labels via $y$. If it ends at $y$, attach one pair label at each end. In both cases the end attachments can be chosen distinct, a contradiction.
	
	Continue to assume $q\ge3$. If no label has just one private point, then $m'\le q$. When a label $F$ sees at least two attachments, merge $T$ to $c$, delete its incidence with $F$, and use $F,c$ as terminals. Every passage has at most two internal labels, since we can start through $F$ from a different attachment. Each remaining label has degree at least three, and equality requires a private pair, so minimum neighborhoods are distinct by the preceding paragraph. By \hyperref[eq:D+]{(D+)} with degree parameter three, budget two and slope one, we have $q+1\ge2+(m'-1)$. If no label has two attachments, divide the actual contacts into two nonempty classes and identify the points in each class. All labels retain degree $r\ge5$, so (D+) with degree parameter four, budget three and slope one gives $q+2\ge2+m'$. In both applications the graph is 2-connected after we add the terminal edge. After deletion of a nonterminal each piece reaches a terminal, and deleting one terminal leaves a connected graph by connectedness of the private component or two-connectivity before merging.
	
	A singleton is possible only at $|T|=r-1$, and has form $T+x$. Replace this label by an edge from $x$ to the merged terminal $c$. Every other $x,c$-path uses at most two labels. Every $y\ne x$ private lies on such a path, so the original component offers three-label passages on at least two end pairs. If there is no other singleton the preceding degree-three count with $x,c$ gives $m'\le q$. If there is a second one $T+y$, some label $F$ contains $x,y$ by the path through $y$. It contains all private points, since otherwise a two-label $x,c$-path through a point outside it could be prefixed through $T+y,F$, with distinct end attachments. Such an $F$ is unique. Otherwise, using two such labels to go from $x$ through a third private point to $y$, and then using $T+y$, we obtain an $x,c$-path with three labels. No label besides $F,T+x$ meets $x$, since if it met $z\ne x,y$ we could follow it through $z,F,y,T+y$. Every remaining label meets $T$ as $q\le r$ and the only possible label on all $r$ private points is $F$. The private traces of the labels other than $F,T+x$ are disjoint. Indeed, suppose two such traces meet at $z$. One contains a second private point $w$, since two singleton traces at the same point are impossible. Starting from $x$, use $F$ to reach $w$, the first label to reach $z$ and the second to reach $c$, a contradiction. Thus $m'\le q+1$.
	
	For $q=2$, at most one label is possible if $|T|=r-2$. For $|T|=r-1$, simplicity implies $m'\le r+1$, with equality only for all labels on these $r+1$ points. When $m'\ge3$ we can use a label through both private points as the middle of a passage with distinct outer labels, by minimum degree two and uniqueness of a singleton at each point. Each outer label has at least $r-2$ attachments, giving the required choices of ends.
	
	Now suppose $|T|=R$ and each of $R$ distinct components supplies a two-label passage on every pair of ends in $T$. Then $e\le L$. Indeed a passage of more than $2+\varepsilon$ labels would close with $R-1$ fresh components in a cyclic ordering of $T$. For $k=2r-1$, the two-label classification therefore yields $e\le2\lfloor(n-R)/2\rfloor$. For $k=2r$, three-label passages in different components on different end pairs would close with $R-2$ fresh components, since the two pairs extend to a cyclic ordering. Thus at most one component has positive surplus. Its surplus is at most $R$, giving $e\le n$. Equality requires a full private pair and only two-label passages in all other components. Each of those components must then have two labels and two private points, so $n-r-1$ is even, as required.
	\subsubsection{Separating pairs and removal}
	
	A passage between two exits has nonempty interior in one component of their deletion. Its budget counts internal labels. Restoring the exits and adding the terminal edge gives a 2-connected graph by Section~\ref{uni:complete}.
	
	Suppose two different components each contain a passage with at least $R$ internal labels. For two point exits each component has $p\ge R$ private points, since otherwise simplicity allows at most one label, contrary to minimum degree. At the odd length all budgets are at most $R$. Here $r\ge6$, so \eqref{br:main} gives $m\le R\lfloor p/R\rfloor$ for the $m$ labels in the branch. Summing over the branches, we obtain $e\le L$. At the even length at most one budget exceeds $R$, and it is at most $R+1$. By \hyperref[eq:D+]{(D+)} and its \hyperref[lem:unit-density]{equality case}, $m\le p$ on each ordinary branch. The \hyperref[lem:even-special-two]{extra-label bound} yields $m\le p+2$ on the exceptional branch. Equality in either bound requires $p=R$. Thus $e\le n$, with equality requiring $R\mid n-2$, again sufficient. With one label exit the closed cycle uses an additional label, so only the even length is possible and all budgets are at most $R$. Each component has a label, by minimum degree. At slope one and degree $r$ the terminal bound gives $p+1\ge m+2$, with no leaf exception. Counting the common label only once, we obtain $e\le n-2$.
	
	Let $Z$ be a longest cycle of $z\le K$ steps with point set $Y$. Mark all unused labels with at least one point outside $Y$. In each exterior component apply the removal procedure of Section~\ref{sec:removal} while the minimum exit count is $h<R$. Use $a$ for the number of interior marks, $s$ for the number of label exits and $x$ for the marked exits. We charge $\beta=1+1/R$ interior points per erased mark, using only neighbors of interior marks. The removal argument ensures that these charges are disjoint from one another and from the support of the surviving marks.
	
	For $a=1$ there are at least $r-h+s\ge2+x\ge\beta(1+x)$ such points. For $a\ge2$, link the exits to $Z$ as in \hyperref[eq:R2]{(R2)}. In order of the hits let $c_i$ be the passage budget between successive exits and $\ell_i$ the length of link $i$ in incidences. Summing the gap bounds yields
	\[
	c=\min_i c_i\ge2,\qquad
	hc+s+x\le\sum_i c_i+s+\sum_i\ell_i\le z\le2R+1.
	\]
	For $h=2$, $c=R$ forces $s\le1$, and the links together with either arc between the hits form an outside passage with at least $R$ internal labels. This is excluded above. Also $x=2$ implies $c\le R-2$.
	
	At $R=4,\ h=c=3$ equality forces three point exits on $Z$ with trivial links and gaps of six incidences. The region is a whole component off $Z$. No path avoiding this component and internally off $Z$ can join interiors of different gaps. Cut both prefixes or both suffixes to the hits, whichever costs less, at most six incidences. Joining the exit ends through the region and the other ends by the path gives a longer cycle. Thus each other component after deleting the exits meets at most one gap interior. Close each passage through this component using the two complementary gaps. If the component meets the interior of one of these gaps, replace that gap by a passage through the original region. Hence every budget is at most three. Each label has at least two private points. The \hyperref[passage:short]{three-step count above} for five-uniform families with three attachments uses just this budget and two-connectivity, giving $m\le p$ per component. Thus $e\le n-3$.
	
	In all remaining cases $h+c\le R+1,\ c+x\le R$. For $3\le h\le R-1,\ R\ge5$, use $h(R+2-h)\ge3(R-1)>2R+1$. A failure of the second inequality would require $h+c=R+1,\ x=s=h$ and $h(R+3-h)\le2R+1$. At $R=4$ only $h=3,c=2$ remains for $h>2$. Keep a pair realizing $c$, with $q$ label ends. Then
	\[
	d=r-h+2+s-q\ge c+2,\qquad
	\beta c\le d-1,\qquad \beta(c+x)\le r+1-h+s .
	\]
	By Section~\ref{sec:removal}, the interior charge is therefore at least
	\[
	\beta a+r+1-h+s-\beta c\ge\beta(a+x)
	\]
	unless the common-set exception in \hyperref[eq:D+]{(D+)} occurs.
	
	\paragraph{The degree exception.} It requires $h+c=R+1,\ q=s$ and $c+1$ marks sharing a $(c+1)$-set, each with its own distinct extra point. Two disjoint first-hit links from the retained exits to this complete bipartite subgraph must end at points. A label hit would permit all $c+1$ labels between the hits. Two point hits permit $c$, leaving no internal label on the links. Thus the retained point exits are common points and label exits are directly linked to distinct interior common points. After restoring the omitted point exits we have $R$ common points, $c-1+s$ of them interior.
	
	From an extra point avoid its own mark and stop at the first common point, exceptional mark or label exit. Such a return exists by two-connectivity. A hit at an interior common point allows the return and its own mark to replace an incident step in a spanning passage on the retained common points. A hit at another exceptional mark permits both marks and the return to replace one step. In either case there are enough unused marks for the other $c-1$ steps. A hit at a label exit yields a link from this exit to a mark, which we have already excluded. For a point exit hit take either neighboring exit. Reserve a direct interior common neighbor for a label end and take $c-1$ remaining interior common points between ends. Inserting the return at the point exit increases the budget by its number $j\ge1$ of extra labels. This increases both incident budgets and is impossible for $h=2$. Otherwise the available slack is
	\[
	2R+1-hc-s=3-(h-2)(c-2)-s\le3 .
	\]
	Each return increases both incident budgets by at least $j$. Hence $2j\le3$, so $j=1$. At most three point exits can be ends of returns, since both gaps at each such exit must increase. After deleting the common points, exceptional marks and label exits, the component of the extra point has just its own mark and these possible point exits on its boundary. Merge the latter and add the terminal edge. The passage argument applies since the component is connected and every piece after one deletion reaches a surviving terminal. Each passage has just one internal label, so every such label uses only the extra point and at most three point exits, contradicting $r\ge5$.
	
	\subsubsection{Two fan centers in the same exterior component}\label{lem:twor-fan}
	For the two lengths under consideration, we compare two fans with one fewer arm than in Lemma~\ref{lm:fan-common}.
	
	Let $R\ge4$ and let $Z$ be a longest cycle of length at most $4R+2$ in a two-connected bipartite graph. Let $F,G$ be distinct vertices of the same color in a component $D$ off $Z$, each with an $R$-fan to $Z$. We claim that every simple $F,G$-path in $D$ has length two.
	
	Call the vertices of the color of $F$ labels, and the others points. The length of either arc between two distinct contacts bounds every path between them internally in $D$. Lengths here count incidences.
	
	Suppose $F,G$ lie in a common two-connected block $B$ of $D$. From each hit on $Z$, follow the incident fan arms in reverse to their first vertices in $B$. Call these vertices the roots of the hit. If $B$ has only two labels the conclusion is immediate. Suppose it has at least three. Group consecutive hits having the same singleton root set, keeping each two-root hit separate. A group with $j$ hits accounts for at most $j+1$ arms, since only a fan centered at a root can use it repeatedly. One group cannot carry both fans, since a singleton root can be the center of at most one. At any group boundary choose distinct roots on the two sides. The two approaches to these roots are disjoint by maximality of the block. Join the roots in $B$ by a path of length at least two, at least three for roots of different types, and at least four for two labels. For the last assertion a third label lies on a path between them by two-connectivity.
	
	If there are $c$ groups and $c+e$ hits, then $2R\le2c+e$ and $4R+2\ge4c+2e$. Thus at most two units are left above the boundary minimum of four and the internal minimum of two. If $c=2$, each fan must use its own center repeatedly as a root in a group, since $R\ge4$. Both boundaries between those groups then cost at least six. If $c\ge3$, at most one group can have a label root, since any boundary involving such a group costs at least five. When $B$ has at least three points every boundary already costs five by the same third-vertex argument. When $B$ has two points each fan uses label roots on at least $R-2\ge2$ arms. One group cannot supply these for both fans. This proves the claim in the common-block case.
	
	Otherwise choose a vertex $v$ separating $F,G$ in $D$, preferring a point. Let $A,B$ be the sides containing $F,G$, respectively. Let $X$ consist of the hits of all fan arms from $F$ avoiding $v$, and $Y$ of $p=R-1$ arbitrary contacts through $B$, available by the fan at $G$. Let $b=|X\cap Y|$. We have $p\le|X|\le R$. Between successive hits we can use opposite sides of $v$ unless both hits are exclusive to one side. If $b<p$ at least $b+2$ gaps allow this, since each exclusive type has at least one run.
	
	If $v$ is a label, each side has at least two neighbors of $v$ or a point would separate $F$ and $G$. An approach from $v$ on either side can therefore use at least three edges, starting with a neighbor different from the last vertex before the hit. For $b<p$ this takes at least $2(2p-b)+4(b+2)>4R+2$ edges. This argument permits arbitrary sets of $p$ contacts on each side, so both sides have exactly the same $p$ contacts. An additional hit via $v$ outside both sides would replace one gap of minimum length six by two gaps of minimum length four. Since $6p+2>4R+2$, this is impossible.
	
	Let $v$ be a point. Say a hit of $X$ is short if its longest approach from $v$ through $A$ has length two. Then $v$ and the hit have the same sole neighbor in $A$, by connectivity. Two short hits force this neighbor to be $F$ by disjointness of the arms. One short hit suffices if another arm goes through $v$, by the same reasoning.
	
	If $|X|=R$ and $b<p$, the minimum $2(2p+1-b)+2(b+2)=4R+2$ forces all crossing gaps to have length four. The at least two $X$-exclusive hits form a single run and its ends are short. If $|X|=R$ and $b=p$, list the hits in cyclic order starting at the unique exclusive hit. Use side $A$ at the start and $B$ at the end of each gap, except that the last gap uses $B$ then $A$. All but the last hit are charged at least one $A$-approach. Each nonshort one among them adds at least two to $4R$, by parity at a point and by counting both approaches at a slot. Thus at least $R-2$ are short.
	
	Suppose $|X|=p$ and none is short. For $b<p$ the minimum total is $2(2p-b)+2(b+2)=4R$. The two boundaries of a run of $X$-exclusive hits need an extra unit each, so each exclusive type has exactly one run. Any shared hit also needs an extra unit on the gap towards the $Y$-exclusive run along its string of shared hits. Hence $b=0$. Both ends of the $X$-run must be slots by parity and all internal gaps have length two. Consecutive slots at distance two have a common sole neighbor in $D$, impossible for one fan.
	
	Thus $b=p$, and varying $Y$ shows that $B$ has exactly these $p$ contacts. A further fan hit via $v$ outside both sides requires at least $6p+2$ edges, since the two approaches at each shared hit together cost at least six. If the extra hit is via $A$, start there and orient the gaps as in the previous $R$-hit comparison. The first $p-1$ shared hits each require six, while the extra hit and the last shared hit each require four, again exceeding $4R+2$. This proves that $F$ is the sole neighbor of $v$ in $A$. By symmetry, $G$ is the sole neighbor of $v$ in $B$. Every $F,G$-path in $D$ must therefore be $FvG$.
	
	\subsubsection{Surviving marks}
	
	Let $D$ be a component with $p$ labels and $w_D$ exterior points. We prove that $w_D\ge\beta p$ apart from two possible losses. A sole survivor with singleton exterior trace in a component touching a slot can lose $1/R$. A component of exactly two labels with the same two exterior points and no slot contact loses $2/R$.
	
	The $m$ survivors have $R$-fans by the stopping rule and Menger's theorem. Section~\ref{lem:twor-fan} applies since the incidence length of $Z$ is at most $4R+2$. Every path in the component between survivors has length two. For $m\ge3$ they share a unique connector $w$. Indeed, two different connectors on two pairs with a common label would form a path of length four between the other two labels. Thus no other exterior point belongs to two survivors. Two singleton traces at the same point are impossible even without the fan condition. Their two sets of $R$ contacts on $Y$ are distinct by simplicity. If their union has size $R+b$, it spans at least $2b-1$ cyclic adjacencies. Opposite labels cannot serve adjacent contacts, since the route through the connector has two steps. Only the two exclusive sets can contribute, at most $2(b-1)$.
	
	\paragraph{Two exterior points.} Suppose survivors $F,G$ share $w$, with traces $\{w,y\}$ and a set of size at most two, respectively. Let $B'=F\cap Y$, $A'=G\cap Y$. Then $|A'|\ge R-1=|B'|$ and $B'$ avoids $A'\pm1$, with shifts taken on the cycle of points.
	
	If a third exterior label meets $y$, its component after deleting $y$ off $Z$ avoids $F,G,w$. Otherwise a first hit at $G$ or $w$ yields a longer $F,G$-path, and $F$ can only be reached through $w$. For a return from $F$ through $y$ and this component to a first hit on $Z$ in $j$ incidences, the hit has distance at least $j+3$ from each distinct contact in $A'$, and $j+1$ from each distinct contact in $B'$. For a slot hit $j\ge4$, leaving a path of at most $z-4$ point positions for $B'$ with $A'$ in its interior. The shifts $A'\pm1$ occupy at least $|A'|+1$ positions there. Together with $B'$ this needs at least $2R-1>z-4$. For a point hit $t$ with $j\ge5$ the available positions for $B'$ are $t$ and those at least three steps away. The shifts of $A'\setminus\{t\}$ use at least $R-1$ positions on the latter path, requiring at least $2R-2>z-4$ positions in total.
	
	Thus every return has length $j=3$ and ends at a point. Merge all hits to one terminal and join it to $y$. By the passage argument each label of this component must use $y$ and $R$ contacts avoiding $A'\pm1,A'\pm2$. Up to translation the excluded set is $C'\cup(C'+1)$ for $C'=A'\cup(A'+3)$. For $z\le2R-1$ it leaves fewer than $R$ positions. For $z\ge2R$, equality $|C'|=R-1$ implies invariance under translation by three, so $z=3(R-1)$. Indeed, each orbit has size $z/\gcd(z,3)$, and $2z/3>R-1$. This forces $R=4,z=9$, with six positions excluded. If $|C'|\ge R$, the only possible failure is $z=2R+1$ and $C'$ a single interval of size $R$. Then $|C'\cap(C'-3)|=R-3<|A'|$, also impossible. Thus no third exterior label meets $y$.
	
	If $y$ touches a slot, its distance from $A'$ is at least five incidences and from $B'$ at least three. Removing the slot ends leaves a path containing $B'$ and the two shifts of $A'$. Hence $z-2\ge |B'|+|A'|+1\ge2R-1$. Equality forces $z=2R+1$ and $A'$ to be an arithmetic progression of difference two on the inner $2R-3$ positions, since its shifts overlap in $|A'|-1$ positions. Thus $A'=B'$, with the slot uniquely at the middle of the five-step gap. Equal exterior traces would now violate simplicity. For equal traces, apply the third-label argument at both points to obtain exactly the two-label exceptional component. If the traces differ, $y$ must meet a slot by the minimum degree condition. The equality above then excludes a singleton for $G$.
	
	For $m=2$ there are therefore at least three exterior points unless the exception occurs. For $m\ge3$, let $i$ count traces of size at least three and $\lambda$ count singletons. If $\lambda=1$ then $i=m-1$. If $\lambda=0$, at most $R-1$ traces have size two, since any two require the same slot and their extra points occupy different spare places. Thus the survivors use at least $1+m+i-\lambda\ge\beta m$ points.
	
	\paragraph{One survivor avoiding slots.} It remains to consider a singleton $F$ with exterior point $x$ and contact set $S$ of size $R$ in a component avoiding slots. Delete $F$, merge the remaining contacts to $y$ and add $xy$. Deleting $F$ leaves the exterior component connected, and after an internal deletion each part reaches $x$ or $y$. Hence the terminal argument applies. Let a longest $x,y$-path have $c$ labels and actual last contact $t$. Prefixing $F$ puts $t$ at least $c+1$ steps from each different member of $S$. Thus $2c\le z-R\le R+1$. For $c=1$ every label has singleton trace at $x$, impossible. For $c\ge2$ some two members of $S$ are consecutive, since otherwise all gaps have length two except possibly one of length three, leaving no possible $t$.
	
	Join an arbitrary remaining label to its first hit on the path before $y$, giving index $i$ for a hit at $x_i$ or $F_i$ in the order $x_0,F_1,x_1,\ldots,F_c,y$. By using the prefix with $F$ and then considering the suffix separately, we see that each contact is at distance at least $\max(1,i)+1$ from distinct members of $S$ and $c-i+1$ from $t$ if different. In the gap containing $t\notin S$, exclude $i$ omitted positions at each end and $c-i$ on each side of $t$. If $t\in S$, exclude $c$ positions in each adjacent gap by the same rule. The $2c$ exclusions are disjoint. Charge each still eligible member of $S$ other than $t$ to the nearest forbidden omission in its adjacent gap directed away from these special gaps towards a fixed empty gap. These charges are distinct. Thus each label has at most $z-R-2c+1\le R+2-2c$ contacts. Its merged degree is at least $2c$, also when it has no contacts since $2c\le R+1$.
	
	For $c\ge3$ take degree parameter $2c-1$ and slope $\beta$ in \hyperref[eq:D+]{(D+)}. There are no nonterminal leaves and $2c-\beta(c+1)\ge1$, giving
	\[
	w_D+1\ge2c+\beta(p-1-c)\ge1+\beta p.
	\]
	For $c=2$ use degree four. A final label on a two-label path has at most $R-3$ contacts. Indeed each gap of $b$ omissions offers $\max(0,b-4)$ possibilities and an eligible member of $S$ needs two omissions on both sides. In a gap with at least four omissions reserve the first and last two, then charge eligible members towards the fixed empty gap as above. This leaves at most $R+1-4$ choices. If no such gap exists, at most $\lfloor(R+1)/2\rfloor-1\le R-3$ members lie between two eligible gaps. Merged degree four needs $R-2$ contacts, so such a label must contain $x$ by the passage property. If two merged neighborhoods of degree four were equal, we could reach one of their labels from $x$ via the other label and a common interior point. This would make it the last label on a two-label path, a contradiction. Thus the degree-four labels have distinct neighborhoods. Applying (D+) with $c=2$, we obtain $w_D+1\ge5+\beta(p-3)\ge1+\beta p$.
	
	\subsubsection{Counting losses}
	
	For the rest of this subsection assume $R\ge5$. Let $P$ count unused labels contained in $Y$, called missed pure labels. Charge one unit for each singleton exception and two for each exceptional pair, in total $D_0$. Summing the bounds over the components and allowing for unused points, we obtain
	\[
	(R+1)(e-z-P)\le R(n-z)+D_0,\qquad
	e-z-R(n-e)\le rP+D_0 .
	\]
	
	Assign each singleton loss to a slot touched by its component, at most $R-1$ per slot. The route from each of its $R$ contacts to the slot has at least three incidences, excluding both slot ends from the contacts. If the following end is in a missed pure label $f$, all successors of these contacts avoid $f$. Otherwise cut the last incidence of the slot and a step from a contact to its successor. Join the starts through the component and the ends through $f$, gaining a step. The same restriction holds for the reverse orientation. For $P>0,\ z\le2R$ both slot ends must avoid $f$, since $R+r>z$. There are at most $R-2$ such slots, hence at most $(R-1)(R-2)$ losses. For $P>0,\ z=2R+1$ some slot has both ends in $f$. Its contacts would have to avoid both shifts of $f$, distinct by oddness, so this slot is unavailable.
	
	Let $U,V$ denote the distinct $(R-1)$-element contact sets of a two-label exception and $T=U\cup V$, with $|T|=R-1+b$. Two contacts assignable to opposite labels admit a two-step passage and cannot be consecutive. When $b=1$ every pair is assignable, so $T$ is independent with gaps two except possibly one of three. We show that every other exceptional pair has the same union. Indeed if $x\notin T$ is its contact, orient the cycle so that $x$ follows $y\in T$. On its opposite label choose $v$ avoiding $x,y$ (at most one is present), the successor of $x$ and the end of the possible long gap. This is possible since $R-1\ge4$. For $u$ the strict predecessor of $v$ in $T$, the cuts $yx$ and the arc from $u$ to $v$ are disjoint, costing at most three steps. Joining $y,u$ and $x,v$ through the respective components gains four.
	
	There are at most $R-1$ such components. Each is still a component after deleting $T$, since neither exterior point meets a slot and the two labels have no other contacts. Each also supplies a two-label passage on every pair in $T$. Thus $R$ such components would imply $e\le L$ by Section~\ref{passage:short}.
	
	If no $b=1$ occurs, choose one adjacency per exceptional pair, possible since $|T|\ge R+1$. Its two ends are exclusive to one label. Two components cannot choose the same adjacency. Their opposite contact sets would lie on a path of at most $2R-3$ points avoiding the adjacency and both neighboring points. We claim that the two sets have distinct representatives at distance at most two. Otherwise each of their $s\ge1$ common points is at distance at least three from every other point of the union. For $s=1$ the union fills the path, while for $s\ge2$ it needs at least $2R-2-s+2(s-1)>2R-3$ positions. Cut the adjacency and the short interval between the two representatives. Join starts and ends separately through the two components in the appropriate order. Four steps replace at most three. Hence in either case
	\[
	D_0\le K(R-1)+2K=K(R+1).
	\]
	
	If an exceptional pair occurs, then $P\le3R+1$, improved to $P\le R$ for $z\le2R$. To see this, in either orientation the contacts whose successors belong to a given $f$ must all belong to a single exclusive set whenever there are at least two. Otherwise their successive steps can be replaced by the two-label route and $f$, gaining a step. For $b=1$ each of $T+1,T-1$ meets $f$ at most once. At $z=2R$ this gives at most $R$ choices. At $z=2R+1$ their intersection has size $R-1$. Using any one of these points determines $f$, and avoiding the intersection leaves $R+2$ positions, giving at most $2R+1$ choices in all. For $b\ge2$ at least $b-1$ successors belong to $f$. At $b=2$ there are at most $R+1$ choices with a single successor and at most $2R$ with two. At $b\ge3$ the label avoids one of $U+1,V+1$, giving at most $2(R+2)$. For $z\le2R$ at least $b$ successors are required, exhausting one exclusive set and determining the label in at most two ways.
	
	\subsubsection{The numerical comparison}
	
	Let $C=\binom{k-3}r$, $\delta=n-e$. Since $e>L$, we have $\delta\le R$ in the odd case and $\delta\le0$ in the even case. By $e>B$, $e\ge C+1+3(n-k+4-R)/R$. Since $k+R-4\le3R$,
	\[
	\frac{R(C-8)}{R-3}\le e-\frac{3\delta}{R-3}
	\le K+D_0+rP+R^2(1-\varepsilon).
	\]
	For the second inequality, use $e\le z+D_0+rP+R\delta$, $z\le K$ and $0\le R-3/(R-3)\le R$.
	
	For $r\le13$, Section~\ref{ourcore} excludes complete sets of orders strictly between $\max\{r+1,k-6\}$ and $k$. At each such order $r+a$ delete a point at cost at most $a$ for $k=2r-1$, or $\max\{r,a+2\}$ for $k=2r$. Indeed a prescribed forest has at most $k-r-a$ steps, so if all degrees exceed the indicated cost, the reversal in Section~\ref{bridge} and completion in Section~\ref{uni:complete} apply whenever at least $r+a$ labels are present. With fewer labels the bound is immediate, as the final binomial is at least the final order and each further allowance is at least one. Smaller point sets can be padded to the starting order.
	
	For $8\le r\le13$ the five deletions from $K$ to $k-6$ cost at most $5r+1$. Thus the right side is at most
	\[
	8r^2+r\binom{k-6}r,\qquad
	\frac{r\binom{k-6}r}{C}
	\le \frac{r(r-3)(r-4)(r-5)}{(2r-3)(2r-4)(2r-5)}.
	\]
	The last expression increases with $r$, since each of the three ratios obtained by pairing the factors in order increases with $r$. It is below $3/10$ at $r=8$ and $9/10$ at $r=13$. For $r=8$ use $(7/4-3/10)495-14>8\cdot8^2$. For $9\le r\le13$ use $(4/3-9/10)\binom{2r-4}r-14>8r^2$, true at $r=9$ since $\binom{14}9=2002$, and preserved by more than doubling of the binomial. Both contradict the comparison.
	
	For $(7,13),(7,14),(6,12)$ the same deletion down to $r+1$ points bounds the total number of labels supported on $K$ points by
	\[
	8+\sum_{a=2}^5a=22,\qquad 8+4\cdot7+8=44,\qquad
	7+3\cdot6+7=32,
	\]
	respectively. At $(7,14)$ we get $13+13\cdot7+7\cdot44<6(330-8)/3$.
	
	For $(r,k)=(7,13)$, an exceptional pair implies $P\le6$. If $P>6$, there are only singleton losses, at most $(R-1)(R-2)=20$ since $z\le2R$. The right side of the comparison is therefore at most
	\[
	12+36+\max\{84+7\cdot6,\ 20+7\cdot22\}
	=222<224=6(120-8)/3 .
	\]
	
	At $(6,12)$, nine and ten points support at most 19 and 25 labels. Maximize pure slots on the defining point set of a longest cycle as in Section~\ref{bridge}. If $P\ge24$, then $10\le z\le11$ and at most one point avoids all missed pure labels. Thus all but at most two slots are pure. The resulting $24+z-2$ pure labels exceed the respective bounds 25 and 32. Hence $P\le23$. For $P>16$ there is no exceptional pair, and at most ten slots can receive singleton losses, giving $D_0\le40$. The same comparison now yields
	\[
	5(84-8)/2=190
	\le 11+\max\{66+6\cdot16,\ 40+6\cdot23\}=189,
	\]
	the last small-rank contradiction.
	
	Finally for $r\ge14$ let $v$ be the maximum complete order at least $r+2$, or zero if absent. Use the higher-rank core bound $\binom vr/C\le1/[2(r+3)]$. Delete points until $\max\{v,r+1\}$ remain. We lose at most $(r-2)(r+1)$ labels, so $P\le\binom vr+r^2$. The comparison now has right side at most
	\[
	r\binom vr+r^3+3r^2-r<C/2+2r^3<C-8.
	\]
	Indeed $\binom{2r-4}r>4r^3+16$ at $r=14$, and the ratio at the next rank is $(2r-2)(2r-3)/((r+1)(r-3))>2$. This proves the upper bound at both lengths except for the two smallest pairs.
	
	\subsection{\texorpdfstring{The pairs $(6,11)$ and $(5,10)$}{The two small boundary cases}}\label{small:boundary}
	Assume $n\ge15$ for $(r,k)=(6,11)$ and $n\ge13$ for $(r,k)=(5,10)$. Let $m=e(H)$ and suppose that $m>M$. The separating pairs with two budgets at least $R$ have been excluded in Section~\ref{sec:twoRnew}. In particular at rank six each such point-terminal branch satisfies $m_i\le5\lfloor p_i/5\rfloor$, by \hyperref[term-round]{the rounding bound} and $p_i\ge5$. We can thus use the component count of Section~\ref{sec:twoRnew} for the survivors.
	Let $Z$ be a longest cycle with $z$ defining points $Y$, chosen to maximize the number of pure slots on this set. Let $P_0$ count the missed pure labels. We first bound the number of labels supported on $v$ points. For $r=6$ and $v=7,8,9,10$, the bounds are $7,9,12,13$, respectively. For $r=5$ and $v=7,8,9$, they are $7,11,14$, respectively.
	
	We have already excluded a complete $(k-3)$-set. At rank six, the first reversal applies up to $11-v$ prescribed steps at degree $v-5$. For $v=8,9$, delete a point of degree at most $v-6$ and apply the preceding bound. If there is no such point, the reversal argument forces completion. At least fourteen labels on ten points would leave at most four points of degree below five, since five such points see at least $28-5>20$ incidences. By the bounds for smaller sets, any one, two, three or four low points meet at least $2,5,7,13$ labels, respectively. By Hall's theorem we can assign two distinct labels to each low point, with no label assigned twice. Make the other points universal and take a spanning path with any two prescribed ends, separating the low points by high points. Even with both ends high there are five available gaps. Reverse the additions with the closing pair prescribed. A two-fan from an outside point then closes this path with at least two more labels.
	
	At rank five a family of eight labels on seven points corresponds to eight omitted pairs. For a single free step, Hall's condition fails only if its ends meet every omitted pair. Two disjoint steps have just four two-point covers. For adjacent steps $yx,xz$ the seven possible covers are the six pairs at $x$ and $yz$. Three steps have at most three two-point covers (a three-edge path, a two-edge path plus an edge, or a matching), and five steps have none. Hence only the singleton and adjacent-step obstructions matter. There is at most one obstructing singleton, as two pairs have at most seven common covers. Keep it out of the free steps by separating its path components in the cyclic order of the at least four prescribed components, counting isolated points. If its ends are in the same component they cannot be joined by a free step. This prevents the adjacent obstruction as well, since the full star must be centered at an end of the singleton and every omitted pair off the star meets the other end. If no singleton obstructs the choice, at most one center can have a full star. We need only consider the case when this center is isolated in the prescribed forest. Three choices of a pair of neighboring components suffice to avoid the two off-star pairs. The prescribed-forest criterion now excludes eight labels.
	
	Suppose that there are at least twelve labels on eight points or at least fifteen labels on nine points. Use the second reversal at degree $v-2$, calling the points below this threshold low. This threshold suffices also when only one step is prescribed on eight points. On eight points five low points would receive at least $36-10>25$ incidences. With four low points we must have exactly twelve labels. Each low point has degree five. Exactly four labels meet the low set once and the others meet it twice. Indeed there are only four possible singletons, and the incidence sum is twenty. The eight pairs on the low set form a four-regular multigraph, which has disjoint edges since it is neither a star nor supported on a triangle.
	
	On nine points at most six are low. Otherwise each label would meet any seven low points at least three times, whereas $3\cdot15>7\cdot6$. With five low points, pairs on them from the at least ten labels meeting two or more cannot form a star (the center has degree at most six) or a triangle (the two remaining points each have degree at least four, with at most one singleton). A disjoint pair of edges has distinct representatives unless one label contains four low points, in which case choose a pair from another label first and then avoid it. With six low points each label meets them at least twice. At most $36-2\cdot15=6$ labels can meet them more often, so at least nine meet them exactly twice. Their pairs are distinct and contain a path on five points. Indeed a point of degree at most one leaves a five-set missing at most two edges, and otherwise the graph is connected by its size and a longest path on at most four points can be closed and extended.
	
	If all points are high, extend the prescribed forest to a cyclic order and assign distinct real labels to all free steps. Otherwise, for $b$ low and $g$ high points, prescribe $i_L,i_H$ same-side steps on the respective sides. Choose $\max(i_L,b-g+i_H)$ low-low steps in total. The only extra steps except when $b=6$ are obtained from the disjoint pairs above, avoiding the prescribed low end of a mixed step if needed. For $b=6$ a high-high step needs the whole five-point path. A mixed step needs three edges of the path with the specified low end of degree at most one. A low-low step needs a matching of two other edges, possible by the two alternating matchings of the path. The union with the prescription is a linear forest. Join high points into as many paths as there are low paths. One mixed prescription needs its high point kept at an end. Two occur only at order eight with no other prescription and $b\le g$. For $b\ge2$ keep distinct prescribed high points on distinct paths or a twice-used high point isolated. For $b=1$ choose the two prescribed high points as the ends of their path. The two classes of paths can thus be alternated with the specified links. Indeed the links on the contracted paths are either disjoint or share a path that has compatible ends, and the only double link occurs with one path on each side.
	
	For the mixed steps, it suffices to check Hall's condition on sets of low points. Each low point needs at most two labels. At order eight with at most three low points no extra pair was taken. Single points have degree at least five and two together see at least six labels. With four low points each retains at least four labels, since the extra pairs are disjoint, and a label sees at most two. At order nine the corresponding neighborhood lower bounds are $4,8,9,14$ on sets of one through four. For at most five low points the loss is at most two. With six low points each loses at most two individually. When four labels were used there are only four mixed steps, and otherwise at most three labels were used and there are six mixed steps. Thus Hall's condition holds in every case. Since the high points are universal, we can assign unused labels to the remaining steps. Undoing the added incidences and applying the completion argument proves the asserted bounds.
	
	At rank five $P_0\ge8$ forces a union of size at least eight, so at least $16-z\ge7$ additional pure slots, impossible. At rank six suppose $P_0\ge6$, maximizing the union $U$ among the permitted choices. If $|U|\ge9$ there are at least eight pure slots besides the missed labels. Otherwise $7\le |U|\le8$, and at most one missed label can have a point of its own, since two would leave at least four distinct six-sets on at most six points. Every step covered by one of the other missed labels has its representative inside $U$. Otherwise exchanging these two labels preserves all points of $U$ and adds a new point, contrary to the choice of $U$. On seven points these labels cover every pair. On eight they miss at most two steps, by the three-edge cover count. Either way there are at least four more labels there, contradicting the caps. Therefore
	\[
	P_0\le5\ (r=6),\qquad P_0\le7\ (r=5).
	\]
	
	\paragraph{Rank six.} Let $n=8+5u+v,\ 0\le v\le4$, $p=m-z,\ w=n-z$. Since $m\ge B+1$, $m\ge L+1$ and $z\le10$, we have
	\[
	6p-5w\ge
	\max\{124-7u-5v,\ 5u-14-5v+30\mathbf1_{\{v=4\}}\}\ge31.
	\]
	For $v\le3$ use the first bound up to $u=11$ and the second from $u=12$ onwards. For $v=4$ switch to the second bound at $u=11$. The boundary component estimate gives $6p-5w\le6P_0+b+2e$, where $b$ counts components with one surviving singleton meeting a slot through its component, and $e$ counts pairs of labels on the same two exterior points avoiding all slots.
	
	Suppose that a component $D$ supplies two-step routes between any two of five contacts $T$. Each gap has at least four incidences. Since $2z\le20$, all five gaps have exactly four. No interior position of a gap meets $D$. Otherwise, join such a position to a first internal vertex of a four-edge route through $D$ between the ends of the gap. The two parts of the gap have total length four. The two parts of the route, each extended by the new link, have total length greater than four. One part of the gap could therefore be replaced by a longer path. No link avoiding $D$ joins interiors of different gaps. Cutting both prefixes or both suffixes costs at most four incidences, and the route through $D$ plus the link gains length. Thus a component $C\ne D$ after deleting $T$ meets at most one gap interior. We claim that every passage in $C$ has at most two labels. If its ends are consecutive in $T$, close it through the four other gaps. If one of these gaps meets $C$ in its interior, use a two-step route through $D$ in its place. These four gaps account for eight labels, so at most two remain for the passage.
	
	Number the points of $T$ cyclically from 0 to 4. For nonconsecutive ends, say $0,2$, consider the orders $0,1,4,3,2$ and $0,4,3,1,2$. Each uses three gaps and one two-step route through $D$. The only gap they share is $34$. Thus one order closes the passage without using any internal vertex of $C$, unless $C$ contains the interior of gap $34$. Only the pair $0,2$ could then have a longer passage. Link either $3$ or $4$ to the first interior hit of that passage through $C$. Both continuations use at most four incidences including the link, forcing a six-incidence passage and a one-incidence link to its middle label. Every neighbor of $3,4$ in $C$ would therefore be that same label, impossible on gap $34$.
	
	By the short passage count each such $C$ has exactly two labels. If one has just two private points, the labels have different four-subsets of $T$ as contacts. They offer a two-step route between any two points of $T$. If this component contains a gap interior, first replace that gap by a route through $D$. Repeating the argument with this component in place of $D$, we obtain exactly two labels in $D$ as well. Hence $m\le2\lfloor(n-5)/2\rfloor$. Otherwise each component other than $D$ has at least three private points and only two labels. The five gap interiors lie in distinct such components. Since $D$ has no slot contact, the component estimate shows that it has at least as many private points as labels. Counting the five points of $T$ as well, we obtain $n-m\ge5+5=10$. Both alternatives contradict $m>L$.
	
	For an exceptional pair let $T$ be the union of its two distinct four-point contact sets and $s=|T|$. There are at least $2s-z$ adjacencies and at most $2(s-5)$, since each must lie within an exclusive set. Thus $z=10$. The case $s=5$ was just excluded. There are two exclusive runs of length $s-4$, isolated common points, and one outside point between runs. If a pure label were missed, at least $s-4$ contacts would have their successor on it. All these contacts belong to one exclusive run by cutting forward at two contacts and joining through the pair and the missed label. Consequently every run starts on the missed label, as all $10-s$ outside points must have successors there. Reversing the orientation shows that the label also contains the last point of every run, contrary to the forward restriction.
	
	Every slot inside an exclusive run is pure. A contact with the pair would lengthen one incidence. Otherwise an impure slot returns through the exterior to another cycle position. For a slot hit, orient so that both slots start in $T$ and cut their initial incidences. For a point hit with a cyclic neighbor in $T$, cut toward that neighbor and from the first slot in the same direction. The new link and a passage through the pair are longer than the cuts, even with just one label on the passage. A hit at a slot end directly lengthens the incidence. The only other hit is a singleton common point. Orient toward a next run that is common or belongs to the other exclusive set. Cut to its first point and from the original slot to its next point, at cost five incidences against at least seven gained. Replacing an internal slot by its corresponding exterior label would thus leave a missed pure label and preserve any second exceptional pair. Hence $e\le1$, and $e=0$ if $P_0>0$.
	
	Assign each surviving singleton counted by $b$ to a slot touched by its component. There are at most four assignments per slot. Its contact set avoids both ends by direct lengthening. Fix the contact set $S$ of one assigned singleton and consider the other assignments. If an assigned slot starts in $S$, its own trace avoids $S+1$, by cutting the initial incidence and a forward step from $S$ to that trace and reconnecting through the two components. Coincident starts give direct lengthening. Thus $z=10$, the trace is the complement of $S+1$, and the starting point has its predecessor in $S$. An internal slot of $S$ would force $S+1=S-1$, impossible with an adjacency. If $S$ has $l$ runs, there are at most $5-l$ slots with both ends outside $S$. In either direction a slot with just its first end in $S$ must leave a run of length at least two. There are at most $\min(l,5-l)$ such runs. The original assignment also avoids both ends. Thus at most $5-l+2\min(l,5-l)\le7$ slots qualify, so $b\le28$. For $P_0>0$ the same cut with a pure six-set excludes both slot ends altogether, giving $b\le12$. Exchanging a pure representative for a missed pure label leaves the assigned components unchanged. The same exclusions therefore apply to the displaced representative. At $P_0=5,\ b>0$ at most eight points remain after excluding assigned ends. On eight they form a path with at least five covered steps, giving ten labels there by exchange. On seven all pairs are covered and at least four steps remain. The latter argument also works for $P_0=4,\ b\ge5$, when at least two slots were assigned. Smaller supports are impossible. Thus $6P_0+b+2e\le30$, a contradiction.
	
	\paragraph{Rank five.} Let $n=7+4u+v,\ 0\le v\le3$, and again let $p=m-z,\ w=n-z$. Since $m\ge B+1$, $m\ge L+1$ and $z\le9$, we have
	\[
	7p-6w\ge \max\{103-3u-6v,\ n-9+7\mathbf1_{\{2\mid n\}}\}
	\ge50 .
	\]
	Use the first bound up to $u=12$ except at $u=12,v=3$. A component with one surviving singleton and $a\ge1$ erased marks uses at least $1+\lceil5a/4\rceil\ge7(a+1)/6$ points, by integrality for $a=1$ and directly for $a\ge2$. Thus the component estimate yields $7p-6w\le7P_0+E$, where $E$ counts individual labels in isolated singleton exceptions or in exceptional pairs on the same two exterior points. There are at most $3z\le27$ singleton assignments.
	
	For an exceptional pair let $U,V$ be its distinct triples of contacts. Let $T=U\cup V$ and $s=|T|$. Only points in the same exclusive set can be adjacent, so $2s-z\le2(s-4)$, giving $8\le z\le9$. For $s=4$, $T$ is independent and four copies are excluded by the short passage count. Every other union $T'$ satisfies
	\[
	|T'\cap(T+1)|,\ |T'\cap(T-1)|\le1
	\]
	by the two forward or two backward cuts, since the first pair gives two labels and the second at least one. A midpoint of a two-step gap uses both allowances. It forces at least three members of $T$ and no other new point, impossible by independence at size four and by a run of three at size five. Hence $T'=T$ at $z=8$. For $z=9$ number the points cyclically so that $T=\{0,2,4,6\}$. Only $7,8$ remain available outside $T$. For size four one can move $6$ to $7$ or $0$ to $8$, but both moves cannot coexist by the shift condition. For size five one can add $7$ or $8$, since using both would force deletion of both $0,6$. Size six would give a run of four. Thus at most twelve labels occur in size-four pairs.
	
	Two larger unions cannot share an adjacency $0,1$. Their opposite triples lie in the interval $[3,z-2]$ of at most five positions. There are distinct representatives at distance at most two, since a point exclusive to one triple has at most two more distant positions, and equal triples have a short gap. Match $0,1$ to the representatives in cyclic order, so two forward cuts of total length at most three are replaced by two two-step passages. Since there are at most nine adjacencies, at most eighteen labels occur in larger unions. If a union of size four also occurs, the preceding list leaves only two possible adjacencies, so at most four labels occur in larger unions. Overall at most eighteen labels occur in pairs and $E\le45$.
	
	For $P_0>0$ every missed pure label $f$ avoids the ends of an assigned slot. Indeed orient from a putative end $x\in f$. The assigned four-set avoids $f+1$, as at rank six, forcing $z=9$ and determining $f$ uniquely. In particular $x-1\in f$, so exchange on the step into $x$ gives a different missed label there, impossible. Thus at most three slots are assigned. If $P_0\ge4$ even one assignment leaves at most seven points for the four labels. On seven they cover at least four of the six remaining path steps by the three-edge cover count. On six they cover every step. Exchange supplies too many labels in either case. Thus $7P_0+E\le\max(21+9+18,28+18)<50$ for $1\le P_0\le4$.
	
	Finally, suppose $P_0\ge5$. We have excluded all singleton assignments. We show that no exceptional pair remains either. For each missed $f$, the predecessors of $f\cap(T+1)$, when at least two, must lie in one exclusive set by the forward cut. The reverse rule holds as well. For $s=4$ a midpoint in $f$ forces $f$ to consist of $T$ and that midpoint. Substitution on an incident step contradicts uniqueness. Thus $z=9$ and all missed labels lie on $\{0,2,4,6,7,8\}$. The five labels cover the three steps there, contradicting the six-point cap by exchange. For $s=6$ avoid one of $U+1,V+1$ and one of $U-1,V-1$. The avoided triples are distinct. A triple cannot be invariant under shift by two on eight or nine positions, and if one triple were a two-shift of the other then an adjacency in either would give a forbidden cross adjacency. Hence at most five points remain for each of the four choices. For $s=5$, two adjacencies give runs of lengths $2,2,1$. The $11-z$ one-point gaps account for the entire intersection of $T+1,T-1$. Their union misses just one point, so $f$ must take it and two disjoint shifted exclusive pairs, giving at most four choices. One adjacency gives $z=9$ and $T=\{0,1,3,5,7\}$. The shifts intersect in $\{2,4,6,8\}$. Two of these in $f$ would be the shift in both directions of the same exclusive pair other than $\{0,1\}$, impossible. If one is taken, at least one of $0,1$ is taken. With $1$ only $2$ is possible by the forward rule, with $0$ only $8$ by the reverse rule. Together with $T$, this leaves just three choices. All cases contradict five missed labels. Hence $E=0$ and $7P_0+E\le49$, the final contradiction.
	
	\subsection{Matching and deletion above twice the rank}\label{uni:delete}
	For $r\ge3$ and $n\ge k\ge2r+1$, let
	\[
	s=k-3,\qquad x=n-s,\qquad w=k-t,\qquad c=\binom t{r-1}.
	\]
	Then $s-w=t-3$ and $L=\binom wr+c(x+t-3)$. We use the same deletion argument for $k\ge2r+2$ when $r=3,4$ and for $k\ge2r+1$ when $r\ge5$.
	
	A family of sets is \emph{Sperner} if no member properly contains another. For such a family on $v$ points, the sum of $1/\binom vi$ over all members, where $i$ is the size of the member, is at most one. Indeed, at most one member is an initial segment of a random ordering of the points. For a fixed $i$-set the probability of this event is $1/\binom vi$. We refer to this bound as the chain inequality.
	
	Match as many labels as possible to distinct pairs they contain. Let $G$ be the graph on all $n$ points whose edges are the matched pairs. Among all maximum matchings, choose one for which $G$ has as few components as possible and, subject to this, as few blocks as possible. Every cycle of $G$ lifts to a Berge cycle of $H$. Starting from the unmatched labels, follow unmatched incidences from labels to pairs and matched incidences from pairs to labels. Let $\mathcal U$ be the family of labels reached and let $J$ be its pair shadow. Every pair of $J$ is matched to a label of $\mathcal U$, since otherwise there is an augmenting path. Thus the number of unmatched labels is $|\mathcal U|-e(J)$, and
	\[
	e(H)=e(G)+|\mathcal U|-e(J).
	\]
	Let $\mathcal F=\mathcal U\cup(E(G)\setminus E(J))$. This family is Sperner and has $e(H)$ members. If a point has current degree $a$ in $G$, the members of the current family containing it form, on removing that point, a Sperner family of singletons and $(r-1)$-sets on its neighbors. By the chain inequality, deleting the point removes at most $b(a)=\max\{a,\binom a{r-1}\}$ members.
	
	Every nonisolated point of $J$ has degree at least $r+1$ in $J$. Indeed, if a point has degree $i>0$, the $i$ pairs at this point are matched to distinct labels in $\mathcal U$. On an alternating path to one of these labels, the first label containing the point is either unmatched or reached through a pair avoiding the point. This is an additional label. Hence $\binom i{r-1}\ge i+1$, so $i\ge r+1$. It follows that no sequence of deletions at current degree at most $r$ can remove a nonisolated point of $J$ or a label of $\mathcal U$.
	
	\paragraph{A degree test for prescribed pairs.} Let a graph on $p$ points and a linear forest of $i$ prescribed pairs on these points be given, where $p\ge i+3$. Suppose that even after adding the prescribed pairs there is no Hamilton cycle containing all of them. We claim that for some $i<j\le\lfloor(p+i-1)/2\rfloor$ at least $j-i$ points have degree at most $j$. Add edges until the graph is maximal subject to having no such cycle. For each missing edge $uv$, adding $uv$ and then removing it from the resulting cycle leaves a spanning $u,v$-path containing the forest. If $d(u)+d(v)\ge p+i$, then among the $p-1$ consecutive pairs $ab$ on the path from $u$ to $v$, at least $d(u)+d(v)-(p-1)\ge i+1$ satisfy $av,bu\in E$. Choose one outside the forest. Replacing $ab$ by $av,bu$ closes the path to the desired cycle, a contradiction. Now choose a missing edge $uv$ of maximum degree sum, with $j=d(u)\le d(v)$. Then $2j\le p+i-1$. Each of the $p-1-d(v)\ge j-i$ nonneighbors of $v$ other than $v$ has degree at most $j$. If $j\le i$, use $u$ alone and the index $i+1$. The same bounds on the degrees hold in the original graph. For $p\ge4$, take $i=1$ and delete the prescribed edge from the resulting cycle. Thus a graph of minimum degree greater than half its order is Hamilton-connected, that is, every two distinct vertices are the ends of a spanning path. The assertion is immediate for $p=3$.
	
	We show that for some $2\le a\le t$ we can reduce $G$ to $k-a$ points by deleting vertices of current degree at most $a$. We need two results. By Bondy and Jackson~\cite{BJ}, in the form stated in~\cite[Theorem~2.2]{NY}, two prescribed vertices of a $2$-connected graph of order at least four are joined by a path of length at least $d$ if all but at most one of the other vertices have degree at least $d$. Let the $a$-core of a graph denote the subgraph left after deleting vertices of current degree at most $a$ until no such vertex remains. By Kopylov's theorem~\cite[Theorem~5.1]{FKL}, if a $2$-connected graph of order at least $k$ is maximal subject to having circumference less than $k$, then either its $t$-core is empty or its $t$-core has order $q$ with $t+2\le q\le k-2$ and coincides with its $(k-q)$-core.
	
	Suppose that a block $B_0$ of $G$ contains an edge $xy$ for which $B_0-xy$ is still $2$-connected. We claim that the label matched to $xy$ is contained in $V(B_0)$. Otherwise choose an outside point $z$ in that label. If $z$ is in another component, replacing $xy$ by $xz$ decreases the number of components. Otherwise the part containing $z$ attaches to $B_0$ at a unique point. Choose an endpoint of $xy$ different from the point of attachment and join it to $z$. This pair is unused, and the replacement merges an outside block with $B_0-xy$, decreasing the number of blocks. Both possibilities contradict the choice of the matching, proving the claim.
	
	It follows that no block of $G$ of order $k-1$ is Hamilton-connected. Indeed, such a block would be $3$-connected, since deleting any two vertices leaves the interior of a spanning path between them. Deleting any single edge would therefore preserve $2$-connectivity. By the preceding claim, all labels matched to edges of the block would lie in the block. Since $n\ge k$, a two-fan in the incidence graph from an outside point to the block yields an ear with distinct ends in the block. Each label of the ear contains an outside point. Hence a spanning path of the block between the ends of the ear uses none of these labels. Together they form a Berge cycle of length at least $(k-2)+2=k$, a contradiction.
	
	We count bridges as blocks. A nontrivial block is a $2$-connected block of order at least three. A graph of order at least two has property $\mathcal P_L$ if every two distinct vertices are joined by a path of at least $L$ edges.
	
	Let $J_1,J_2$ be subgraphs of $G$ meeting in at most one vertex, where $J_i$ has property $\mathcal P_{L_i}$ and $L_i\ge3$ for $i=1,2$. We claim that $L_1+L_2<k$. For disjoint subgraphs, incidence $2$-connectivity gives two vertex- and label-disjoint Berge connections between their vertex sets. Choose them with minimum total length, and stop them at their first contacts with the two sets. Their internal defining vertices avoid both sets. If a connection label is matched to an edge in $J_i$ but is not the label nearest $J_i$ on its connection, at least one end of that edge is unused by the other connection. Starting there shortens the chosen connection, contrary to minimality. Thus only endpoint labels can conflict with labels of an internal graph path.
	
	For each such endpoint label, choose an endpoint of its matching edge as the new connection endpoint. These choices can be made distinct on each side. Two conflicting labels correspond to distinct pairs, from which we can choose distinct points. With just one conflict we can avoid the other fixed endpoint. Take a long graph path between the chosen endpoints in each $J_i$. A matching edge whose label conflicts with a connection can occur only as its first or last edge. If it occurs, remove that edge and move the connection endpoint across it, using the same original hyperedge. Since $L_i\ge3$, each path still has an edge after at most two such deletions. If the connections have total length $h$ and $b$ internal edges were removed, then $b\le h$ because the removed edges have different matching labels among the connection labels. The resulting original Berge cycle has length at least $L_1+L_2-b+h\ge L_1+L_2$. Thus $L_1+L_2<k$. If $J_1,J_2$ meet at $v$, use one shortest connection in the incidence graph with $v$ deleted. Join its endpoints to $v$ by the two long internal paths. The same argument applies, choosing the endpoint different from $v$ whenever a conflicting matching edge contains $v$.
	
	Let $a\ge2$ and fix a vertex $z$ of a $2$-connected block without $\mathcal P_{a+1}$. We show that all vertices of the block other than $z$ can be deleted at current degree at most $a$ within the block. Repeatedly delete such vertices, keeping $z$. If any other vertex remains, choose a remaining component containing such a vertex. If this component is $2$-connected, take the whole component. Otherwise take an end block whose interior avoids $z$. It cannot be a bridge, since its end in the interior would have been deleted. In either case all but at most one of the vertices in the chosen block have degree at least $a+1$ within it. Its order is at least $a+2\ge4$, so it has $\mathcal P_{a+1}$ by the Bondy--Jackson theorem. By Menger's theorem, any two vertices of the original block can be joined to distinct vertices of this block by disjoint paths, possibly of length zero. Stop both paths at their first contacts and join the contacts by a path of length at least $a+1$ inside the chosen block. Thus the original block has $\mathcal P_{a+1}$, a contradiction.
	
	By the bound on $L_1+L_2$, at most one block has $\mathcal P_{t+1}$, since $2(t+1)\ge k$. Keep that block, if present, and remove the others starting at the leaves of the block trees. Use the preceding deletion procedure to retain each attachment, deleting bridges and isolated vertices directly. If all vertices can be removed at this threshold, stop at $w=k-t$ vertices.
	
	Otherwise the retained block $B_0$ has a nonempty $t$-core $C_0$. If $|B_0|\ge k$, saturate $B_0$ subject to circumference less than $k$ and let $Z$ be the vertex set of the resulting $t$-core. By Kopylov's theorem, $C_0\subseteq Z$, $|Z|\le k-2$ and $Z$ is also the $(k-|Z|)$-core of the saturated block. If $|B_0|<k$, let $Z=V(B_0)$. In either case the $a$-core of the original $B_0$ lies in $Z$ whenever $a\ge k-|Z|$. This inclusion is the only use of the added edges.
	
	The graph $G[C_0]$ is Hamilton-connected by the degree test, since its minimum degree is at least $t+1$ and $|C_0|\le k-1$. Take a largest set $Y_0\subseteq Z$ for which $G[Y_0]$ is Hamilton-connected, and let $q=|Y_0|$. Then $t+2\le q\le k-2$. Indeed, equality $q=k-1$ would give the forbidden Hamilton-connected block of order $k-1$.
	
	Now let $a=k-q$. Then $2\le a\le t$. Since $G[Y_0]$ has $\mathcal P_{q-1}$ and $(q-1)+(a+1)=k$, no other block has $\mathcal P_{a+1}$. Thus in the original graph we can remove the other blocks at this threshold, retaining their attachments as before. Continue inside $B_0$ until $q$ vertices remain or the process stops on a set $U$ of $u>q$ vertices. In the latter case $U\subseteq Z$ by the inclusion above, so $G[U]$ is not Hamilton-connected by maximality of $Y_0$. Apply the degree test to one pair of endpoints with no spanning path. At least $j-1$ vertices have degree at most $j$ for some
	\[
	a+1\le j\le\lfloor u/2\rfloor\le t.
	\]
	Delete just $u-k+j$ of them. This number is positive and at most $j-1$ since $q<u\le k-1$. This leaves $k-j$ vertices. Since $a<j$, every deletion was at degree at most $j$, as required.
	
	If the $t$-core of $G$ has more than $w=k-t$ vertices, no deletion at degree at most $t$ removes any vertex of this core. Hence the threshold obtained above must satisfy $a<t$.
	
	For an edge-maximal $H$ we use the extension property of Section~\ref{uni:complete} on $k-\ell$ surviving points, where $2\le\ell\le4$. If every nonempty linear forest of at most $\ell$ prescribed steps extends to a cyclic order with distinct representatives on the surviving points for all other steps, then the surviving set is complete.
	
	\subsection{The initial interval at long lengths}\label{uni:longinit}
	Let $r\ge3,\ n\ge k\ge2r+2$, and take $H$ edge-maximal. Recall that $s=k-3$, $x=n-s$, $w=k-t$ and $c=\binom t{r-1}$. Use the matching and the deletion order of Section~\ref{uni:delete}. Here and in the next subsection $Q$ denotes a set of points. For some $2\le a\le t$ the last $k-a$ points form a set $Q$ with
	\begin{equation}\label{uni34:deletion}
		e(H)-(x+a-3)b(a)\le|\mathcal F[Q]|\le\binom{k-a}r,
		\qquad b(a)=\max\left\{a,\binom a{r-1}\right\}.
	\end{equation}
	Indeed, each deletion costs at most $b(a)$, and the chain inequality on $k-a\ge w\ge r+2$ points gives the second bound. Consequently
	\[
	e(H)\le f(a):=\binom{k-a}r+(x+a-3)b(a),\qquad f(t)=L .
	\]
	The sequence $f$ is convex on $[2,t]$. Both sequences in the maximum defining $b$ are nondecreasing and convex, so their maximum has the same properties. Multiplication by the nonnegative increasing affine factor $x+a-3$ preserves convexity.
	
	We now assume $2\le d=n-k+2\le r-1$ and let $p=k-2$. It suffices to consider $e(H)\ge\binom pr+2$. Since $x=d+1\le r$ and $b(3)=3$,
	\[
	f(3)\le\binom{p-1}r+3r\le\binom pr ,
	\]
	where $\binom{p-1}{r-1}\ge\binom{2r-1}{r-1}\ge3r$. If $t\ge4$, expanding with $p=w+t-2$ and $w\ge t+1$ gives
	\begin{align*}
		\binom pr-\binom wr
		&\ge (t-2)\binom{t+1}{r-1}+\binom{t-2}2\binom t{r-2}\\
		&=(t-2)c+\binom{t-1}2\binom t{r-2}
		\ge(t+r-3)c .
	\end{align*}
	The last step uses $\binom{t-1}2\ge t-r+2$ and $(t-r+2)\binom t{r-2}=(r-1)c$. Thus $f(t)\le\binom pr$ since $n-w\le t+r-3$, and this bound already holds for $t=3$. Since $e(H)\ge\binom pr+2$, convexity on $[3,t]$ forces $a=2$. The numerical comparison $L\le\binom pr$ also holds at $k=2r+1,\ r\ge4$, since the expansion needs only $t\ge4$ and $w\ge t+1$.
	
	It follows from \eqref{uni34:deletion} that $|Q|=p$ and
	\[
	\binom pr-|\mathcal F[Q]|\le2d-2\le2r-4
	<\binom{p-2}{r-2}-1 ,
	\]
	using $p\ge2r$. If $J[Q]$ misses a pair, one of its ends has degree $h\le p-2$ in $J[Q]$. The number of members of $\mathcal F[Q]$ through that point is at most
	\[
	\binom h{r-1}+p-1-h\le \binom{p-2}{r-1}+1
	\]
	by convexity in $h$ and $\binom{p-2}{r-1}\ge p-2$. The other $p-1\ge r+2$ points support at most $\binom{p-1}r$ members. By Pascal's identity the deficit is at least $\binom{p-2}{r-2}-1$, a contradiction.
	
	Thus $J[Q]$ is complete. Its pairs have distinct matching labels supported on $Q$, since the deletions preserve all reachable labels. Any linear forest of one or two prescribed steps extends to a cyclic order of $Q$, and the matching supplies the remaining steps. By Section~\ref{uni:complete}, $Q$ is a complete $(k-2)$-set and there are exactly two exterior labels. This gives the upper bound $\binom{k-2}r+2$ throughout the initial interval.
	
	\subsection{The remaining orders above twice the rank}\label{uni:longend}
	We now consider $k\ge2r+3$ for every $r\ge3$, together with $k=2r+2$ for $r=3,4$.
	
	Keep the notation of Section~\ref{uni:longinit} and assume $d=n-k+2=x-1\ge r$. Suppose $e(H)>\max\{A,B,L\}$, omitting $A$ unless $r-1$ divides $d$. All uses of the degree test and the matching below refer to Section~\ref{uni:delete}.
	
	\subsubsection{Triples}
	Here $f(3)=\binom s3+3x=B$ and $f(t)=L$. Convexity in \eqref{uni34:deletion} forces $a=2$, so $Q$ has $k-2$ points and
	\begin{equation}\label{uniend:triples}
		|\mathcal F[Q]|\ge e(H)-2d\ge\binom s3+d+4 .
	\end{equation}
	All reachable triples survive. Hence $G[Q]$ is the pair shadow of $\mathcal F[Q]$, and only the pairs outside $J$ can be matched to labels not contained in $Q$.
	
	Suppose there is a $Q$-ear using at least three labels, or there are two $Q$-ears in different components with distinct end pairs. Let $i$ be the number of ears chosen. Erase from $G[Q]$ the $h$ pairs matched to labels of these ears, and erase the same pairs from $\mathcal F[Q]$. Each erased pair lies outside $J$, since the corresponding label meets the exterior. Hence these pairs are members of $\mathcal F[Q]$, and the reduced graph remains the pair shadow of the reduced family. Only the first and last labels of each ear can contain a pair of $Q$, since each intermediate triple contains two exterior points. Thus $h\le2i$. The prescribed end pairs form a linear forest. If they extend to a cyclic order on $Q$ with all remaining steps in the reduced graph, insert the ears and lift the other steps by the matching. No label is repeated, and the ears supply at least two exterior points, giving a forbidden cycle.
	
	The degree test therefore yields at least $j-i$ points of degree at most $j$ for some $i<j\le t$. At $j=2$ we have $i=1$. Counting at one witness and then on the remaining $s\ge5$ points gives $|\mathcal F[Q]|\le2+\binom s3+h$, contrary to \eqref{uniend:triples}. At $j\ge3$ count at $j-2$ witnesses. Each costs at most $b(j)$ by the chain inequality on its link. The other $k-j\ge w\ge5$ points support at most $\binom{k-j}3$ members. Consequently
	\[
	f(j)<e(H)\le2d+|\mathcal F[Q]|
	\le2d+\binom{k-j}3+(j-2)b(j)+h .
	\]
	Since $f(j)=\binom{k-j}3+(d+j-2)b(j)$, we have $h>d(b(j)-2)$. As $d\ge3$ and $h\le4$, this forces $j=d=3,\ h=4,\ i=2$, with equality in both upper bounds by integrality. In particular a single ear with three or more labels has already been excluded.
	
	In this equality case, deleting the witness $v$ from the reduced family leaves $\binom s3$ members on $Q-\{v\}$. Every pair there excludes $s-2$ triples, each excluded triple being counted at most three times. For $s>5$ each pair would thus exclude more than one triple on average, so all members must be triples. For $s=5$ the presence of a pair forces all three pairs of any triple containing it, hence all pairs by propagation. This would exclude every triple on $Q$, since each contains two points different from $v$. But then $|\mathcal F[Q]|\le\binom62<\binom53+7$, a contradiction.
	
	Thus $Q-\{v\}$ supports all triples. The four erased pairs must contain $v$ by the Sperner property before erasure. The two ears each have two labels, so for distinct exterior points $z,z'$ their labels are $vu_1z,vu_2z,vu_3z',vu_4z'$, where juxtaposition denotes a set and $u_1,u_2,u_3,u_4$ are distinct by the matching. Use these labels in the displayed order on $u_1,z,v,z',u_4$. A spanning Berge path from $u_4$ to $u_1$ on $Q-\{v\}$ closes a cycle of length $s+3=k$. This path exists by Hall's theorem, since each step has $s-2$ choices and a triple covers at most two steps.
	
	All ears now have two labels. The short-ear argument of Section~\ref{uni:complete} applies without assuming $Q$ complete. Every component has at most two exterior points, so there are at least two components. All ears must have the same end pair. This excludes a component on one point, since two different incident triples would have distinct two-point supports and would allow more than one pair of ends. Each component therefore has two points and two labels, giving even $d$ and $e(H)\le\binom{k-2}3+d=A$, a contradiction.
	
	\subsubsection{All ranks at least four}
	Assume $r\ge4$. Here $x\ge r+1$. Sections~\ref{uni:complete} and~\ref{j:core} exclude any complete set of order at least $s$, by the bounds $A,B$.
	
	\paragraph{Restricting the deletion threshold.} Let $Y=\binom sr$ and $M=\binom{s-1}{r-1}$, so $rY=sM$. When $t\ge5$ we have $t\ge r+1$. Hence $c\ge\binom t2$. Since $e(H)>\max\{Y,L\}$, taking the weighted average of $Y$ and $L$ with weights $1-4/c$ and $4/c$, respectively, yields
	\begin{equation}\label{uniend:weight}
		e(H)-4x>
		(1-4/c)Y+\frac4c\binom wr+4(t-3)>Y-M+2s-1 .
	\end{equation}
	To see the second inequality, use $2t-2\le s\le2t-1$ and $w\ge t+1$. It suffices that
	\[
	M\left(1-\frac{4s}{rc}\right)+\frac{4(t+1)}{r}>9.
	\]
	At rank four, $M\ge35$, $s/c\le(2t-1)/\binom t3\le9/10$ and $t+1\ge6$. At higher ranks $t\ge6$, $M\ge\binom94=126$ and $4s/(rc)\le 44/75$, since $(2t-1)/\binom t2$ decreases with $t$.
	
	Since $2s-1>4$, we have $e(H)>Y-M+4x+4=f(4)$. For $t=4$ we have $f(4)=L$ directly. Convexity between $4$ and $t$ now leaves $a=2,3$ in \eqref{uni34:deletion}.
	
	\paragraph{Extending a prescribed forest.} Start with $U=Q$ and let $\ell=k-|U|$. We also allow deletion of one isolated vertex of $J[Q]$ when $\ell=2$, as described below. In either case $\ell=2$ or $3$, and every edge of $J$ keeps its matching label inside $U$. If every nonempty linear forest of at most $\ell$ prescribed pairs extended to a cyclic order with remaining steps in $J[U]$, the matching and Section~\ref{uni:complete} would make $U$ complete. Choose a forest of $i\le\ell$ pairs for which no such order exists. By the degree test, at least $j-i$ points have degree at most $j$ in $J[U]$ for some $i<j\le\lfloor(|U|+i-1)/2\rfloor\le t$. If $j\le\ell$, keep one such point and raise $j$ to $\ell+1\le t$. Otherwise retain $j-\ell$ of the witnesses.
	
	When $v$ points remain, a witness of degree $b\le j$ in the remaining subgraph of $J$ belongs to at most $\binom b{r-1}$ reachable labels and $v-1-b$ pair members of $\mathcal F$. By convexity of $\binom b{r-1}-b$ the sum is at most $v-1+g(j)$, where $g(j)=\max\{0,\binom j{r-1}-j\}$. Delete the $j-\ell$ witnesses in turn and use the chain inequality on the remaining $k-j\ge w\ge6$ points. We obtain
	\begin{equation}\label{uniend:witness}
		|\mathcal F[U]|\le V_\ell(j):=
		\binom{k-j}r+\sum_{i=\ell}^{j-1}(k-i-1)+(j-\ell)g(j).
	\end{equation}
	At $(\ell,j)=(2,3)$ the witness is isolated in $J$, since every nonisolated vertex of $J$ has degree at least $r+1$. Remove it at cost at most $s$ and repeat the extension test with $\ell=3$. It remains to exclude $j\ge4$.
	
	\paragraph{The endpoint comparisons.} For $t\ge5$ it suffices to prove $e(H)-4x>V_2(j)$. Indeed the original deletions cost at most $2(x-1)$ or $3x$, and $V_2(j)=V_3(j)+s+g(j)$ covers the possible further loss of $s$. The sequence $V_2(j)$ is convex on $[4,t]$. The second difference of the binomial term is $\binom{k-j-1}{r-2}\ge1$, offsetting the second difference $-1$ of the sum. The product $(j-2)g(j)$ is convex because $g$ is nonnegative, nondecreasing and convex. The two endpoint tests for \eqref{uniend:witness} use
	\[
	V_2(4)=Y-M+2s-1,\qquad
	V_2(t)=\binom wr+(t-2)c+\frac{(t-2)(2k-3t-3)}2 .
	\]
	The comparison with $V_2(4)$ follows from \eqref{uniend:weight}. To compare with $V_2(t)$, note that $s-w=t-3$ and $w\ge t+1$ give
	\begin{align*}
		Y-\binom wr
		&\ge\sum_{h=1}^{t-3}\binom{t+h}{r-1}\\
		&\ge(t-3)c+\binom{t-2}2\binom t{r-2}
		+\binom{t-2}3\binom t{r-3}
		\ge\frac{5(t-3)+1}{2}\,c .
	\end{align*}
	Indeed, for fixed $t$ the ratios of the last two terms to $c$ increase with $r$. At $r=4$ they are $3(t-3)/2$ and $(t-3)(t-4)/(t-1)\ge1/2$.
	
	Subtracting $V_2(t)$ from the middle expression in \eqref{uniend:weight} and using $k\le2t+2$, we get at least
	\[
	\frac{(c-4)(3t-10)-8-(t-2)(t+1)}2
	\ge\frac{5(t-5)^2+19(t-5)+4}2>0 ,
	\]
	since $c\ge2t$. This proves the desired comparison.
	
	Finally, if $t=4$, then $k=10,\ s=7,\ L=4x+19$. The only remaining index is $j=4$, with $V_2(4)=28$ and $V_3(4)=21$. As $x\ge5$,
	\[
	e(H)-2(x-1)\ge2x+22\ge32,\qquad
	e(H)-3x\ge x+20\ge25 .
	\]
	In the first case we still have at least $32-7=25>V_3(4)$ members if we delete the isolated point. This contradicts \eqref{uniend:witness} in every case.
	
	\subsection{The two boundary lengths in ranks at least five}\label{new:large}
	It remains to consider $r\ge5$ and $k\in\{2r+1,2r+2\}$. Take $H$ edge-maximal. By Sections~\ref{uni:complete}, \ref{j:core} and \ref{all:core}, we may assume that $x\ge r+1$ and that $H$ has no complete $s$-set. Use the matching of Section~\ref{uni:delete} and let $D=\binom sr$ and $Y=\binom{s-1}r$. Since $B>D$, the proposed maximum is at least $\max\{D,L\}$. For $k=2r+1$ we have $L=1+r(n-r)$.
	\paragraph{The case of a full matching.}
	
	First suppose that all labels are matched. If $k=2r+2$, then $e(H)=e(G)\le\binom{k-a}2+a(n-k+a)$. This bound is convex in $a$, so it suffices to consider $a=2,r$. At $a=r$ it is $\binom{r+2}2+r(n-r-2)=L$. At $a=2$ it is $\binom{2r}2+2(x-1)$. When $x=2r$, the latter expression is at most both $D$ and $L$. Since their slopes in $x$ are $0$ and $r$, respectively, the bound is at most $D$ for $x\le2r$ and at most $L$ for $x\ge2r$.
	
	Now let $k=2r+1$, still with all labels matched. We first show that $e(H)\le L$ if $G$ contains a $K_{r,r+1}$ with at most one edge missing. Denote its parts by $A_0,W$, where $|A_0|=r$. We claim that the points of $W$ lie in different components of the incidence graph after deleting $A_0$. Otherwise take a shortest path between two distinct points of $W$ in this graph. If the path uses just one label and that label is matched to an $A_0,W$-pair, choose the point of $W$ in that pair as one end. If the path is longer, no label on it contains two points of $W$, and only its end labels meet $W$, by minimality. Thus each end has at least $r-2$ choices of a neighbor in $A_0$ whose matching label is unused. Choose distinct such neighbors and order the $r$ points of $A_0$ with these neighbors first and last. Fill the $r-1$ gaps with the remaining $r-1$ points of $W$. A point missing a neighbor can be assigned to a gap avoiding that neighbor, since at most two gaps meet it. We obtain a Berge cycle with at least $1+2+2(r-1)=k$ labels, a contradiction. Similarly, every $A_0$-ear uses at most two labels, since $r-1$ points of $W$ in other components suffice to close it. By Section~\ref{uni:complete}, each component with at least two points has exactly two labels. A component with one point has at most $\binom r{r-1}=r$ labels. Counting also the possible label $A_0$, we obtain $e(H)\le1+r(n-r)=L$.
	
	We may therefore assume that $G$ contains no such subgraph. We prove
	\[
	e(H)\le\max\left\{\binom{2r-1}2+2(x-1),\,
	(r-1)n-r(r-3)/2\right\}.
	\]
	If the $r$-core is nonempty then it has at least $r+2>w$ points. By Section~\ref{uni:delete}, the deletion threshold is at most $r-1$. The graph bound is convex for $2\le a\le r-1$. At $a=2$ it gives the first term, and at $a=r-1$ it gives $(r-1)n-(r+2)(r-3)/2$, strictly below the second term.
	
	Otherwise every induced graph admits successive deletions at degree at most $r$. With $u$ vertices left, $r+1\le u\le2r$, we have at most
	\[
	ru-\binom{r+1}2\le(r-1)u-r(r-3)/2
	\]
	edges, with equality in the comparison only at $u=2r$. While $u\ge2r+1$, delete a vertex of degree at most $r-1$ whenever possible. If none exists and there is more than one block, discard an end block lacking $\mathcal P_{r+1}$, retaining its attachment or any one point if it is a component. Such a choice exists by the two-subgraph bound, and another block of order at least $r+1$ remains. We show that a discarded block of order $h$ costs strictly less than $(r-1)(h-1)$. For $h\le2r$, this follows from $rh-\binom{r+1}2<(r-1)(h-1)$, since $h+r-1\le3r-1<\binom{r+1}2$ for $r\ge5$.
	
	Consider a larger end block or the single remaining block on $h\ge2r+1$ points with no low-degree vertex left to delete. The block is $2$-connected. Its circumference is at most $2r<h$, so it is non-Hamiltonian. Only its possible cut vertex can have degree below $r$ in the block. By Ning and Yuan~\cite[Theorem~1.6 and Definitions~1.2--1.3]{NY}, for $r\ge5$ the following alternatives suffice.
	\begin{itemize}
		\item There are $r$ vertices, called anchors, meeting every edge except possibly one. In the single-block case every outside vertex other than the ends of the possible exceptional edge is adjacent to all anchors. If there is no exceptional edge, we have the excluded $K_{r,r+1}$. Otherwise each end has at least $r-1$ neighbors among the anchors. Choose distinct such neighbors, one for each end, and make them consecutive in a cyclic order of the anchors. Insert the exceptional edge between them and fill the other $r-1$ gaps with distinct outside vertices adjacent to all anchors. This yields a cycle of length $2r+1$, a contradiction.
		
		For a discarded block choose $r$ outside vertices avoiding the one possible vertex of degree less than $r$. Together with the anchors they contain a $K_{r,r}$ with at most two edges missing. We show that this subgraph has $\mathcal P_{r+1}$. For prescribed ends in one part, omit from the other part one end of each missing edge. Retain $r-2$ vertices there and $r-1$ in the first part, including the prescribed ends. The remaining complete bipartite graph has a path between the ends of length $2r-4\ge r+1$. For ends in opposite parts choose a uniformly random alternating spanning order with these ends. A missing edge incident with a prescribed end occurs with probability at most $1/(r-1)$. Each other missing edge occurs with probability $(2r-3)/(r-1)^2$, since the order has $2r-3$ internal adjacencies. As $2(2r-3)/(r-1)^2<1$ for $r\ge5$, some order avoids both missing edges. Two disjoint paths extend $\mathcal P_{r+1}$ to the whole block as before, a contradiction.
		\item The block is a subgraph of a member of $F_1$ or $F$. Outside two or three distinguished points the host consists of cliques of order at most $r-1$, each joined to at most two distinguished points, with one possible clique of order $r$ in the two-point case. The ordinary cliques contribute at most $(r+2)/2$ edges per vertex and the exceptional one at most $r/2$ extra in total. Including the distinguished points gives at most $(r+2)(h-1)/2$ edges. If only one distinguished point is present each outside vertex costs at most $(r+1)/2$, which also suffices. The bound is strictly below both $(r-1)(h-1)$ and $(r-1)h-r(r-3)/2$.
	\end{itemize}
	Each discarded block costs less than $r-1$ edges per deleted vertex, and each single deletion costs at most $r-1$ edges. Restoring the deleted vertices therefore proves the claimed bound for $G$.
	
	For $r\ge6$ the second expression in the graph bound equals $L$ at $x=(r^2-r+2)/2$, and the first is no larger there. The common upper bound there is at most $r^2(r+1)/2\le \binom{2r-2}r=D$, since the last inequality holds at $r=6$ and the ratio of the right side to the left side increases with $r$. For smaller $x$ use $D$, and for larger $x$ use the slope of $L$.
	
	At $(r,k)=(5,11)$ we have $L=5n-24$ and the graph bound is $\max\{2n+18,4n-5\}$. For $11\le n\le14$ the value $A=128$ was established in Section~\ref{all:core}. Use $B\ge60$ at $n=15,16$, $A=130$ at $n=17$, and $L$ from $n=19$ onwards. At $n=18$ the only possible violation is $e(G)=67$. Equality in the graph bound requires an empty 5-core, no discarded end block, and deletions of degree four down to ten points with 35 edges. The induced graph on these ten points has minimum degree at least five, as nine points can have at most $5\cdot9-15=30$ edges. Restore the last deleted vertex and add edges among the ten original points whenever their current degree sum within the ten is at least eleven. A Hamilton cycle on the eleven points would lift through these additions, by the switching argument in the degree test with no prescribed pairs.
	
	In the resulting graph on ten points every nonuniversal vertex has degree five. Indeed, any nonneighbor would have degree at least five, so degree at least six would allow another addition. Each nonuniversal vertex therefore has four nonneighbors. Since at most ten edges are missing, there are either no nonuniversal vertices or exactly five. In the first case the restored vertex and the clique form a Hamiltonian graph. In the second case the five nonuniversal vertices are independent and adjacent to all five remaining vertices, which we call anchors. All ten missing edges lie in the independent set, so the original graph on ten points already had this form. If the restored vertex has a neighbor in the independent set, choose a second neighbor. If both neighbors are in the independent set, insert the three-vertex path through the restored vertex in one gap of a cyclic order of the anchors. Fill three other gaps with the remaining independent vertices and use one edge between anchors. If the second neighbor is an anchor, insert the restored vertex and its independent neighbor next to that anchor and fill the four remaining gaps separately. Both cases yield a Hamilton cycle. Thus all four neighbors are anchors, contrary to the exclusion of a $K_{5,6}$ with one missing edge.
	
	\paragraph{Unmatched labels when $t=r$.} Suppose an unmatched label exists. Let $v$ be the number of nonisolated points of $J$. Each has degree at least $r+1$ in $J$, so all survive the deletion sequence and $v\le k-a$. By counting incidences of pairs and labels,
	\[
	0<|\mathcal U|-e(J)\le
	e(J)\left(\frac{\binom{v-2}{r-2}}{\binom r2}-1\right)
	\le \binom vr-\binom v2.
	\]
	In particular $v\ge r+3$. If $v\ge s$, the set of nonisolated points must be complete in $H$. Indeed $2\le k-v\le3$, and for $1\le i\le k-v$ prescribed pairs forming a linear forest, the degree test extends them to a Hamilton cycle on these $v$ points in $J$ with the prescribed pairs added. A witness to failure would have degree at most $\lfloor(v+i-1)/2\rfloor\le r$, and $v\ge i+3$. All other steps have distinct representatives among these $v$ points, so completion would give a complete $s$-set. Hence $v\le s-1$, already a contradiction at $(5,11)$. Also $a\le r-1$ since $v\ge r+3$.
	
	Since $\binom vr-\binom v2$ increases for $v\ge r+3$, using $v\le\min\{k-a,s-1\}$ in the graph bound gives
	\[
	e(H)\le
	\begin{cases}
		Y+2x+2s-3,&a=2,\\
		Y+3x+s-1,&a=3,\\
		\binom{k-a}r+a(x+a-3),&4\le a\le r-1.
	\end{cases}
	\]
	For $x\le s-3$ the first two bounds are at most $Y+4(s-2)\le D$, since $\binom{s-1}{r-1}\ge4(s-2)$. For $x\ge s-3$ both are at most $Y+4(x+1)$. The last expression is convex in $a$, so only $a=4,r-1$ remain.
	
	For $r\ge6$ the endpoint $a=r-1$ is at most $D/r+(1-1/r)L$. Indeed it suffices that
	\[
	D+(r-1)\binom wr+r(r-1)\ge r\binom{w+1}r .
	\]
	For $r=6,7$ this follows by substituting $w=r+1,r+2$. For $r\ge8$ we have $\binom{2r-2}r\ge r\binom{r+3}3$, by comparing successive ratios. For $a=4$ and $r^2\ge4s$, we have $D-Y=rD/s\ge4D/r$ and $L-rx=\binom wr+r(r-3)\ge r$. Hence $Y+4(x+1)\le(1-4/r)D+(4/r)L$. For $(r,k)=(6,13)$ and $(7,16)$, let $x_0=32$ and $244$, respectively. At $x=x_0$ direct substitution yields $Y+4(x+1)\le\min\{D+3x/(r-1)-3,L\}$. Comparing slopes, we use $D+3x/(r-1)-3\le B$ for $x\le x_0$ and $L$ for $x\ge x_0$.
	
	This leaves $(r,k)=(5,12),(6,14)$ and $a=2,3,4$.
	
	For $a=2,3$ the first two bounds above are at most $Y+3x+16$, since $x\ge r+1$.
	
	\paragraph{The fourth threshold at $(5,12)$ and $(6,14)$.} At $a=4,\ x\ge r+1$ we claim
	\[
	e(H)\le\max\left\{Y+4(x+1)-\binom{k-6}{r-2}+1,\,
	Y+3x+17\right\}.
	\]
	Let $Q$ denote the surviving set, let $q=k-4$ and let $m=n-q=x+1$. If the first bound fails, then at most $4m$ members were lost in the deletions, so
	\[
	|\mathcal F[Q]|>\binom qr-\binom{q-2}{r-2}+1 .
	\]
	If a point is incident with $i\ge1$ surviving pairs outside $J$, it lies in at most $i+\binom{q-1-i}{r-1}\le1+\binom{q-2}{r-1}$ members, by convexity and $q\ge r+3$. The other points support at most $\binom{q-1}r$ members by the chain inequality. The sum is at most $\binom qr-\binom{q-2}{r-2}+1$, a contradiction. Now a missing pair in $J[Q]$ would lose all $\binom{q-2}{r-2}$ labels containing it. Thus $J[Q]$ is complete and all its representatives are internal. Completion forces $H[Q]$ to be complete.
	
	Each external label $f$ has nonempty private trace $P_f=f\setminus Q$ and core support $S_f=f\cap Q$. Since all pairs in $Q$ have internal representatives, $f$ is matched to a pair meeting $P_f$. Count $f$ when the first endpoint of this pair is deleted. Each deletion accounts for at most four labels, so
	\begin{equation}\label{upx:local}
		|\{f:\varnothing\ne P_f\subseteq Z\}|\le4|Z|
		\qquad (Z\subseteq V(H)\setminus Q).
	\end{equation}
	By Section~\ref{uni:complete}, every $Q$-ear has at most four labels. A four-label ear and a second ear disjoint in labels and private defining points must have the same endpoint pair. The same holds for two such three-label ears. Each singleton trace $\{z\}$ occurs at most once. Otherwise prescribe up to three steps forming a linear forest on $Q\cup\{z\}$. Supply any missing steps at $z$ from the two labels with this trace. If one step is needed, avoid the other points of its path and internal vertices of the other paths, at most three forbidden points. If two are needed, avoid the at most two internal vertices. The two supports have size $r-1\ge4$ and union of size at least five before the exclusions. At least three points remain in their union. Since each component of the forest has at most two available ends, we can choose one point from each support in different components, counting isolated points as components. The forest extends to a cyclic order with representatives in $Q$ on the other steps by Hall's theorem. By Section~\ref{uni:complete}, $Q\cup\{z\}$ would be a complete $s$-set, a contradiction.
	
	Let $\mathcal L$ consist of the external labels meeting $Q$. We claim that at most $m-2$ labels lie entirely outside $Q$. First, these labels contain no Berge cycle of length at least five. Otherwise, in the incidence graph, join two distinct vertices of this cycle to distinct points of $Q$ by disjoint paths, stopping at their first contacts. Each path uses a label off the cycle, since no cycle label meets $Q$. The longer arc contains at least three cycle labels. Together they form a $Q$-ear with at least five labels, a contradiction. If the claimed bound fails, choose an inclusion-minimal nonempty family of $b$ such labels with at most $b+1$ points in its support. Then $b\ge2$. Each proper nonempty subfamily has at least two more points than labels. Thus no point has degree one. If a partition of the labels into two nonempty families had at most one common point, their union would have at least $b+3$ points. Similarly, if deleting one label left two nonempty families with disjoint supports, they would have at least $b+3$ points in total. Hence the incidence graph on this family and its support is $2$-connected. Choose an incident point and label as terminals. Every terminal path has at most three internal labels, since closing it with the terminal incidence produces a cycle. By \hyperref[eq:D+]{(D+)} with $d=r,\ c=3,\ \beta=1$, the remaining $b-1$ labels have at least $b-1+r+1-3>b+1$ points in their union, a contradiction.
	
	Let $h=4$ if a four-label $Q$-ear exists and $h=3$ otherwise. Every cycle in the incidence graph of the private traces of $\mathcal L$ has at most $h$ labels. Indeed, if some consecutive labels admit distinct core contacts, the long arc between them gives an ear using all cycle labels. Otherwise all cycle labels have the same singleton support $\{a\}$. In the incidence graph with $a$ deleted, take a shortest path from $Q\setminus\{a\}$ to the cycle. From its first contact follow the cycle through all its labels and exit via the last label to $a$. This again gives an ear at least as long as the number of cycle labels.
	
	We set aside at most sixteen labels of $\mathcal L$ and delete some private points at a cost of at most two labels each. We then match the remaining labels to distinct pairs in their private traces.
	
	\smallskip\noindent\emph{Case $h=4$.}
	Fix a four-label ear with ends $a,b$ and let $D_0$ be the set of its three private points. Set aside its labels in $\mathcal L$ and all members of $\mathcal L$ with private trace contained in $D_0$. This costs at most $4+4|D_0|=16$ by~\eqref{upx:local}. Repeatedly delete points outside $D_0$ of current $\mathcal L$-degree at most two, discarding their incident labels. Each remaining label $f$ contains a private point $x$ outside $D_0$. Since $x$ now lies in at least three labels, we may choose another label through $x$. Whenever two such labels admit distinct core contacts, these contacts must form the pair $\{a,b\}$. Otherwise their two-label ear combines with the fixed ear to give a forbidden cycle. Hence $S_f$ is a singleton or $\{a,b\}$, and $|P_f|\ge r-2\ge3$.
	
	\smallskip\noindent\emph{Case $h=3$.}
	Repeatedly delete private points of current $\mathcal L$-degree at most two with their incident labels. A surviving singleton trace $P_f=\{x\}$ forces a repeated pair trace. Choose $g$ through $x$ with another private point $y$, using the singleton bound. For any label $j\ne g$ through $y$ we have $P_j\subseteq\{x,y\}$. Indeed, any further point $z$ of $P_j$ lies in at least three labels and is outside $P_f$. Thus there is a label $i$ through $z$ outside $\{f,g,j\}$, so $f,x,g,y,j,z,i$ gives a four-label ear since $|S_f|\ge2$. As $y$ has degree at least three and at most one singleton trace, some such $j$ has trace $\{x,y\}$. Interchanging $g$ and $j$ shows that $P_g=\{x,y\}$ as well.
	
	Any repeated pair trace $\{x,y\}$ forms an isolated component on $x,y$ among the surviving labels. Indeed, if a third label at $x$ had a further private point, we could start with the two copies joined at $y$ and continue through $x$ as above to form a four-label ear. The same holds with $x,y$ interchanged. Such a component gives a three-label ear with a choice of endpoint pairs, using the two copies and a third label at $x$. Two such components would therefore give a forbidden cycle. Set aside the labels of this one possible component, at most eight by~\eqref{upx:local}. All remaining traces have size at least two, and no pair trace repeats.
	
	\smallskip\noindent\emph{Matching and counting.}
	Suppose a maximum matching to private pairs misses a remaining label. The alternating search used above yields a family of reachable labels whose private traces contain fewer distinct pairs than there are labels in the family. Let $J$ be the graph of these pairs. Every edge of $J$ is matched to a distinct reachable label. Thus any cycle in $J$ lifts to a private incidence cycle of $\mathcal L$, so $J$ has circumference at most $h$. Each reachable trace induces a clique in a single block.
	
	For $h=3$ the blocks containing edges are single edges and triangles. A single edge supports at most one label. A triangle supports at most three labels. Indeed, since pair traces do not repeat, four labels would include two full traces or one full trace and all three pairs. In the first case use the two full traces in the middle and choose distinct private points in the two end labels, with the third point between the middle labels. In the second case, on points $x,y,z$ use traces $xy,xz,xyz,yz$ in order, with connectors $x,z,y$. In both cases the first and last labels admit distinct core contacts, since their traces have size at most three and $r\ge5$. We obtain a four-label ear, a contradiction.
	
	For $h=4$ each reachable trace has size three or four, since it induces a clique and $J$ has circumference at most four. A $K_4$ is an entire block, since an outside path joining two of its vertices gives a cycle of length at least five. It supports at most six labels. In rank six only the full trace with support $\{a,b\}$ is possible. In rank five each triple has support $\{a,b\}$, so there are at most four triple labels. If one occurs, its private point outside $D_0$ belongs to every full trace, forcing the singleton supports of those labels into $\{a,b\}$. Thus at most two full traces occur. With full traces alone, five labels would give a five-label ear through the four private points, since their singleton supports are distinct. In any other block each triangle supports at most one label and has at least two edges in no other triangle. Indeed, triangles $uxp,xvy$ on two edges of $uxv$ give the five-cycle $v,y,x,p,u,v$ if $p\ne y$ and a $K_4$ otherwise. Thus we can assign a distinct edge to each such triangle.
	
	In either case each block supports at most as many reachable labels as it has edges. Summing over the blocks contradicts the choice of $J$. Hence the required matching exists. The resulting matched graph on the $v$ surviving private points has circumference at most four, hence at most $2v$ edges by Erd\H{o}s--Gallai. Consequently
	\[
	e(H)-\binom qr\le (m-2)+16+2(m-v)+2v=3m+14.
	\]
	
	This proves the second bound since $m=x+1$.
	
	For $r=5$ the two affine functions in the maximum are $41+4x$ and $73+3x$. Both are at most $123+3x/4\le B$ for $x\le21$ and at most $31+5x=L$ for $x\ge21$. For $r=6$ the two functions are $145+4x$ and $227+3x$. Both are at most $D=462$ for $x\le61$ and at most $46+6x=L$ for $x\ge61$. This completes the upper bound.\par Together with the constructions and all preceding ranges, this proves Theorem~\ref{thm:large}.\hfill$\square$
	
	\subsection{Consequences for the dependence on the order}\label{drop}
	For every fixed $r\ge3$ and $k\ge r+5$, we have $E_{r,k}(n)=L$ for all sufficiently large $n$. Indeed, when $r\ge5$, the terms $A$ and $B$ have leading coefficients $2/(r-1)$ and $3/(r-1)$, respectively, on the residue classes where they are defined. Both coefficients are smaller than that of $L$.
	
	For $r=3,4$ we have $k\ge2r+1$, so $L$ has coefficient $\binom t{r-1}$. This is at least $3$ when $r=3$ and at least $4$ when $r=4$. The coefficient of $B$ is $3$ or $1$, respectively. Equality is possible for triples at $k=8$, where $B=L=3n-5$ whenever $B$ is defined. Here $A=n+14$ is defined at even orders and exceeds $L$ only at $n=8$. For $r=4$ and $k=9$ the last order at which $A>L$ is $n=13$. Thus $14$ is the least order from which $L$ is always optimal in this case.
	
	If the maximum ever falls, its largest decrease occurs on passing from $k+r-3$ to $k+r-2$. Let $[u]_+=\max\{u,0\}$. We claim that
	\[
	\max_{n\ge k}\,[E_{r,k}(n)-E_{r,k}(n+1)]_+
	=\left[\binom{k-2}r+2-E_{r,k}(k+r-2)\right]_+ .
	\]
	Indeed, $L$ and $B$ are nondecreasing on their domains. Only the loss of $A$ at $d=q(r-1)$, $q\ge1$, can give a decrease.
	
	At the next order after $d=q(r-1)$ we have $x=q(r-1)+2$. There $L$ has increased by at least $2(q-1)$ from its value at $q=1$, directly from its four formulas. For $r=3$ the summand $3x$ in $B$ is $6q+6$. For $r\ge4$ the corresponding summand is $4$ at $q=1$ and at least $3q\ge4+2(q-1)$ at $q\ge2$. The corresponding increase in $A$ immediately before the decrease is $2q-2$. Thus the decrease cannot exceed the one at $q=1$, proving the identity.
	
	Fix $r$ and let $n=k+r-2$. As $k\to\infty$, we have $L/\binom kr\to(r+1)/2^r<1$, whereas $B/\binom kr\to1$. Thus, for all sufficiently large $k$, the largest decrease is $\binom{k-3}{r-1}-10$ for $r=3$ and $\binom{k-3}{r-1}-2$ for $r\ge4$.
	
	Theorems~\ref{thm:small}--\ref{thm:large} determine the maximum number of edges. When two constructions attain the same maximum, which families are extremal? More generally, how many edges must one add or delete to turn a near-extremal family into an extremal one?
	
	\section*{Funding}
	Leilei Zhang's work was supported by the National Natural Science Foundation of China (Grant Nos.~12601664, 12571365), JSPS KAKENHI (Grant No.~25KF0036), the Hubei Provincial Natural Science Foundation of China (Grant No.~2025AFB309), the China Postdoctoral Science Foundation (Grant No.~2025M773113), and the Fundamental Research Funds for the Central Universities, Central China Normal University (Grant No.~CCNU24XJ026).
	
	\section*{Declarations}
	
	\noindent \textbf{Conflict~of~interest}:
	The authors declare that they have no known competing financial interests or personal relationships that could have appeared to influence the work reported in this paper.
	
	\noindent \textbf{Data~availability}:
	Data sharing is not applicable to this paper as no datasets were generated or analyzed during the current study.

	\noindent \textbf{AI~usage}:
	The authors used ChatGPT (OpenAI) to assist with language editing and the refinement of the presentation of the manuscript. The authors carefully reviewed and revised all AI-assisted text and take full responsibility for the content of the manuscript.
	
	\clearpage\phantomsection
\end{document}